\documentclass[11pt,reqno]{amsart}
\usepackage[letterpaper,margin=1in]{geometry}
\usepackage[T1]{fontenc}
\usepackage[utf8]{inputenc}
\usepackage{lmodern,microtype,amsmath,amssymb,amsthm,mathtools,mathrsfs}
\usepackage{enumitem,booktabs,tabularx,array,xurl,needspace}
\usepackage{placeins}
\usepackage{tikz}
\usetikzlibrary{arrows.meta,positioning,calc,decorations.pathreplacing,fit,patterns,matrix}
\definecolor{figInk}{HTML}{28323C}
\definecolor{figBlue}{HTML}{245D83}
\definecolor{figRust}{HTML}{B5623E}
\definecolor{figSlate}{HTML}{597385}
\tikzset{
  ls line/.style={draw=figInk,line width=.5pt},
  ls arrow/.style={-{Stealth[length=1.7mm,width=1.2mm]},draw=figInk,line width=.6pt},
  ls cell/.style={draw=figInk,line width=.4pt,minimum size=5mm,inner sep=0pt},
  ls panel/.style={font=\small\scshape,anchor=west,text=figInk},
  ls note/.style={font=\footnotesize,text=figInk,align=left},
  ls fine/.style={font=\footnotesize,text=figInk,align=left}
}

\definecolor{figGrey}{HTML}{E9ECEF}
\usepackage[colorlinks=true,linkcolor=figBlue,citecolor=figBlue,urlcolor=figBlue]{hyperref}
\hypersetup{pdftitle={Linear saturation for Rota's basis conjecture in every rank, and two copies in almost every even rank},pdfauthor={Eren Ercan},bookmarksnumbered=true}
\setlist{itemsep=3pt,topsep=5pt,leftmargin=2.2em}

\allowdisplaybreaks[2]
\theoremstyle{plain}
\newtheorem{theorem}{Theorem}[section]
\newtheorem{maintheorem}{Theorem}
\newtheorem{introcor}[maintheorem]{Corollary}

\newtheorem{lemma}[theorem]{Lemma}
\newtheorem{proposition}[theorem]{Proposition}
\newtheorem{corollary}[theorem]{Corollary}

\newtheorem*{flagonline}{Corollary (online arrangements along a complete flag)}
\theoremstyle{definition}

\theoremstyle{remark}
\newtheorem{remark}[theorem]{Remark}

\newcommand{\GL}{\operatorname{GL}}
\newcommand{\SL}{\operatorname{SL}}
\newcommand{\Sym}{\operatorname{Sym}}

\newcommand{\End}{\operatorname{End}}

\newcommand{\tr}{\operatorname{tr}}
\newcommand{\sgn}{\operatorname{sgn}}
\newcommand{\Span}{\operatorname{span}}

\newcommand{\Z}{\mathbb Z}
\newcommand{\Q}{\mathbb Q}

\newcommand{\C}{\mathbb C}

\newcommand{\Fp}{\mathbb F_p}

\newcommand{\Schur}{\mathbb S}
\numberwithin{equation}{section}
\title[Linear saturation for Rota's basis conjecture]
{Linear saturation for Rota's basis conjecture in every rank, and two copies in almost every even rank}
\author{Eren Ercan}
\date{7 December 2026}

\begin{document}

\begin{abstract}
For every $k\ge\lceil n/2\rceil$, any $n$ bases of an $n$-dimensional vector space over a field of characteristic zero can be arranged into $kn$ transversal bases that use each input vector exactly $k$ times. More generally each basis may be replaced by $k$ independently chosen bases, and every arriving basis is placed irrevocably, in any adaptive order, in a prescribed cyclic interval of $n$ outputs. The same holds, on destinations fixed in advance, in every positive characteristic outside a finite set of primes depending only on $n$. In characteristic zero, multiplicity two suffices, again online, in almost every even rank and in every rank from $p-2$ to $p+4$ around each odd prime $p$. In the covered odd ranks $n\ge3$, two is the least online multiplicity over $\mathbb C$.

For regular matroids, a nonzero Alon--Tarsi count in even order $m$ gives Rota's basis conjecture in ranks $m$ and $m+1$. Hence the Alon--Tarsi conjecture implies Rota's basis conjecture for every regular matroid, including all graphic and cographic matroids. Known counts give every rank through $121$, and ranks $q$ and $q+2$ for every odd prime $q$. Regular matroids also have balanced twofold arrangements in almost every rank of either parity, and in rank $n\ge3$ one transversal basis through any prescribed element can be used $k$ times in a balanced arrangement for every $k\ge\lceil(n-1)/2\rceil$.

In every rank $n$ in characteristic zero, let $P$ be the largest prime at most $n+1$. After any $P-1$ vectors of each basis are prescribed, there are $n$ transversal bases that contain all of them, use each input vector at most twice and cover at least $n^2-(n-1)(n+1-P)$ of the $n^2$ input vectors.
\end{abstract}
\maketitle

\section{Introduction}
Rota's basis conjecture asks whether the labels of $n$ bases
$B_1,\ldots,B_n$ of an $n$-dimensional vector space can be partitioned
into $n$ transversal bases \cite{HuangRota}. A transversal takes one
vector from each $B_i$. We call $i$ its colour and distinguish the
labels of equal vectors. Imagine writing each basis in a row. Rota
asks for a permutation of each row that makes every column a basis.

At multiplicity $k$ there are $kn$ columns, and a balanced arrangement
uses each original label exactly $k$ times. One can ask more: at each
of the $k$ arrivals of a given colour, allow a fresh basis. Each vector
of that basis must then be placed exactly once. Our first theorem fixes
the destination columns before any of the bases are known.

\begin{maintheorem}[Cyclic linear saturation]
\label{intro:linear-saturation}\label{thm:linear-online-frames}
Let $n\ge1$ and $k\ge\lceil n/2\rceil$. Over any field of
characteristic zero, index $kn$ inputs and outputs by $\mathbb Z/(kn)$
and give input $s$ colour $s\bmod n$. There is a rule that places the
arriving basis at $s$ bijectively in the outputs
\[
                          s,s+1,\ldots,s+n-1\pmod{kn}
\]
so that every output is a transversal basis. The first bijection may
be prescribed. Each later input index and basis may depend on all
earlier placements, which are irrevocable.
\end{maintheorem}

At output $t$ the indices $t-n+1,\ldots,t$ represent every colour.
Taking identical bases at the $k$ inputs of each colour therefore
gives balanced repetition on the original labels. Yeliussizov obtained
balanced repetition over $\mathbb C$ from semistability of the
Levi-Civita tensor \cite[Theorem~2 and Remark~23]{Yeliussizov}.
Hernandez Juan proved a rank-dependent threshold over every field
\cite[Theorem~1.3 and Corollary~4.2]{HernandezJuan}.
For finite matroids, an offline threshold $O(n^{7/2}\log(2n))$ is
available in the author's companion manuscript \cite{ErcanRepetition}.

\Needspace{8\baselineskip}
\begin{maintheorem}[Two bases per colour]\label{thm:main-density}
Over every field of characteristic zero, outside
$O_\epsilon(X^{9/10+\epsilon})$ even ranks $n\in[X,2X]$, there are
fixed destinations on $2n$ outputs for two independent bases of each
colour. The bases can be placed irrevocably in any adaptive arrival
order, with any prescribed first bijection. Using the Riemann hypothesis
(RH), the exceptional set has size $O(X^{2/3}\log^2 X)$.
The same placement holds in every positive rank in $[p-2,p+4]$ and in
ranks $2p,2(p-1)$ for every odd prime $p$.
\end{maintheorem}

In each covered odd rank $n\ge3$ the least online multiplicity over
$\mathbb C$ is two: Bollen and Draisma proved the obstruction at
multiplicity one \cite{BollenDraisma}. The signed count also attains
the least positive degree, $2n$, of a homogeneous
$\mathrm{SL}_n(\mathbb C)^n$-invariant nonzero at the alternating tensor
(Proposition~\ref{prop:balanced-invariant-frames} and
Corollary~\ref{cor:odd-optimal-online-invariant}). A nonzero
Alon--Tarsi count in order $n+1$ gives both minima in rank $n$
by bordering. The Alon--Tarsi conjecture would therefore determine
both minima in every odd rank $n\ge3$.

When $n\ge3$ is odd and $p-2\le n\le p+4$ for some odd prime $p$,
the two lists of $n$ transversal bases can also be chosen to use two
specified colours in full in each list. Each other colour omits at most
one label per list, and together the lists use every label twice
(Corollary~\ref{cor:odd-complementary-exact}).

\begin{maintheorem}[An ordinary square with prescribed labels]
\label{intro:ordinary-defect}
Let $p$ be the largest prime at most $n+1$ and put $s=n+1-p$.
Over a field of characteristic zero or $p$, designate any $p-1$
labels in each input basis. There exist $n$ transversal bases that
contain every designated label, cover at least $n^2-(n-1)s$ distinct
labels and use each label at most twice. One specified input occurs
in full and every other input omits at most $s$ labels.

When the placement rule chooses the labels on arrival, it can use
the first input and one further named input in full for $n\ge2$.
In any adaptive order the resulting square then covers at least
$n^2-(n-2)s$ labels.
\end{maintheorem}

Montgomery and Sauermann give disjoint transversal bases numbering
$(1-o(1))n$ and cover all labels by $(1+o(1))n$ transversal bases in
an arbitrary matroid \cite{MontgomerySauermann}. Here the size of the
square is fixed. In Theorem~\ref{intro:ordinary-defect}, a regular
subgraph of its cells carries the prescribed labels and its complement
carries distinct choices in each row. A generic quotient separates
the two determinants. It also permits an intermediate disclosure rule:
each priority list can be placed as it arrives and the remaining cells
can subsequently be filled in any row order
(Corollary~\ref{cor:priority-two-stage}). The largest-prime estimate
gives $s=O(n^{0.52})$ by Li, or $O(n^{0.525})$ by Baker, Harman
and Pintz \cite{Li,BakerHarmanPintz}.

\begin{maintheorem}[One transversal through a prescribed label]
\label{intro:regular-rota}
Let $B_1,\ldots,B_n$ be bases of a rank-$n$ regular matroid, $n\ge3$.
For each label $e$ there is a transversal basis $T$ containing $e$
such that for every $k\ge\lceil(n-1)/2\rceil$ there are transversal
bases $T_1,\ldots,T_{k(n-1)}$ satisfying the multiset identity
\[
             k(B_1\sqcup\cdots\sqcup B_n)
                 = kT\;\sqcup\;T_1\sqcup\cdots\sqcup T_{k(n-1)}.
\]
For arbitrary bases over a field of characteristic zero, such a $T$
exists for all even $k\ge K(n)$, for a bound depending only on $n$.
\end{maintheorem}

All $k$ copies of each label of $T$ have already been used on the
right. Thus the remaining columns avoid $T$ altogether. In a graph,
$B_1,\ldots,B_n$ are spanning trees on $n+1$ vertices. One may name an
edge in advance and retain the same rainbow spanning tree through that
edge as the multiplicity varies. The proof selects the vectors of $T$
and their complementary hyperplanes at the same time
(Figure~\ref{fig:marked-rank-step}).

\begin{introcor}[Two consecutive ranks for regular matroids]
\label{intro:adjacent-regular}
If the numbers of even and odd Latin squares of even order $m$ differ,
Rota's basis conjecture holds for every regular matroid of ranks $m$
and $m+1$. In particular it holds in every rank through $121$, and in
ranks $q$ and $q+2$ for every odd prime $q$.
\end{introcor}

The same rank step transfers the twofold theorem to regular matroids in
both parities, with the exceptional-set bounds of
Theorem~\ref{thm:main-density}. In each covered odd rank one may require
a doubled transversal through a specified label. The odd-rank
construction uses the input bases jointly. Its proof also applies to
linear representations admitting simultaneous good reduction at two,
and, at multiplicity two, at three (Theorem~\ref{thm:marked-rank-step}).

\begin{table}[!tbp]
\caption{Principal results in rank $n$.}
\label{tab:results}
\small\renewcommand{\arraystretch}{1.14}
\begin{tabularx}{\textwidth}{@{}p{.223\textwidth}X@{}}
\toprule
Input or object & Conclusion and location \\
\midrule
Independent bases in characteristic zero &
All $k\ge\lceil n/2\rceil$ on a fixed cycle
(\ref{intro:linear-saturation}); also $k=(n-1)/2$ in rank $7$
and in ranks $n=2^a+1$, $a\ge2$
(\ref{cor:dyadic-critical-width}, \ref{prop:rank-seven-boundary}). \\
Two bases per colour &
In characteristic zero, almost every even rank and $[p-2,p+4]$, $2p$, $2(p-1)$ for odd
primes $p$ (\ref{thm:main-density}, \ref{arch:families}).
Under RH two ordinary squares can jointly use every label twice
with at most $(n-1)(\log n)^2L(n)$ omissions each in almost every
even rank, for any nondecreasing $L\to\infty$ (\ref{cor:log-squares}). \\
One square &
In characteristic zero or $p$, the largest prime $p\le n+1$
controls every row's prescribed labels (\ref{intro:ordinary-defect}).
On a fixed cycle over every field, $m\ge n\ge2$ inputs omit at most
$\lfloor(n-1)^2/4\rfloor$ labels in total; $m-n+2$ inputs occur
in full (\ref{thm:online-winding-packing}). \\
Regular matroids &
A fixed transversal repeats throughout the linear range
(\ref{intro:regular-rota}). An even-order Alon--Tarsi count
gives ordinary squares in two consecutive ranks (\ref{intro:adjacent-regular});
twofold holds in almost every rank of both parities (\ref{cor:regular-density}). \\
Signed graph counts &
In degree $r$, a simple regular bipartite graph with a pinned count
prime to $p$ exists exactly for $r\le2p-2$ (\ref{thm:sharp-prime-content}).
Every such count in degree $r$ is divisible by
$\prod_p p^{\lfloor r/(2p-1)\rfloor}$ (\ref{thm:prime-power-content}). \\
Cyclic colourings &
At circumference $m\ge n$, the signed count with given windings
equals the number of labelled tournaments with those scores
modulo $2^m$ (\ref{thm:winding-tournament}). \\
One shared subspace &
In characteristic zero, in almost every even $n$, a onefold square exists with
$n/2-O_\epsilon(n^{7/12+\epsilon})$ arbitrary inputs and
all remaining bases adapted to one subspace of the prescribed dimension
(\ref{shared:near}). \\
Arbitrary matroids &
A specified transversal has an attained maximum frequency given by a
minimum over flats. Its possible values are exactly the fractions in $[0,1]$
of reduced denominator at most $n-1$, all realized over $\mathbb Q$
(\ref{cor:maximum-mark-frequency}). \\
Alternating tensor &
In every even rank the Alon--Tarsi conjecture at that order is
equivalent to smoothness, normality or seminormality of the invariant quotient curve
(\ref{thm:at-quotient-curve}). The full orbit closure fails seminormality in every rank $n\ge3$ (\ref{prop:full-seminormal}). \\
\bottomrule
\end{tabularx}
\end{table}

\subsection{From a signed count to an online placement}
Let $A(G)$ be the signed count of ordered factorizations of an $n$-regular
bipartite graph $G$ into perfect matchings. Prescribing the order at
one input divides this integer by $n!$. If $A(G)/n!$ is nonzero in
the field, the signed sum of products of output determinants remains
nonzero after a suitable placement of each arriving basis. At the last
arrival this sum is a single product. Lemma~\ref{lem:frame-residual} proves the online rule.

For the cyclic graph the signed count is, up to orientation, the trace
of the $m$th power of one operator $T_n$ on a tensor product of
exterior powers. The summand indexed by the staircase partition has dimension
$2^{\binom n2}$, and the transfer acts there as the identity.
On each other multiplicity space $T_n$ preserves an integral lattice on
which it is divisible by two. Hence
\[
          \operatorname{tr}(T_n^m)\equiv 2^{\binom n2}\pmod{2^m}.
\]
At $m=kn>\binom n2$ this gives Theorem~\ref{intro:linear-saturation}.
Retaining the individual torus weights gives the tournament congruence
in Table~\ref{tab:results}. At an extremal weight there is only one
colouring. Its unit coefficient gives the bound over every field. More generally,
when some groups of positions in a row are alternated separately, a
nonzero tensor yields both irrevocable placements and a distribution
on successful lists. If input $i$ has $r_i$ positions and one fixed
basis, every one of its labels has mean use $r_i/n$
(Proposition~\ref{prop:grouped-occupation-distribution}).

For Theorem~\ref{thm:main-density} the graph has two inputs per
colour, and we seek a nonzero pinned count modulo a prime $p$ near
$n$. Write $h=n-p+1$. Summing the final $p-1$ matchings leaves a
polynomial controlled by $h$ matchings on a board with one row and
column deleted. A nonzero determinant coefficient in dimension $h$
then gives a rank-$n$ graph when the auxiliary blocks fit.
The exceptional ranks are bounded by counting pairs $(n,p)$ for
which $p$ divides the chosen coefficient. The unconditional exponent
comes from Theorem~\ref{thm:cubic-without-critical-line}; the RH
estimate and the count of admissible characteristics are in
Theorem~\ref{thm:rota-logarithmic-exception}.

In the marked rank step, $n=m+1$. After selecting $T$, one omits its vector
in every nonpivot input and appends $k$ copies of $T$. A coefficient
of $m$ linear forms restores the other pivot labels with their correct
multiplicities (Figure~\ref{fig:marked-rank-step}). In characteristic
two that coefficient is the $k$th power of a determinant for every
$k$. This is the arithmetic reason that one selection of $T$ works
throughout the linear range in Theorem~\ref{intro:regular-rota}.

\FloatBarrier
\Needspace{32\baselineskip}
\begingroup\small\tableofcontents\endgroup
\medskip

\section{A signed coefficient that produces transversal bases}
\label{mod:graphs}

Fix a volume form on an $n$-space $V$. For input matrices $B_i$
write $D(B)=\prod_i\det B_i$. On generic matrices denote this
polynomial by $D_n$ and put
\[
          t_{j_1\ldots j_n}=\det(B_1e_{j_1},\ldots,B_ne_{j_n}),
          \qquad R_n=\mathbb Q[t_{j_1\ldots j_n}].
\]
A balanced product of mixed minors uses each labelled vector the
same number of times. We allow any multiplicity $k\ge1$ and put $d=kn$.

Consider a simple bipartite graph $G$ with ordered vertex sets
$\{1,\ldots,d\}$ and
$\{(j,a):1\le j\le n,\ 1\le a\le k\}$.
The vertices on the first side will index transversal columns.
The vertex $(j,a)$ on the second side denotes the $a$th copy of the
$j$th input basis.  Suppose that every vertex has degree $n$ and that
each column vertex is adjacent to exactly one copy of each input basis.
Order the edges at a column by the input-basis index $j$, and order the
edges at a basis-copy vertex by their column indices.

At every basis-copy vertex assign its $n$ basis vectors bijectively to
its incident edges, and weight this assignment by its permutation sign.
At every column take the determinant of its incident vectors, in
input-basis order.  The sum of the resulting signed products is an
integral polynomial, denoted by $\Phi_G(B)$.  In every term each original
label occurs once at each copy of its input basis, hence exactly $k$
times in total.  Thus every determinant product appearing in $\Phi_G$
is a balanced $k$-fold transversal product.

For the same graph, a proper edge-colouring with colours $1,\ldots,n$
is an ordered factorization into $n$ perfect matchings.  Write
$\pi_c$ for the permutation from the ordered column side to the
ordered basis-copy side defined by colour $c$, and set
\[
 A(G)=\sum_{(\pi_1,\ldots,\pi_n)}
                 \prod_{c=1}^{n}\operatorname{sgn}(\pi_c).
\]
The sum runs over the ordered factorizations of $G$.

\begin{proposition}\label{mod:graph-identity}
There is a sign $\eta_G\in\{1,-1\}$, determined only by the orders of
the edges, for which
\begin{equation}\label{mod:graph-polynomial}
 \Phi_G(B)=\eta_G A(G)D(B)^k.
\end{equation}
Consequently $A(G)\ne0$ gives a balanced $k$-fold arrangement for every
list of $n$ labelled bases over every characteristic-zero field.
\end{proposition}

\begin{proof}
Temporarily allow the $k$ copies of every input basis to vary
independently.  The definition of $\Phi_G$ is multilinear and
alternating in the $n$ vectors at each basis-copy vertex.  The space
of alternating $n$-forms is one-dimensional, so
\[
 \Phi_G((B_{j,a})_{j,a})
       =\Phi_G((I_n)_{j,a})\prod_{j,a}\det B_{j,a}.
\]
Specialize $B_{j,a}=B_j$.

At the coordinate bases a summand is zero unless the edge labels form
a proper edge-colouring.  For a proper colouring its sign is the
product of the local permutation signs at all vertices.  Reorder the
edges first by column and colour, then by colour and column, and then
by colour and basis-copy vertex.  Comparing this order with the
order by basis-copy vertex and colour shows that this product is
$\eta_G\prod_c\operatorname{sgn}(\pi_c)$.  The two transpositions of
a $d$ by $n$ rectangular ordering have the same sign and cancel;
$\eta_G$ is the fixed sign comparing the original column order of
the edges with their basis-copy order.  This proves
\eqref{mod:graph-polynomial}.

For nonsingular input bases the right side is nonzero in characteristic
zero.  Therefore at least one product of determinants in the defining
sum is nonzero.  Its $kn$ columns are the required transversal bases.
\end{proof}

The signed count also has a coefficient expression.  If
$Z=(z_{tv})$ is a $d$ by $d$ matrix of independent variables, then
\begin{equation}\label{mod:matching-coefficient}
 A(G)=\left[\prod_{(t,v)\in E(G)}z_{tv}\right]\det(Z)^n.
\end{equation}
Indeed the $n$ determinant factors specify the ordered perfect
matchings.  In particular, all the scalars in
Proposition~\ref{mod:graph-identity} have an integral normalization.

We shall use the normalized integer
\begin{equation}\label{mod:normalization}
 U(G)=\frac{A(G)}{n!}.
\end{equation}
To see integrality, choose one column vertex and fix the complete
order of its incident colours.  Permuting all colours acts freely
on the set of ordered factorizations, preserves their signs, and
gives precisely $n!$ factorizations for each fixed order.  Thus
$U(G)$ is the signed sum with this order prescribed.  Formula
\eqref{mod:normalization} is an equality of integers; its use in
characteristic $p$ will always mean reducing this integer after
the root order has been fixed.

\subsection{An integral identity with one fixed basis-copy assignment}
\label{sec:normalized-integral-graph}

Let $G$ satisfy the graph hypotheses of
Proposition~\ref{mod:graph-identity}, in rank $n$ and multiplicity $k$,
and put $d=kn$.  Recall that $A(G)$ is its signed ordered
factorization count and $U(G)=A(G)/n!\in\mathbb Z$.
The division by $n!$ can also be performed at the level of the
determinantal identity.

\begin{theorem}\label{thm:normalized-integral-graph}
There is an integral polynomial $\Psi_G$ which is a signed sum of
balanced $k$-fold products of transversal determinants and satisfies
\begin{equation}\label{eq:normalized-integral-graph}
                   \Psi_G(B)=\eta_G U(G)D(B)^k
\end{equation}
as a polynomial identity over $\mathbb Z$.  Here $\eta_G$ is the
orientation sign in Proposition~\ref{mod:graph-identity}.
Consequently, if a field $K$ has characteristic zero and $U(G)\ne0$,
or has prime characteristic $\ell$ with $\ell\nmid U(G)$, every
list of $n$ labelled bases of $K^n$ has a balanced $k$-fold arrangement.
\end{theorem}

\begin{proof}
First keep all $d$ matrices at the basis-copy vertices independent;
write them as $B_v$, where $v$ runs over those vertices.  Choose one
vertex $v_0$.  At $v_0$ assign the $n$ columns of $B_{v_0}$ to its
incident edges in their fixed order, with no permutation sum.  At
every other basis-copy vertex perform the usual signed permutation
sum.  Taking the determinant at every transversal vertex defines an
integral polynomial $\widetilde\Psi_G((B_v)_v)$.

For $v\ne v_0$ the sum is alternating and multilinear in $B_v$.
Consequently it factors over $\mathbb Z$ as
\begin{equation}\label{eq:pinned-factorization}
 \widetilde\Psi_G=C(B_{v_0})\prod_{v\ne v_0}\det B_v .
\end{equation}
Simultaneous left multiplication by $g$ acts on the product of the
$d$ output determinants by $(\det g)^d$. Cancelling the $d-1$
input factors gives $C(gB)=(\det g)C(B)$. Setting $B=I$ and
using the density of invertible matrices over $\mathbb Q$ yields
$C(B)=C(I)\det B$ as an integral polynomial identity.
On coordinate frames the pinned order selects one colouring per
orbit of the colour permutations, so $C(I)=\eta_G U(G)$.
Identifying the input copies gives the asserted identity and the
field conclusions.
\end{proof}

\begin{figure}[tbp]
\centering
\begin{minipage}[c]{.41\textwidth}
\centering
\begin{tikzpicture}[x=.47cm,y=.47cm,font=\footnotesize]
 \fill[figRust!12] (0,0) rectangle (1,-8);
 \foreach \j in {0,...,3} {
   \pgfmathtruncatemacro{\figBasisIndex}{\j+1}
   \node at (2*\j+1,1.05) {$B_{\figBasisIndex}$};
   \node at (2*\j+.5,.43) {$1$};
   \node at (2*\j+1.5,.43) {$2$};
 }
 \foreach \t in {0,...,7} {
   \pgfmathtruncatemacro{\time}{\t+1}
   \node[anchor=east] at (-.18,-\t-.5) {$\time$};
   \foreach \j in {0,...,3} {
     \pgfmathtruncatemacro{\delta}{mod(\t-\j+8,8)}
     \ifnum\delta<4
       \pgfmathtruncatemacro{\col}{2*\j}
     \else
       \pgfmathtruncatemacro{\col}{2*\j+1}
     \fi
     \ifnum\j=0
       \ifnum\t<4
         \fill[figRust] (\col+.5,-\t-.5) circle[radius=5.2pt];
         \node[font=\scriptsize,text=white] at
                  (\col+.5,-\t-.5) {$\time$};
       \else
         \fill[figBlue] (\col+.5,-\t-.5) circle[radius=2.3pt];
       \fi
     \else
       \fill[figBlue] (\col+.5,-\t-.5) circle[radius=2.3pt];
     \fi
   }
 }
 \draw[step=1,figInk!17,very thin] (0,0) grid (8,-8);
 \foreach \x in {0,2,4,6,8}
     \draw[figInk,thin] (\x,0)--(\x,-8);
 \draw[figInk,thin] (0,0)--(8,0) (0,-8)--(8,-8);
 \node[rotate=90,anchor=south] at (-1.1,-4) {Transversal positions};
 \node[anchor=north] at (4,-8.45) {Two copies of each input basis};
\end{tikzpicture}
\end{minipage}\hfill
\begin{minipage}[c]{.55\textwidth}
\small
Fix the displayed assignment at one basis-copy vertex. Alternating
at all other vertices gives
\[
 \widetilde\Psi_G=C(B_{v_0})
                  \prod_{v\ne v_0}\det B_v.
\]
Simultaneous change of coordinates implies
\[
 C(gB)=(\det g)C(B),\qquad C(B)=c\det B.
\]
Restoring the omitted alternation shows
\[
 n!c=\eta_G A(G),\qquad c=\eta_G U(G)\in\mathbb Z.
\]
Identifying the two copies therefore gives
\[
                 \Psi_G=\eta_G U(G)D_n^2.
\]
\end{minipage}
\caption{The graph and its integral normalization. The incidence
matrix shows the cyclic graph in rank four and multiplicity two,
with columns reordered into basis-copy pairs. Every row meets one
copy of each basis, and every copy has four incident edges. The
numbered entries fix the original vector labels at one copy.
The argument at right proves the normalized identity in every rank
over the integers, so its reduction modulo a prime uses \(U(G)\)
directly. The displayed graph illustrates the construction; the
nonvanishing theorem is proved in
Section~\ref{sec:auxiliary-integral-contractions}.}
\label{fig:graph-normalization}
\label{fig:cyclic-contraction}
\end{figure}

\begin{corollary}\label{cor:normalized-graph-local-rings}
Let $A$ be a commutative ring in which $U(G)$ is a unit, and let all
the original matrices be invertible over $A$.  The balanced products
in~\eqref{eq:normalized-integral-graph} generate the unit ideal of
$A$.  Their principal open sets cover $\operatorname{Spec}A$, and on
each such open set there is a balanced $k$-fold arrangement of bases.
If $A$ is local, one such arrangement is a list of bases over $A$
itself.
\end{corollary}

\begin{proof}
The right side of~\eqref{eq:normalized-integral-graph} is a unit.
If one balanced determinant product is inverted, each of its factors
becomes a unit, so its transversal matrices are invertible.  In a
local ring a finite family generating the unit ideal contains a
unit.  These observations prove all the assertions.
\end{proof}

\subsection{The complete normalized graph family}
\label{paper:normalized-content}

For rank $r$ and multiplicity $a$, let $\mathcal G_{r,a}$ be the finite
family of bipartite graphs with $ar$ ordered column vertices and
vertices $(i,b)$, $1\le i\le r$, $1\le b\le a$, on the other side.
Every vertex has degree $r$, and every column is adjacent to exactly
one copy of each input basis $i$.  All edge orders are retained.  Write
$A(G)$ for the signed ordered factorization count and
\[
 U(G)=\frac{A(G)}{r!}\in\Z.
\]
Fixing the colour order at one column proves integrality.  Define
\begin{equation}\label{paper:content}
 g_{r,a}=\gcd\{U(G):G\in\mathcal G_{r,a}\}\ge0,
\end{equation}
where the gcd of an all-zero family is zero.  This integer is the content of the complete normalized graph family.

\begin{proposition}\label{paper:complete-content}\label{stx:complete-content}
The graph family has an integral homogeneous identity
\begin{equation}\label{paper:content-identity}
 g_{r,a}D_r^a=\sum_\sigma z_\sigma R_\sigma,\qquad z_\sigma\in\Z,
\end{equation}
where every $R_\sigma$ is an original balanced product.
For a commutative ring $R$, the scalar evaluation map of the complete
graph family has image $g_{r,a}R$ and cokernel $R/g_{r,a}R$.
In particular, a prime $\ell$ detects a nonzero normalized graph
coefficient if and only if $\ell\nmid g_{r,a}$.

If $g_{r,a}$ and the input determinants are units in $R$, the admissible
products in \eqref{paper:content-identity} generate the unit ideal.
They give arrangements on a finite principal-open cover, and an
arrangement over a local ring.
\end{proposition}
\begin{proof}
The family is finite.  B\'ezout's identity gives integers $z_G$ with
$\sum_G z_G\eta_G U(G)=g_{r,a}$.  Sum the integral identities of
Theorem~\ref{thm:normalized-integral-graph}.  The same B\'ezout coefficients show, after every coefficient
change, that the image of
\[
 \Z^{\mathcal G_{r,a}}\longrightarrow\Z,\qquad
 (x_G)\longmapsto\sum_G x_G U(G)
\]
is precisely $g_{r,a}\Z$ and becomes $g_{r,a}R$.  This proves the
cokernel and prime assertions.  A unit right side of
\eqref{paper:content-identity} makes its finitely many admissible products
generate the unit ideal.  Inverting one product makes each of its
determinant factors invertible.  Over a local ring at least one
member of a finite family generating the unit ideal is a unit.
\end{proof}

\begin{remark}\label{paper:content-bound}\label{stx:content-bound}
Any fixed subfamily containing a nonzero graph coefficient gives
a corresponding content certificate.  If one
known graph has coefficient $b_{r,a}=A(G)\ne0$, then
\[
 g_{r,a}\le |U(G)|=\frac{|b_{r,a}|}{r!}.
\]
Consequently the heights of these contents are bounded by the
heights of any chosen nonzero witnesses.  For the auxiliary
rank $h$, the full squarefree coefficients are $A(G)=h!U(G)$,
so their complete content at multiplicity two is $h!g_{h,2}$.
For every prime $p>h$, these two contents have exactly the same
nonvanishing condition modulo $p$.
\end{remark}

\subsection{Successive placement of independently chosen bases}
\begin{lemma}[Successive placement on a bipartite graph]\label{lem:frame-residual}
Let $G$ be a simple $n$-regular bipartite graph with $m$ input vertices
and $m$ output vertices, where $n\ge1$. Let $A(G)$ denote the signed sum
over its ordered factorizations into perfect matchings, as in
Proposition~\ref{mod:graph-identity}. Then $U(G)=A(G)/n!$ is an integer.
If its image in a field $K$ is nonzero, the following rule exists.
At each step choose any unused input vertex and give it an arbitrary
ordered basis of $K^n$. Its vectors can be assigned immediately,
one to each incident edge, so that every output ultimately receives a
basis. The choice of the next vertex and its basis can depend on every
earlier placement. At the first arriving vertex an arbitrary bijection
of its basis with its incident edges may be prescribed.
\end{lemma}

\begin{proof}
Order the edges at each vertex. In the coordinate-basis evaluation,
the nonzero contributions are proper edge-colourings. The product of
the signs of the input permutations and the output determinants is,
up to a fixed sign, the product of the matching signs, by the sign
comparison in Proposition~\ref{mod:graph-identity}. Simultaneously
permuting the $n$ colours acts freely and preserves the weight: the
local signs acquire a factor $(\sgn\pi)^{2m}=1$. Each orbit realizes
any specified ordering at one input vertex exactly once. Consequently
the signed coordinate sum with that ordering fixed is $\pm U(G)$,
as an identity of integers.

Use the first arriving basis as the coordinate basis and give it the
prescribed ordering. With each subsequent placement, retain the signed
sum over all assignments still open, inserting coordinate bases at
unrevealed vertices. Its initial value is $\pm U(G)$. If the next
basis has matrix $B$ in the chosen coordinates, substituting it into
this sum multiplies the value by $\det B$, since the sum is alternating
and multilinear in the $n$ vectors at that one vertex. The resulting
value is nonzero. Expanding over the assignments of $B$, choose any
assignment leaving a nonzero sum and fix it. When all inputs have
arrived, the remaining value is the signed product of the output
determinants.
\end{proof}

\begin{corollary}\label{online:normalized}
If $U(G)$ is nonzero in the field, the same rule places the $k$ copies of an arriving
basis before any later basis is revealed. Over a local ring it suffices
that $U(G)$ be a unit.
\end{corollary}
\begin{proof}
Process the copies consecutively. Over a local ring make each decision
on the residues of the arriving vectors and retain the corresponding
original labels. The determinant of each output then has nonzero residue.
\end{proof}

\subsection{Placement with several alternating groups at an input}
\begin{lemma}\label{lem:first-split-bijection}
Let a placement graph have $n$ slots at every output, with vectors
in an $n$-space, and let $P$ be the product of its output determinants.
Partition the slots at each input into groups and alternate $P$
separately in each group.
Suppose this tensor is nonzero over $K$. At each arrival one may
supply an independent basis for each group. There is an irrevocable
assignment, in any adaptive input order, using distinct labels
within each group and making every output a basis. If the first
input has $r\le n$ slots and supplies a common basis, one may
prescribe any ordered $r$ distinct labels there. More generally,
assignments at several initial inputs may be prescribed whenever
the assigned vectors together form a linearly independent tuple,
or when there are $n+1$ of them and every $n$ are independent.
\end{lemma}
\begin{proof}
An alternating group of $d$ slots defines a functional on
$\bigwedge^d V$, also in characteristic two, since the terms with
equal arguments cancel in pairs. Keep the unseen groups alternating.
At the arriving input the subset wedges of the supplied basis span
each exterior power. Some choice of one wedge per group therefore
leaves a nonzero residual on the unseen inputs. Expand the alternations
at this input and fix a summand with nonzero residual. Induction ends
with a nonzero value of $P$ on the assigned vectors.

For the prescribed inputs omit all their alternations. The resulting
map $f:V^r\to W$ on their $r$ slots is nonzero, since alternating it
recovers the original tensor. A simultaneous ambient change of basis
scales the product of determinants and acts invertibly on the unseen
factors. Rescaling individual prescribed vectors also preserves
nonvanishing by multilinearity. Over the algebraic closure the
independent $r$-tuples, for $r\le n$, form a dense orbit under change
of basis. For $r=n+1$ the tuples in the statement form a dense orbit
under change of basis and individual scalings: after choosing the
first $n$ as a basis, the last vector has all coordinates nonzero.
Thus $f$ is nonzero on every prescribed tuple of either type. The
actual residual is defined over $K$ and the expansion above places
the remaining inputs.
\end{proof}

\section{The cyclic transfer and linear saturation}
\label{sec:auxiliary-integral-contractions}

To route independent bases on a fixed cycle, we compute a signed
colouring count as the trace of a single integral operator. A cut
through the cycle meets rows of lengths $h-1,h-2,\ldots,1$. Moving
the cut once chooses one letter from each row to form the next longest
row. The exterior powers record precisely the signs of these choices.

Let $h\ge2$ and $k\ge1$, and put $m=kh$.  Write
\[
 \varepsilon_h=\sum_{\pi\in\mathfrak S_h}\operatorname{sgn}(\pi)
       e_{\pi(0)}\otimes\cdots\otimes e_{\pi(h-1)}
       \in(\mathbb Z^h)^{\otimes h}.
\]
The basis is numbered from zero throughout this section.  Form a
bipartite graph with vertices $L_q,R_q$, indexed by $q\in\mathbb Z/m\mathbb Z$,
and edges
\begin{equation}\label{eq:aux-cyclic-graph}
             L_qR_{q-a},\qquad 0\le a<h.
\end{equation}
Place a tensor $t\in(\mathbb Z^h)^{\otimes h}$ at every $L_q$.
An edge ending at $R_s$ uses slot $s\bmod h$ of that tensor.
Order the edges at $R_s$ by the residues modulo $h$ of their left
endpoints and contract them with $\varepsilon_h$.
Denote the resulting polynomial by $F_{h,k}(t)$.

Every vertex has degree $h$, and exactly $k$ right vertices use each
tensor factor.  Consequently $F_{h,k}$ is an integral polynomial of
degree $kh$ and satisfies the polynomial identity
\begin{equation}\label{eq:aux-determinant-character}
 F_{h,k}\bigl((g_0\otimes\cdots\otimes g_{h-1})t\bigr)
       =\prod_{j=0}^{h-1}\det(g_j)^k\,F_{h,k}(t).
\end{equation}
Figure~\ref{fig:graph-normalization} displays the cyclic incidence pattern for $h=4$ and $k=2$, with its right vertices grouped by tensor factor.

No division occurs in this definition.  At $t=\varepsilon_h$, its
value is the signed number of edge-colourings of
\eqref{eq:aux-cyclic-graph} in which every vertex sees every colour
once.  The sign is the product of the permutation signs at the ordered
vertices.

\begin{proposition}\label{prop:auxiliary-integer}
If $k\ge\lceil h/2\rceil$, then
\begin{equation}\label{eq:auxiliary-integer-estimates}
 \nu_2\bigl(F_{h,k}(\varepsilon_h)\bigr)=\binom h2,
 \qquad
 1\le\bigl|F_{h,k}(\varepsilon_h)\bigr|\le(h!)^{hk}.
\end{equation}
In particular, for even $h\ge2$, the choice
\[
            k_h=\max\{2,h/2\},\qquad
            a_h=F_{h,k_h}(\varepsilon_h)
\]
gives a nonzero integer with
\[
              \nu_2(a_h)=\binom h2,
              \log |a_h|\le h^3\log h.
\]
\end{proposition}

The cyclic count is, up to its port sign, the trace of $T_h^{kh}$.
One summand contributes $2^{\binom h2}$ for every power of $T_h$.
On the multiplicity space of each other summand the transfer is twice
an integral matrix. Its $kh$th power therefore contributes a multiple
of $2^{kh}$. The strict inequality $kh>\binom h2$ is where the
multiplicity threshold enters.

\subsection{The transfer on exterior powers}

Put $r=h-1$, $b=\binom h2$, and
\[
 W_{h,\mathbb Z}
   =\Lambda^{h-1}\mathbb Z^h\otimes
      \Lambda^{h-2}\mathbb Z^h\otimes\cdots\otimes\mathbb Z^h.
\]
An increasing word $I=(i_0<\cdots<i_{p-1})$ denotes the exterior
basis vector $e_{i_0}\wedge\cdots\wedge e_{i_{p-1}}$.
With $p_i=r-i$, define an integral endomorphism $T_h$ by
\begin{equation}\label{eq:aux-transfer-definition}
\begin{split}
 T_h\Bigl(\bigotimes_{i=0}^{r-1}I_i\Bigr)
 =\sum_{0\le q_i<p_i}(-1)^{\sum_iq_i}
 &\bigl(e_{I_0[q_0]}\wedge\cdots\wedge e_{I_{r-1}[q_{r-1}]}\bigr)
 \\
 &\otimes\bigotimes_{i=0}^{r-2}
                  \bigl(I_i\setminus I_i[q_i]\bigr).
\end{split}
\end{equation}
Each exterior factor contributes one entry to the new first factor.
Its other entries form the next factor, and the last empty factor
is omitted.

\begin{lemma}\label{lem:aux-cyclic-trace}
For every $h\ge2$ and $k\ge1$,
\begin{equation}\label{eq:aux-cyclic-trace}
 F_{h,k}(\varepsilon_h)
      =(-1)^{hk\binom{h-1}{2}}\operatorname{tr}(T_h^{hk}).
\end{equation}
\end{lemma}

\begin{proof}
Cut the cyclic graph between successive times.  Its crossing edges
have row lengths $r,r-1,\ldots,1$.  Work first on the tensor-power
space $L_h=(\mathbb Z^h)^{\otimes b}$, with this row order.
Write an input row as $(\eta_i,c_i)$, where $c_i$ is its last
entry.  One move of the cut keeps every $\eta_i$ and makes a new
first row $\beta=(\beta_0,\ldots,\beta_{r-1})$ with coefficient
\begin{equation}\label{eq:aux-raw-gate}
                   \det[\delta_{\beta_j,c_i}]_{0\le i,j<r}.
\end{equation}
Indeed the two vertices passed by the cut share one internal edge,
whose colour is summed. At time $w\equiv i\pmod h$ the left
slots start at $i+1$ and the right slots at $i$. Reordering them
by time gives rotations of signs $(-1)^{r(i+1)}$ and $(-1)^{ri}$.
Their product is $(-1)^r$. With the orders in
\eqref{eq:aux-cyclic-graph}, the contraction is
\[
 (-1)^r\sum_c
   \varepsilon_{\beta_0\cdots\beta_{r-1}c}
   \varepsilon_{cc_0\cdots c_{r-1}}
 =\sum_c
   \varepsilon_{\beta_0\cdots\beta_{r-1}c}
   \varepsilon_{c_0\cdots c_{r-1}c},
\]
which is \eqref{eq:aux-raw-gate}.  If $G_h$ denotes this integral
operator, closing all $hk$ steps gives
$F_{h,k}(\varepsilon_h)=\operatorname{tr}(G_h^{hk})$.

Let $\iota:W_{h,\mathbb Z}\to L_h$ alternate the entries in each
row without dividing by its factorial.  Expanding an alternating
row according to its last position gives
\[
 \iota_p(I)_{\eta,c}
   =\sum_{q=0}^{p-1}(-1)^{p-1-q}
      \delta_{c,I[q]}\,
      \iota_{p-1}(I\setminus I[q])_\eta.
\]
Substitution in \eqref{eq:aux-raw-gate} yields
\begin{equation}\label{eq:aux-raw-intertwining}
              G_h\iota=(-1)^{\binom{h-1}{2}}\iota T_h.
\end{equation}
Reading just the coefficients with increasing words in every row
is an integral left inverse of $\iota$.  Thus its image is a
saturated sublattice.  Every step of $G_h$ creates an alternating
first row and preserves alternation in all retained row remainders.
After $h-2$ steps every row of length at least two is alternating.
Hence $G_h^{h-2}L_h\subseteq\iota W_{h,\mathbb Z}$ for $h\ge3$.
The induced operator on the quotient is nilpotent and contributes
zero to every positive trace.  Equation
\eqref{eq:aux-raw-intertwining} proves the claim.  When $h=2$,
$\iota W_{h,\mathbb Z}=L_h$ and the same calculation applies
without a quotient.
\end{proof}

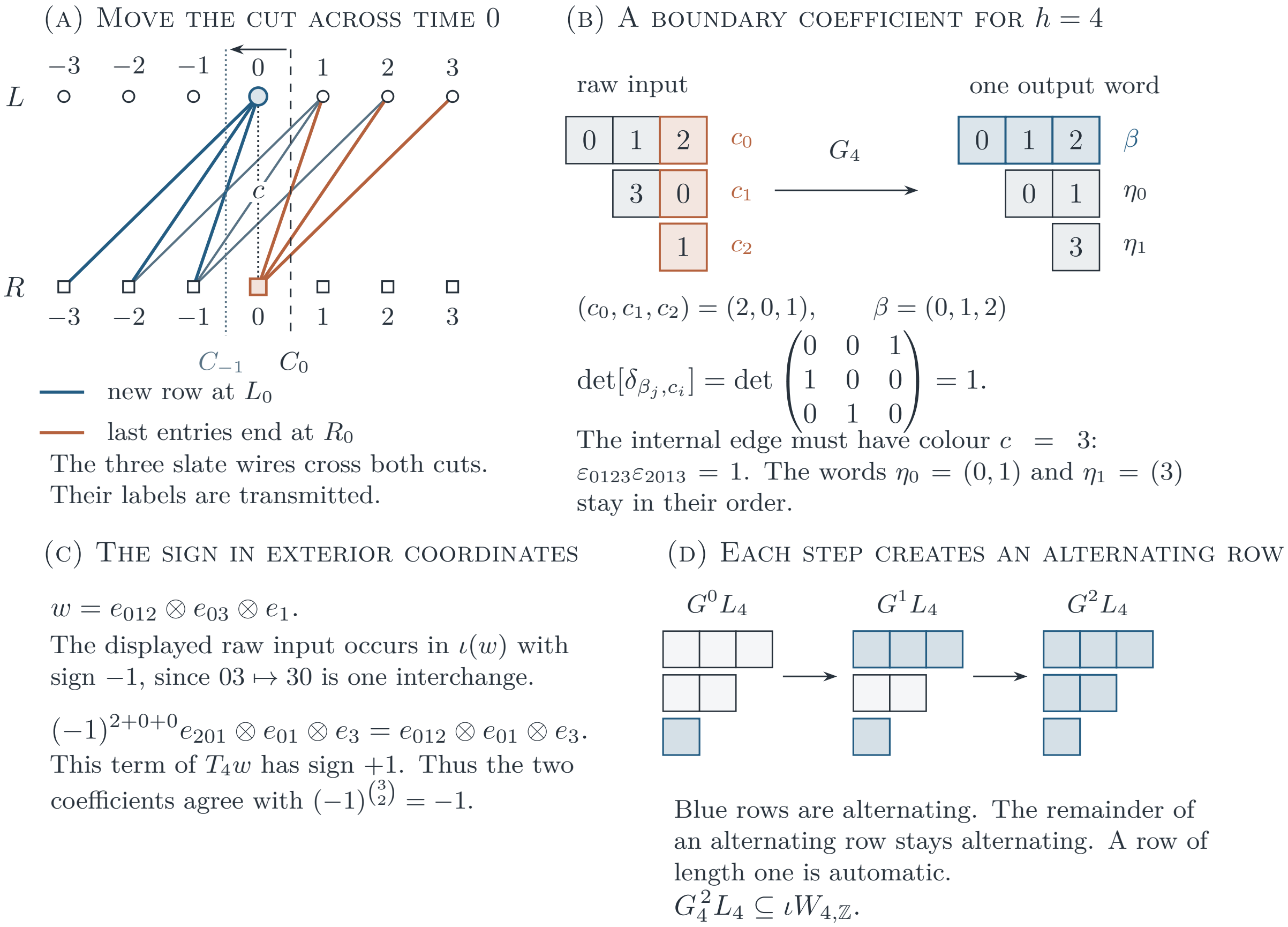
\begin{figure}[tbp]
\centering
\begin{tikzpicture}[x=1cm,y=1cm,font=\small,text=figInk]
  \node[ls panel] at (0,.95) {(a) Move the cut across time $0$};
  % Only the wires met by one of the two cuts are drawn.
  \foreach \t/\s in {1/-2,1/-1,2/-1}
    \draw[draw=figSlate,line width=.8pt]
      (.8*\t+2.8,0)--(.8*\s+2.8,-2.35);
  \foreach \t in {1,2,3}
    \draw[draw=figRust,line width=1.1pt]
      (.8*\t+2.8,0)--(2.8,-2.35);
  \foreach \s in {-3,-2,-1}
    \draw[draw=figBlue,line width=1.1pt]
      (2.8,0)--(.8*\s+2.8,-2.35);
  \draw[draw=figInk,densely dotted,line width=.7pt]
    (2.8,0)--(2.8,-2.35);
  \node[fill=white,inner sep=1.3pt] at (2.8,-1.18) {$c$};
  \foreach \t in {-3,...,3} {
    \node[font=\footnotesize,anchor=south] at (.8*\t+2.8,.12) {$\t$};
    \node[font=\footnotesize,anchor=north] at (.8*\t+2.8,-2.48) {$\t$};
    \filldraw[draw=figInk,fill=white,line width=.6pt]
      (.8*\t+2.8,0) circle (2pt);
    \draw[draw=figInk,fill=white,line width=.6pt]
      (.8*\t+2.73,-2.42) rectangle ++(.14,.14);
  }
  \filldraw[draw=figBlue,fill=figBlue!16,line width=.9pt]
    (2.8,0) circle (3.1pt);
  \draw[draw=figRust,fill=figRust!18,line width=.9pt]
    (2.7,-2.45) rectangle ++(.2,.2);
  \node[anchor=east] at (.05,0) {$L$};
  \node[anchor=east] at (.05,-2.35) {$R$};
  \draw[draw=figInk,dashed,line width=.6pt] (3.2,.58)--(3.2,-2.95);
  \draw[draw=figSlate,densely dotted,line width=.7pt] (2.4,.58)--(2.4,-2.95);
  \node[font=\footnotesize,anchor=north] at (3.25,-3.02) {$C_0$};
  \node[font=\footnotesize,anchor=north,text=figSlate] at (2.35,-3.02) {$C_{-1}$};
  \draw[ls arrow] (3.15,.58)--(2.45,.58);
  \draw[draw=figBlue,line width=1.1pt] (.1,-3.65)--(.65,-3.65);
  \node[font=\footnotesize,anchor=west] at (.8,-3.65) {new row at $L_0$};
  \draw[draw=figRust,line width=1.1pt] (.1,-4.15)--(.65,-4.15);
  \node[font=\footnotesize,anchor=west] at (.8,-4.15) {last entries end at $R_0$};
  \node[ls fine,anchor=west,text width=5.5cm] at (.1,-4.72)
    {The three slate wires cross both cuts. Their labels are transmitted.};

  \node[ls panel] at (6.45,.95) {(b) A boundary coefficient for $h=4$};
  \node[font=\footnotesize,anchor=west] at (6.6,.12) {raw input};
  \node[font=\footnotesize,anchor=west] at (11.45,.12) {one output word};
  \foreach \i/\j/\v in {0/0/0,0/1/1,0/2/2,1/1/3,1/2/0,2/2/1} {
    \ifnum\j=2
      \draw[draw=figRust,fill=figRust!16,line width=.7pt]
        (6.6+.58*\j,-.25-.66*\i) rectangle ++(.58,-.58);
    \else
      \draw[ls line,fill=figSlate!12]
        (6.6+.58*\j,-.25-.66*\i) rectangle ++(.58,-.58);
    \fi
    \node at (6.89+.58*\j,-.54-.66*\i) {$\v$};
  }
  \foreach \i in {0,1,2}
    \node[font=\footnotesize,anchor=west,text=figRust] at (8.5,-.54-.66*\i) {$c_\i$};
  \foreach \i/\j/\v in {0/0/0,0/1/1,0/2/2,1/1/0,1/2/1,2/2/3} {
    \ifnum\i=0
      \draw[draw=figBlue,fill=figBlue!16,line width=.7pt]
        (11.45+.58*\j,-.25-.66*\i) rectangle ++(.58,-.58);
    \else
      \draw[ls line,fill=figSlate!12]
        (11.45+.58*\j,-.25-.66*\i) rectangle ++(.58,-.58);
    \fi
    \node at (11.74+.58*\j,-.54-.66*\i) {$\v$};
  }
  \node[font=\footnotesize,anchor=west,text=figBlue] at (13.35,-.54) {$\beta$};
  \node[font=\footnotesize,anchor=west] at (13.35,-1.2) {$\eta_0$};
  \node[font=\footnotesize,anchor=west] at (13.35,-1.86) {$\eta_1$};
  \draw[ls arrow] (9.18,-1.16)--(10.95,-1.16);
  \node[font=\footnotesize,align=center] at (10.05,-.67) {$G_4$};
  \node[font=\footnotesize,anchor=west] at (6.6,-2.62)
    {$(c_0,c_1,c_2)=(2,0,1),\qquad\beta=(0,1,2)$};
  \node[anchor=west] at (6.6,-3.52)
    {$\displaystyle\det[\delta_{\beta_j,c_i}]
      =\det\begin{pmatrix}0&0&1\\1&0&0\\0&1&0\end{pmatrix}=1.$};
  \node[ls fine,anchor=west,text width=7.75cm] at (6.6,-4.65)
    {The internal edge must have colour $c=3$:
     $\varepsilon_{0123}\varepsilon_{2013}=1$.
     The words $\eta_0=(0,1)$ and $\eta_1=(3)$ stay in their order.};

  \node[ls panel] at (0,-5.65) {(c) The sign in exterior coordinates};
  \node[anchor=west] at (.1,-6.34)
    {$\displaystyle w=e_{012}\otimes e_{03}\otimes e_1.$};
  \node[ls fine,anchor=west,text width=6.7cm] at (.1,-6.98)
    {The displayed raw input occurs in $\iota(w)$ with sign $-1$, since $03\mapsto30$ is one interchange.};
  \node[anchor=west] at (.1,-7.82)
    {$\displaystyle(-1)^{2+0+0}e_{201}\otimes e_{01}\otimes e_3
                =e_{012}\otimes e_{01}\otimes e_3.$};
  \node[ls fine,anchor=west,text width=6.7cm] at (.1,-8.5)
    {This term of $T_4w$ has sign $+1$.
     Thus the two coefficients agree with $(-1)^{\binom32}=-1$.};

  \node[ls panel] at (7.7,-5.65) {(d) Each step creates an alternating row};
  \foreach \step/\x in {0/7.8,1/10.15,2/12.5} {
    \node[font=\footnotesize] at (\x+.675,-6.25) {$G^{\step}L_4$};
    \foreach \i/\len in {0/3,1/2,2/1} {
      \foreach \j in {1,...,\len} {
        \ifnum\i<\step
          \draw[draw=figBlue,fill=figBlue!19,line width=.6pt]
            (\x+.45*\j-.45,-6.6-.54*\i) rectangle ++(.45,-.45);
        \else
          \ifnum\i=2
            \draw[draw=figBlue,fill=figBlue!19,line width=.6pt]
              (\x+.45*\j-.45,-6.6-.54*\i) rectangle ++(.45,-.45);
          \else
            \draw[ls line,fill=figGrey!45]
              (\x+.45*\j-.45,-6.6-.54*\i) rectangle ++(.45,-.45);
          \fi
        \fi
      }
    }
  }
  \draw[ls arrow] (9.28,-7.16)--(9.95,-7.16);
  \draw[ls arrow] (11.63,-7.16)--(12.3,-7.16);
  \node[ls fine,anchor=north west,text width=6.6cm] at (7.8,-8.55)
    {Blue rows are alternating. The remainder of an alternating row stays alternating. A row of length one is automatic.};
  \node[anchor=west] at (7.8,-10.0)
    {$\displaystyle G_4^{\,2}L_4\subseteq\iota W_{4,\mathbb Z}.$};
\end{tikzpicture}
\caption{The moving cut, its coefficient and the passage to exterior powers.
Panel (a) shows the wires affected by moving from $C_0$ to $C_{-1}$.
The two vertices at time $0$ contract along their internal edge.
Panel (b) checks the resulting determinant on one raw boundary word;
its last letters become the alternating new row.
With $e_{abc}=e_a\wedge e_b\wedge e_c$, panel (c) separates the extraction
sign from the sign of the raw row order.
Panel (d) shows why two steps for $h=4$ put the entire tensor-power
boundary in the exterior sublattice. In general this takes $h-2$ steps,
so the quotient contributes zero to every trace.}
\label{fig:cyclic-cut}
\end{figure}

Figure~\ref{fig:cyclic-cut} shows the signs and the nilpotent quotient in rank four.
\subsection{Adjacent exterior exchanges}

For a vector space $V$ over $\mathbb Q$, define
\[
 X^{(a)}:\Lambda^aV\otimes\Lambda^{a-1}V
                  \longrightarrow\Lambda^aV\otimes\Lambda^{a-1}V
\]
by
\begin{equation}\label{eq:aux-adjacent-exchange}
 X^{(a)}((u_1\wedge\cdots\wedge u_a)\otimes v)
  =\sum_{j=1}^a(-1)^{j-1}(u_j\wedge v)
      \otimes u_1\wedge\cdots\widehat{u_j}\cdots\wedge u_a.
\end{equation}
Append $\Lambda^0V=\mathbb Q$ to $W_h=W_{h,\mathbb Z}\otimes\mathbb Q$,
and let $X_i$ apply $X^{(h-1-i)}$ to factors $i,i+1$.
Expanding successively from the right gives the integral factorization
\begin{equation}\label{eq:aux-transfer-factorization}
                        T_h=X_0X_1\cdots X_{h-2}.
\end{equation}
The rightmost factor acts first; it is the identity on factors of
degrees $1,0$.

An adjacent exchange transfers one colour vector and interchanges
the factor indices. To separate those actions, put $U=\mathbb Q^h$
with one basis vector per factor and order the exterior basis of
$\Lambda^b(V\otimes U)$ first by factor index, then by colour.
A diagonal matrix on $U$ counts the vectors in each factor.
Thus the weight space for
\[
                      \delta_h=(h-1,h-2,\ldots,1,0)
\]
is $W_h$. Changes of colour basis act on $V$ and commute with the
transfer. To express an exchange using the action on $U$, write
$E_i=E_{i,i+1}$, $F_i=E_{i+1,i}$ and let $s_i$ interchange indices
$i,i+1$.  Its action on the exterior algebra is denoted by $\Gamma$.
Deleting an entry from a wedge and then interchanging the two
factor indices gives
\begin{equation}\label{eq:aux-root-exchange}
        X^{(a)}=(-1)^{a-1}\Gamma(s_i)F_i
\end{equation}
on factors of degrees $a,a-1$.

The following identity keeps the factor indices fixed:
\begin{equation}\label{eq:aux-divided-exchange}
              X_i=\sum_{q\ge0}(-1)^qF_i^{(q)}E_i^{(q)},
              \qquad A^{(q)}=A^q/q!.
\end{equation}
To verify it, decompose the two exterior factors by the exterior
Cauchy identity.  Their summands are
\[
 S_{(2^{a-1-j},1^{2j+1})}V,
 \qquad 0\le j\le\min(a-1,\dim V-a).
\]
The corresponding representation of the two factor indices is
$(\det)^{a-1-j}\otimes\operatorname{Sym}^{2j+1}\mathbb Q^2$.
Its weight-$(a,a-1)$ line is represented by $x^{j+1}y^j$.
Formula \eqref{eq:aux-root-exchange} acts on this line by
$(-1)^j(j+1)$, while the right-hand side of
\eqref{eq:aux-divided-exchange} acts by
\[
 \sum_{q=0}^j(-1)^q\binom jq\binom{j+q+1}{q}
   =\sum_{q=0}^j\binom j{j-q}\binom{-j-2}{q}
   =\binom{-2}{j}=(-1)^j(j+1).
\]
The middle equality compares coefficients of $z^j$ in
$(1+z)^j(1+z)^{-j-2}$.

\subsection{Decomposition of the multiplicity spaces}

Take $V=\mathbb Q^h$. The exterior Cauchy decomposition for
$\mathrm{GL}(V)\times\mathrm{GL}(U)$ pairs the colour partition
$\mu^{\mathsf T}$ with the factor partition $\mu$
\cite{FultonHarris}. Taking the $\delta_h$ weight on the factor
side and applying the weight criterion for Schur modules gives
\begin{equation}\label{eq:aux-cauchy-weight}
 W_h=\bigoplus_{\substack{\mu\vdash b,\ \mu_0\le h,\ \ell(\mu)\le h\\
                                \mu\unrhd\delta_h}}
       S_{\mu^{\mathsf T}}V\otimes H_\mu,
 \qquad H_\mu=(S_\mu\mathbb Q^h)_{\delta_h}.
\end{equation}
Here $\mu\unrhd\delta_h$ is dominance, and zero parts are appended
to $\mu$ as needed.  The transfer acts as $I\otimes T_\mu$ on
the displayed summand.  Thus
\begin{equation}\label{eq:aux-trace-decomposition}
 \operatorname{tr}(T_h^m)
    =\sum_\mu\dim S_{\mu^{\mathsf T}}V\,
                      \operatorname{tr}(T_\mu^m).
\end{equation}

Define the nonnegative integers
\[
 \beta_i=\sum_{j=0}^i(\mu_j-\delta_{h,j}),\qquad 0\le i\le h-2.
\]
Then $\mu-\delta_h=\sum_i\beta_i(e_i-e_{i+1})$.
Because the two partitions have the same size and the last part of
$\delta_h$ is zero, $\beta_{h-2}=-\mu_{h-1}=0$.
If $\beta_{-1}=\beta_{h-1}=0$, the partition inequalities read
\begin{equation}\label{eq:aux-beta-convexity}
       1+2\beta_i-\beta_{i-1}-\beta_{i+1}
                 =\mu_i-\mu_{i+1}\ge0.
\end{equation}
Consequently the last coefficient of every maximal interval of
positive $\beta_i$ is one: applying
\eqref{eq:aux-beta-convexity} at the next zero coefficient gives
this assertion.

\begin{lemma}\label{lem:aux-multiplicity-factorization}
For each maximal positive interval $J=[s,s+\ell-1]$, put
$N=\ell+2$, $c=h-s-\ell-2$ and
\[
       \nu^J=(\mu_s-c,\ldots,\mu_{s+\ell}-c,0).
\]
Then $\nu^J$ is a partition of $\binom N2$ with at most $N-2$
positive parts, and
\begin{equation}\label{eq:aux-multiplicity-factorization}
 (H_\mu,T_\mu)
   \cong\bigotimes_{J}
       \left((S_{\nu^J}\mathbb Q^N)_{\delta_N},T_{\nu^J}\right).
\end{equation}
Each $T_{\nu^J}$ is the product of the adjacent exchanges
\eqref{eq:aux-divided-exchange} for the smaller staircase.
\end{lemma}

\begin{proof}
By the Poincar\'e--Birkhoff--Witt theorem, the weight space $H_\mu$
is spanned by lowering monomials applied to a highest vector.
The operator $E_{ba}$, $a<b$, subtracts
$\alpha_a+\cdots+\alpha_{b-1}$ from the weight, where
$\alpha_i=e_i-e_{i+1}$.  All these root coefficients are
nonnegative.  A monomial with final weight $\delta_h$ therefore
contains no lowering root crossing an edge with $\beta_i=0$.
The cyclic representation generated by the highest vector under
the remaining commuting general linear groups is the tensor product
of their irreducible highest-weight representations.  Taking the
specified weight proves the tensor factorization of $H_\mu$ over
the disjoint sets of indices $\{s,\ldots,s+\ell\}$.

If $\beta_i=0$, then $\delta_h+\alpha_i$ cannot be a weight,
because $\mu-(\delta_h+\alpha_i)$ has a negative simple-root
coefficient.  Thus $E_iH_\mu=0$, so
\eqref{eq:aux-divided-exchange} makes $X_i$ the identity there.
Every other $X_i$ acts within one tensor factor.  The ordered
product \eqref{eq:aux-transfer-factorization} factors accordingly.

Subtract the determinant twist $c$ from every part on
$\{s,\ldots,s+\ell\}$.  It does not change the root operators,
and its target weight becomes $(\ell+1,\ell,\ldots,1)$.
The last positive root coefficient equals one, so
\[
 \mu_{s+\ell}-c
     =(h-1-s-\ell)-c-\beta_{s+\ell-1}=1-1=0.
\]
Appending a zero coordinate to both highest and target weights
gives $\nu^J$ and $\delta_N$.  Appending this coordinate preserves
the weight space: a lowering monomial whose final value in that
coordinate is zero cannot enter it.  The added adjacent exchange
has occupations $1,0$ and is the identity.  Both final parts of
$\nu^J$ are zero, proving the asserted bound on its positive parts
and the operator identity in
\eqref{eq:aux-multiplicity-factorization}.
\end{proof}

\begin{figure}[tbp]
\centering
\begin{tikzpicture}[x=1cm,y=1cm,font=\small,text=figInk]
  \node[ls panel] at (0,1.4) {(a) A zero coefficient forbids a root from crossing};
  \node[font=\footnotesize,anchor=east] at (1.45,.72) {row $i$};
  \node[anchor=east] at (1.45,.12) {$\mu_i$};
  \node[anchor=east] at (1.45,-.48) {$\delta_i$};
  \foreach \i/\m/\d in {0/8/7,1/6/6,2/4/5,3/4/4,4/4/3,5/1/2,6/1/1,7/0/0} {
    \node[font=\footnotesize] at (2+1.65*\i,.72) {$\i$};
    \node at (2+1.65*\i,.12) {$\m$};
    \node at (2+1.65*\i,-.48) {$\d$};
    \fill[figInk] (2+1.65*\i,-1.5) circle (1.6pt);
  }
  \node[font=\footnotesize,anchor=east] at (1.45,-1.15) {$\beta_i$};
  \foreach \i/\b in {0/1,1/1,2/0,3/0,4/1,5/0,6/0} {
    \ifnum\b=1
      \draw[draw=figBlue,line width=1.25pt]
        (2+1.65*\i,-1.5)--++(1.65,0);
      \node[text=figBlue] at (2.825+1.65*\i,-1.08) {$\b$};
    \else
      \draw[draw=figSlate,densely dashed,line width=.55pt]
        (2+1.65*\i,-1.5)--++(1.65,0);
      \node[text=figSlate] at (2.825+1.65*\i,-1.08) {$\b$};
    \fi
    \node[font=\footnotesize] at (2.825+1.65*\i,-1.94) {$\alpha_{\i}$};
  }
  \draw[ls arrow,draw=figBlue] (2,-2.58)--(5.3,-2.58);
  \node[font=\footnotesize,text=figBlue,fill=white,inner sep=1pt] at (3.65,-2.28)
    {$E_{20}:\ \alpha_0+\alpha_1$};
  \node[font=\footnotesize,anchor=west] at (2,-3.07)
    {$E_{21}E_{10}$ has the same root degree.};
  \draw[ls arrow,draw=figBlue] (8.6,-2.58)--(10.25,-2.58);
  \node[font=\footnotesize,text=figBlue,fill=white,inner sep=1pt] at (9.425,-2.28)
    {$E_{54}:\ \alpha_4$};
  \draw[draw=figRust,densely dotted,line width=.7pt]
    (6.125,-.82)--(6.125,-4.13);
  \draw[ls arrow,draw=figRust,densely dashed] (2,-3.78)--(6.95,-3.78);
  \draw[draw=figRust,line width=1pt] (5.98,-3.63)--(6.27,-3.93);
  \draw[draw=figRust,line width=1pt] (5.98,-3.93)--(6.27,-3.63);
  \node[font=\footnotesize,text=figRust,fill=white,inner sep=1pt] at (3.85,-3.49)
    {$E_{30}:\ \alpha_0+\alpha_1+\alpha_2$};
  \node[ls fine,anchor=west,text width=6.4cm] at (8.05,-3.65)
    {A lowering root uses one unit on every edge it crosses.
     The required total has $\beta_2=0$, so no lowering operator can cross this edge.};

  \node[ls panel] at (0,-4.85) {(b) Remove the same determinant rectangle from both weights};
  \node[font=\footnotesize,anchor=west,text=figBlue] at (.5,-5.38)
    {$J=\{0,1\}$: rows $0,1,2$};
  \node[font=\footnotesize,anchor=west,text=figBlue] at (8.7,-5.38)
    {$J=\{4\}$: rows $4,5$};
  % First component: both highest and target weights lose a 3 by 4 rectangle.
  \foreach \which/\y in {0/-5.82,1/-7.25} {
    \ifnum\which=0
      \def\lsParts{0/8,1/6,2/4}
      \node[font=\footnotesize,anchor=east] at (.34,\y-.4) {$\mu_J$};
    \else
      \def\lsParts{0/7,1/6,2/5}
      \node[font=\footnotesize,anchor=east] at (.34,\y-.4) {$\delta_J$};
    \fi
    \foreach \i/\len in \lsParts
      \foreach \j in {1,...,\len} {
        \ifnum\j<5
          \draw[ls line,fill=figGrey,pattern=north east lines,pattern color=figSlate!40]
            (.5+.27*\j-.27,\y-.27*\i) rectangle ++(.27,-.27);
        \else
          \draw[ls line,fill=figBlue!19]
            (.5+.27*\j-.27,\y-.27*\i) rectangle ++(.27,-.27);
        \fi
      }
    \draw[ls arrow] (2.95,\y-.39)--(4.12,\y-.39);
    \node[font=\footnotesize] at (3.535,\y-.05) {$-4$};
  }
  \foreach \i/\len in {0/4,1/2}
    \foreach \j in {1,...,\len}
      \draw[ls line,fill=figBlue!19]
        (4.5+.27*\j-.27,-5.82-.27*\i) rectangle ++(.27,-.27);
  \foreach \i in {2,3} {
    \draw[draw=figSlate,densely dotted,line width=.45pt]
      (4.5,-5.955-.27*\i)--(5.58,-5.955-.27*\i);
    \node[font=\footnotesize,text=figBlue,fill=white,inner sep=1pt]
      at (4.64,-5.955-.27*\i) {$0$};
  }
  \foreach \i/\len in {0/3,1/2,2/1}
    \foreach \j in {1,...,\len}
      \draw[ls line,fill=figBlue!19]
        (4.5+.27*\j-.27,-7.25-.27*\i) rectangle ++(.27,-.27);
  \draw[draw=figSlate,densely dotted,line width=.45pt] (4.5,-8.195)--(5.58,-8.195);
  \node[font=\footnotesize,text=figBlue,fill=white,inner sep=1pt] at (4.64,-8.195) {$0$};
  \node[font=\footnotesize,anchor=west] at (5.85,-6.29) {$(4,2,0,0)$};
  \node[font=\footnotesize,anchor=west] at (5.85,-7.72) {$(3,2,1,0)$};

  % Second component: both weights lose a 2 by 1 rectangle.
  \foreach \which/\y in {0/-5.82,1/-7.25} {
    \ifnum\which=0
      \def\lsParts{0/4,1/1}
      \node[font=\footnotesize,anchor=east] at (8.54,\y-.27) {$\mu_J$};
    \else
      \def\lsParts{0/3,1/2}
      \node[font=\footnotesize,anchor=east] at (8.54,\y-.27) {$\delta_J$};
    \fi
    \foreach \i/\len in \lsParts
      \foreach \j in {1,...,\len} {
        \ifnum\j=1
          \draw[ls line,fill=figGrey,pattern=north east lines,pattern color=figSlate!40]
            (8.7+.27*\j-.27,\y-.27*\i) rectangle ++(.27,-.27);
        \else
          \draw[ls line,fill=figBlue!19]
            (8.7+.27*\j-.27,\y-.27*\i) rectangle ++(.27,-.27);
        \fi
      }
    \draw[ls arrow] (10.05,\y-.27)--(11.2,\y-.27);
    \node[font=\footnotesize] at (10.625,\y+.05) {$-1$};
  }
  \foreach \j in {1,2,3}
    \draw[ls line,fill=figBlue!19]
      (11.6+.27*\j-.27,-5.82) rectangle ++(.27,-.27);
  \foreach \i in {1,2} {
    \draw[draw=figSlate,densely dotted,line width=.45pt]
      (11.6,-5.955-.27*\i)--(12.41,-5.955-.27*\i);
    \node[font=\footnotesize,text=figBlue,fill=white,inner sep=1pt]
      at (11.74,-5.955-.27*\i) {$0$};
  }
  \foreach \i/\len in {0/2,1/1}
    \foreach \j in {1,...,\len}
      \draw[ls line,fill=figBlue!19]
        (11.6+.27*\j-.27,-7.25-.27*\i) rectangle ++(.27,-.27);
  \draw[draw=figSlate,densely dotted,line width=.45pt] (11.6,-7.925)--(12.41,-7.925);
  \node[font=\footnotesize,text=figBlue,fill=white,inner sep=1pt] at (11.74,-7.925) {$0$};
  \node[font=\footnotesize,anchor=west] at (12.7,-6.15) {$(3,0,0)$};
  \node[font=\footnotesize,anchor=west] at (12.7,-7.6) {$(2,1,0)$};
  \node[ls fine,anchor=west,text width=7.2cm] at (.5,-8.78)
    {$N=4$: the highest partition has two positive rows; the transfer makes three last-row moves.};
  \node[ls fine,anchor=west,text width=6.4cm] at (8.7,-8.78)
    {$N=3$: the highest partition has one positive row; the transfer makes two last-row moves.};
  \node[anchor=west] at (.5,-10.24)
    {$\displaystyle (H_\mu,T_\mu)\cong
       (H_{(4,2,0,0)},T_{(4,2,0,0)})\otimes
       (H_{(3,0,0)},T_{(3,0,0)}).$};

  \node[ls panel] at (0,-10.96)
    {(c) The $(4,2)$ factor in the divided-power lattice};
  \node[font=\footnotesize,anchor=west] at (.5,-11.61)
    {row length};
  \node[font=\footnotesize,anchor=west] at (2.6,-11.61)
    {input monomial};
  \node[font=\footnotesize,anchor=west] at (6.3,-11.61)
    {root operators};
  \node[font=\footnotesize,anchor=west] at (10.15,-11.61)
    {one term of the output};
  \foreach \y/\len in {-12.23/4,-13.02/2}
    \node[anchor=west] at (.8,\y) {$\len$};
  \node[anchor=west] at (2.6,-12.23) {$e_0^{[2]}e_1 e_2$};
  \node[anchor=west] at (2.6,-13.02) {$e_0e_1$};
  \draw[ls arrow,draw=figBlue] (5.15,-12.23)--(9.7,-12.23);
  \draw[ls arrow,draw=figSlate,dashed] (5.15,-13.02)--(9.7,-13.02);
  \node[fill=white,inner sep=2pt] at (7.4,-12.23) {$E_{30},\ E_{32}$};
  \node[fill=white,inner sep=2pt] at (7.4,-13.02) {$E_{31}$};
  \node[anchor=west] at (10.15,-12.23) {$\mathbf{2}\,e_0 e_1 e_3^{[2]}$};
  \node[anchor=west] at (10.15,-13.02) {$e_0e_3$};
\end{tikzpicture}
\caption{Root components and determinant twists for $h=8$.
The partial sums of the displayed $\mu-\delta_8$ give the edge
coefficients in panel (a). Every lowering root has nonnegative
degree on each edge, so a zero coefficient prevents any monomial
in lowering operators from connecting the two sides. In panel (b), $\mu_J$ and
$\delta_J$ are the restrictions to the listed rows. Remove the
hatched rectangle from both partitions, then append a zero
coordinate. The blue boxes are the remaining partitions.
In panel (c), the target coordinate $3$ starts empty. The first move
to that coordinate in the length-four row has coefficient $1$, and the
second has coefficient $2$. Every distribution of the three moves
between these two rows puts at least two in one row.}
\label{fig:root-components}
\end{figure}
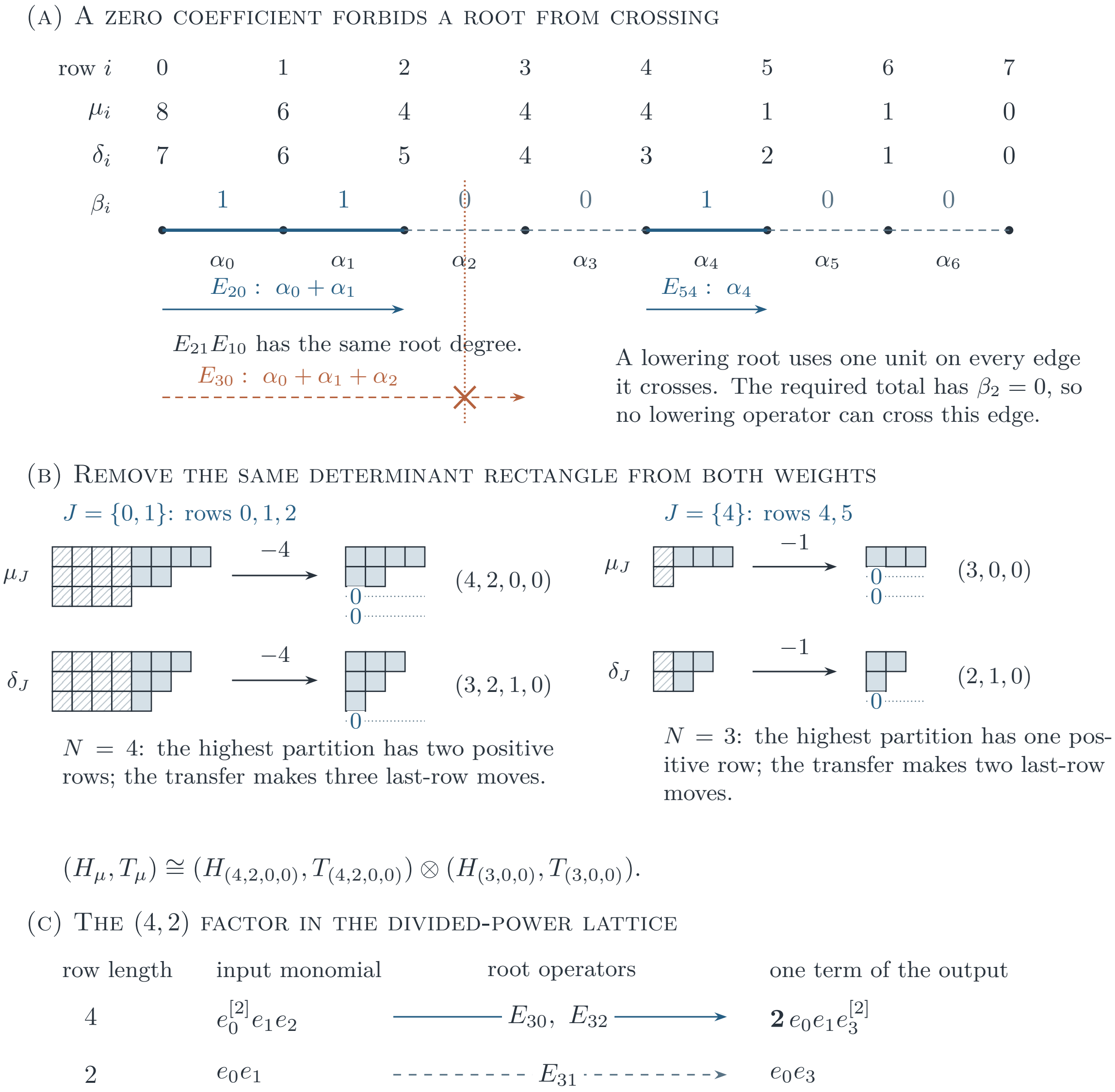
\subsection{Divisibility on an integral lattice}

Each nontrivial factor in
\eqref{eq:aux-multiplicity-factorization} has a highest partition with
at most $N-2$ positive rows. Its transfer moves $N-1$ entries to
the last coordinate. On a divided-power lattice, two moves to that
coordinate in one row supply a factor of $2$.
For a partition $\nu$ with positive parts $\nu_1,\ldots,\nu_s$,
let $\Gamma^a\mathbb Z^N$ denote the $a$th divided power.  Its
monomials use the rule
$x^{[u]}x^{[v]}=\binom{u+v}{u}x^{[u+v]}$.
Splitting each divided-power factor into its individual boxes and
wedging down each column of the Young diagram defines a homomorphism
\begin{equation}\label{eq:aux-weyl-lattice}
 \Phi_\nu:\bigotimes_{i=1}^s\Gamma^{\nu_i}\mathbb Z^N
       \longrightarrow
       \bigotimes_{j=1}^{\nu_1}\Lambda^{\nu_j^{\mathsf T}}\mathbb Z^N.
\end{equation}
Its image $L_N(\nu)$ is free, has rational span $S_\nu\mathbb Q^N$,
and is stable under permutations of the basis and divided root
operators.  The map preserves torus weights.  This is the usual
divided-power construction of the integral Weyl module \cite{ABW}.

\begin{lemma}\label{lem:aux-even-lattice}
If $\nu$ has at most $N-2$ positive parts, the smaller staircase
transfer satisfies
\[
 T_\nu L_N(\nu)_{\delta_N}
                 \subseteq 2L_N(\nu)_{\delta_N}.
\]
\end{lemma}

\begin{proof}
Let $c_N$ be the cyclic permutation $j\mapsto j+1\pmod N$.
Substituting \eqref{eq:aux-root-exchange} in the adjacent
factorization and moving all permutations to the left gives
\begin{equation}\label{eq:aux-common-target}
 T_\nu=(-1)^{\binom{N-1}{2}}\Gamma(c_N)
                  E_{N-1,0}E_{N-1,1}\cdots E_{N-1,N-2}
\end{equation}
on weight $\delta_N$.  For example, the conjugation attached to
the $i$th adjacent factor is
\[
 (s_{i+1}\cdots s_{N-2})^{-1}E_{i+1,i}
          (s_{i+1}\cdots s_{N-2})=E_{N-1,i}.
\]
The product on the right changes the weight from
$(N-1,N-2,\ldots,1,0)$ to $(N-2,N-3,\ldots,0,N-1)$,
and $\Gamma(c_N)$ restores the original weight.

Before applying \eqref{eq:aux-weyl-lattice}, distribute these
$N-1$ commuting root operators among the $s$ divided-power
factors.  Each factor initially has exponent zero at $e_{N-1}$.
If a factor receives $t$ operators, its successive coefficients
are $1,2,\ldots,t$, because
\[
 E_{N-1,j}
   \left(e_j^{[a]}e_{N-1}^{[v]}\prod_{q\ne j,N-1}e_q^{[a_q]}\right)
 =(v+1)e_j^{[a-1]}e_{N-1}^{[v+1]}
                           \prod_{q\ne j,N-1}e_q^{[a_q]}.
\]
A surviving assignment therefore has coefficient
$\prod_{i=1}^s t_i!$, where $\sum_i t_i=N-1$.
Since $s\le N-2$, at least one $t_i$ is at least two.
Every assignment is even.  The weight-preserving map
$\Phi_\nu$ commutes with the root operators, so the same
divisibility holds in its image.  Finally the integral permutation
$\Gamma(c_N)$ preserves $L_N(\nu)$ and restores its staircase
weight, proving the claim.
\end{proof}

For $\mu\ne\delta_h$, at least one interval is positive. Transport
the tensor product of its interval lattices to a full lattice
$\mathcal L_\mu\subset H_\mu$ by
\eqref{eq:aux-multiplicity-factorization}. On this lattice
$T_\mu=2B_\mu$ with $B_\mu$ integral. The decomposition was taken
over $\mathbb Q$, but \eqref{eq:aux-trace-decomposition} only uses the
trace on each summand, which can be computed in its own lattice.

\begin{proposition}\label{prop:aux-trace-congruence}
For every integer $m\ge1$,
\begin{equation}\label{eq:aux-trace-congruence}
              \operatorname{tr}(T_h^m)
                  \equiv2^{\binom h2}\pmod{2^m}.
\end{equation}
\end{proposition}

\begin{proof}
For $\mu=\delta_h$, the multiplicity space is the highest-weight
line, and all adjacent exchanges act as the identity by
\eqref{eq:aux-divided-exchange}.  Its colour representation is
$S_{\delta_h}\mathbb Q^h$, since the staircase partition is
self-conjugate.  The Weyl dimension formula gives
\[
 \dim S_{\delta_h}\mathbb Q^h
   =\prod_{0\le i<j<h}
       \frac{(h-1-i)-(h-1-j)+j-i}{j-i}
   =2^{\binom h2}.
\]
For every other $\mu$, write $T_\mu=2B_\mu$ on
$\mathcal L_\mu$, with $B_\mu$ an integer matrix.  Its $m$th
power has trace divisible by $2^m$.  Substituting in
\eqref{eq:aux-trace-decomposition} proves
\eqref{eq:aux-trace-congruence}.
\end{proof}

\begin{proof}[Proof of Proposition~\ref{prop:auxiliary-integer}]
The assumption $k\ge\lceil h/2\rceil$ implies
$hk>\binom h2$.  The trace congruence therefore has exact
valuation $\binom h2$, which is unchanged by the sign in
\eqref{eq:aux-cyclic-trace}.
For the absolute-value bound, choose the permutation of the $h$
colours on the edges at each of the $hk$ left vertices.  These
choices determine every edge colour.  There are $(h!)^{hk}$
choices, and the remaining right-volume product is $0$, $1$ or
$-1$.  Hence $|F_{h,k}(\varepsilon_h)|\le(h!)^{hk}$.
For the stated choice $k_h$, one has $k_h\le h$ and
$\log(h!)\le h\log h$, giving $\log|a_h|\le h^3\log h$.
\end{proof}

\subsection{A coefficient of a power of a determinant}
\label{subsec:aux-determinant-coefficient}

The same integer can be read from a single squarefree monomial in
the $h$th power of a determinant.  This description will retain
the individual auxiliary basis labels when the contraction is used
in the larger rank.

Let $A=(a_{st})$ be a $kh\times kh$ matrix of independent
variables.  Its columns are the vertices $L_t$ and its rows the
vertices $R_s$.  Group the rows by $s\bmod h$, so there are $h$
groups of size $k$.  Define
\begin{equation}\label{eq:aux-determinant-monomial}
           M_{h,k}(A)=\prod_{L_tR_s\text{ an edge}}a_{st}.
\end{equation}
It is squarefree, has degree $h$ in every row and column, and
in each column it chooses exactly one row from every group.

\begin{lemma}\label{lem:aux-det-power-coefficient}
With a sign determined only by the chosen row, column and edge
orders,
\begin{equation}\label{eq:aux-det-power-coefficient}
             [M_{h,k}]\det(A)^h
                    =\pm F_{h,k}(\varepsilon_h).
\end{equation}
In particular, when $p\nmid a_h$, this coefficient is nonzero in
$\mathbb F_p$ for $k=k_h$.
\end{lemma}

\begin{proof}
The cyclic graph satisfies the hypotheses of
Proposition~\ref{mod:graph-identity}: its row groups are the residue
classes modulo $h$, and each column meets every group once.
Equation~\eqref{mod:matching-coefficient} therefore identifies the
coefficient with the signed sum over ordered perfect matchings.
The sign comparison in Proposition~\ref{mod:graph-identity} identifies
this sum with the contraction $F_{h,k}(\varepsilon_h)$, up to the
fixed permutation of local ports. Each colouring occurs once, because
the selected monomial is squarefree. This proves the formula and its
nonvanishing consequence.
\end{proof}

Fix one row group of size $k$, and expand each determinant in
$\det(A)^h$ along it.  In a term contributing to
$M_{h,k}$, the selected column sets form a partition
$B_1\sqcup\cdots\sqcup B_h=[kh]$, with $|B_c|=k$, because
each sample column has exactly one entry from the fixed group.
After deleting those rows and transposing the remaining matrix,
the complementary factors are
\begin{equation}\label{eq:aux-complementary-minors}
              \prod_{c=1}^h\det Y_{\widehat{B_c}},
              \qquad Y\in\operatorname{Mat}_{kh,k(h-1)}.
\end{equation}
If the coefficient in \eqref{eq:aux-det-power-coefficient} is
nonzero in a field, at least one partition $(B_1,\ldots,B_h)$
in this Laplace expansion has a nonzero remaining coefficient.
At each row of $Y$, its monomial chooses exactly one column from
each of the other $h-1$ groups of $k$ consecutive columns.
This is the coefficient of the complementary-minor product that
the larger-rank construction uses.

\begin{corollary}\label{cor:linear-saturation}
For every rank $h\ge2$ and every integer $k\ge\lceil h/2\rceil$,
one has $D_h^k\in R_h$.  Every list of $h$ labelled bases of an
$h$-dimensional vector space over a characteristic-zero field
therefore admits a balanced $k$-fold arrangement.
\end{corollary}

\begin{proof}
The graph \eqref{eq:aux-cyclic-graph} has $k$ right vertices for
each residue class modulo $h$, and each left vertex meets exactly
one of them.  It satisfies the hypotheses of Proposition
\ref{mod:graph-identity} with rank $h$ and multiplicity $k$.
Lemma~\ref{lem:aux-det-power-coefficient} identifies its signed
factorization count, up to sign, with
$F_{h,k}(\varepsilon_h)$, which is nonzero by Proposition
\ref{prop:auxiliary-integer}.  The integral graph identity proves
the asserted homogeneous membership, and its evaluation proves
the arrangement statement.
\end{proof}

\subsection{Cyclic placement and its critical width}\label{sec:independent-frames}
\begin{proof}[Proof of Theorem~\ref{intro:linear-saturation}]
For $n=1$ each input already occupies its own output. For $n\ge2$ use
the graph of \eqref{eq:aux-cyclic-graph} with $h=n$, taking $R_s$
as input and $L_t$ as output. The neighbours of $R_s$ are exactly the
displayed destinations. An output $L_t$ sees the inputs with indices
$t,t-1,\ldots,t-n+1$, one in each residue class modulo $n$.
Lemma~\ref{lem:aux-det-power-coefficient} identifies $A(G)$, up to
sign, with $F_{n,k}(\varepsilon_n)$; Proposition~\ref{prop:auxiliary-integer}
gives its $2$-adic valuation $\binom n2$. Thus $U(G)$ is nonzero in
$K$, and Lemma~\ref{lem:frame-residual} applies. Taking the $k$ bases of
each colour equal recovers the balanced multiplicities of
Corollary~\ref{cor:linear-saturation}.
\end{proof}

\begin{corollary}\label{cor:linear-online-characteristics}
For each $n\ge2$ put $q=\lceil n/2\rceil$ and let
\[
          \Delta_n=\prod_{j=q}^{2q-1}
                   \frac{|F_{n,j}(\varepsilon_n)|}{n!}.
\]
For every field of characteristic zero or prime characteristic
$p\nmid\Delta_n$, and for every $k\ge q$, one can prescribe $n$
different destinations for each of the $k$ bases of every colour
before any basis is revealed. The online placement, colour and
occurrence conclusions of Theorem~\ref{thm:linear-online-frames}
hold on those destinations.
\end{corollary}

\begin{proof}
The factors in $\Delta_n$ are nonzero integers by
Lemma~\ref{lem:frame-residual} and Proposition~\ref{prop:auxiliary-integer}.
Use the cyclic graph for $q\le j<2q$. Every $k\ge q$ is a sum of
such $j$: subtract $q$ until the remainder is in $[q,2q-1]$.
Partition the $k$ positions of each colour according to the same sum,
give each group its own cyclic graph, and apply
Lemma~\ref{lem:frame-residual} in each component as its inputs arrive.
\end{proof}

The cyclic placement also applies at widths not divisible by $n$.
\begin{corollary}\label{cor:cyclic-width}
Let $n\ge2$, and let $m>\binom n2$. Over any characteristic-zero field,
$m$ bases of dimension $n$ can be placed in any order, assigning the
basis indexed by $s\in\Z/m\Z$ bijectively to the outputs
$s,s+1,\ldots,s+n-1$, so that every output is a basis.
The same holds for $m=\binom n2$ when $n\ge4$ is even.
\end{corollary}
\begin{proof}
Use the same bipartite graph on $m$ vertices on each side. The
signed sum of its coordinate edge-colourings is
$\pm\operatorname{tr}(T_n^m)$: cut the cycle after any one position
and close the $m$ identical local gates in the proof of
Lemma~\ref{lem:aux-cyclic-trace}. In this calculation all ports can be
ordered by their delays $0,\ldots,n-1$; the residue classes used to
identify the tensor factors at widths divisible by $n$ are unnecessary
for the coordinate count. Proposition~\ref{prop:aux-trace-congruence}
gives nonvanishing for $m>\binom n2$.

For the even boundary let $b=\binom n2$. Every colour representation
in \eqref{eq:aux-trace-decomposition} is homogeneous of degree $b$
on $\mathrm{GL}_n$. Its dimension is even. Indeed, cycle the $n$
coordinates of its weights. For an orbit of size $d\mid n$, the weight
has $n/d$ equal blocks, so $n/d$ divides $b$. As
$n/\gcd(n,b)=2$, the orbit has even size; its weight multiplicities
are equal. Thus the non-Cartan summands in the proof of
Proposition~\ref{prop:aux-trace-congruence} are multiples of $2^{m+1}$.
The Cartan summand is $2^b$, so the trace is nonzero also at $m=b$.
Lemma~\ref{lem:frame-residual} now gives the placements.
\end{proof}

\begin{corollary}\label{cor:dyadic-critical-width}
Let $n=2^a+1$ with $a\ge2$. In characteristic zero the cyclic
placement in Theorem~\ref{intro:linear-saturation} works for every
$k\ge(n-1)/2$. At $k=(n-1)/2$ the signed colouring count of the
cyclic graph has $2$-adic valuation $\binom n2$.
\end{corollary}
\begin{proof}
Put $b=\binom n2=n2^{a-1}$. On each non-staircase summand write
$T_\mu=2B_\mu$ on the lattice constructed in the proof of
Proposition~\ref{prop:aux-trace-congruence}. Thus
\[
 S_m=2^{-m}\bigl(\operatorname{tr}(T_n^m)-2^b\bigr)
   =\sum_{\mu\ne\delta_n}\dim S_{\mu^{\mathsf T}}\mathbb Q^n\,
          \operatorname{tr}(B_\mu^m)\in\mathbb Z .
\]
Over $\mathbb F_2$ one has
$\operatorname{tr}(B^{2m})=\operatorname{tr}(B^m)^2$, as is seen
by triangularizing over an algebraic closure. Hence
$S_b\equiv S_n\pmod2$. At width $n$ the cyclic graph is $K_{n,n}$.
Interchanging two columns pairs the Latin squares of odd order
$n$ with opposite signs, so $\operatorname{tr}(T_n^n)=0$ by
Lemma~\ref{lem:aux-cyclic-trace}. Therefore $S_n=-2^{b-n}$ is even.
It follows that $\operatorname{tr}(T_n^b)=2^b(1+S_b)$ has valuation
$b$. Lemma~\ref{lem:frame-residual} gives the placement at the
additional multiplicity. The larger multiplicities follow from
Theorem~\ref{intro:linear-saturation}.
\end{proof}

\subsection{Signed colourings with prescribed winding numbers}
\label{subsec:winding}
Give the edges $L_qR_{q-a}$ of the cyclic band the displacements
$a=0,\ldots,h-1$, and order the edges at every vertex by increasing
displacement. The circumference $m$ may be any integer at least $h$.
For a proper edge-colouring with colours $1,\ldots,h$, define
\[
 w_c=\frac1m\sum_{L_qR_{q-a}\text{ of colour }c}a .
\]
The edges of colour $c$ form a perfect matching. When a cut moves past
$R_q,L_q$, as many edges of this matching enter as leave, so its
number of crossings is constant. An edge of displacement $a$ crosses
$a$ of the $m$ cuts. Consequently $w_c$ is the number of crossings of
any cut by colour $c$. Write $A_{h,m}(w)$ for the signed count with
this ordered vector and $N_h(w)$ for the number of tournaments on the
labelled vertices $1,\ldots,h$ with outdegrees $w_1,\ldots,w_h$.

\begin{theorem}\label{thm:winding-tournament}
For $m\ge h$ and every $w$,
\[
 A_{h,m}(w)\equiv N_h(w)\pmod {2^m}.
\]
If $N_h(w)=0$, then $A_{h,m}(w)=0$ and no colouring has winding
vector $w$. If $N_h(w)>0$ and $m>\nu_2(N_h(w))$, then
$\nu_2(A_{h,m}(w))=\nu_2(N_h(w))$. In particular, every tournament
score vector occurs with nonzero signed count as soon as
\[
 m>\sum_{j=1}^{h-1}\log_2\binom j{\lfloor j/2\rfloor}
   =\binom h2-\tfrac12h\log_2 h+O(h).
\]
\end{theorem}
\begin{proof}
Put $x^w=\prod_c x_c^{w_c}$ and $g=\mathrm{diag}(x_1,\ldots,x_h)$.
In the proof of Lemma~\ref{lem:aux-cyclic-trace}, apply $g$ to every
wire on the closing cut. Each colouring acquires the monomial $x^w$.
The nilpotent quotient and the alternating inclusion respect the
colour weights, so the argument identifies the signed generating
polynomial with $\tr(g T_h^m)$ up to one common sign. The cut proof is
local and uses any $m\ge h$ with the incident displacements ordered
as above. To determine the sign, take $w=(0,1,\ldots,h-1)$.
The colour of winding zero uses only zero displacement. Removing that
colour successively forces each colour to use its own constant
displacement. This colouring has local signs with product $+1$.
The extremal weight line of $W_h$ is unique and is contained in the
Cartan component, where $T_h$ acts identically. Thus the sign is $+1$.

Use the Cauchy decomposition \eqref{eq:aux-cauchy-weight} and the
integral lattices of Proposition~\ref{prop:aux-trace-congruence} to
obtain a coefficientwise identity modulo $2^m$:
\[
 \sum_w A_{h,m}(w)x^w=\tr(gT_h^m)
 \equiv s_{\delta_h}(x)
 =\frac{\det[x_i^{2(h-j)}]_{i,j=1}^h}
         {\det[x_i^{h-j}]_{i,j=1}^h}
 =\prod_{i<j}(x_i+x_j)\pmod {2^m}.
\]
In the product, choosing the tail of each oriented edge records its
contribution to its vertex's outdegree. This gives the congruence.

For support, any $s$ colours take $s$ distinct displacements at each
left vertex, whence $\sum_{c\in S}w_c\ge\binom s2$ for every
$S$ of size $s$, with equality for the full set. These inequalities
suffice for a tournament: make $w_c$ slots at vertex $c$ and match
each undirected edge to a slot at one of its endpoints. For a set
of edges with endpoint set $S$, the available slots number at least
$\binom{|S|}2$, which bounds the number of edges in the set. Hall's
theorem provides a matching; directing each edge from the chosen
endpoint gives the prescribed scores.

Expose tournament vertices in order. With $j$ other vertices
remaining, the required remaining outdegree is determined, so the
number of choices is at most $\binom j{\lfloor j/2\rfloor}$.
Multiplication and Stirling's formula give the bound. Exact valuation
follows whenever $2^m>N_h(w)$, and more generally whenever
$m>\nu_2(N_h(w))$.
\end{proof}

\begin{proposition}\label{prop:winding-faces}
Partition the colours into an ordered sequence $C_1,\ldots,C_t$ with
sizes $r_i$, and put $s_i=r_1+\cdots+r_{i-1}$. On the face
$\sum_{c\in C_1\cup\cdots\cup C_j} w_c=\binom{s_j+r_j}2$ for each
$j$, the signed counts satisfy the exact product formula
\[
 A_{h,m}(w)=\prod_{i=1}^t A_{r_i,m}\bigl((w_c-s_i)_{c\in C_i}\bigr).
\]
The same formula holds for $N_h$.
\end{proposition}
\begin{proof}
Equality for any union of initial blocks forces its colours to take
the least available displacements at every left vertex, by the
pointwise inequality used above. The colours of $C_i$ therefore
occupy the entire interval $s_i,\ldots,s_i+r_i-1$ at every left
vertex. Shifting the right indices by $s_i$ identifies this part
with the rank-$r_i$ cyclic band, lowering its windings by $s_i$.
Every tuple of colourings gives one colouring on the face. After
ordering colours by blocks, the local signs multiply. Reordering
colours has sign raised to $2m$ and leaves the signed count unchanged.
For tournaments all edges between earlier and later blocks must be
oriented from the later block, leaving independent tournaments
within the blocks.
\end{proof}

In rank four, the signed counts below exhaust the score vectors up to
permutation. For every $m\ge4$,
\[
\begin{array}{c|r|l}
w&N_4(w)&A_{4,m}(w)\\\hline
(0,1,2,3)&1&1\\
(0,2,2,2),\ (1,1,1,3)&2&2+(-2)^m\\
(1,1,2,2)&4&4+2(-2)^m+2^{m+1}\cos(\pi m/2).
\end{array}
\]
Indeed, the non-Cartan partitions $\mu$ are $(4,1,1),(3,3),(4,2)$.
The first two colour modules are $\det\otimes\operatorname{Sym}^2V$
and $\det^2\otimes\operatorname{Sym}^2V^*$, respectively, with
one-dimensional row spaces on which $T=-2$. The third colour module
is $\det\otimes\Lambda^2V$. On its row space use $F_1F_2v,F_2F_1v$
for a highest vector $v$ of weight $(4,2,0)$. Here $X_i=I-F_iE_i$,
and the two factors have matrices
\[
 X_1=\begin{pmatrix}-2&-2\\0&1\end{pmatrix},\qquad
 X_2=\begin{pmatrix}1&0\\-2&-2\end{pmatrix}.
\]
Their product has characteristic polynomial $x^2+4$. The weight
multiplicities in the three indicated colour modules give the table.
For blocks of size at most three the same counts are the appropriate
faces of the rank-four table. Proposition~\ref{prop:winding-faces}
therefore gives nonzero signed counts on every face whose blocks
have size at most four, for every $m\ge h$.

\begin{figure}[tbp]
\centering
\begin{tikzpicture}[x=1cm,y=1cm,font=\footnotesize,text=figInk]
\node[ls panel] at (-.4,.98) {(a) A cut in $K_{4,4}$};
\node[anchor=west,text=figSlate] at (-.4,.56) {A cell denotes $L_qR_j$};
\foreach \i in {0,...,3}{
 \node[font=\scriptsize] at ({.62*\i+.31},.12) {$R_{\i}$};
 \node[anchor=east,font=\scriptsize] at (-.04,{-.62*\i-.31}) {$L_{\i}$};
 \foreach \j in {0,...,3}{
   \ifnum\i<\j\relax
     \fill[figBlue!16] ({.62*\j},{-.62*\i}) rectangle ++(.62,-.62);
   \fi
   \draw[figSlate!45,line width=.35pt] ({.62*\j},{-.62*\i}) rectangle ++(.62,-.62);
 }}
\draw[figBlue,line width=.9pt] (.62,0)--(.62,-.62)--(1.24,-.62)--(1.24,-1.24)--(1.86,-1.24)--(1.86,-1.86)--(2.48,-1.86);
\foreach \i/\j/\v in {0/0/A,0/1/B,0/2/C,0/3/D,1/0/B,1/1/A,1/2/D,1/3/C,2/0/C,2/1/D,2/2/B,2/3/A,3/0/D,3/1/C,3/2/A,3/3/B}{
 \node at ({.62*\j+.31},{-.62*\i-.31}) {$\v$};}
\node[anchor=west,text=figBlue] at (-.4,-2.83) {$w=(1,1,2,2)$};
\begin{scope}[xshift=4.0cm]
\node[ls panel] at (-.15,.98) {(b) Tournaments with these scores};
\node[anchor=west,text=figSlate] at (-.15,.56) {Each entry gives the tail of the oriented edge};
\foreach \j/\pair in {0/AB,1/AC,2/AD,3/BC,4/BD,5/CD}{
 \node[font=\scriptsize] at ({.64*\j+.32},.12) {$\pair$};}
\foreach \i in {0,...,3}{
 \ifodd\i\relax\fill[figGrey!70] (0,{-.62*\i}) rectangle ++(3.84,-.62);\fi
 \draw[figSlate!35] (0,{-.62*\i}) -- (3.84,{-.62*\i});}
\draw[figSlate!35] (0,-2.48)--(3.84,-2.48);
\foreach \i/\row in {0/{A,C,D,B,D,C},1/{A,C,D,C,B,D},2/{B,A,D,C,D,C},3/{B,C,A,C,D,D}}{
  \foreach \v [count=\j from 0] in \row {\node at ({.64*\j+.32},{-.62*\i-.31}) {$\v$};}}
\node[anchor=west,text=figBlue] at (-.15,-2.83) {$[x_Ax_Bx_C^2x_D^2]\,s_{(3,2,1)}=4$};
\end{scope}
\end{tikzpicture}
\caption{The six shaded edges cross the cut between times $3$ and $0$.
Their colours give the winding vector of the displayed colouring.
The four tournaments give the corresponding staircase weight
multiplicity. At circumferences $4,5,6$ the signed counts in this
sector are $68,-60,4$, respectively; their residues modulo
$16,32,64$ all equal $4$.}
\label{fig:winding-cut}
\end{figure}

Summing the signed counts over all windings recovers the scalar
invariant with the graph-order sign from Lemma~\ref{lem:aux-cyclic-trace}.
The separate valuations above determine the winding-restricted
counts. Different windings can cancel: at $m=h$ the total vanishes
in every odd rank $h\ge3$ although the extremal windings each
contribute $1$.

There is an exact reduction of the first unaccounted binary digit.
Let $H_m(w)=(A_{h,m}(w)-N_h(w))/2^m$. The reflection
$L_q\mapsto L_{-q}$, $R_j\mapsto R_{-j-(h-1)}$ reverses every
displacement and reverses the order at each of $2m$ vertices. Hence
it preserves the sign and replaces $w$ by $(h-1)\mathbf1-w$.
Reversing every tournament edge has the same effect, so $H_m$
is equal at these two ordered vectors. In even rank the involution has
no fixed vector. In odd rank its sole fixed vector is
$w_*=((h-1)/2,\ldots,(h-1)/2)$. Consequently
\[
 \frac{\tr(T_h^m)-2^{\binom h2}}{2^m}\equiv
 \begin{cases}0,&h\text{ even},\\ H_m(w_*),&h\text{ odd}\end{cases}
 \pmod2.
\]
In particular, at the odd critical width $m=\binom h2$ the scalar
has valuation exactly $m$ if and only if the normalized discrepancy
for the regular tournaments is even.

\subsection{The Alon--Tarsi number of a line graph}\label{sec:line-graphs}
Let $G$ be any simple $n$-regular bipartite graph on $m+m$ vertices.
Its line graph $L(G)$ has the edges of $G$ as vertices, with adjacency
at a common endpoint. The Alon--Tarsi number of a graph is the least
$q$ for which its graph polynomial has a nonzero monomial with all
exponents below $q$ \cite{AlonTarsi}.
\begin{corollary}\label{cor:linegraphs}
Every graph with $A(G)\ne0$ has $\operatorname{AT}(L(G))=n$.
For the cyclic band this holds for every $m>\binom n2$, and at
$m=\binom n2$ for even $n\ge4$, for $n=7$ by
Proposition~\ref{prop:rank-seven-boundary}, and for the odd ranks of
Corollary~\ref{cor:dyadic-critical-width}. In these cases the
central coefficient has $2$-adic valuation $\binom n2$.
\end{corollary}
\begin{proof}
Order the edges incident with each vertex. The graph polynomial of
$L(G)$ is a product of one Vandermonde polynomial at each vertex.
In the expansion, each local assignment of the exponents
$0,\ldots,n-1$ contributes its permutation sign. To give every edge
total exponent $n-1$, the two exponents at its endpoints must be
complementary. Reversing their order on the right identifies these
terms with proper edge-colourings. The central coefficient is
therefore $\pm A(G)$ by the sign comparison of
Proposition~\ref{mod:graph-identity}. Its degree is
$|E(G)|(n-1)$, which forces the lower bound $n$ by homogeneity.
The valuations follow from the cyclic trace.
\end{proof}

\section{All-field placements from a single cut}\label{sec:single-cut}
\subsection{A common flag at one cut of the cycle}
\label{subsec:boundary-flag}
\begin{theorem}\label{thm:boundary-flag}
Let $m\ge n\ge2$. Over every field, give an independent labelled
basis to each $R_s$ of the cyclic band of width $m$. Suppose that the
$n-1$ bases at $R_{m-j}$, $1\le j<n$, are independently adapted to
one known complete flag. Send the vector of flag level $a+1$ in
each of these inputs to its output of displacement $a$. After these
inputs have been placed, the other $m-n+1$ inputs may arrive in any
order and be placed irrevocably so that every output is a basis.
In particular this works at every multiplicity $k\ge1$ when $m=kn$,
with precisely the destinations of Theorem~\ref{intro:linear-saturation}.
If the $n-1$ boundary inputs have the same known projective basis,
all $m$ inputs may arrive in any order.
\end{theorem}
\begin{proof}
Only the indicated inputs meet the cut between $m-1$ and $0$;
$R_{m-j}$ supplies crossing edges of displacements $j,\ldots,n-1$.
If all inputs are coordinate bases, the prescribed placements force
$w=(0,1,\ldots,n-1)$. By the extremal argument of
Theorem~\ref{thm:winding-tournament}, exactly one coordinate
colouring extends these placements, and its signed contribution is
a unit over $\mathbb Z$.

Fix the boundary assignments and alternate the product of the $m$
output determinants over each remaining input. Denote its matrix by
$B_s$ and the boundary matrices by $C_j$. Full alternation factors
out $\prod_s\det B_s$, leaving a polynomial $F(C_1,\ldots,C_{n-1})$
with $F(I,\ldots,I)=\pm1$. Under simultaneous left substitution by
$g$, $F$ has character $\det(g)^{n-1}$. Each boundary column occurs
once. Thus the total sum of the coordinate indices of each monomial
equals the total sum of its boundary column indices, by applying an
indeterminate diagonal matrix. In flag coordinates the $C_j$ are
upper triangular, so every nonzero entry has coordinate index at
most its column index. Equality of the sums forces equality for
every entry. Hence
\[
                 F(C_1,\ldots,C_{n-1})=\pm\prod_{j=1}^{n-1}\det C_j .
\]
The argument gives a polynomial identity over $\mathbb Z$.
With those positions fixed, inserting an arbitrary arriving basis
into its remaining alternation multiplies the residual with coordinate
placeholders by the determinant of the new basis. One term remains
nonzero, so its placement can be fixed. Continue in the arrival order.
For a common known projective basis, place its representatives in
all the prescribed boundary slots as placeholders. Each actual
rescaling subsequently multiplies every product by the same unit.
\end{proof}

There is a weaker incidence hypothesis when the boundary inputs are
available together before their individual destinations must be fixed.
Given a complete flag $0=U_0\subset U_1\subset\cdots\subset U_n=V$
with $\dim U_i=i$, require each $R_{m-j}$ to contain a basis of
$U_{n-j}$, with no restrictions at the other levels. These $n-j$
vectors can be sent to the $n-j$ crossing positions and the remaining
$j$ vectors to the other positions. With the boundary assignments so
chosen, all $m-n+1$ arbitrary inputs can again be placed on arrival
in any order.

Indeed order the coordinate basis so that $U_{n-j}$ is spanned by
the last $n-j$ coordinates, numbered $j,\ldots,n-1$. In each
boundary input alternate separately in its two groups of positions,
and alternate fully in every arbitrary input. The coordinate test
is still a unit: the crossing colours at $R_{m-j}$ must be precisely
$j,\ldots,n-1$, which forces the same extremal winding. After
factoring out the arbitrary determinants, the resulting $F$ is
alternating in both boundary groups. Use column changes within each
group to reduce the matrices of the given subspace bases and of
the quotient bases to identities. The two changes multiply $F$ by
their determinants. The remaining off-diagonal block in each
normalized matrix lies strictly below its diagonal in the chosen
coordinate order, so the same index-sum argument gives
$F=\pm1$ on all normalized inputs. Thus the simultaneous expansion
over the boundary permutations has a nonzero term. Fix those
placements, and use the unrestricted input alternations as before.

\subsection{Online placement with repetitions confined to one cut}
\label{subsec:cut-packing}
\begin{theorem}\label{thm:online-winding-packing}
Let $m\ge n\ge2$. Over any field let $m$ independent labelled bases
of an $n$-dimensional space arrive in any order at the inputs of the
cyclic band. Each input has its $n$ destinations prescribed in advance.
It can be placed irrevocably on arrival so that every output is a
basis, every input label is used at most twice, and the total number
of omitted labels is at most $\lfloor(n-1)^2/4\rfloor$. At least
$m-n+2$ inputs use every label exactly once, and the first input may
be placed bijectively in any prescribed order. When $m=kn$ each
output uses one vector of each colour.

More precisely, rotate the cut after the first input is known to put
that input at $R_{m-j_0}$, $j_0=\lfloor n/2\rfloor$. At every other
boundary input $R_{m-j}$ the $n-j$ crossing positions receive
distinct labels, as do the $j$ remaining positions. The number
omitted there equals the number repeated and is at most
$\min(j,n-j)$. All other inputs use every label exactly once.
\end{theorem}
\begin{proof}
Alternate the product of the output determinants at every input,
using separate groups for the crossing and noncrossing slots at
$R_{m-j}$. Evaluate these groups on the coordinate labels
$j,\ldots,n-1$ and $0,\ldots,j-1$, respectively, and the uncut
inputs on the full coordinate basis. Every nonzero summand is a
proper colouring with winding $(0,1,\ldots,n-1)$. The unique one
has constant displacements, so this exterior coordinate is $\pm1$.
Lemma~\ref{lem:first-split-bijection} now prescribes the first
bijection and places the remaining inputs in their arrival order.

At a split input the overlap of its two chosen sets is at most
$\min(j,n-j)$, and its cardinality is both the number of omitted
labels and the number repeated. There are $n-1$ split inputs and
the first uses each label once. The total omission bound is
\[
 \sum_{j=1}^{n-1}\min(j,n-j)-\lfloor n/2\rfloor
 =\lfloor(n-1)^2/4\rfloor .\qedhere
\]
\end{proof}
For $m=n$ this gives $n$ transversal bases online covering at least
$n^2-\lfloor(n-1)^2/4\rfloor$ of the original labels. For fixed $n$
the absolute loss is bounded independently of $m$.
With the circular indexing fixed, the first input $R_t$ and the input
$R_{t+\lfloor n/2\rfloor}$ both use each label once. At $m=n$ the
incidence graph is complete, so its input indices can be permuted
without changing a single prescribed destination set. Thus the
second exact input may be any specified input distinct from the
first, irrespective of its arrival time. One can also fix any global
order of all inputs in advance for assigning the remaining bounds
once the first is disclosed.

\begin{figure}[tbp]
\centering
\begin{tikzpicture}[x=1cm,y=1cm,font=\footnotesize,text=figInk]
\node[ls panel] at (-.48,1.00) {(a) Inputs and destinations};
\node[anchor=west,text=figSlate] at (-.48,.61) {Entries give the displacement};
\foreach \q in {0,...,6}{
  \node[font=\scriptsize] at ({.52*\q+.26},.15) {$L_{\q}$};}
\foreach \s in {0,...,6}{
  \node[anchor=east,font=\scriptsize] at (-.035,{-.47*\s-.235}) {$R_{\s}$};
  \foreach \q in {0,...,6}{
    \pgfmathtruncatemacro{\da}{mod(\q-\s+7,7)}
    \ifnum\da<5\relax
      \ifnum\q<\s\relax\def\shade{figRust!24}\else\def\shade{figBlue!11}\fi
      \path[fill=\shade] ({.52*\q},{-.47*\s}) rectangle ++(.52,-.47);
      \node[font=\scriptsize] at ({.52*\q+.26},{-.47*\s-.235}) {$\da$};
    \fi
    \draw[figSlate!33,line width=.3pt] ({.52*\q},{-.47*\s}) rectangle ++(.52,-.47);
  }}
\draw[figBlue,line width=1.0pt] (0,-2.35) rectangle (3.64,-2.82);
\fill[figRust!24,draw=figRust!65] (0,-3.66) rectangle ++(.23,.17);
\node[anchor=west,font=\scriptsize] at (.31,-3.575) {Crosses the cut after time $6$};
\draw[figBlue,line width=.9pt] (0,-3.97) rectangle ++(.23,.17);
\node[anchor=west,font=\scriptsize] at (.31,-3.885) {First arrival, assigned bijectively};
\begin{scope}[xshift=5.75cm]
\node[ls panel] at (-.15,1.00) {(b) Label use at each input};
\node[anchor=west,text=figSlate] at (-.15,.61) {Distinct within each group};
\node[anchor=west,font=\scriptsize] at (0,.15) {group sizes};
\node[anchor=west,font=\scriptsize] at (2.14,.15) {omissions};
\foreach \s/\v/\lost in {0/{5}/0,1/{5}/0,2/{5}/0,3/{4+1}/1,4/{3+2}/2,5/{5}/0,6/{1+4}/1}{
   \ifnum\s=5\relax
      \fill[figBlue!10] (-.08,{-.47*\s}) rectangle ++(3.17,-.47);
   \fi
   \node[anchor=west] at (.07,{-.47*\s-.235}) {$\v$};
   \ifnum\s=5\relax\node[anchor=west,font=\scriptsize,text=figBlue] at (.45,{-.47*\s-.235}) {prescribed};\fi
   \node[anchor=east] at (2.82,{-.47*\s-.235}) {$\lost$};
   \draw[figSlate!25,line width=.35pt] (-.08,{-.47*\s-.47}) -- (3.09,{-.47*\s-.47});}
\node[anchor=west,font=\scriptsize] at (-.09,-3.575) {$R_0,R_1,R_2,R_5$ use every label once};
\node[anchor=west,font=\scriptsize] at (-.09,-3.885) {Total omissions $\le 1+2+1=4$};
\end{scope}
\end{tikzpicture}
\caption{In dimension five the seven input bases have five destinations each.
At $R_4$, for example, the positions of displacements $0,1,2$ receive
three distinct labels and the two positions crossing the cut receive
two distinct labels; at most two can occur in both groups. The first
input $R_5$ may send its entire basis in any prescribed order. Placing
the cut two time steps after that input removes its potential loss of
two labels. The other three boundary inputs account for every omission.}
\label{fig:cut-packing}
\end{figure}

\section{Completion of one square with prescribed labels}\label{sec:prime-one-square}

The coefficient for the two complementary boards is the squarefree case of
Glynn's finite-field determinant identity~\cite{Glynn}.  Its short
proof fixes the normalization needed here.

\begin{lemma}\label{mod:glynn}
Let $p$ be a prime and $Q$ a simple $(p-1)$-regular bipartite graph on two ordered
sets of size $d$.  Its signed ordered factorization count satisfies
\[
 A(Q)\equiv(-1)^d\pmod p.
\]
\end{lemma}

\begin{proof}
In $\mathbb F_p[z_{ij}]$ one has
\begin{equation}\label{mod:glynn-polynomial}
 \det(Z)^{p-1}
    =(-1)^d\sum_{v\in\mathbb F_p^d}
                  \prod_{i=1}^{d}(Zv)_i^{p-1}.
\end{equation}
On an invertible matrix the change of variables $w=Zv$ makes the
right side equal to
$(-1)^d(\sum_{a\in\mathbb F_p}a^{p-1})^d=1$.
On a singular matrix every fibre of $v\mapsto Zv$ has cardinality
divisible by $p$, so the right side is zero.  The degree in every
matrix entry is at most $p-1$ on both sides.  Interpolation in each
entry therefore upgrades this equality of functions to the polynomial
identity \eqref{mod:glynn-polynomial}.

Extract the squarefree monomial of $Q$.  Its row degrees and column
degrees are all $p-1$.  In the right side the row multinomials
contribute $((p-1)!)^d=(-1)^d$, while the sums over the $d$ coordinates
of $v$ contribute another $(-1)^d$.  Together with the displayed
factor $(-1)^d$ this gives $(-1)^d$.
\end{proof}

\subsection{Prescribed labels in completed transversal bases}
\label{sec:prime-defect-packing}

Let $A(G)=[x^G]\det(X)^q$ for a simple $q$-regular bipartite graph
on $n+n$ vertices, where $x^G$ is the squarefree product of its edge
variables. Set $A(\varnothing)=1$.

\begin{proposition}\label{prop:split-donor}
Let $D$ be any simple $(p-1)$-regular bipartite graph on $m+m$
vertices and let $r_1+\cdots+r_t=p-1$ with all $r_i>0$.
Its edges can be partitioned into spanning $r_i$-regular graphs
$D_i$ with $p\nmid A(D_i)$ for every $i$. Thus one can prescribe
the exact $r_i$ destinations of every input in each of $t$
simultaneous rectangular arrangements, on this single donor graph.
In rank $r_i$ every one of the $m$ independently arriving inputs is
placed online, over characteristic zero or $p$.
\end{proposition}
\begin{proof}
Expand $\det(X)^{p-1}=\prod_i\det(X)^{r_i}$ on the squarefree
monomial of $D$. Its coefficient is the sum of $\prod_i A(D_i)$
over the indicated ordered edge partitions. Glynn's congruence
makes the sum a unit modulo $p$. At least one product is a unit.
Each regular subgraph has a nonzero determinant identity in its
own rank, and successive expansion of the input alternations gives
the rule. The schedules on different subgraphs are independent.
\end{proof}

\begin{theorem}\label{thm:prime-defect-packing}
Let $p$ be prime, put $d=p-1$ and $s=n-d$, and assume $0\le s\le d$.
Over any field of characteristic zero or $p$, choose $d$ labels in
each of $n$ bases of an $n$-space, and distinguish one input basis.
There are $n$ transversal bases which use every chosen label, use the
distinguished basis exactly once, and use every other label at most
twice. In each input basis at most $s$ labels are repeated and the
same number are omitted. Consequently the transversals cover at least
\[
                         n^2-(n-1)s
\]
distinct labels. There is a fixed set of $d$ positions in each
undistinguished row which receives its chosen labels bijectively.
Its remaining $s$ positions also receive distinct labels. The sets
of positions depend only on $n,p$ and the distinguished row.

With the same positions and with the choice of labels left to the
placement rule, all rows can be placed irrevocably in any adaptive
arrival order. Each undistinguished row may even receive two
independent input frames, one for its $d$ positions and the other for
its $s$ positions, with distinct labels within each frame.
\end{theorem}

\begin{proof}
Take any simple $d$-regular spanning board $D\subseteq K_{n,n}$.
Lemma~\ref{mod:glynn} gives $A(D)\ne0\pmod p$. Grouping its ordered
matchings by the union $S$ of the first $s$ gives
\[
 A(D)=\sum_{S\subset D,\; S\text{ $s$-regular}} A(S)A(D\setminus S).
\]
Choose a summand nonzero modulo $p$. The complement $H=K_{n,n}\setminus S$
has degree $d$, so $A(H)\ne0\pmod p$ by the same lemma. Both scalars
are nonzero also in characteristic zero.

At each column take the determinant of its $n$ entries. In each
undistinguished row alternate the $d$ entries on $H$ and, separately,
the $s$ entries on $S$. In the distinguished row alternate all $n$
entries together. The resulting product of column determinants, summed
with these signs, defines a multilinear functional $L$ on one copy of
$\bigwedge^d V\otimes\bigwedge^s V$ for each undistinguished row and
one copy of $\bigwedge^n V$ for the distinguished row.

Over a rational function field choose an $s$-plane $W$ transverse to
each span of the $d$ chosen vectors. Such planes form a nonempty open
set in the Grassmannian, since transversality to each individual span
is nonempty and open. In an undistinguished row put its chosen wedge
on $H$ and a volume of $W$ on $S$. Evaluate the distinguished row on
a basis adapted to $W$. Its $s$ vectors in $W$ must all occupy $S$:
each of its $H$ columns already contains $s$ vectors from $W$.
Each column determinant now factors, with a fixed sign, as the product
of the determinant in $W$ and that in $V/W$. In both row groups the
order signs agree up to a fixed sign with the product of the two local
permutation signs. In either grade, alternation at every input extracts
the determinant of its grade frame; on coordinate grade frames the sign
comparison of Proposition~\ref{mod:graph-identity} gives $\pm A(S)$ and
$\pm A(H)$, respectively. Thus the value of $L$ is a nonzero product
of $A(S)A(H)$ and the grade-frame determinants. The distinguished
row can be replaced by its actual full basis, since this changes its
volume by a nonzero scalar.

For every other row express its $W$-volume in the exterior basis of
$s$-subsets of its actual input. Multilinearity leaves a nonzero
term with one such subset in each row. Expand the alternations: a
nonzero summand gives a list of transversal bases over the original
field, since its entries belong to that field. All chosen labels of
an undistinguished row appear in its $d$ prescribed positions. The
intersection with its $s$ other labels accounts for precisely its
repetitions and omissions. This proves the coverage claim.

Apply Lemma~\ref{lem:first-split-bijection} to $L$ for the online
assertion, using independent frames in the two groups if supplied.
When $s=0$ the degree-zero volume is $1$.
\end{proof}

\begin{corollary}\label{cor:prime-defect-all-ranks}
In every rank let $p$ be the greatest prime at most $n+1$. Theorem~\ref{thm:prime-defect-packing} applies with $s=n+1-p$. Thus in characteristic zero there are $n$ full transversal bases with at most two occurrences of each label and at most $O(n^{1.52})$ omissions in total. The same asymptotic bound holds online when the choice of labels is made on arrival.
\end{corollary}
\begin{proof}
Bertrand's postulate gives $p>(n+1)/2$ and $p\ge(n+2)/2$ for $n\ge2$, so $s\le d$. Rank one is immediate. Use the short-interval estimate in Corollary~\ref{shared:partial}; the published Baker--Harman--Pintz estimate gives exponent $1.525$.
\end{proof}

\begin{figure}[tbp]
\centering
\begin{tikzpicture}[x=1cm,y=1cm,font=\footnotesize,text=figInk,>=Stealth]
\node[anchor=west,font=\small\bfseries] at (0,0) {The two boards};
\node[anchor=west,font=\small\bfseries] at (6.39,0) {The distinguished row};
\node[anchor=west] at (0,-.49) {$n=8,\quad d=6,\quad s=2,\quad p=7$};
\node[anchor=west] at (6.39,-.49) {Other entries already assigned to $W$ or $V/W$};
\begin{scope}[shift={(.65,-1.08)},x=.43cm,y=-.43cm]
\foreach \i in {1,...,8}{
 \node[font=\scriptsize] at (\i-.5,-.48) {\i};
 \node[font=\scriptsize] at (-.46,\i-.5) {\i};
 \foreach \j in {1,...,8}{
  \pgfmathtruncatemacro{\iss}{mod(\j-\i+8,8)<=1?1:0}
  \ifnum\iss=1
    \fill[figBlue!17] (\j-1,\i-1) rectangle (\j,\i);
    \fill[figBlue] (\j-.5,\i-.5) circle[radius=.075];
  \fi
 }
}
\foreach \k in {0,...,8}{\draw[figSlate!50,line width=.3pt] (0,\k)--(8,\k) (\k,0)--(\k,8);}
\draw[figRust,line width=1pt] (0,3.02) rectangle (8,3.98);
\end{scope}
\node[anchor=west] at (.38,-4.93) {$A(S)=-2$, \quad $A(H)\equiv 1\pmod7$};
\draw[figSlate!45,line width=.4pt] (5.66,-.93)--(5.66,-4.95);
\node[anchor=west] at (6.39,-1.28) {Column $2$};
\node[anchor=west] at (6.39,-2.60) {Column $4$};
\foreach \a in {0,...,7}{
 \pgfmathsetmacro{\xc}{8.34+.64*\a}
 \ifnum\a<2\fill[figBlue!18] (\xc,-1.56) rectangle +(0.56,.56);\fi
 \ifnum\a=0\fill[figBlue!18] (\xc,-2.88) rectangle +(0.56,.56);\fi
 \draw[figSlate!65] (\xc,-1.56) rectangle +(0.56,.56);
 \draw[figSlate!65] (\xc,-2.88) rectangle +(0.56,.56);
 \ifnum\a<2\node at (\xc+.28,-1.28) {$w$};\else\ifnum\a<7\node at (\xc+.28,-1.28) {$v$};\fi\fi
 \ifnum\a=0\node at (\xc+.28,-2.60) {$w$};\else\ifnum\a<7\node at (\xc+.28,-2.60) {$v$};\fi\fi
 \ifnum\a=7\draw[figRust,line width=.9pt] (\xc,-1.56) rectangle +(.56,.56);\node[text=figRust] at (\xc+.28,-1.28) {$v$};
 \draw[figRust,line width=.9pt] (\xc,-2.88) rectangle +(.56,.56);\node[text=figRust] at (\xc+.28,-2.60) {$w$};\fi
}
\node[anchor=west,font=\scriptsize] at (8.24,-1.86) {$W$ is full before the last entry is inserted.};
\node[anchor=west,font=\scriptsize] at (8.24,-3.19) {One of the two $W$-vectors must go here.};
\node[anchor=west] at (6.39,-4.02) {$w$ lies in $W$ and $v$ is read in $V/W$.};
\node[anchor=west] at (6.39,-4.67) {$\det_V=\pm\det_W\,\det_{V/W}$ on each surviving column.};
\end{tikzpicture}
\caption{A distinguished row can use its whole basis while the other rows retain six prescribed labels. The marked cells form the union $S$ of the identity matching and an eight-cycle. Its two ordered factorizations have matching-sign product $-1$. Its complement $H$ is $6$-regular, so Glynn's congruence applies. In row $4$ each of the six unmarked columns already contains two vectors from $W$. This forces the two vectors of that row in $W$ into columns $4$ and $5$, which yields the two signed factors.}
\label{fig:prime-defect}
\end{figure}
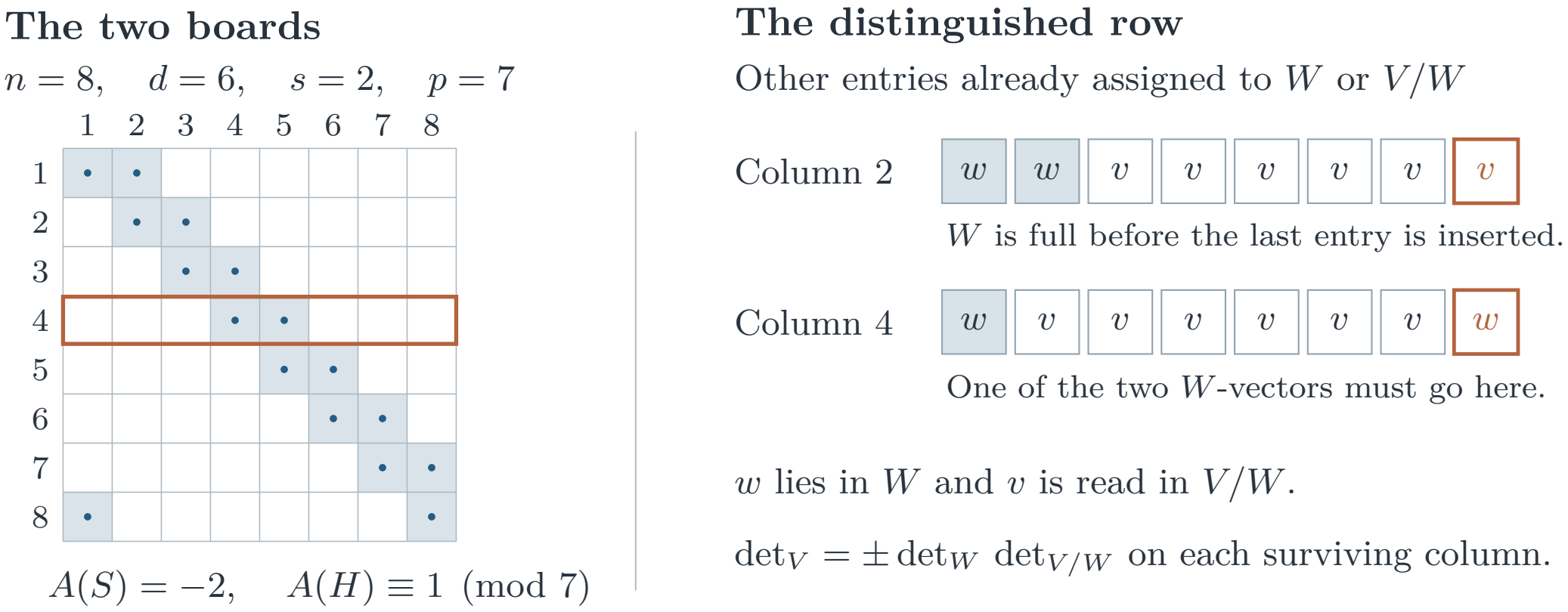

\begin{proposition}\label{prop:extend-partial-square}
Let $S$ be a simple $s$-regular board on $n$ rows and $n$ columns
with $A(S)\ne0$ in $K$. In an $n$-space fix entries in all cells
outside $S$, with the $n-s$ entries of each column independent.
For every row supply a new basis of the space. The cells of $S$
can be filled irrevocably, in any adaptive row order, using $s$
distinct labels of each arriving basis, so that every column is a basis.
\end{proposition}
\begin{proof}
Over a purely transcendental extension take a common $s$-plane
$W$ complementary to every fixed column span. Alternate the open cells
in each row. On a volume of $W$ at each row the resulting functional
evaluates to $\pm A(S)$ times the product of the quotient volumes of
the fixed columns. Indeed moving the $W$ slots to the front changes
each column determinant by a fixed sign. This evaluation is nonzero.
As a basis arrives its $s$-subset wedges span, so one subset preserves
a nonzero residual. Expanding its alternation fixes the actual
placement. Every output determinant has entries in $K$, and its
nonvanishing after extension proves the assertion over $K$.
\end{proof}

\begin{corollary}\label{cor:priority-two-stage}
For the boards $H,S$ of Theorem~\ref{thm:prime-defect-packing} one
can place the $d$ named labels of every undistinguished row as soon
as that list is disclosed. After this first phase, the $s$ vacant
positions of those rows may be filled from independently supplied
bases in any adaptive order, interspersed with the placement of the
entire distinguished basis. If the filling bases are the original
ones, every priority and coverage conclusion of the theorem holds.
\end{corollary}
\begin{proof}
Over a rational function field take a generic $s$-plane $W$.
Every $d$-list independent over the ground field projects to a
basis of $V/W$: the determinant polynomial for that fixed list
has an evaluation at a complementary plane where it is nonzero.
This applies to each list even if its choice depends on earlier
placements. In the quotient, use the nonzero $d$-regular signed
coefficient $A(H)$ and successive row expansion. Place the
priority entries at each arrival and keep the distinguished row
alternating on its $d$ slots. The residual on its top wedge is nonzero.

For the second phase retain the original $n$-dimensional column
determinants, alternating on the remaining $s$ slots of each
undistinguished row and on all slots of the distinguished row.
Evaluate the former on volumes of $W$ and the latter on an adapted
volume. The distinguished row must put its $s$ vectors in $W$ on
$S$, as in Theorem~\ref{thm:prime-defect-packing}. The value factors
as $\pm A(S)$ times the nonzero quotient residual just constructed,
with nonzero choices of volumes. Subset expansion at each new
$s$-frame and full expansion at the distinguished frame finish the
placement, in whichever order these inputs arrive.
\end{proof}

The two disclosure rules have different force. In rank three,
take $d=2$, $s=1$ and let the distinguished row arrive last.
Suppose all three slots of each earlier row must be filled on
arrival and the two chosen labels of the second row must occupy
its prescribed pair of slots. After the first placement, choose
a plane containing its entries in those two columns. Supply the
second row with its two chosen labels a basis of that plane, and
the final row with two vectors in the same plane. Both columns
would require the sole final vector outside the plane. The exact
distinguished row rules out this placement.

\begin{corollary}\label{cor:prime-two-exact-rows}\label{cor:prime-defect-distribution}
Under the hypotheses of Theorem~\ref{thm:prime-defect-packing}, let
the rule choose the labels and let $n\ge2$. The first input may use
its entire basis in any prescribed order, and any other named input
also uses its entire basis. The rule is online in any adaptive
arrival order. At most $(n-2)s$ labels are omitted, with distinct
labels on each of the two prescribed sets of positions in every
remaining row.

For fixed input bases, a rational distribution on at most
$(n-2)(n-1)+1$ such lists uses every label once in expectation,
with the same two exact inputs and the same positions in each group.
The first-input bijection may vary in this distribution.
\end{corollary}
\begin{proof}
Fully alternate the second named input and prescribe the first
bijection by Lemma~\ref{lem:first-split-bijection}. Only the other
$n-2$ rows can omit labels, at most $s$ apiece. The boards may be
chosen once the first input is identified, before its values are
used. Proposition~\ref{prop:grouped-occupation-distribution} gives
the distribution. If output names may vary from list to list, they
may be chosen to put either exact basis in a prescribed order.
Over a local ring the same label choices lift from the residue field
whenever it satisfies the characteristic hypothesis.
\end{proof}

\subsection{Two vacancies in every row and column}
Let $M$ be a matroid of rank $r\ge2$. The vacant cells of a partial
array form a bipartite graph on its rows and columns. A column with
$d$ vacancies starts with an independent set of $r-d$ elements of
$M$. As each row arrives, its supplied basis of $M$ must fill its
vacancies with distinct labels; the columns must end as bases.
The following criterion uses only ranks and closures in $M$.

\begin{theorem}\label{thm:two-hole-matroids}
Suppose every vertex of the vacancy graph has degree at most two.
An online rule works for every adaptive sequence of row bases if and
only if there is no path component of positive length with both ends at columns for
which all fixed entries of all its columns lie in a common hyperplane.
In particular every board with exactly two vacancies in each row and
column admits such a rule, for every matroid.
\end{theorem}
\begin{proof}
In a path with two column ends, both end columns have $r-1$ fixed
independent elements. If the common hyperplane $K$ exists, supply
each row with a basis consisting of a basis of $K$ and one element
outside $K$. Each column needs an element outside $K$; each row can
provide at most one. The path has one more column than rows.

Conversely, after each placement delete the row and every completed
column. Retain the independence of each fixed column and the stated
condition on every remaining path. At a column of current degree two
let $H$ be the closure of its fixed entries, of rank $r-2$. An entry
$x\notin H$ makes the column a new end with hyperplane
$\operatorname{cl}(H\cup\{x\})$. At a column of degree one, the
new entry must avoid the existing hyperplane $K$.

First suppose the arriving row lies on a cycle. At one adjacent
column choose $x\notin H_1$ and put
$K_1=\operatorname{cl}(H_1\cup\{x\})$. If $H_2\subset K_1$,
choose the entry in the other column outside $K_1$; this entry is
automatically different from $x$. If $H_2\not\subset K_1$, choose
any entry outside $H_2$ different from $x$, possible because a basis
has at least two elements outside a rank-$(r-2)$ flat. In either
case the new path has distinct end hyperplanes.

Now suppose the arriving row belongs to a path. Each of its incident
edges forbids a single proper flat. A degree-one column forbids
its current hyperplane. For an adjacent degree-two column with flat
$H$, follow the remaining path on that side away from the arriving
row. Usually it suffices to forbid $H$. The additional condition
arises precisely when the far end is a column with hyperplane $K$,
every intervening fixed column set lies in $K$, and $H\subset K$.
In that case forbid $K$. Indeed, a choice outside $K$ makes the
new end hyperplane different from $K$. In all other cases a row end,
an intervening vector outside $K$, or $H\not\subset K$ already
excludes a path lying in one hyperplane.

Each edge has a permissible element in the arriving basis. For a
two-edge row, distinct choices exist unless the two complements in
this basis are the same singleton. In that event both forbidden
flats contain the other $r-1$ elements of the basis and are the
same hyperplane. By the description of the forbidden flats, the
original path then has two column ends and every fixed column set
lies in this hyperplane. Our maintained condition excludes that case.
The chosen entries preserve independence and the condition on both
remaining components. Induction completes the array.
\end{proof}

\begin{corollary}\label{cor:two-holes-all-fields}
Over every field any independent partial columns with two vacancies
in every row and column can be completed as the bases arrive, using
two distinct labels of each arriving basis.
\end{corollary}
The entire vacant $3$-by-$3$ square over $\mathbb C$ would require
online onefold Rota placement, which Bollen and Draisma exclude
\cite[Theorem~2.3]{BollenDraisma}. Thus degree three already
permits a failure of universal online completion for a regular board.

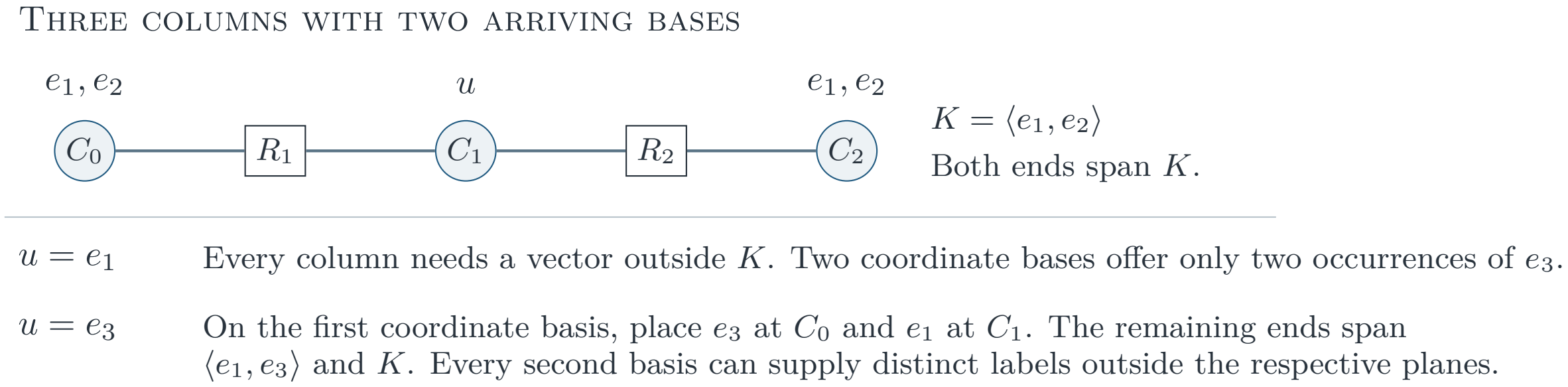
\begin{figure}[tbp]
\centering
\begin{tikzpicture}[x=1cm,y=1cm,font=\footnotesize,text=figInk,
 col/.style={circle,draw=figBlue,fill=figBlue!8,minimum size=6mm,inner sep=0pt},
 row/.style={draw=figInk,fill=white,minimum width=6mm,minimum height=5mm,inner sep=0pt}]
\node[ls panel] at (0,1.32) {Three columns with two arriving bases};
\foreach \x/\t/\z in {.8/0/{$e_1,e_2$},4.6/1/{$u$},8.4/2/{$e_1,e_2$}}{
 \node[col] (c\t) at (\x,0) {$C_{\t}$};
 \node[font=\small] at (\x,.65) {\z};}
\node[row] (a) at (2.7,0) {$R_1$}; \node[row] (b) at (6.5,0) {$R_2$};
\draw[figSlate,line width=.8pt] (c0)--(a)--(c1)--(b)--(c2);
\node[anchor=west,align=left] at (9.1,.30) {$K=\langle e_1,e_2\rangle$};
\node[anchor=west,align=left] at (9.1,-.17) {Both ends span $K$.};
\draw[figSlate!42] (0,-.66)--(12.68,-.66);
\node[anchor=west,font=\small] at (0,-1.09) {$u=e_1$};
\node[anchor=west] at (1.84,-1.09)
 {Every column needs a vector outside $K$. Two coordinate bases offer only two occurrences of $e_3$.};
\node[anchor=west,font=\small] at (0,-1.78) {$u=e_3$};
\node[anchor=west] at (1.84,-1.78)
 {On the first coordinate basis, place $e_3$ at $C_0$ and $e_1$ at $C_1$. The remaining ends span};
\node[anchor=west] at (1.84,-2.14)
 {$\langle e_1,e_3\rangle$ and $K$. Every second basis can supply distinct labels outside the respective planes.};
\end{tikzpicture}
\caption{Each edge is a vacant cell. Changing one fixed entry of the
middle column removes the obstruction even though the two end
hyperplanes coincide initially. In the general proof an interior
flat outside their common hyperplane plays the role of $\langle e_3\rangle$.}
\label{fig:two-vacancy-path}
\end{figure}

\section{Determinant powers and invariants of the alternating tensor}
\label{sec:independent-colour-frames}

Write $E_n\in (\mathbb C^n)^{\otimes n}$ for the alternating tensor
whose entries are the permutation signs. An invariant below is a
homogeneous polynomial on this tensor space, invariant under independent
actions of $\mathrm{SL}_n(\mathbb C)$ on its $n$ factors.

\begin{proposition}\label{prop:balanced-invariant-frames}
For $k\ge1$, the following are equivalent: $D_n^k\in R_n$; an invariant
of degree $nk$ is nonzero at $E_n$; and some graph of
Proposition~\ref{mod:graph-identity} has $A(G)\ne0$.
Whenever these conditions hold, there is a fixed choice of destinations
for $k$ independently chosen labelled bases of each of $n$ colours.
Over every characteristic-zero field, the $nk$ bases may arrive in any
order. Each basis can be permuted irrevocably on arrival among its $n$
destinations so that all $nk$ outputs are bases, each containing one
occurrence of every colour. Every input occurrence is used once.
\end{proposition}
\begin{proof}
Let $t(A)$ denote the tensor of mixed determinants of the $n$ matrices
$A_i$. Then
\[
             t(A)=(A_1^{\mathsf T}\otimes\cdots\otimes
                         A_n^{\mathsf T})E_n .
\]
If $D_n^k\in R_n$, take a homogeneous polynomial $F$ of degree $nk$
with $F(t(A))=D_n^k$. Average $F$ over the compact group
$\mathrm{SU}(n)^n$. Since a separate determinant-one change of labels
in each row preserves $D_n^k$, the averaged polynomial still has value
$1$ at $E_n$. It is invariant under the complex group by Zariski density.

By multilinear polarization and the first fundamental theorem for
$\mathrm{SL}_n$, every degree-$nk$ invariant is a linear combination of
contractions of $nk$ copies of a tensor $T$ as follows
\cite[Lemma~10]{Yeliussizov}. In each tensor factor $i$, partition
the copies into $k$ ordered blocks of size $n$, and apply the volume
form to each block. Make the copies the output vertices and the blocks
the input vertices of colour $i$, with edges recording membership.
At $T=E_n$ each contributing term assigns distinct coordinate indices
at every vertex. The value is therefore $\pm A(G)$ by the sign
calculation in Proposition~\ref{mod:graph-identity}. A nonzero
evaluation gives a graph with $A(G)\ne0$. Conversely, this graph
gives $D_n^k\in R_n$ by the same proposition.

Now give each input vertex its own basis. Since $A(G)\ne0$,
Lemma~\ref{lem:frame-residual} gives the irrevocable placements in
any arrival order over every characteristic-zero field.
\end{proof}

In particular, the linear range $k\ge\lceil n/2\rceil$ gives
nonvanishing at $E_n$ in \emph{every} degree $nk$ in that range.
Theorem~\ref{thm:main-density} gives two independently varying bases
per colour, with fixed destinations, in almost every even dimension.
For each such $n$ and every $a\ge1$, the disjoint union of $a$
copies of that graph handles $2a$ arbitrary bases per colour at
multiplicity $2a$, even when arrivals from different copies are
interleaved. Theorem~\ref{intro:linear-saturation} gives the remaining
odd multiplicities from $\lceil n/2\rceil$ onward. Taking the bases of
each colour equal recovers balanced repetition.

\subsection{The split diagonal and its twofold graph}
At each row and each column of an $n$-by-$n$ grid put a copy of the
alternating tensor, with the slots at each vertex in increasing order.
Identify the two indices at every off-diagonal cell. Leave the two
indices at each diagonal cell free, giving words $a,b$ on $n$ symbols,
and sum over the internal indices. Write $\mathcal C_n(a,b)$ for the
resulting integer matrix. Transposing the board interchanges $a$ and
$b$, so $\mathcal C_n$ is symmetric. Glue two copies crosswise on their
diagonals. The resulting graph has $2n$ outputs and two input vertices
in each colour. Its signed count, up to overall sign, is
\begin{equation}\label{arch:norm}
  \operatorname{tr}(\mathcal C_n^2)=\sum_{a,b}\mathcal C_n(a,b)^2 .
\end{equation}
Thus a single nonzero entry gives a nonzero twofold graph in
characteristic zero.

\paragraph{The Schur--Weyl constituents.}

Let $V=\mathbb Q^n$ and use the natural order on the slots of
the cut in~\eqref{arch:norm}. For a Latin square $L$, let $\epsilon(L)$ be the
product of its row and column signs. Write $\mathcal U_d$ for the
Latin squares of order $d$ whose diagonal entries are $1$ and whose
first row is $(1,\ldots,d)$.

\begin{proposition}\label{nov:crown-constituents}
For each partition $\lambda$ of $n$, let $[\lambda]$ denote its Specht
module. On the Schur--Weyl summand $\Schur_\lambda V\otimes[\lambda]$ of
$V^{\otimes n}$, the operator $\mathcal C_n$ acts by an integer $c_\lambda$.
The graph obtained by gluing the two cut grids has coordinate
evaluation, up to its overall port sign,
\[
  \operatorname{tr}(\mathcal C_n^2)
   =\sum_{\lambda\vdash n}
     \dim(\Schur_\lambda V)\,\dim[\lambda]\,c_\lambda^2.
\]
Thus any nonzero $c_\lambda$ gives a homogeneous twofold certificate
in characteristic zero. On the symmetric and exterior powers the
scalars are respectively
\begin{equation}\label{nov:crown-extremes}
 c_{(n)}=(n-1)!\sum_{L\in\mathcal U_n}\epsilon(L),
 \qquad c_{(1^n)}=\sum_{L\in\mathcal U_{n+1}}\epsilon(L).
\end{equation}
\end{proposition}

\begin{figure}[tbp]
\centering
\begin{tikzpicture}[x=1cm,y=1cm,font=\small,text=figInk]
  \node[ls panel] at (0,.85) {(a) A crown array and its boundary};
  \foreach \i in {0,1,2}
    \foreach \j in {0,1,2} {
      \draw[ls line,fill=figGrey!35] (.8*\j,-.8*\i) rectangle ++(.8,-.8);
      \ifnum\i=\j
        \draw[draw=figSlate,densely dotted] (.8*\j+.1,-.8*\i-.1)--++(.6,-.6);
        \node[fill=white,inner sep=1.5pt,text=figSlate] at (.8*\j+.4,-.8*\i-.4) {$*$};
      \fi
    }
  \foreach \i/\j/\v in {0/1/0,0/2/1,1/0/0,1/2/2,2/0/1,2/1/2}
    \node at (.8*\j+.4,-.8*\i-.4) {$\v$};
  \foreach \i/\v in {0/2,1/1,2/0} {
    \draw[draw=figBlue,fill=figBlue!14,line width=.8pt] (3.05,-.8*\i-.4) circle (.23);
    \node at (3.05,-.8*\i-.4) {$\v$};
    \node[font=\footnotesize,anchor=west,text=figBlue] at (3.45,-.8*\i-.4) {$a_{\i}$};
    \draw[draw=figRust,fill=figRust!14,line width=.8pt]
      (.8*\i+.17,-3.22) rectangle ++(.46,.46);
    \node at (.8*\i+.4,-2.99) {$\v$};
    \node[font=\footnotesize,anchor=north,text=figRust] at (.8*\i+.4,-3.4) {$b_{\i}$};
  }
  \node[ls fine,anchor=north west,text width=5.9cm] at (0,-4)
    {Each row omits $a_i$; each column omits $b_i$.
     Both boundary lists are permutations of $0,1,2$.};
  \node[ls panel] at (8,.85) {(b) A Latin square of order $4$};
  \foreach \i in {0,1,2,3}
    \foreach \j in {0,1,2,3} {
      \ifnum\j=3
        \draw[ls line,fill=figBlue!14] (8+.8*\j,-.8*\i) rectangle ++(.8,-.8);
      \else
        \ifnum\i=3
          \draw[ls line,fill=figRust!14] (8+.8*\j,-.8*\i) rectangle ++(.8,-.8);
        \else
          \draw[ls line,fill=figGrey!35] (8+.8*\j,-.8*\i) rectangle ++(.8,-.8);
        \fi
      \fi
    }
  \foreach \i/\j/\v in {0/0/3,0/1/0,0/2/1,0/3/2,1/0/0,1/1/3,1/2/2,1/3/1,2/0/1,2/1/2,2/2/3,2/3/0,3/0/2,3/1/1,3/2/0,3/3/3}
    \node at (8.4+.8*\j,-.8*\i-.4) {$\v$};
  \foreach \i in {0,1,2,3}
    \draw[draw=figInk,line width=.9pt] (8.08+.8*\i,-.08-.8*\i) rectangle ++(.64,-.64);
  \foreach \i in {0,1,2} {
    \draw[draw=figBlue,line width=.8pt] (10.8,-.8*\i-.4) circle (.23);
    \draw[draw=figRust,line width=.8pt] (8.17+.8*\i,-2.63) rectangle ++(.46,-.46);
  }
  \draw[ls arrow,draw=figBlue,rounded corners=4pt]
    (4.3,-1.05) .. controls (6.2,-1.05) and (6.5,.4) .. (8,.4)
      -- (10.8,.4) -- (10.8,.12);
  \draw[ls arrow,draw=figRust] (2.95,-3.1) to[out=-20,in=180] (7.72,-2.8);
  \node[ls fine,text=figBlue,anchor=west,text width=2.6cm] at (11.6,-.55)
    {$a$ becomes the\newline last column};
  \node[ls fine,text=figRust,anchor=west,text width=2.6cm] at (11.6,-2.15)
    {$b$ becomes the\newline last row};
  \node[ls fine,anchor=north west,text width=6.9cm] at (8,-4)
    {Put the new symbol $3$ on the old diagonal and in the
     lower-right corner. The square is now Latin.};
  \node[ls panel] at (0,-5.95) {(c) The sign of the bordering operation};
  \foreach \x/\v in {0/{x_{i0}},1.3/{a_i},2.6/{x_{i2}},3.9/n}
    \node at (\x+.4,-6.7) {$\v$};
  \draw[ls arrow,draw=figBlue] (1.7,-7) to[out=-55,in=-125] (4.3,-7);
  \node[font=\footnotesize,text=figBlue] at (3,-7.75) {swap the two marked positions};
  \node at (5.6,-6.7) {$\longmapsto$};
  \foreach \x/\v in {7/{x_{i0}},8.3/n,9.6/{x_{i2}},10.9/{a_i}}
    \node at (\x+.4,-6.7) {$\v$};
  \node[ls fine,anchor=west,text width=5.2cm] at (7,-7.4)
    {One swap in each row and each column:
     $(-1)^n(-1)^n=1$.};
\end{tikzpicture}
\caption{The bordering correspondence behind the adjacent-order
Alon--Tarsi evaluation. Circles mark row boundary entries and squares
mark column boundary entries, so the correspondence remains visible
without colour. Panel (c) depicts row $i=1$ when $n=3$; the same
transposition occurs in every row and column. The product of their
sign changes is one.}
\label{fig:crown-border}
\end{figure}
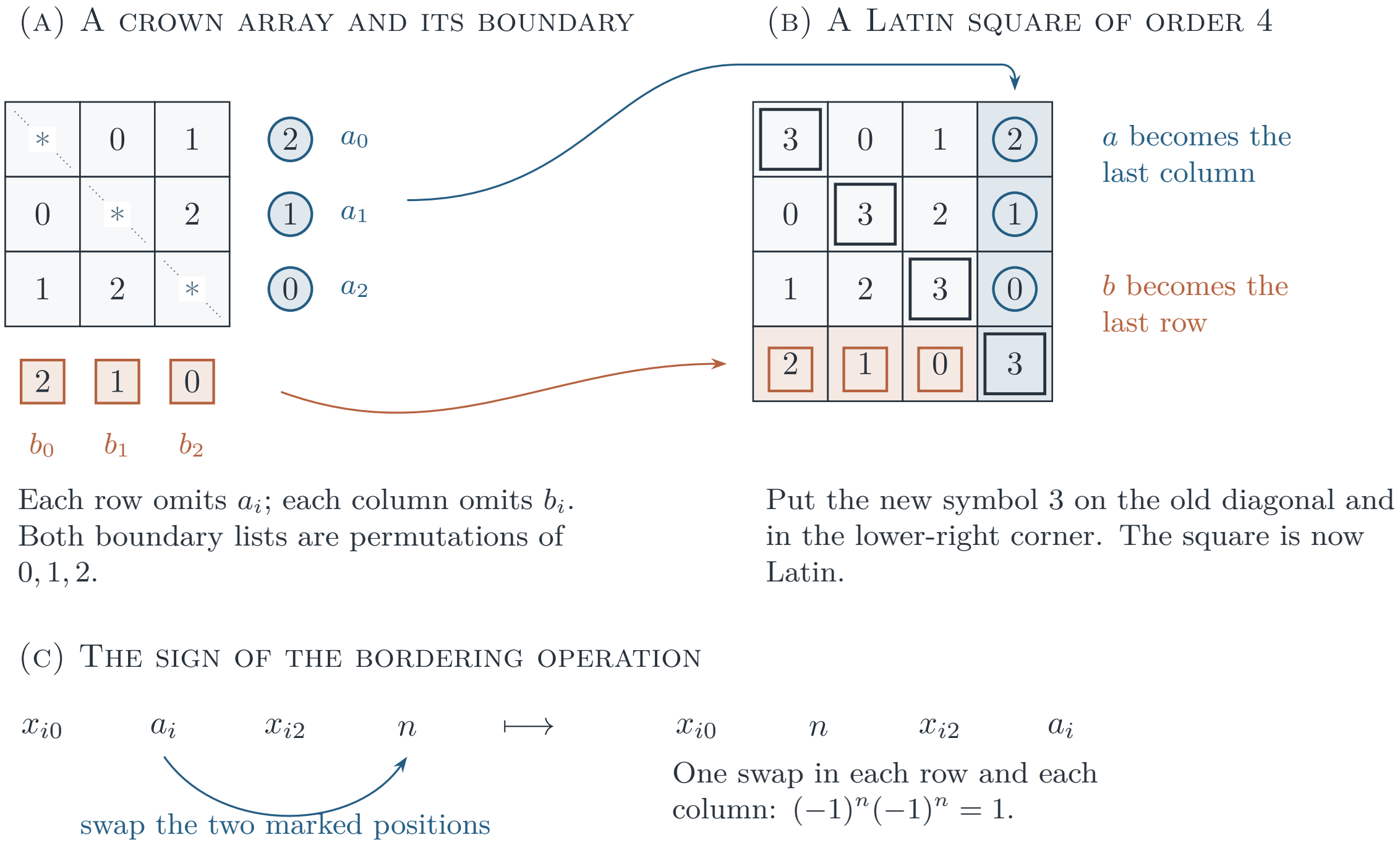

\begin{proof}
Write $\mathcal C_n=AB^{\mathsf T}$, where $A$ and $B$ are the products of
the row and column volume tensors, respectively, viewed as matrices
with boundary words as row indices and off-diagonal words as column
indices. For $g\in\mathrm U(n)$ write $g_S=g^{\otimes n}$ and
$g_I=g^{\otimes(n^2-n)}$. Alternation gives
$g_S A=(\det g)^n A\overline{g_I}$ and the same formula for $B$.
The determinant factors cancel in $g_SAB^*g_S^*$, and the two
off-diagonal actions cancel by unitarity. Since $A$ and $B$ are
real, $\mathcal C_n$ commutes with the unitary group and hence, by Zariski
density, with $\mathrm{GL}(V)$. Simultaneously permuting the rows and
columns of the grid by $\pi$ multiplies each volume product by
$(\operatorname{sgn}\pi)^n$ and permutes the summed indices. The two
signs cancel, so $\mathcal C_n$ also commutes with the permutations of its
boundary factors. Schur--Weyl duality now gives one scalar on each
summand. The summands are defined over $\mathbb Q$, so their scalars
are rational eigenvalues of an integral matrix and hence integers.
Taking the trace of the square in~\eqref{arch:norm} gives the graph
evaluation.

The pure power $e_1^{\otimes n}$ lies in the symmetric summand. Its
diagonal entry counts squares with diagonal symbol $1$, with weight
$\epsilon$. Relabelling the other $n-1$ symbols preserves this
weight and fixes the first row in exactly one way. For the exterior
summand take the alternating sum $\omega$ of the permutation basis
tensors, whose squared norm is $n!$. In a nonzero term of $\omega^{\mathsf T}\mathcal C_n\omega$,
keep the off-diagonal cells, put a new symbol on the diagonal and in
the new corner, and append the boundary words as the last column and
row. This gives a Latin square of order $n+1$ with fixed diagonal symbol,
and deletion inverts the construction. Switching the diagonal and the
appended position in each old row and column contributes $(-1)^{2n}=1$.
The signs of the new row and column are the two signs from $\omega$
(Figure~\ref{fig:crown-border}). Relabelling the remaining $n$ symbols divides that
count by $n!$ when the first row is fixed. This gives both identities
in~\eqref{nov:crown-extremes}.
\end{proof}

\begin{corollary}\label{nov:crown-central-class}
For the word $w=(1,\ldots,n)$ put
$a_\pi=\mathcal C_n(w,\pi(w))$, where $\pi$ permutes tensor
positions. These integers depend only on the cycle type of $\pi$.
If $P_\pi$ is the permutation of tensor factors, then
\begin{equation}\label{nov:crown-class-expansion}
  \mathcal C_n=\sum_{\pi\in S_n}a_\pi P_\pi,
  \qquad
  c_\lambda=\frac{1}{\dim[\lambda]}
     \sum_{\pi\in S_n}a_\pi\chi^\lambda(\pi),
\end{equation}
where $\chi^\lambda$ is the character of $[\lambda]$.
The entries of $\mathcal C_n$ generate the same ideal in $\mathbb Z$
as the $a_\pi$ taken once per cycle type. In particular, over every
field the cut matrix is nonzero if and only if one of these entries
is nonzero in the field.
\end{corollary}
\begin{proof}
By Schur--Weyl duality, commutation with $\mathrm{GL}(V)$ expresses
$\mathcal C_n$ as a rational linear combination of the $P_\pi$.
The vectors $P_\pi e_w$ are distinct basis vectors, so the
coefficients are unique. Applying the combination to $e_w$ reads
off its coefficients in that basis. Symmetry of $\mathcal C_n$
identifies them with the integers $a_\pi$. Commutation with each
$P_\sigma$ makes the coefficients constant on conjugacy classes.
Taking the trace on $[\lambda]$ gives the character formula. For
any two words $u,v$, the entry at $(u,v)$ is the sum of $a_\pi$
over those $\pi$ for which $P_\pi e_v=e_u$. Every $a_\pi$ is
itself an entry, which proves the ideal identity and its reduction
over any field.
\end{proof}

\begin{corollary}\label{cor:odd-optimal-online-invariant}\label{shared:odd-donor}
Let $n\ge3$ be odd. If the numbers of even and odd Latin squares of
order $n+1$ differ, then over $\mathbb C$ the least online multiplicity
for arbitrary bases in dimension $n$ is two, and the least positive
degree of an invariant nonzero at $E_n$ is $2n$. In particular both
conclusions hold whenever $n$ or $n+2$ is prime.
\end{corollary}
\begin{proof}
For even $n+1$ the signed count is $(n+1)!$ times the count
with a fixed diagonal symbol. By \eqref{nov:crown-extremes} its
nonvanishing gives a nonzero exterior scalar for $\mathcal C_n$,
and \eqref{arch:norm} gives a nonzero twofold graph. Drisko's theorem gives the hypothesis when
$n$ is prime, and Glynn's theorem gives it when $n+2$ is prime
\cite{Drisko1997,Glynn}.

Proposition~\ref{prop:balanced-invariant-frames} gives both upper
bounds. The onefold online obstruction in odd complex dimension is
Theorem~2.3 of Bollen and Draisma~\cite{BollenDraisma}.
A scalar matrix in the centre of one $\mathrm{SL}_n$ factor forces
every invariant degree to be divisible by $n$. In degree $n$ the
contraction above uses one volume form per factor. Exchanging two
tensor copies multiplies the contraction by $(-1)^n$ and leaves its
value unchanged. Thus every degree-$n$ invariant vanishes.
\end{proof}

There is also a sufficient condition in the odd order itself.
Let $U_n$ denote Zappa's signed count of unipotent Latin squares,
with diagonal symbol $1$ and first row $(1,\ldots,n)$, each
weighted by the product of the signs of its symbol permutations
\cite{Zappa,Juenemann}. If $n\ge3$ is odd and $U_n\ne0$, then
the least online multiplicity is two and the least positive invariant
degree at $E_n$ is $2n$ over $\mathbb C$.
Indeed, prescribe the diagonal symbol $1$ at every row and column end
in the split-diagonal matrix of \eqref{arch:norm}.
An off-diagonal completion gives an ordered factorization of
$K_{n,n}$ with its diagonal removed. The port-order identity
of Proposition~\ref{mod:graph-identity} identifies its row-and-column
weight with its matching-permutation weight up to a fixed sign.
Permuting the $n-1$ off-diagonal symbols normalizes the first row
and preserves the product of the matching signs. Consequently
\[
 C_{(1,\ldots,1),(1,\ldots,1)}=\pm(n-1)!\,U_n .
\]
Gluing the cut to its transpose and applying the lower bounds in
Corollary~\ref{cor:odd-optimal-online-invariant} proves the claim.
Thus Zappa's conjecture restricted to odd orders would determine both
minima in every odd dimension.

For comparison, Berndsen's congruence for $U_{p+2}/p$ gives a
nonzero residue at all odd primes $p<2^{20}$ except $234781$
\cite[Theorem~1.4]{Juenemann}. Proposition~\ref{arch:prop:prime-plus-two-cusp-input}
detects a nonzero coefficient of the entire cut matrix at every odd
prime, including this one.

\subsection{The invariant quotient of the alternating-tensor orbit closure}
\label{subsec:invariant-curve}
Let $H=\mathrm{SL}_n(\mathbb C)^n$, and let $X_n$ be the affine
closure of the $\mathrm{GL}_n(\mathbb C)^n$-orbit of $E_n$.
The identity $t(A)=(\bigotimes_i A_i^{\mathsf T})E_n$ identifies
$\mathbb C[X_n]$ with the mixed-minor algebra $R_{n,\mathbb C}$:
invertible inputs are dense in the space of all inputs. Write
$\Gamma_n=\{k\ge0:D_n^k\in R_{n,\mathbb C}\}$.
The affine quotient $X_n/\!/H$ has coordinate ring
\[
 \mathbb C[X_n]^H=\mathbb C[D_n^k:k\in\Gamma_n].
\]
Indeed each homogeneous polynomial of degree $d$ in the mixed minors
has degree $d$ in the entries of each input matrix. The right
$\mathrm{SL}_n$-invariants on one square matrix are the polynomials
in its determinant: on invertible matrices the determinant fibres are
single orbits, and restriction to $\operatorname{diag}(z,1,\ldots,1)$
gives a polynomial in $z$. Applying this to every matrix shows that a
nonzero homogeneous invariant is a scalar multiple of $D_n^{d/n}$,
where $n\mid d$. Conversely each such power in the algebra is invariant.
Restriction to the line $tE_n$ realizes this ring inside $\mathbb C[t]$
by $D_n^k\mapsto t^{nk}$.

\begin{corollary}\label{cor:scalar-curve}
If $2\in\Gamma_n$, there is a unique
$0\le g\le\lfloor(n+1)/4\rfloor$ with
\[
 \Gamma_n=\langle 2,2g+1\rangle,\qquad
 X_n/\!/H\simeq\operatorname{Spec}\mathbb C[u,v]/(v^2-u^{2g+1}).
\]
Here $u=D_n^2$, $v=D_n^{2g+1}$ have degrees $2n,(2g+1)n$.
For $g>0$ the origin is a plane singularity of type $A_{2g}$,
with normalization $\mathbb C[D_n]$, conductor
$D_n^{2g}\mathbb C[D_n]$, and delta invariant $g$.
In odd dimension $n\ge3$ one has $g\ge1$.
In ranks $3,5,7$ one has $g=1$ and every multiplicity $k\ge2$
admits independently chosen bases in any arrival order on a fixed graph.
\end{corollary}
\begin{proof}
The least odd member of $\Gamma_n$ exists by
Corollary~\ref{cor:linear-saturation}; write it as $2g+1$.
Closure under addition of $2$ gives the asserted monoid, and the
least odd integer at least $\lceil n/2\rceil$ gives the stated bound.
Even and odd exponents are disjoint, so the kernel of the parametrization
$u\mapsto D_n^2,v\mapsto D_n^{2g+1}$ is generated by $v^2-u^{2g+1}$.
The missing exponents $1,3,\ldots,2g-1$ give the conductor and delta
invariant. The degree-$n$ contraction vanishes in odd rank by the proof
of Corollary~\ref{cor:odd-optimal-online-invariant}.
The twofold graph exists in ranks $3,5,7$ by that corollary.
Multiplicity three follows from the linear range at $n=3,5$ and
Proposition~\ref{prop:rank-seven-boundary} at $n=7$.
Now apply Proposition~\ref{prop:balanced-invariant-frames}.
\end{proof}

\begin{theorem}\label{thm:at-quotient-curve}
For every even $n\ge2$ the Alon--Tarsi conjecture in order $n$ is
equivalent to each of smoothness, normality and seminormality of
$X_n/\!/\mathrm{SL}_n(\mathbb C)^n$. In every odd rank $n\ge3$
this quotient curve fails seminormality.
\end{theorem}
\begin{proof}
In even dimension the degree-$n$ contraction is unique up to scalar
by the volume-form expansion of Proposition~\ref{prop:balanced-invariant-frames}.
Its value at $E_n$ is, up to sign, the Alon--Tarsi difference in
order $n$. Put $q=\lceil n/2\rceil$. Both $D_n^q$
and $D_n^{q+1}$ belong to the curve ring, so adjoining $D_n$ gives its
normalization. This finite birational extension is subintegral: after
inverting $D_n^q$ the ratio of the two consecutive powers recovers
$D_n$, and over the origin there is one point with residue field
$\mathbb C$. Thus seminormality already forces the polynomial ring
$\mathbb C[D_n]$, equivalently degree-$n$ nonvanishing. In odd rank
$n\ge3$ this argument shows that the curve fails seminormality.
\end{proof}

These degree statements also describe the finite map obtained by
adjoining the determinant product to the full mixed-minor ring.
\begin{proposition}\label{prop:determinant-adjunction}
Over any characteristic-zero field put $R=R_{n,K}$, $D=D_n$,
$A=R[D]$, and let $c$ be the conductor of $\Gamma_n$, allowing $c=0$.
Then
\[
 \min\{j\ge0:D^jA\subset R\}=c,\qquad
 (R:A)\cap K[D]=D^c K[D].
\]
The fibre at the homogeneous vertex is
$\operatorname{Spec}K[z]/(z^s)$, where $s$ is the least positive
element of $\Gamma_n$. The adjunction $R\subseteq A$ is subintegral.
\end{proposition}
\begin{proof}
Membership of $D^k$ in the mixed-minor algebra in a fixed homogeneous
degree is a system of linear equations with rational coefficients, so
$\Gamma_n$ is unchanged on extending the characteristic-zero field.
Now $D^jA\subset R$ is equivalent to
$j+\mathbb N_0\subset\Gamma_n$; the polynomial assertion follows
by homogeneity. In the twofold case $c=2g$.
Writing $q=\lceil n/2\rceil$, the powers $D^q,D^{q+1}\in R$ show
that $A$ is finite and birational over $R$. After inverting $D^q$ the
two rings agree. At any prime containing $D^q$, the fibre is a nonzero
quotient of $\kappa(\mathfrak p)[z]/(z^q)$, so it has one point
with unchanged residue field. Thus the adjunction is subintegral.

In fact, let $s$ be the least positive member of $\Gamma_n$. Over the
homogeneous vertex $R_+$ its scheme-theoretic fibre is
$\operatorname{Spec}K[z]/(z^s)$. The relation $D^s\in R_+$ gives
one inclusion. A homogeneous relation of smaller exponent would write
$D^j=\sum_{i<j}a_iD^i$, with $a_i$ of mixed-minor degree $n(j-i)$ and $0<j<s$.
Apply the Reynolds projector for the independent right
$\mathrm{SL}_n^n$ action, which exists in characteristic zero and
commutes with multiplication by the invariant $D$. Every $a_i$ has
zero invariant projection by the description of $R^H$, a contradiction.
In particular, every twofold-covered odd rank has a double point
over the vertex of this subintegral extension.
\end{proof}

\begin{proposition}\label{prop:full-seminormal}
The full orbit closure $X_n$ fails seminormality in every rank
$n\ge3$. If $n\ge4$, even $R_{n,\mathbb C}[D_n]$ is strictly
contained in the seminormalization of $R_{n,\mathbb C}$.
\end{proposition}
\begin{proof}
For every $n\ge3$ the ring $\mathbb C[X_n]$ fails the seminormality
criterion. To see this directly, put $w_j=A_j e_1$ for $4\le j\le n$
and
\[
 Q=\prod_{i=1}^{3}\det(A_ie_1,A_ie_2,A_ie_3,w_4,\ldots,w_n).
\]
Where the $w_j$ are independent, quotient by their span and use
$\det(v_1,v_2,v_3,w_4,\ldots,w_n)$ as the volume form.
The rank-three identities at multiplicities $2$ and $3$ express
$Q^2,Q^3$ in the ambient mixed minors: in each remaining colour they
choose the fixed label $1$. Both sides have the same degree in the
volume form, so the identities hold with this choice and extend by
density. Specialize the first three input matrices to arbitrary
$3$-by-$3$ blocks with all other entries zero, and set
$w_j=e_j$ in the remaining matrices with all other columns zero.
Then $Q$ specializes to $D_3$ and every ambient generator specializes
to a rank-three mixed minor or zero. Since $D_3\notin R_{3,\mathbb C}$,
one has $Q\notin R_{n,\mathbb C}$. In its fraction field
$Q=Q^3/Q^2$ therefore witnesses failure of seminormality even in ranks
whose quotient curve is smooth. For $n\ge4$ the specialization above
also sends $D_n$ to zero, so $Q\notin R_{n,\mathbb C}[D_n]$.
Since $Q^2,Q^3$ belong to $R_{n,\mathbb C}$, its seminormalization
contains $Q$; subintegrality puts $R_{n,\mathbb C}[D_n]$ in that
same seminormalization.
\end{proof}

The full normalization measures how the branches of $X_n$ meet. At
an irreducible multilinear form $x$ its fibre gives the local formula
\[
    e(\mathcal O_{X_n,x})=\sum_{y\in\nu^{-1}(x)}2^{\dim T_y(\nu^{-1}(x))},
\]
where $\nu$ denotes the normalization and the sum runs over geometric
points. The companion paper proves this formula in every characteristic
and classifies its maximizers \cite{ErcanFibres}.

\subsection{The determinant product in an online arrangement}
\label{sec:quantitative-online}
Fix a volume form. If the inputs are complex or real, a choice at
each step can retain a definite fraction of the determinant product
of the input bases. The estimate is uniform in the order of arrival
and in the shapes of the input parallelotopes.

\begin{proposition}\label{thm:volume-online}
Let $G$ be a simple $n$-regular bipartite graph on $m+m$ vertices,
with $A(G)\ne0$. For arbitrary ordered input bases $B_s$ over
$\mathbb R$ or $\mathbb C$, one can choose the online placements
with output bases $C_t$ so that
\[
    \prod_t |\det C_t|\ \ge     \frac{|A(G)|}{(n!)^m}\prod_s |\det B_s|.
\]
Every first-row bijection is allowed. For a nonarchimedean absolute
value on a field with $U(G)\ne0$, the same rule gives the constant
$|U(G)|$ in place of $|A(G)|/(n!)^m$.
\end{proposition}
\begin{proof}
Use the prescribed first basis as the coordinate basis. A common
change of coordinates multiplies the two products of volumes by the
same factor, since each has $m$ determinants. In these coordinates the
pinned sum with all remaining inputs set to $I$ has absolute value $|U(G)|$. At any subsequent input $B_s$, alternation
multiplies the current residual by $\det B_s$. Expand in the
$n!$ assignments of $B_s$ and select a summand of largest absolute
value. The triangle inequality loses at most a factor of $n!$ at
this step, and the ultrametric inequality incurs no loss.
After $m-1$ steps the residual is the product of the determinants
of the output bases, up to sign.
\end{proof}
For the cyclic graph in the linear range,
$|A(G)|\ge 2^{\binom n2}$. Thus the estimate applies even if the next
input basis is chosen after all previous output volumes are observed.

For repeated frames, let $Q_{n,k}$ sum the squared absolute determinant
products over all ordered balanced lists, including lists with a
singular column. With $m=nk$ one also has
\[
 Q_{n,k}(B)\ \ge\ \frac{|A(G)|^2}{(n!)^m}|D_n(B)|^{2k}.
\]
Indeed the graph has $(n!)^m$ assignments and its fixed incidences
recover the assignment uniquely from the ordered list of original
labels. Cauchy--Schwarz in \eqref{mod:graph-polynomial} gives the
inequality.
\subsection{The invariant projection and a sum of squares}

Write $v_{ia}$ for column $a$ of the input matrix $A_i$, and
$t(A)$ for the tensor of their mixed determinants. In the standard
orthonormal basis of the ordered tensor power let $B_m$ project onto
the words for which every label occurs $k$ times in each colour.
Thus $\|B_m t(A)^{\otimes m}\|^2=Q_{n,k}(A)$. Form $\Omega_G$ from
one alternating volume tensor at each input vertex, reordering the
slots by output vertex. The sign expansion on the graph gives
\[
 \|\Omega_G\|^2=(n!)^m,\qquad
 |\langle\Omega_G,E_n^{\otimes m}\rangle|=|A(G)|.
\]
Let $P_m$ be the orthogonal projection onto the invariant tensors
of $\SL_n(\mathbb C)^n$ in the ordered $m$th tensor power of
$(\mathbb C^n)^{\otimes n}$. Set
\[
 \psi_n=\frac{E_n}{\sqrt{n!}},
 \qquad J_m=\|P_m\psi_n^{\otimes m}\|^2.
\]
The same Cauchy--Schwarz argument, now using
$P_m\Omega_G=\Omega_G$, gives $J_m\ge |A(G)|^2/(n!)^{2m}$.
For the cyclic graph this yields
\begin{equation}\label{eq:invariant-moment-bound}
 J_{nk}\ge \frac{4^{\binom n2}}{(n!)^{2nk}}
                \qquad(k\ge\lceil n/2\rceil).
\end{equation}

\begin{proposition}\label{prop:sum-of-squares}
For all $n,k\ge1$ and complex matrices $A_i$,
\begin{equation}\label{eq:projection-sos}
 Q_{n,k}(A)-(n!)^{nk}J_{nk}|D_n(A)|^{2k}
            =\|(B_{nk}-P_{nk})t(A)^{\otimes nk}\|^2.
\end{equation}
For real input matrices, the right side is a sum of squares of
polynomials with rational coefficients.
\end{proposition}
\begin{proof}
An invariant tensor has balanced torus weight, so $P_m\le B_m$.
Orthogonal decomposition gives
\[
 \|B_mt^{\otimes m}\|^2
      =\|P_mt^{\otimes m}\|^2+
                       \|(B_m-P_m)t^{\otimes m}\|^2.
\]
The projection $P_m$ commutes with the independent general linear
actions, as the Schur--Weyl formula below shows. These actions have
character $D_n^k$ on its image. Therefore
\[
 P_mt(A)^{\otimes m}=D_n(A)^kP_mE_n^{\otimes m},
 \qquad
 \|P_mE_n^{\otimes m}\|^2=(n!)^mJ_m.
\]
These identities prove \eqref{eq:projection-sos}.

To see rationality, regroup the ordered tensor power by input
factor. In each group of $m=nk$ slots, the invariant space is
the Schur--Weyl summand for the rectangle $\lambda=(k^n)$.
Its orthogonal projector is
\[
     \frac{f^\lambda}{m!}\sum_{\sigma\in S_m}
               \chi^\lambda(\sigma)\rho(\sigma),
\]
where $f^\lambda=\chi^\lambda(1)$ and $\rho$ permutes the slots.
All coefficients are rational. Taking the tensor product of these
$n$ projectors and undoing the regrouping proves that $P_m$ has
rational entries. Since $B_m$ has entries $0,1$, the final norm
is the sum of squares of rational polynomial coordinates.
\end{proof}

There are $N_{n,k}=((nk)!/(k!)^n)^n$ ordered balanced lists. The identity gives a count of arrangements. For basis
inputs, define
\[
 \eta(A)=\frac{|D_n(A)|^2}{\prod_{i,a}\|v_{ia}\|^2}\in(0,1],
 \qquad C(A)=(n!)^{nk}L_{nk}\eta(A)^k,
\]
where $L_{nk}>0$ is any proved lower bound for $J_{nk}$.

\begin{corollary}\label{cor:counts}
At least $\lceil C(A)\rceil$ ordered balanced lists consist of
transversal bases. At least $\lceil C(A)/2\rceil$ such lists satisfy
\[
 \prod_{s=1}^{nk}|t_{\alpha_s}(A)|
   >|D_n(A)|^k\sqrt{\frac{(n!)^{nk}L_{nk}}{2N_{n,k}}}.
\]
In the linear range, one may take
$L_{nk}=4^{\binom n2}/(n!)^{2nk}$.
\end{corollary}
\begin{proof}
Hadamard's inequality and balance bound each squared determinant
product by $M_A=\prod_{i,a}\|v_{ia}\|^{2k}$. The normalized
summands $y_{\boldsymbol\alpha}$ therefore lie in $[0,1]$, and
\eqref{eq:projection-sos} gives
$\sum y_{\boldsymbol\alpha}\ge C(A)$.
At least $\lceil C(A)\rceil$ summands are positive.
Those satisfying $y_{\boldsymbol\alpha}\le C(A)/(2N_{n,k})$
have total at most $C(A)/2$. Hence at least
$\lceil C(A)/2\rceil$ exceed that threshold. Multiplying by
$M_A$ and taking square roots gives the displayed bound.
\end{proof}

\begin{corollary}[A fixed family for later multiplicities]\label{cor:balanced-fixed-menu}
Let $n$ labelled bases of an $n$-dimensional vector space over a
characteristic-zero field be given, and write $q=\lceil n/2\rceil$.
One can construct a family of at most $nq(3q-1)/2$ distinct
transversal bases on the original labels that supports a balanced
$k$-fold arrangement for every $k\ge q$.
If $D_n^2\in R_n$ and $s$ is the least odd integer at least $q$,
a family of at most $n(2+s)$ suffices for every positive even
multiplicity and every odd multiplicity at least $s$.
In each case the same family works whichever multiplicity is later
prescribed.
\end{corollary}
\begin{proof}
Run Theorem~\ref{intro:linear-saturation} for each integer
$j=q,\ldots,2q-1$, using $j$ copies of each arriving basis.
Keep the union of the resulting transversals. Its size is at most
$n\sum_{j=q}^{2q-1}j=nq(3q-1)/2$. Each $k\ge q$ is a sum of
these integers: writing $k=tq+b$ with $0\le b<q$ gives
$k=(t-1)q+(q+b)$. Combining the corresponding lists of bases
adds the multiplicities at every original label.
For the second assertion run the twofold and $s$-fold rules together.
They produce at most $2n+sn$ distinct transversals. A positive
even multiplicity is a sum of twos, and each odd $k\ge s$ is $s$
plus a nonnegative even integer.
\end{proof}

\section{Pinned counts modulo a prime}
\label{mod:finite-field}

Let $p$ be prime, $n\ge p$ and $h=n-p+1$. Let $G$ be a simple
$n$-regular bipartite graph on two ordered sets of size $N$. Neither
the size $N$ nor a partition of the vertices is needed for the
following calculation. Its application to twofold arrangements uses
$N=2n$ and one neighbour of each colour.

Take the last row as a root.  Fix an ordering of all its allowed
columns, and prescribe the first $h$ colours there.  After choosing
the first $h$ disjoint perfect matchings, the residual graph has
degree $p-1$.  Lemma~\ref{mod:glynn} evaluates its unpinned signed
count as $(-1)^N$.  Prescribing the remaining root-colour order
divides this residual integer count by $(p-1)!$, a unit with residue
$-1$.  If $P_h(G)$ denotes the signed sum over the first $h$ matchings
with their root entries prescribed, we obtain
\begin{equation}\label{mod:pinned}
                    U(G)\equiv(-1)^{N+1}P_h(G)\pmod p.
\end{equation}

The prescribed entries can now be removed.  Let
$E=\mathbb F_p^N$ have its ordered coordinate basis $e_1,\ldots,e_N$,
let $\alpha(e_v)=1$, and put $H=\ker\alpha$.  For a nonroot row
with allowed set $S_t$, define
\[
 L_t=\sum_{v_1,\ldots,v_h\in S_t\ \mathrm{distinct}}
                     e_{v_1}\otimes\cdots\otimes e_{v_h}.
\]
Contracting any one tensor factor with $\alpha$ gives zero: after
fixing the other $h-1$ entries there are
$n-h+1=p$ remaining choices.  Thus $L_t\in H^{\otimes h}$.
The sum $P_h(G)$ contracts these tensors by one determinant per
colour, with the prescribed coordinate vector in the root row.
Every such root vector can be replaced by $e_N$, because their
difference lies in $H$, as do the other $N-1$ vectors in that
determinant.

\begin{proposition}\label{mod:deleted-row}
Let $R_h(G)$ be the sum of products of permutation signs over ordered
$h$-tuples of disjoint perfect matchings on the submatrix obtained by
deleting the last row and last column of $G$.  The inherited orders
give
\begin{equation}\label{mod:deleted-congruence}
                         U(G)\equiv(-1)^{N+1}R_h(G)\pmod p.
\end{equation}
The deleted column need not be allowed at the root.
\end{proposition}

\begin{proof}
Replace all root vectors by $e_N$ as above and expand every
determinant in its last row.  The resulting signed sum is
$R_h(G)$.  Equation~\eqref{mod:pinned} proves the assertion.
\end{proof}

\begin{corollary}\label{cor:pinned-prime-obstruction}
For every simple $n$-regular bipartite graph, the pinned signed
factorization count $U(G)$ is divisible by every prime $p$ with
$2p-1\le n$. Thus $A(G)$ is divisible by
\[
                     n!\prod_{p\le(n+1)/2}p ,
\]
where the product runs through primes. The assertion holds for every
number of vertices on each side.
\end{corollary}
\begin{proof}
In the deleted submatrix, permuting the $h$ ordered matchings is free
and preserves their product of signs. Hence $h!\mid R_h(G)$.
If $n\ge2p-1$ then $h\ge p$, so
\eqref{mod:deleted-congruence} gives $p\mid U(G)$.
\end{proof}
In particular every twofold construction based on a nonzero pinned
coefficient modulo $p$ has $n\le2p-2$. This is an obstruction to
that coefficient, irrespective of the multiplicity or the input
restrictions used in other arrangement arguments.

\begin{theorem}\label{thm:sharp-prime-content}
Let $p$ be prime. A simple $r$-regular bipartite graph with
$p\nmid U(G)$ exists if and only if $1\le r\le2p-2$, for positive
degrees $r$. Every admissible degree occurs on $4(p-1)$ vertices
per side, in one descending chain of spanning subgraphs.
Consequently the primes dividing the gcd of the pinned counts of all
simple $r$-regular bipartite graphs, over all positive widths, are
precisely the primes at most $(r+1)/2$.
\end{theorem}
\begin{proof}
Corollary~\ref{cor:pinned-prime-obstruction} gives the upper bound.
For odd $p$ the binary-discriminant calculation of
Theorem~\ref{arch:tm:th:main} expresses $1\bmod p$ as a linear
combination of pinned counts of degree $2(p-1)$ on $4(p-1)$ vertices
per side. Some summand is a unit. For $p=2$ the alternating
factorization of the eight-cycle is unique after one root order is
pinned, hence $U=\pm1$.

Fix any root order in a unit graph and let $e$ be its first port.
Grouping its factorizations by the first perfect matching gives the
integer identity
\[
             U(G)=\sum_{M\ni e}\sgn(M)\,U(G\setminus M).
\]
The sum runs over perfect matchings containing $e$, and the root
order on the right drops that port. At least one term is a unit.
Iterate down to degree one without changing either vertex set.
For fixed $r$ this proves both divisibilities required for the
description of the prime divisors of the gcd.
\end{proof}
The lower-degree subgraphs prescribe exactly $r$ destinations for
each of $4(p-1)$ independently arriving rank-$r$ bases in
characteristic $p$ or zero. For this rectangular assertion the
inputs have distinct colours. Removing a matching need not preserve
the paired colours of a twofold square.

\begin{theorem}[Prime powers in the universal content]\label{thm:prime-power-content}
Let $g_r$ be the positive gcd of the integers $U(G)$ over all simple $r$-regular bipartite graphs of all widths, and put $g_0=1$. For every composition $r=r_1+\cdots+r_t$,
\[
 g_{r_1}\cdots g_{r_t}\mid g_r,\qquad
 P_r:=\prod_{p\ {\rm prime}}p^{\lfloor r/(2p-1)\rfloor}\mid g_r.
\]
If $p\nmid U(G)$, every prescribed partition of the edges at one vertex into sets of sizes $r_1,\ldots,r_t$ extends to a partition of $G$ into spanning $r_i$-regular graphs $G_i$ with $p\nmid U(G_i)$ for every $i$. One may repeat the construction inside each of these graphs.
\end{theorem}
\begin{proof}
Order the two vertex sets once, so that each perfect matching has the sign of its bijection between them. Pin the colour of every edge at the chosen vertex. Each unordered factorization has exactly one such ordering, and the product of its matching signs is independent of that ordering. Partition the pinned colours into the prescribed sets. Grouping factorizations by the unions of the matchings in these sets gives
\[
 U(G)=\sum_{(G_1,\ldots,G_t)}\prod_{i=1}^t U(G_i).
\]
The sum runs over ordered edge partitions with the prescribed degrees and the prescribed edges at the chosen vertex. Conversely, factorizations pinned within each $G_i$ assemble uniquely into a pinned factorization of $G$. Since all matching signs use the same two vertex orders, the identity has the displayed signs; any conversion to local orders of determinant slots introduces only the fixed sign for that board. The product of the smaller contents divides every term. If the left side is a unit modulo $p$, at least one product consists entirely of units. This proves the first assertion and the prescribed decomposition, including its iteration. Theorem~\ref{thm:sharp-prime-content} gives $p\mid g_{2p-1}$; splitting off $\lfloor r/(2p-1)\rfloor$ blocks of degree $2p-1$ proves the prime-power assertion.
\end{proof}
In particular every nonzero signed count $A(G)=r!U(G)$ has absolute value at least $r!P_r$. As $r\to\infty$,
\[
  \log P_r=\tfrac12 r\log r+O(r),\qquad
  \log(r!P_r)=\tfrac32 r\log r+O(r).
\]
Indeed, with $m=\lfloor r/2\rfloor$, the first exponents in Legendre's formula for $\log(m!)$ differ from those of $P_r$ by $O(1+r/p^2)$ for $p\le(r+1)/2$. Chebyshev's bound $\sum_{p\le x}\log p=O(x)$ and convergence of $\sum_{p}(\log p)/p^2$ make their total weighted difference $O(r)$. The higher prime powers in $m!$ contribute at most $m\sum_p(\log p)/(p(p-1))=O(r)$. Stirling's formula gives both estimates.

For the tree interpretation take $N=2n$ and $1\le h<p$.
Identify the columns
with the rows in their given order, and regard an allowed cell
$(t,v)$ as an arc $t\to v$.  After choosing $e_N$ at the root,
replace each nonroot vector $e_v$ in row $t$ by $e_v-e_t$.
This linear map fixes $H$, so it leaves the contracted tensor
unchanged.  A directed cycle makes the determinant zero.  If every
path reaches the root, the selected arcs form a tree directed
towards it, and the determinant is $(-1)^{N-1}$: successively
eliminating a leaf gives one factor $-1$ at each nonroot vertex.
Consequently
\begin{equation}\label{mod:tree-count}
 U(G)\equiv(-1)^{h+1}
    \#\{\text{ordered packs of $h$ arc-disjoint trees towards $N$}\}
       \pmod p.
\end{equation}
Loops contribute zero.  In the proof below we use the determinant
form \eqref{mod:deleted-congruence}, which retains the vector entries
needed for coefficient extraction.

\subsection{Prime dimension and arbitrary widths}\label{arch:prime-width}
Let $p$ be an odd prime. For a simple $p$-regular bipartite graph
with $m$ vertices on each side, let $B$ be its $m$-by-$m$
biadjacency matrix in the orders used for $A(G)$.

\begin{proposition}\label{arch:prime-cofactor}
At every edge $(r,s)$,
\[
        U(G)=\frac{A(G)}{p!}\equiv
                    (-1)^{m+1}\operatorname{cof}_{rs}(B)\pmod p.
\]
Consequently $U(G)$ is a unit modulo $p$ if and only if $B$ has
corank one over $\mathbb F_p$. For a graph with $k$ input vertices
of each of $p$ colours and one neighbour of every colour at each
output, $p\mid U(G)$ for every $k\ge1$.
\end{proposition}
\begin{proof}
In exactly $1/p$ of the signed sum, the edge $(r,s)$ has the first
colour: permuting the colours preserves the sign and acts transitively
on the possible colours there. Fix its entire matching $M$.
The remaining graph is $(p-1)$-regular, so
Lemma~\ref{mod:glynn} gives signed count $(-1)^m$ modulo $p$.
Summing $\sgn M$ over the matchings through $(r,s)$ gives
$\operatorname{cof}_{rs}(B)$ by expansion of the determinant.
Now divide by $(p-1)!\equiv-1\pmod p$.
The row and column sums of $B$ vanish modulo $p$. If $B$ has corank
one then its adjugate is a nonzero scalar multiple of the all-ones
matrix, and if it has greater corank all its cofactors vanish.
For the final assertion, write $u_i$ for the indicator of the input
vertices of colour $i$. Applying the incidence map from inputs to outputs sends each $u_i$
to the all-ones vector, so
$u_i-u_1$, $2\le i\le p$, are $p-1$ independent kernel vectors.
\end{proof}

\begin{corollary}\label{arch:prime-width-congruence}
For $m\ge p$, let $G$ be the cyclic interval graph of width $m$
with $p$ consecutive destinations at each input. In the cyclic
orders of its two sides,
\[
        U(G)\equiv
        \begin{cases}
        (-1)^{m+1}m^{-1}\pmod p,&p\nmid m,\\
        0\pmod p,&p\mid m .
        \end{cases}
\]
Thus in dimension $p$ all widths $m\ge p$ coprime to $p$ admit
irrevocable placement of arbitrary bases on these intervals, in
any order, over characteristic zero and over characteristic $p$.
\end{corollary}
\begin{proof}
A circulant with first column supported in $0,\ldots,p-1$ represents
multiplication by $f(z)=1+z+\cdots+z^{p-1}$ in
$\mathbb F_p[z]/(z^m-1)$. Its transpose has the same corank.
Here $f(z)=(z-1)^{p-1}$ and $1$ has multiplicity
$p^{\nu_p(m)}$ in $z^m-1$. The corank is therefore
$\min\{p-1,p^{\nu_p(m)}\}$. If $p\nmid m$, the integral determinant
of $B$ equals $p$: the eigenvalue on constants is $p$ and the
remaining eigenvalues have product
\[
 \prod_{\zeta^m=1,\ \zeta\ne1}
                  \frac{1-\zeta^p}{1-\zeta}=1 .
\]
It follows that $\operatorname{adj}(B)\mathbf1=\mathbf1$. Reducing
modulo $p$ gives $\operatorname{adj}(B)=m^{-1}J$, where $J$
is the all-ones matrix. Apply Proposition~\ref{arch:prime-cofactor}
and Lemma~\ref{lem:frame-residual}.
\end{proof}

\begin{corollary}\label{arch:all-prime-widths}
In prime dimension $p$, every width $m>p$ admits a fixed board for
irrevocable onefold placement, in characteristic zero and in
characteristic $p$. Over $\mathbb C$ the surplus of one is optimal
for odd $p$.
\end{corollary}
\begin{proof}
For $p=2$ the cyclic board is a single even cycle, and its
decomposition into two unordered perfect matchings is unique. Thus
$U=\pm1$ at every width. Now let $p$ be odd. If $p\nmid m$ use
Corollary~\ref{arch:prime-width-congruence}.
At $m=2p$ for odd $p$ take the circulant defined by
$f(x)=1+x+\cdots+x^{p-2}+x^p$. Its exponents are distinct,
$f(1)=0$, $f'(1)=1$ and $f(-1)=-1$ in $\mathbb F_p$.
Since $x^{2p}-1=(x-1)^p(x+1)^p$, its corank is one.
For $p\mid m$ and $m\ge3p$ take the disjoint union of boards of
widths $p+1$ and $m-p-1$, both prime to $p$ and larger than $p$.
Cross-switch an edge of each board, replacing $ac,be$ by $ae,bc$.
For a kernel vector of the new matrix, summing the row equations
over the first component gives $v_c=v_e$. Thus the original
block matrix kills the same vector. It is constant on each
component and the two constants agree. Proposition~\ref{arch:prime-cofactor}
and Lemma~\ref{lem:frame-residual} now give the placement. The lower bound is the odd-dimensional
online obstruction of Bollen and Draisma.
\end{proof}

\section{Prescribing destinations on balanced subsets}
\label{mod:switches}

We return to the original input-basis indices $j=1,\ldots,n$.
Write $e_{j,0},e_{j,1}$ for the two coordinate vectors of input basis
$j$, in lexicographic order, and put
\[
 \delta_j=e_{j,1}-e_{j,0},\qquad
 \alpha(e_{j,a})=1,
 \qquad H=\ker\alpha.
\]
There are $N=2n$ sample rows, with row $N$ deleted.  In the remaining
rows introduce variables $x_{tj}$ and set
\begin{equation}\label{mod:row-tensor}
 L_t(x)=\sum_{j_1,\ldots,j_h\ \mathrm{distinct}}
       \bigotimes_{c=1}^{h}
            (e_{j_c,0}+x_{t,j_c}\delta_{j_c}).
\end{equation}
As before, contracting one factor with $\alpha$ multiplies the
remaining sum by $n-h+1=p$, so $L_t(x)\in H^{\otimes h}$.

Define a volume form $\omega$ on $H$ by
\[
 \omega(u_1,\ldots,u_{N-1})
            =\det(u_1,\ldots,u_{N-1},e_{n,1}),
\]
where determinants use the displayed coordinate order.  The last vector
can be replaced by any vector of augmentation one.  Contract the
tensor product of \eqref{mod:row-tensor}, in increasing row order,
with one copy of $\omega$ in each colour, and call the resulting
polynomial $F(x)$.

\begin{lemma}\label{mod:boolean-polynomial}
The polynomial $F$ is squarefree in every variable $x_{tj}$ and is
homogeneous of degree $h$ in the variables belonging to each fixed
input-basis index $j$.  If a Boolean matrix $x\in\{0,1\}^{N\times n}$
has exactly $n$ ones in each column, let $G_x$ have its edge from
sample $t$ to vertex $(j,x_{tj})$ for every $j$.  Then
\begin{equation}\label{mod:mask-evaluation}
                         U(G_x)\equiv-F(x)\pmod p.
\end{equation}
The polynomial is independent of the deleted-row variables.
\end{lemma}

\begin{proof}
The row sum uses distinct input-basis indices, so a variable
$x_{tj}$ can occur at most once in any term.  Choose an index $o$,
and use $e_{o,0}$ as the common vector of augmentation one.
Projection onto $H$ replaces every vector in
\eqref{mod:row-tensor} by
\[
 b_j+x_{tj}\delta_j,
       \qquad b_j=e_{j,0}-e_{o,0},\quad b_o=0.
\]
The vectors $b_j$ for $j\ne o$, together with all $\delta_j$, form
a basis of $H$.  A nonzero determinant in each colour must therefore
use every $\delta_j$ exactly once.  Across $h$ colours this gives
degree $h$ at each $j$.  At a Boolean mask the row tensors are those
of the graph $G_x$, and Proposition~\ref{mod:deleted-row} gives
\eqref{mod:mask-evaluation}.
\end{proof}

For each index $j$, choose $h$ pairwise disjoint pairs of sample
positions $(a_{j\ell},b_{j\ell})$, $1\le\ell\le h$.
On every pair put opposite bits and take the difference of the two
orientations.  Fill the remaining $2n-2h$ positions by $n-h$ ones
and $n-h$ zeros.  Every evaluation is therefore a graph of the
form required in Proposition~\ref{mod:graph-identity}.
Taking all these differences gives
\begin{equation}\label{mod:switch-extraction}
 \Delta F=
 \left(\prod_{j=1}^{n}\prod_{\ell=1}^{h}
      (\partial_{a_{j\ell},j}-\partial_{b_{j\ell},j})\right)F,
       \qquad \partial_{N,j}F=0.
\end{equation}
The right side is a constant.  A monomial survives a difference
only if it uses one endpoint of that pair.  Homogeneity forces it
to use exactly one endpoint of every pair and no further position
at that index.  This proves \eqref{mod:switch-extraction}, including
the case in which a pair meets the deleted row.  A nonzero value
of this expression makes at least one $U(G_x)$ nonzero modulo $p$,
and hence gives an integral twofold identity with scalar prime to $p$.

\subsection{Twofold arrangements near prescribed destinations}
\label{sec:prescribed-destinations}
A balanced mask assigns a set of $n$ outputs to the first input of
each colour and the complementary set to the second. For two such
sets put $d(I,J)=|I\setminus J|$. This is the number of exchanges
of one selected and one unselected output needed to change $I$ into $J$.

\begin{lemma}\label{lem:slice-ball}
Let $f$ be a polynomial over a field in $r$ groups of Boolean
variables. In group $j$ restrict to subsets of fixed size $a_j$,
and suppose that the degree in that group is at most $h_j$.
If $f$ is nonzero at one point of the product, then, for any prescribed
sets $I_1,\ldots,I_r$ of the specified sizes, there are sets $J_j$
with $d(I_j,J_j)\le h_j$ at which $f$ is nonzero.
\end{lemma}
\begin{proof}
Keep every group except one fixed at a nonzero evaluation, and let
$J$ be its current set. When $d(I,J)>h$, pair $h+1$ distinct
elements of $J\setminus I$ with $h+1$ distinct elements of
$I\setminus J$. Interchanging any subset of the pairs stays on the
slice. In the resulting $h+1$ switch variables the polynomial still
has degree at most $h$: every original coordinate is constant, one
switch variable or its complement. The alternating sum over the cube
is zero, since every monomial omits a switch. At least one of the
other vertices therefore gives a nonzero value. All of them have
smaller distance to $I$. Iterate to distance at most $h$, and treat
the next group with the preceding choices fixed.
\end{proof}

\begin{theorem}\label{thm:prescribed-destinations}
Put $n=p+h-1$ for a prime $p$ and $1\le h<p$.
Suppose one balanced twofold graph in rank $n$ has $p\nmid U(G)$.
For each colour $j$ prescribe any $n$-subset $I_j$ of the same $2n$
outputs, and distinguish one colour $i$. There is a graph with
$p\nmid U$ whose first inputs have destinations $J_j$ satisfying
\[
                       J_i=I_i,\qquad d(I_j,J_j)\le h
                          \quad(j\ne i).
\]
These destinations work online over every field of characteristic
zero or $p$ for two independently chosen bases of each colour.
They depend only on the sets and the distinguished colour.
\end{theorem}
\begin{proof}
Permute the outputs of the given witness until its selected set at
$i$ is $I_i$. Relabelling preserves nonvanishing of the signed
count. Fix that column of its mask. On all remaining columns
Lemma~\ref{mod:boolean-polynomial} represents $-U$ modulo $p$
by a polynomial of degree $h$ per colour. Lemma~\ref{lem:slice-ball}
gives the claimed sets. The pinned determinant identity and its
successive expansion give the online placement.
\end{proof}

\begin{corollary}\label{cor:two-squares}
Under the hypotheses of Theorem~\ref{thm:prescribed-destinations},
$n$ labelled bases admit two lists of $n$ transversal bases such that
every label occurs exactly twice across the two lists. Each list uses
the distinguished basis exactly once and covers at least
$n^2-(n-1)h$ labels. In each other row at most $h$ labels are omitted
in either list. Choosing a list with equal probability gives expected
use one for every label.
\end{corollary}
\begin{proof}
Take all the $I_j$ equal to one half $I$ of the outputs, and disclose
two copies of each basis. At colour $j$, the first copy puts $n-d_j$
distinct labels into $I$ and the second puts $d_j$ distinct labels
there, where $d_j=d(I,J_j)$. Their intersection has size at most
$d_j$. In the complementary half the two sizes are reversed. Each
label occurs once in each input copy, which proves the exact sum.
\end{proof}

\begin{figure}[tbp]
\centering
\begin{tikzpicture}[x=1cm,y=1cm,font=\footnotesize,text=figInk]
\node[ls panel] at (-.25,1.18) {(a) A cube of exchanges};
\node[anchor=west] at (-.25,.70) {$h=2$; three pairs can be exchanged};
\begin{scope}[shift={(.60,-.06)}]
\coordinate (a) at (0,0); \coordinate (b) at (2.1,0);
\coordinate (c) at (0,-1.58); \coordinate (d) at (2.1,-1.58);
\coordinate (e) at (.70,.38); \coordinate (f) at (2.80,.38);
\coordinate (g) at (.70,-1.20); \coordinate (h) at (2.80,-1.20);
\draw[figSlate!76] (a)--(b)--(d)--(c)--cycle (e)--(f)--(h)--(g)--cycle
(a)--(e) (b)--(f) (c)--(g) (d)--(h);
\foreach \p/\v in {a/0,b/1,c/1,d/2,e/1,f/2,g/2,h/3}{
 \node[draw=figSlate,fill=white,circle,inner sep=1.7pt] at (\p) {\v};}
\node[circle,draw=figRust,line width=1pt,fill=figRust!12,inner sep=1.7pt] at (a) {0};
\end{scope}
\node[anchor=west] at (-.25,-2.25) {Vertex label = exchanges towards $I$.};
\node[anchor=west] at (-.25,-2.97) {$f(0)=\textstyle\sum_{\varnothing\ne E\subseteq[3]}(-1)^{|E|+1}f(E)$.};
\draw[figSlate!45] (5.67,1.16)--(5.67,-3.12);
\node[ls panel] at (6.05,1.18) {(b) Two exchanges in rank four};
\node[anchor=west] at (6.05,.70) {Outputs $1,\ldots,4$ and $5,\ldots,8$ form the two squares.};
\begin{scope}[shift={(6.86,.05)},x=.67cm,y=-.48cm]
\foreach \t in {1,...,8}{\node[font=\scriptsize] at (\t-.5,-.36) {$\t$};}
\foreach \i in {1,...,4}{
 \node[anchor=east] at (-.12,\i-.5) {$B_{\i}$};
 \foreach \t in {1,...,8}{
  \pgfmathtruncatemacro{\old}{\t<5}
  \pgfmathtruncatemacro{\sw}{(\i==3&&(\t==1||\t==5))||(\i==4&&(\t==2||\t==6))}
  \pgfmathtruncatemacro{\bit}{mod(\old+\sw,2)}
  \ifnum\bit=1\relax\fill[figBlue!17] (\t-1,\i-1) rectangle (\t,\i);\fi
  \draw[figSlate!50,very thin] (\t-1,\i-1) rectangle (\t,\i);
  \ifnum\bit=1\relax\fill[figBlue] (\t-.5,\i-.5) circle[radius=.063];\fi
  \ifnum\sw=1\relax\draw[figRust,line width=.9pt] (\t-.93,\i-.91) rectangle (\t-.07,\i-.09);\fi
 }}
\draw[figInk,semithick] (4,-.05)--(4,4.05);
\end{scope}
\node[anchor=west] at (6.05,-2.25) {Dot: first copy. Open cell: second copy.};
\node[anchor=west] at (6.05,-2.67) {$U_{\rm initial}=13\,824$,\quad $U_{\rm final}=1\,024\equiv1\pmod3$.};
\end{tikzpicture}
\caption{A vanishing third difference lets a nonzero evaluation move towards
the prescribed mask. The matrix on the right gives an independently
enumerated example with $p=3$. Rows $3$ and $4$ each exchange one
destination. The first two bases remain entirely in their original
halves. Direct enumeration of the pinned factorizations gives the
displayed integers; the corresponding deleted-matrix sums are $0$
and $32$.}
\label{fig:prescribed-destinations}
\end{figure}
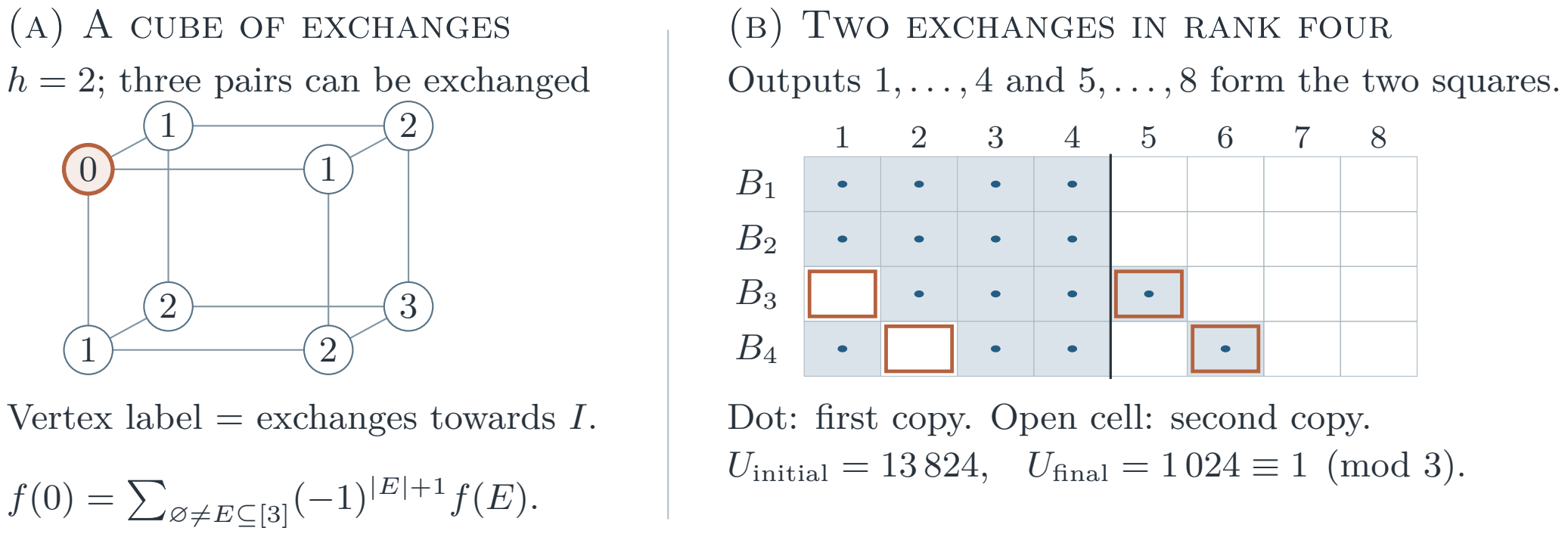

\section{Lifting a determinant identity from a smaller rank}
\label{mod:lower-dimensional}

In rank $n=p+h-1$ each chosen input-basis index has $h$ marked
positions. The lower-rank determinant fills $h-1$ and leaves the
missing colour as a free index. Its nonzero coefficient will give a
nonzero functional on these free indices. Permuting the input-basis
indices then supplies all invariant functionals in the block.
This is what allows us to detect an outside tensor by computing just
one of its coordinates.
Suppose that $k\ge2$, $kh<p$, and that there is a nonzero balanced
coefficient of
\begin{equation}\label{mod:lower-coefficient}
                             \det(Z)^{h},
                  \qquad Z\in\operatorname{Mat}_{kh}(\mathbb F_p).
\end{equation}
Here the $kh$ rows of $Z$ are divided into $h$ groups of $k$ rows,
and a balanced coefficient chooses, in every column, one entry
from each group; every row occurs $h$ times.  By
\eqref{mod:matching-coefficient}, a lower-rank determinant identity
whose integral graph scalar is nonzero modulo $p$ has this form.

Choose $kh$ distinct input-basis indices in the upper-rank problem,
and a block of $k(h-1)$ sample times.  At each chosen index extract
$h-1$ marked occurrences at these times.  Their number is
$kh(h-1)$, so they occupy all $h$ colour positions of every block
time.  In a nonzero determinant an index occurs at most once in
each colour.  Thus it has exactly one missing colour in the block,
and every colour is missing at exactly $k$ indices.

For a fixed missing-colour partition
$J=B_1\sqcup\cdots\sqcup B_h$, $|B_c|=k$, order the times and the
indices increasingly within each colour.  In these orders the
polynomial on the marked block is
\begin{equation}\label{mod:high-polynomial}
 f_{B_1,\ldots,B_h}(Y)
          =\prod_{c=1}^{h}\det Y_{J\setminus B_c},
      \qquad Y\in\operatorname{Mat}_{kh,k(h-1)}.
\end{equation}
Rows are indexed by $J$ and columns by the block times.  Each
determinant assigns the indices present in its colour to all the
block times.  The conversion to the tensor product ordered by input
basis uses the exterior shuffle signs specified below.

\begin{lemma}\label{mod:lower-to-block}
Under hypothesis \eqref{mod:lower-coefficient}, an expression
\eqref{mod:high-polynomial} has a nonzero squarefree coefficient
that can be extracted by disjoint Boolean switches.  These
switches leave one further switch available at every index of $J$.
\end{lemma}

\begin{proof}
Expand every determinant in \eqref{mod:lower-coefficient} along
the $k$ rows belonging to one chosen lower input basis.  The chosen
balanced monomial uses exactly one entry in these rows in every
column.  Therefore the column sets omitted in the $h$ complementary
minors are disjoint $k$-sets which partition all $kh$ columns.
The variables in the chosen $k$ rows and in the remaining rows are
disjoint.  Coefficient extraction in each Laplace term therefore
factors between these two sets of variables.  Since the original
coefficient is nonzero, at least one term has a nonzero coefficient
on the remaining matrix.  Transposing that matrix gives
\eqref{mod:high-polynomial}.

In the resulting monomial, the selected $h-1$ times at each row
of $Y$ contain one member of every consecutive group of $k$ times.
Call this set $I_j$.  Match each selected time to a strictly later
unselected time, allowing the deleted row as one additional final
position.  The matching exists: in every suffix the number of
selected times is at most the number of unselected times plus one.
Indeed each complete group contributes one selected and $k-1$
unselected positions, while a partial group contributes an excess
of at most one.  A greedy matching from the last position proves
the assertion.

Use the matched pairs as the $h-1$ block switches at index $j$.
Orient every pair from its selected time to its later partner.
The product of the resulting difference operators contains the
desired monomial functional with coefficient $+1$.  Any alternative
using the deleted row contributes zero.  Every other alternative
weakly increases every changed time and strictly increases at
least one.  If $T=k(h-1)$, every monomial of
\eqref{mod:high-polynomial} has total weighted time degree
\[
                         h\sum_{t=1}^{T}t,
\]
because every time has degree $h$.  The selected monomial has
this same degree.  Every altered monomial functional therefore
has zero coefficient.  The switch test equals the selected
coefficient, including its determinant orientation; no further
sum of terms or factorial occurs.

If these switches do not use the deleted row, that row is available
as the second endpoint of the remaining outside switch.  If they
do use it, at most $2(h-1)-1$ block positions have been used.
There are $k(h-1)\ge2(h-1)$ such positions, so an unused block
position remains.  It can be the second endpoint of the outside
switch.
\end{proof}

\begin{figure}[tbp]
\centering
\begin{tikzpicture}[x=.86cm,y=.65cm,font=\small,>=Stealth]
 \foreach \t in {1,...,9} {
   \draw[figInk,thin] (\t-.36,-.24) rectangle (\t+.36,.24);
   \node at (\t,-.62) {$\t$};
 }
 \foreach \t in {3,5,9}
       \fill[figBlue] (\t,0) circle[radius=3pt];
 \node[draw=figInk,minimum width=.9cm,minimum height=.32cm]
       at (10.8,0) {root};
 \draw[->,figRust,semithick]
       (3,.28) to[out=65,in=115] (4,.28);
 \draw[->,figRust,semithick]
       (5,.28) to[out=65,in=115] (6,.28);
 \draw[->,figRust,semithick]
       (9,.28) to[out=65,in=115] (10.8,.28);
 \foreach \a/\b/\lab in {1/3/1,4/6/2,7/9/3} {
   \draw[decorate,decoration={brace,mirror,amplitude=4pt},figInk]
        (\a-.36,-1.02) -- (\b+.36,-1.02);
   \node[font=\footnotesize] at ({(\a+\b)/2},-1.53)
        {Group $\lab$};
 }
 \node[anchor=west,font=\footnotesize,align=left]
       at (.64,1.62)
       {$k=3,\ h=4$: one selected time in each group of three};
\end{tikzpicture}
\[
  (\partial_{3,j}-\partial_{4,j})
  (\partial_{5,j}-\partial_{6,j})
  (\partial_{9,j}-\partial_{N,j}),
                   \qquad \partial_{N,j}F=0.
\]
\caption{Disjoint switches for one block index with selected times
$I_j=\{3,5,9\}$.  Every alternative is later or is the deleted root.
Across a saturated block, the total sum of selected time indices is
fixed by degree $h$ at each time.  A surviving alternative would
increase that sum, so the switches extract the specified coefficient.
The unused time $1$, for example, remains available as the second
endpoint of the outside switch at this index.}
\label{fig:block-switches}
\end{figure}

\subsection{The invariant tensors at the remaining positions}

Put $\mathcal C=\mathbb F_p^h$, with its ordered colour basis.  Invariants
under $\operatorname{SL}(\mathcal C)$ below mean invariants for the algebraic
group.  At one block index the $h-1$ used colour positions give
$\Lambda^{h-1}\mathcal C$.
The volume identification
\[
 \Lambda^{h-1}\mathcal C\simeq \mathcal C^*\otimes\Lambda^h \mathcal C
\]
identifies their value with a functional on the one remaining
colour position.  Explicitly, if
$\operatorname{vol}_{\mathcal C}(f_1\wedge\cdots\wedge f_h)=1$, this
identification is
\[
 u\longmapsto\bigl(v\longmapsto\operatorname{vol}_{\mathcal C}(u\wedge v)\bigr),
 \qquad
 (-1)^{h-c}f_1\wedge\cdots\wedge\widehat f_c\wedge\cdots\wedge f_h
                          \longmapsto f^c.
\]
Use the same increasing order of the block indices in every test.
Thus the block outputs are tensors in
$(\mathcal C^*)^{\otimes kh}$ invariant under $\operatorname{SL}(\mathcal C)$.
Their coordinates are \eqref{mod:high-polynomial}, with the signs
obtained by reordering the colour-first exterior factors into
increasing input-basis order and applying this identification at
every index.  This gives an unambiguous sign at every missing-colour
word.  In particular, a nonzero coefficient of
\eqref{mod:high-polynomial} gives a nonzero coordinate of the block
tensor.

We record the representation-theoretic fact needed to pass from
one nonzero output to arbitrary determinant tensors.  All degrees
in its application are strictly less than $p$.

\begin{lemma}\label{mod:invariant-pairing}
Let $m=hq<p$.  The spaces
\[
 \mathcal I_m=(\mathcal C^{\otimes m})^{\operatorname{SL}(\mathcal C)},\qquad
 \mathcal I_m^*=((\mathcal C^*)^{\otimes m})^{\operatorname{SL}(\mathcal C)}
\]
are irreducible modules for the permutations of the $m$ factors.
Each is spanned by products of $q$ determinants on disjoint sets
of $h$ positions.  Their natural pairing is nondegenerate.
\end{lemma}

\begin{proof}
Schur--Weyl decomposition in degree $m<p$ applies because $m!$ is
invertible; the Young symmetrizers and the irreducibility of the
Specht modules have the same form in this range as in characteristic
zero~\cite{James,FultonHarris}.  It decomposes $\mathcal C^{\otimes m}$ into the summands
$S_\lambda \mathcal C\otimes\operatorname{Sp}_\lambda$, with
$\ell(\lambda)\le h$.  The only $S_\lambda \mathcal C$ containing an
$\operatorname{SL}(\mathcal C)$-fixed vector is
$S_{(q^h)}\mathcal C=(\det \mathcal C)^q$.  This space is one-dimensional, and the
corresponding Specht module is irreducible in degree $m<p$.
The tensor consisting of $q$ ordered volume tensors is a nonzero
fixed vector, so its factor permutations span all of $\mathcal I_m$.
The same argument applies to the dual.

The pairing is invariant under simultaneous factor permutations.
Its radical is therefore a submodule of an irreducible module.
Pair a product of $q$ coordinate volume tensors with the
corresponding product of dual volume tensors.  Its value is
$(h!)^q$, which is nonzero in $\mathbb F_p$.  The pairing has zero
radical.
\end{proof}

\begin{proposition}\label{mod:whole-block-space}
As the switches of Lemma~\ref{mod:lower-to-block} vary, the block
outputs span $\mathcal I_{kh}^*$.
\end{proposition}

\begin{proof}
Their span is invariant under permutations of the $kh$ block
indices: permuting these indices permutes the allowed switch
choices.  In the displayed exterior identification, interchanging
two such indices contributes the fixed sign
$(-1)^{(h-1)^2}$ from their exterior degrees.  Thus the span is
stable under the usual factor permutations.  Lemma~\ref{mod:lower-to-block} makes this span
nonzero, and Lemma~\ref{mod:invariant-pairing} makes it the whole
invariant module.
\end{proof}

For clarity, colour invariance also follows directly from the row
construction.  A symmetric $h$-tensor on a vector space $W$ maps
into $\Lambda^h(W\otimes \mathcal C)$ by the polarized rule
\[
       v^{\otimes h}\longmapsto
                 (v\otimes f_1)\wedge\cdots\wedge(v\otimes f_h).
\]
This rule is defined because $h!$ is invertible, and its colour
character is $\det \mathcal C$.  Every row tensor
\eqref{mod:row-tensor} is symmetric in its $h$ colours.  Performing
the prescribed exterior contractions therefore leaves an
$\operatorname{SL}(\mathcal C)$-invariant tensor at its uncontracted colour
positions.  This applies both to the block tensor and to the
outside tensor paired with it.

\subsection{Several blocks with the same outside tensor}

Set
\[
       b=\left\lfloor\frac{p}{kh}\right\rfloor,
                     \qquad B=kb,
\]
and suppose $b\ge1$.  Partition a fixed set of $hB$ upper input-basis
indices into $b$ blocks of $kh$ indices.  Give each block
$k(h-1)$ sample times.  At every block index, one marked colour
position remains outside the blocks; all other indices retain
their $h$ marked positions.

Every prescribed outside occurrence can be selected by switches
on the original Boolean masks.  At a block index use the spare
endpoint found in Lemma~\ref{mod:lower-to-block}.  At an index outside the blocks pair its $h$ prescribed outside positions with $h$ distinct
times in one saturated block; such times exist since
$k(h-1)\ge h$.  In any surviving term the switches belonging to a
block already supply $kh(h-1)$ marks at its $k(h-1)$ times.  The
total capacity of these times is exactly $kh(h-1)$, so an additional
outside mark at a block time makes the term zero.  Each time must
then carry exactly $h$ block marks.  The monotonicity argument in the proof
of Lemma~\ref{mod:lower-to-block} then extracts the desired block
coefficient.  All pairs at a given index are disjoint, so these
are precisely the admissible switches of
\eqref{mod:switch-extraction}.

The partition into blocks can be changed while these outside
positions are held fixed.  Every product of $B$ disjoint
$h$-determinants on the $hB$ remaining colour positions can be
grouped into $b$ groups of $k$ determinants.  Proposition
\ref{mod:whole-block-space} realizes each group on a block.
The resulting products therefore span the entire invariant
functional space on all $hB$ positions.  To compare their signs,
write the marked exterior factors in the fixed increasing order of
the block indices, using the displayed identification with $\mathcal C^*$
at each index.  Interchanging two index factors moves $h-1$
exterior entries past $h-1$ entries and contributes
$(-1)^{(h-1)^2}$.  This sign is independent of the missing colours.
Permuting the blocks or their high-time volumes likewise contributes
only the sign of a fixed permutation of the prescribed slots.
The outside tensor, its ordinary coordinate vector at each original index, and
all its sample positions are unchanged.  Hence regrouping realizes
the displayed invariant span on that one outside tensor, with
only fixed ordering signs changing between the tests.

Here $hB=hk\lfloor p/(hk)\rfloor<p$, since the composite
integer $hk$ cannot divide $p$.  Lemma
\ref{mod:invariant-pairing} consequently applies to the full set
of remaining positions.  We have proved the following implication.

\begin{proposition}\label{mod:outside-coordinate}
Assume \eqref{mod:lower-coefficient}, $k,h\ge2$, and $b\ge1$.
After fixing the outside marked positions, contract all ordinary
directions and all marked directions belonging to indices outside the blocks by the volumes inherited
from $F$, retaining the sums over their colour assignments.  Let $Q$
be the tensor on the one
remaining colour position at each of the $hB$ block indices.
If one coordinate of $Q$ is nonzero, then a linear
combination of balanced Boolean switch tests is nonzero.  Hence
some original graph $G_x$ has $U(G_x)\not\equiv0\pmod p$, and
balanced twofold holds in dimension $n=p+h-1$ over every field
of characteristic zero or $p$.
\end{proposition}

\begin{proof}
The row construction makes $Q$ invariant under
$\operatorname{SL}(\mathcal C)$.  A nonzero coordinate makes $Q\ne0$.
The nondegenerate pairing in Lemma~\ref{mod:invariant-pairing}
detects it by a functional in $\mathcal I_{hB}^*$, and the block
construction realizes that functional as a linear combination
of admissible switch tests.  Equations
\eqref{mod:switch-extraction} and \eqref{mod:mask-evaluation},
followed by Theorem~\ref{thm:normalized-integral-graph}, give the
stated conclusion.
\end{proof}

\section{A mixed difference on the original input coordinates}
\label{sec:ordinary-evaluation}

To detect the outside tensor of
Proposition~\ref{mod:outside-coordinate}, we use a multilinear form
on $\mathbb F_p^p$ whose value at distinct coordinates is
\[
 T(y_{a_1},\ldots,y_{a_h})=-1
 \quad\text{for distinct }a_1,\ldots,a_h.
\]
Two assignments of the original labels change the argument in colour
$c$ from $S-(h-2)y_{a_c}$ to $S-(h-1)y_{a_c}$, where
$S$ is the sum of the coordinate vectors. Subtracting the first
evaluation from the second in each colour removes every term containing
$S$. The construction realizes all $2^h$ choices on the original
labelled inputs. Assume that
$h\ge2$ is even, $k\ge2$, and
\begin{equation}\label{eq:ordinary-hypotheses}
 p>h+1,\qquad
 b=\left\lfloor\frac{p}{kh}\right\rfloor,\qquad
 B=kb\ge (h-1)^2+h.
\end{equation}
In particular $b\ge1$ and $kh<p$: the floor is positive, and equality
$kh=p$ is impossible for the prime $p$ with $k,h\ge2$.
Suppose also that the lower-dimensional coefficient
\eqref{mod:lower-coefficient} is nonzero modulo $p$.
Set
\[
 n=p+h-1,\qquad s=h-1,\qquad u=p-hB.
\]
Thus $1\le u<kh$.  The $b$ blocks use $hB$ original basis indices
and $B(h-1)$ rows.  Every block index has one marked occurrence
left outside these rows.  The remaining $s+u$ indices each have
$h$ such occurrences.

\subsection{The ordinary quotient}

Choose a set $C$ of $s$ indices outside the blocks and an origin
$o\in C$.  As in Section~\ref{mod:switches}, write
\[
 b_j=e_{j,0}-e_{o,0},\qquad b_o=0.
\]
These vectors span the ordinary coordinate space
$V_0\simeq\mathbb F_p^{n-1}$; its direct complement in $H$ is
spanned by the marked vectors $\delta_j$.  Fix an order of
$C\setminus\{o\}$ and put
\[
 W_C=\bigwedge_{i\in C\setminus\{o\}}b_i,
 \qquad
 \overline V=V_0/\Span\{b_i:i\in C\setminus\{o\}\}.
\]
The quotient has dimension $p$.  If $P$ is the set of indices
outside $C$, the images $y_a$ of $b_a$, $a\in P$, form its ordered
basis.  All $b_i$ with $i\in C$ have zero image.  A contraction
containing $W_C$ in every colour therefore induces the standard
volume in $\overline V$, up to a fixed sign.

Take $p-1$ rows with no marked occurrences.  Their projected row
tensor is
\[
 \sum_{a_1,\ldots,a_h\in P\ \mathrm{distinct}}
                     y_{a_1}\otimes\cdots\otimes y_{a_h}.
\]
Append one vector $v_c\in\overline V$ in each colour and contract
with one $p$-dimensional determinant per colour, always placing
the appended vector last.  Denote the resulting multilinear form
by
\begin{equation}\label{eq:ordinary-T-definition}
                   T(v_1,\ldots,v_h).
\end{equation}
If $\sigma$ is a permutation of $P$, simultaneous relabelling
$y_a\mapsto y_{\sigma(a)}$ multiplies the product of volumes by
$\sgn(\sigma)^h=1$.  It preserves every row tensor.  Hence
\begin{equation}\label{eq:ordinary-permutation-invariance}
 T(\sigma v_1,\ldots,\sigma v_h)=T(v_1,\ldots,v_h).
\end{equation}

\begin{lemma}\label{lem:ordinary-unit}
For pairwise distinct $a_1,\ldots,a_h\in P$,
\begin{equation}\label{eq:ordinary-unit}
                  T(y_{a_1},\ldots,y_{a_h})=-1
                          \quad\text{in }\mathbb F_p.
\end{equation}
\end{lemma}

\begin{proof}
First count over the integers.  Appending the specified ordered
tuple turns a nonzero determinant term into $h$ permutations of
$P$ whose values are pairwise distinct at every position.  Let
$D_h(p)$ be the signed count of such $h$-tuples with the first
permutation equal to the identity.  The sign of a tuple is the
product of its permutation signs.

Relabelling the values makes the first permutation the identity.
Since $h$ is even, this preserves the product sign, so the total
signed count of all tuples is $p!D_h(p)$.  The same relabelling
shows that the count with a prescribed ordered distinct final
tuple is constant.  There are $(p)_h=p!/(p-h)!$ such tuples.
Consequently the integer identity is
\begin{equation}\label{eq:ordinary-integer-count}
       T(y_{a_1},\ldots,y_{a_h})=(p-h)!D_h(p).
\end{equation}
Here $T$ on the left denotes the identical signed expression
before reduction modulo $p$.

Identify $P$ with $\mathbb Z/p\mathbb Z$, and conjugate all
permutations by its translation cycle.  This action preserves
disjointness, the first identity permutation, and every sign.
Its orbits have size one or $p$.  A permutation commuting with
the cycle is a translation.  A fixed tuple therefore consists
of the identity and $h-1$ distinct nonzero translations.
Every nonzero translation is an even permutation because $p$ is
odd.  It follows that
\[
 D_h(p)\equiv(p-1)(p-2)\cdots(p-h+1)\pmod p.
\]
Multiplying by $(p-h)!$ in
\eqref{eq:ordinary-integer-count} and applying Wilson's theorem
gives $(p-1)!\equiv-1$.  The argument never divides by $p$.
\end{proof}

\begin{proposition}\label{paper:ordinary-parity}\label{stx:ordinary-parity}
Let $p$ be an odd prime, let $1\le h<p-1$, and let
$T:(\Fp^p)^{\otimes h}\to\Fp$ be the ordinary tensor obtained by
contracting $p-1$ identical rows of ordered distinct $h$-tuples
with one $p$-dimensional volume in each colour, leaving the final
vector of each colour uncontracted.  If $h$ is odd, then $T=0$.
\end{proposition}
\begin{proof}
For a permutation $\sigma$ of the $p$ coordinate labels, the row
tensors are unchanged and the product of the $h$ volumes acquires
the factor $\sgn(\sigma)^h$.  Hence
\[
 T(\sigma v_1,\ldots,\sigma v_h)
       =\sgn(\sigma)^h T(v_1,\ldots,v_h).
\]
Any coordinate tuple $(e_{a_1},\ldots,e_{a_h})$ omits at least two
labels because $h<p-1$, even when its entries repeat.  Transpose
two omitted labels.  The arguments are fixed and the displayed
factor is $-1$.  Since $p$ is odd, the coordinate is zero.
Every coordinate of $T$ therefore vanishes.
\end{proof}

\begin{remark}
For even $h$, Lemma~\ref{lem:ordinary-unit} gives an ordered
distinct coordinate equal to $-1$ modulo $p$.  For odd $h<p-1$,
the entire tensor vanishes.  Since $n=p+h-1$ and $p$ is odd,
the parity of $h$ is the parity of the ambient rank in this
ordinary quotient construction.
\end{remark}

\subsection{Rows that produce the quotient}

The quotient just used must be obtained from the original row tensors
\eqref{mod:row-tensor}.  We construct it by alternating assignments
of the indices in $C$.

Fix one cycle $m$ of length $h$ on the colour set.  For each colour
$c$, reserve a group of $s$ partially marked rows, each containing
$h-1$ marked occurrences and leaving one ordinary vector.
Every marked block index used outside its block occurs exactly
once, so all such indices used below are distinct.  At each group
choose independently one of the following patterns.

\begin{enumerate}[label=(\roman*)]
\item At all $s$ partial rows put one index from $C$ in colour
$m(c)$, and $h-2$ distinct block indices in the colours other than
$c,m(c)$.  Assign the indices of $C$ bijectively to these rows.
The remaining ordinary colour is $c$.

\item At $s-1$ of the partial rows use the preceding pattern.
At the last partial row use $h-1$ distinct block indices in all
colours other than $c$.  Reserve one additional fully marked row,
put its remaining $C$ index in colour $m(c)$, and fill its other
colours with distinct block indices.  Assign $C$ bijectively to
these $s$ positions, including the additional row.
\end{enumerate}

The additional fully marked row in (ii) will be called a buffer
row.  This term only distinguishes its role in the construction.
We prove below that all the required rows and distinct indices
are available.  For the moment, fix their assignments.

Prescribing a colour for each block index specifies a coordinate
of the outside tensor in Proposition~\ref{mod:outside-coordinate}.
The colours of indices outside the blocks must still be summed.
The reference choice gives each $i\in C$ colour $m(c)$ in group
$c$.  A $C$ index in a partial row can instead use its ordinary
colour $c$.  A $C$ index in a buffer row is forced to use $m(c)$.

\begin{lemma}\label{lem:ordinary-cycle-choices}
For a fixed assignment of the indices in $C$, let $e$ be the
number of them that occur in no buffer row.  There are exactly
$2^e$ possible colourings of their marked occurrences.  All give
the same signed scalar after contraction of the ordinary directions.
\end{lemma}

\begin{proof}
Each $i\in C$ occurs once in every group and must use each colour
once.  At group $c$ its only possible colours are $c$ and $m(c)$.
Since $m$ is one cycle, a bijection obtained by making these
choices must use $m(c)$ at every group or $c$ at every group.
For example, a choice of $c$ prevents its predecessor from using
the same colour and propagates around the cycle.  A buffer row
forces the first choice throughout.  The choices for different
indices are independent, proving the count.

Consider switching a single index $i$ from the reference choice
to the other one.  In each colour, this exchanges its marked
vector $\delta_i$ and one ordinary vector in two rows.
The product of determinant signs is $(-1)^h=1$.
At a partial row $t$ carrying $i$, let $O_t$ be the set of its
$h-2$ block indices.  Once the marked directions have been
sorted, the remaining ordinary vector at that row is
\begin{equation}\label{eq:ordinary-row-vector}
        V_t-b_i,\qquad
        V_t=\sum_jb_j-\sum_{a\in O_t}b_a.
\end{equation}
This follows directly by summing the unused index in the row
tensor; it must avoid $i$ and every member of $O_t$.

The switch cyclically permutes these ordinary vectors among the
colour groups.  Their sets $O_t$ have equal size and are pairwise
disjoint.  A permutation $\sigma$ of their original block indices
can therefore restore all the sets to their reference positions.
Act on the ordinary space by $b_a\mapsto b_{\sigma(a)}$, fixing
every $b_i$ with $i\in C$ and every marked vector $\delta_j$.
This is an automorphism of the coordinate space, since the ordinary
and marked directions are independent.  It fixes all other
partial-row factors because their block-index sets are disjoint.
It preserves the complete unmarked row tensors and the sum
$\sum_jb_j$.  Its effect on the product of the $h$ ordinary
volumes is $\sgn(\sigma)^h=1$.  Thus the switched contraction has
the reference value.  Applying this argument to each switchable
index proves the assertion.
\end{proof}

Because $p$ is odd, each factor $2^e$ is a unit.  We can divide
each outside coefficient by its own $2^e$ and multiply
by the fixed sign that puts its marked vectors in the reference
order.  These operations are scalar multiples of the original
coefficients.  We may therefore take any signed sum of the
normalized reference expressions.  In particular we alternate
the assignments of $C$ independently in every group.

\begin{lemma}\label{lem:ordinary-alternation}
The signed sum over assignments of $C$ produces, up to a fixed
sign, the following exterior factors in the ordinary colour $c$:
\begin{align}
 \text{pattern (i):}\quad
       &s!\,W_C\wedge\overline V_c,
       &\overline V_c&=s^{-1}\sum_{t=1}^{s}V_t,
                       \label{eq:ordinary-unbuffered}\\
 \text{pattern (ii):}\quad
       &(s-1)!\,W_C\wedge V_c^*,
       &V_c^*&=\sum_jb_j-\sum_{a\in O_c}b_a,
                       \label{eq:ordinary-buffered}
\end{align}
where $O_c$ in \eqref{eq:ordinary-buffered} is the set of $h-1$
block indices at the partial row containing no $C$ index.
\end{lemma}

\begin{proof}
Order $C=(i_1,\ldots,i_s)$, with one of its members equal to
$o$ and hence $b_o=0$.  In pattern (i) the alternating expression is
\[
 \sum_{\pi\in\mathfrak S_s}\sgn(\pi)
          \bigwedge_{t=1}^{s}(V_t-b_{i_{\pi(t)}}).
\]
If a term uses at most $s-2$ of the label-dependent factors,
interchanging two omitted labels cancels it in the alternating
sum.  A term using all $s$ such factors is zero because $b_o=0$.
The remaining terms use exactly $s-1$ factors, and the omitted
label must be $o$.  For each choice of the one remaining $V_t$,
the $(s-1)!$ possible orders give the same exterior product,
with the common sign obtained by sorting the $b_i$.  Moving $V_t$
to the final position makes the resulting sign independent of
$t$.  Thus the sum is
\[
          \pm(s-1)!W_C\wedge\sum_{t=1}^{s}V_t
             =\pm s!W_C\wedge\overline V_c.
\]

In pattern (ii), $s-1$ partial rows contain $C$ indices and
the buffer row contains the omitted one.  Apply the same
cancellation to their $s-1$ ordinary factors.  Every surviving
term uses all those label-dependent factors, so the buffer
index must be $o$.  Their alternating sum is
$\pm(s-1)!W_C$.  The last partial row contributes $V_c^*$,
proving \eqref{eq:ordinary-buffered}.  These formulas also hold
for $s=1$, when $W_C=1$ and $0!=1$.
\end{proof}

All displayed factorials and $s$ are units because $p>h+1$.
The lemma realizes the same quotient $\overline V$ in every colour
using signed sums of the original labelled rows.

\begin{figure}[tbp]
\centering
\small
With $S=\sum_{a\in P}y_a$, take $h=4$, $s=3$, $c=1$, and $m(c)=2$.

\medskip
\begin{minipage}[t]{.47\textwidth}
\centering
Pattern (i): three partial rows
\[
\begin{array}{c|cccc}
 &1&2&3&4\\ \hline
 t_1&\color{figBlue}v_1&\color{figRust}\delta_{i_1}
                      &\delta_{a_1}&\delta_{a_2}\\
 t_2&\color{figBlue}v_2&\color{figRust}\delta_{i_2}
                      &\delta_{a_3}&\delta_{a_4}\\
 t_3&\color{figBlue}v_3&\color{figRust}\delta_{i_3}
                      &\delta_{a_5}&\delta_{a_6}
\end{array}
\]
After alternation and passage to the quotient:
\[
        S-\frac13\sum_{j=1}^{6}y_{a_j}.
\]
The corresponding parameter in $T$ is $\gamma_1=2$.
\end{minipage}\hfill
\begin{minipage}[t]{.49\textwidth}
\centering
Pattern (ii): three partial rows and a buffer
\[
\begin{array}{c|cccc}
 &1&2&3&4\\ \hline
 t_1&\color{figBlue}w_1&\color{figRust}\delta_{i_1}
                      &\delta_{a_1}&\delta_{a_2}\\
 t_2&\color{figBlue}w_2&\color{figRust}\delta_{i_2}
                      &\delta_{a_3}&\delta_{a_4}\\
 t_3&\color{figBlue}w_3&\delta_{a_5}&\delta_{a_6}&\delta_{a_7}\\ \hline
 t_4&\delta_{a_8}&\color{figRust}\delta_{i_3}
                      &\delta_{a_9}&\delta_{a_{10}}
\end{array}
\]
After alternation and passage to the quotient:
\[
                    S-\sum_{j=5}^{7}y_{a_j}.
\]
The corresponding parameter in $T$ is $\gamma_1=3$.
\end{minipage}
\caption{Reference colour assignments for one group.  The $i_j$
run through $C$, and all $a_j$ in a panel are distinct block indices.
Blue entries are ordinary vectors.  Alternation produces the same
$W_C$ in both patterns, after the displayed unit factors in
Lemma~\ref{lem:ordinary-alternation} are removed.  The parameters
$2$ and $3$ describe equality of evaluations of $T$, as proved in
\eqref{eq:ordinary-collapse-evaluation}.}
\label{fig:partial-rows}
\end{figure}

\subsection{The mixed difference}

Put $S=\sum_{a\in P}y_a$.  In the quotient, the final ordinary
vector supplied by the preceding construction is
\begin{equation}\label{eq:ordinary-two-vectors}
 \begin{cases}
  S-s^{-1}\displaystyle\sum_{a\in O_c}y_a,
       &|O_c|=s(h-2),\quad\text{in pattern (i)},\\[4pt]
  S-\displaystyle\sum_{a\in O_c}y_a,
       &|O_c|=h-1,\quad\text{in pattern (ii)}.
 \end{cases}
\end{equation}
In pattern (i), $O_c$ is the union of the $s$ disjoint sets
occurring in \eqref{eq:ordinary-row-vector}.  Across all colours
the sets in \eqref{eq:ordinary-two-vectors} remain pairwise
disjoint.  The $p-1$ completely unmarked rows are unchanged.

Fix distinct $a_1,\ldots,a_h\in P$.  Multilinearity and
\eqref{eq:ordinary-permutation-invariance} give the exact equality
of evaluations
\begin{equation}\label{eq:ordinary-collapse-evaluation}
 T\left(S-\lambda_1\sum_{a\in O_1}y_a,\ldots,
         S-\lambda_h\sum_{a\in O_h}y_a\right)
   =T(S-\gamma_1y_{a_1},\ldots,S-\gamma_hy_{a_h}),
 \qquad \gamma_c=\lambda_c|O_c|.
\end{equation}
Indeed, expand according to the subset of colours choosing a
summand from $O_c$.  In each such term the chosen labels are
distinct.  A simultaneous permutation takes them to the
corresponding $a_c$ and fixes $S$.  Every term for that subset
therefore has the same value, and its multiplicity is the product
of the relevant $|O_c|$.  This proves
\eqref{eq:ordinary-collapse-evaluation} without identifying any
of the original basis coordinates.

Patterns (i) and (ii) give, independently at each colour,
\[
          \gamma_c=h-2\quad\text{or}\quad\gamma_c=h-1.
\]
Define the multilinear polynomial
\[
        \Psi(z_1,\ldots,z_h)
                  =T(S-z_1y_{a_1},\ldots,S-z_hy_{a_h}).
\]
Its mixed difference at these consecutive arguments is
\begin{align}
 &\sum_{\epsilon\in\{0,1\}^h}
        (-1)^{h-|\epsilon|}
        \Psi(h-2+\epsilon_1,\ldots,h-2+\epsilon_h)
                  \label{eq:ordinary-mixed-difference}\\
 &\hspace{35mm}=(-1)^hT(y_{a_1},\ldots,y_{a_h})=-1.
                         \notag
\end{align}
The last equality uses Lemma~\ref{lem:ordinary-unit} and the evenness
of $h$. Once the two assignments are available in every colour, each
term on the left is a linear combination of outside coefficients with
unit normalizations. At least one such coefficient must survive.

\subsection{Availability of rows and indices}

It remains to verify that every pattern entering
\eqref{eq:ordinary-mixed-difference} can be imposed within the
original $2n-1$ nonroot rows.  In each colour, after the block rows
have been used, the number of marked directions still required is
\[
                         r=B+s+u.
\]
There are $2n-1-Bs$ outside rows.  Reserve the $p-1$ completely
unmarked rows first.  Since $p=hB+u$ and $n=p+s$, the number
remaining is
\[
        2n-1-Bs-(p-1)=B+u+2s=r+s.
\]
Reserve $hs$ partial rows.  Each colour then has $s$ ordinary
positions there, as required: together with the $p-1$ unmarked
rows, it has $p-1+s=n-1$ ordinary directions.  The number of
fully marked rows is
\begin{equation}\label{eq:ordinary-full-row-count}
                       r+s-hs=r-s^2.
\end{equation}
At most $h$ of these are buffer rows.

The $u$ remaining indices outside both the blocks and $C$ must
each occur once in every colour.  Number them $\ell=1,\ldots,u$.
Use $u+h-1$ fully marked rows, numbered $t=1,\ldots,u+h-1$ for
this purpose, and place index $\ell$ in rows
\[
       t=\ell,\ell+1,\ldots,\ell+h-1,
          \qquad\text{with intended colour }q_{\ell t}=t-\ell+1.
\]
At each row, fill all other colours with unused block indices.
The indicated colours are distinct at a row.

\begin{lemma}\label{lem:ordinary-forced-colours}
The indicated colour assignment of these $u$ indices is unique.
\end{lemma}

\begin{proof}
Let $c_{\ell t}$ be another assignment.  For each fixed $\ell$,
its colours are $1,\ldots,h$.  For each fixed $t$, their multiset
equals the intended multiset, since the block-index colours at
that row are already prescribed.  Therefore
\[
 \sum_{\ell,t}c_{\ell t}^2
       =\sum_{\ell,t}q_{\ell t}^2,
 \qquad
 \sum_{\ell,t}(t-\ell+1)c_{\ell t}
       =\sum_{\ell,t}(t-\ell+1)q_{\ell t}.
\]
For the second identity, use the fixed row sums for the coefficient
$t$ and the fixed sums at each index for the coefficient $1-\ell$.
Since $q_{\ell t}=t-\ell+1$, these identities give
\[
                 \sum_{\ell,t}(c_{\ell t}-q_{\ell t})^2=0.
\]
This is an equality of ordinary integers, so every summand is zero.
\end{proof}

There are enough fully marked rows because
\begin{align*}
 r-s^2\ge h+(u+h-1)
 &\quad\Longleftrightarrow\quad
 B\ge s^2+h,
\end{align*}
which is \eqref{eq:ordinary-hypotheses}.  Any remaining full rows
are filled entirely by block indices.  In each colour the indices
in $C$ use $s$ marked positions and the additional indices use
$u$.  Exactly $r-s-u=B$ marked positions remain for the block
indices.  There are $hB$ such indices, each needing one occurrence,
so assign $B$ distinct ones to each colour and then bijectively
to its remaining positions.  This ensures the global distinctness
used throughout the construction, including all partial and buffer
rows.  It works for every independent choice of the two patterns.

\begin{theorem}\label{thm:general-prime-offset}
Let $h\ge2$ be even, let $k\ge2$, and let $p$ be an odd prime.
Suppose that the balanced
coefficient \eqref{mod:lower-coefficient} is nonzero over
$\mathbb F_p$, and that
\[
           p>h+1,\qquad
           k\left\lfloor\frac{p}{kh}\right\rfloor
                          \ge(h-1)^2+h.
\]
In rank $n=p+h-1$ there is a twofold graph $G$ with
$p\nmid U(G)$. Its integral determinant identity gives
$D_n^2\in R_n$ in characteristic zero and in characteristic $p$.
Over every field of either characteristic, two independently chosen
bases of each colour admit online placement on the fixed graph in
any adaptive arrival order, with any prescribed first bijection.
\end{theorem}

\begin{proof}
The count above makes every term of
\eqref{eq:ordinary-mixed-difference} an admissible outside construction.
That difference is $-1$, so one outside coordinate is nonzero.
Proposition~\ref{mod:outside-coordinate} supplies an admissible Boolean
graph $G$ with $U(G)\not\equiv0\pmod p$.
Theorem~\ref{thm:normalized-integral-graph} gives
\[
 \Psi_G(B)=\eta_G U(G)D_n^2,
\]
where each summand of $\Psi_G$ is a balanced product of
transversal determinants. Its scalar is invertible over every field
of characteristic zero or $p$. Division gives the membership, and
Lemma~\ref{lem:frame-residual} gives the online placement on $G$.
\end{proof}

\subsection{Mixed auxiliary multiplicities}
\label{paper:mixed-multiplicities}

The construction also permits auxiliary blocks with different
multiplicities.  As above, put
\[
 C_h=(h-1)^2+h.
\]

\begin{theorem}\label{paper:mixed-lift}\label{stx:mixed-lift}
Let $h\ge2$ be even, let $p>h+1$ be prime, and set
$n=p+h-1$.  Suppose there are
integers $a_1,\ldots,a_b\ge2$ such that
\begin{equation}\label{paper:mixed-hypotheses}
 B=\sum_{\nu=1}^b a_\nu,\qquad C_h\le B,\qquad hB<p,
 \qquad p\nmid g_{h,a_\nu}\quad(1\le\nu\le b).
\end{equation}
Then the original rank-$n$ graph family has a normalized coefficient
nonzero modulo $p$.  Hence $D_n^2$ has an integral graph identity with
scalar a unit modulo $p$, and every input has a balanced twofold
arrangement over every characteristic-zero field and every field of
characteristic $p$.
\end{theorem}
\begin{proof}
For each $\nu$, choose a specific auxiliary graph with
$U(G_\nu)\not\equiv0\pmod p$.  Since $p>h$, its full scalar
$A(G_\nu)=h!U(G_\nu)$ is also nonzero.  The coefficient of the
graph's squarefree monomial in the $h$th power of an
$a_\nu h$ by $a_\nu h$ determinant is therefore nonzero.

The Laplace expansion of Lemma~\ref{mod:lower-to-block}
gives a nonzero coefficient
in a product of $h$ complementary minors.  On $a_\nu h$ original
input-basis indices, extract $h-1$ marked occurrences at
$a_\nu(h-1)$ rows.  At each index the selected rows contain one
member from each consecutive group of $a_\nu$ rows.  Matching a
selected row to a later unselected row, with the deleted root as
one possible endpoint, produces $h-1$ disjoint Boolean switches.
Every alternative either uses the deleted root or strictly increases
the total row index.  The latter cannot contribute because each
saturated row has degree $h$.  Thus the switches extract the
chosen coefficient without an additional scalar.  There is a spare
endpoint for the final outside switch at every index; the argument
uses only $a_\nu\ge2$.

The block leaves one colour position at each of its $a_\nu h$
indices.  The map
$\Lambda^{h-1}\Fp^h\simeq(\Fp^h)^*\otimes\det(\Fp^h)$, with its
original exterior signs, identifies the block output with a
nonzero invariant covector on these positions.  Permuting the
indices of the original basis permutes admissible switch choices.  Since
$a_\nu h\le hB<p$, Lemma~\ref{mod:invariant-pairing} identifies the invariant
space with the irreducible rectangular Specht module, spanned by
products of
$a_\nu$ volume tensors.  Consequently the block outputs
span its entire invariant covector space.

The $b$ blocks together use $hB$ input-basis indices and $B(h-1)$
rows.  Regrouping the same outside indices into blocks of the
specified sizes realizes every product of $B$ volumes: partition
its $B$ determinant factors into groups of sizes
$a_1,\ldots,a_b$.  No outside vector or colour position changes.
The ordering corrections are fixed exterior shuffle signs.
Since $hB<p$, the invariant pairing on all $hB$ remaining
positions is nondegenerate.

It remains to check that the existing outside construction depends
only on $B$, rather than on equality of the block sizes.  Put
$s=h-1$ and $u=p-hB\ge1$.  The remaining input-basis indices consist
of a distinguished set $C$ of size $s$ and $u$ further indices.
In each colour, $r=B+s+u$ marked occurrences remain.  There are
$p-1$ fully unmarked rows and $hs$ partially marked rows.
After reserving them, the number of fully marked rows is
$r-s^2$.  At most $h$ are buffer rows.  The $u$ further indices
use $u+h-1$ rows with their unique consecutive colour assignment.
The required inequality is exactly
\[
 r-s^2\ge h+(u+h-1)
 \quad\Longleftrightarrow\quad B\ge s^2+h=C_h.
\]
Thus every pattern of the outside mixed difference is admissible.

The alternation of Lemma~\ref{lem:ordinary-alternation}
gives the same ordinary quotient of
dimension $p$ in every colour.  The two patterns yield the
parameters $h-2$ and $h-1$.  Their full mixed difference is the
signed count of $h$ disjoint permutations with an ordered distinct
final tuple.  By Lemma~\ref{lem:ordinary-unit}, conjugation by a $p$-cycle
and Wilson's theorem give this count as $-1$ modulo $p$,
because $h$ is even.  Therefore an
outside coordinate is nonzero.  The complete invariant
pairing detects it by a linear combination of the admissible blocks
already constructed.  The Boolean switch expansion then gives
an original graph with $U(G)\ne0$ in $\Fp$.

Apply Theorem~\ref{thm:normalized-integral-graph} to that upper graph.
\end{proof}

\begin{corollary}\label{paper:semigroup-lift}\label{stx:semigroup-lift}
Let $\mathcal K_{h,p}=\{a\ge2:p\nmid g_{h,a}\}$.  The conclusion
of Theorem~\ref{paper:mixed-lift} holds whenever the additive
semigroup generated by $\mathcal K_{h,p}$ meets
\[
 [C_h,\lfloor(p-1)/h\rfloor].
\]
The original single-multiplicity condition is the special case
$a_1=\cdots=a_b=a$.
\end{corollary}
\begin{proof}
Choose a representation of a member of the displayed interval as
a sum of elements of $\mathcal K_{h,p}$.  Its summands automatically
satisfy $a_\nu h\le hB<p$, so all conditions of the theorem hold.
\end{proof}

\begin{theorem}\label{thm:variable-offset}
Let $h\ge2$ be even, let $p$ be an odd prime and set $n=p+h-1$.
If
\begin{equation}\label{eq:intro-offset-criterion}
 p>h+1,\qquad p\nmid a_h,\qquad
 k_h\left\lfloor\frac p{k_hh}\right\rfloor\ge(h-1)^2+h,
\end{equation}
then balanced twofold holds in rank $n$ over every field of
characteristic zero and every field of characteristic $p$.
The construction gives $D_n^2\in R_n$ and an integral identity
whose scalar is prime to $p$.
\end{theorem}

\begin{proof}
Put $k=k_h$ in Theorem~\ref{thm:general-prime-offset}.
Lemma~\ref{lem:aux-det-power-coefficient} makes its lower coefficient
nonzero modulo $p$. The normalized identity of
Theorem~\ref{thm:normalized-integral-graph} gives the asserted integral
identity and both field conclusions.
\end{proof}

\section{Prime offsets and the density of twofold ranks}
\label{sec:arithmetic}

For a fixed even rank $n$, a prime $p$ just below $n$ determines
the even offset $h=n-p+1$. The two obstructions in
Theorem~\ref{thm:variable-offset} enter different counts. The capacity
inequality is automatic for $p\ge\max\{11,h^3\}$. Among primes of
size $X$, at most $\log|a_h|/\log(X/2)$ primes in $[X/2,2X]$
can divide the fixed nonzero coefficient $a_h$. Varying $p$ through
a short interval gives several chances to certify the same $n$.

\begin{lemma}\label{lem:offset-numerics}
Let $h\ge2$ be even, put $k_h=\max\{2,h/2\}$, and take
$k\in\{2,k_h\}$. If $p$ is a prime with
$p\ge\max\{11,h^3\}$, then
\[
 p>h+1,\qquad
 k\left\lfloor\frac{p}{kh}\right\rfloor
                              \ge(h-1)^2+h.
\]
\end{lemma}

\begin{proof}
For $h=2$, the second expression is $2\lfloor p/4\rfloor$, which
is at least $4$ when $p\ge11$, while the required lower bound is $3$.
For $h\ge4$ we have $k_h=h/2$, and therefore
\[
 k_h\left\lfloor\frac{p}{k_hh}\right\rfloor
       \ge\frac ph-k_h
       \ge h^2-\frac h2
       \ge h^2-h+1=(h-1)^2+h.
\]
For $k=2$ and $h\ge4$, similarly
\[
 2\left\lfloor\frac p{2h}\right\rfloor
 \ge \frac ph-2\ge h^2-2\ge h^2-h+1.
\]
The bound $p>h+1$ holds in all cases.
\end{proof}

\begin{corollary}\label{thm:fixed-offset}
For every fixed positive odd integer $d$, every sufficiently large
prime $p$ gives a balanced twofold arrangement in rank $p+d$ for
every input over every field of characteristic zero or characteristic
$p$.
\end{corollary}

\begin{proof}
Given a positive odd integer $d$, set $h=d+1$.  This is a fixed even
integer.  Since $a_h$ is nonzero, only finitely many primes divide it.
Every sufficiently large prime consequently satisfies $p\nmid a_h$
as well as the numerical hypotheses of
Lemma~\ref{lem:offset-numerics}.  Theorem~\ref{thm:variable-offset}
then applies in rank $p+h-1=p+d$.
\end{proof}

\subsection{An explicit threshold for every prime}
\label{expl:subsection}

Allowing the auxiliary multiplicity to depend on the prime removes
the divisibility condition on the fixed integer $a_h$.  Put
\begin{equation}\label{expl:constants}
 d_h=\operatorname{rank}_{\mathbb Z}W_{h,\mathbb Z}
       =\prod_{i=1}^{h-1}\binom hi,
 \qquad C_h=(h-1)^2+h,
 \qquad M_h=\max\{2C_h-2,d_h,2\}.
\end{equation}

\begin{theorem}\label{expl:threshold}
Let $h\ge2$ be even.  Every prime $p$ satisfying
\begin{equation}\label{expl:prime-bound}
                   \left\lfloor\frac ph\right\rfloor\ge M_h
\end{equation}
satisfies $D_{p+h-1}^2\in R_{p+h-1}$.  Thus every list of
$p+h-1$ labelled bases in dimension $p+h-1$, over every field of
characteristic zero or characteristic $p$, has a balanced twofold arrangement.
Equivalently, the conclusion holds for every prime $p\ge hM_h$.
\end{theorem}

The auxiliary multiplicity in this theorem can always be chosen
between $2$ and $d_h$.  The proof uses invertibility of the integral
transfer, followed by a trace argument in characteristic $p$.

\begin{lemma}\label{expl:transfer-invertible}
If $p>h$ is prime, the reduction of $T_h$ is invertible on
$W_{h,\mathbb Z}\otimes\mathbb F_p$.
\end{lemma}

\begin{proof}
The factorization \eqref{eq:aux-transfer-factorization} is integral.
On two adjacent exterior factors of degrees $a,a-1$, the rational
eigenvalues of $X^{(a)}$ are
\[
             (-1)^j(j+1),\qquad
             0\le j\le\min(a-1,h-a).
\]
This is the calculation preceding
\eqref{eq:aux-divided-exchange}.  Every eigenvalue is a nonzero
integer of absolute value at most $h$.  Tensoring with the other
exterior factors only changes their multiplicities.  Therefore the
integer determinant of each $X_i$ is a product of powers of these
integers, and is a unit modulo $p$.  Each $X_i$, and hence their
product $T_h$, is invertible modulo $p$.
This determinant calculation uses the rational decomposition only
over $\mathbb Q$; it requires no decomposition of the integral
lattice after reduction.
\end{proof}

\begin{lemma}\label{expl:short-trace}
Let $A$ be a $d$ by $d$ matrix over a commutative ring $R$, and write
\[
 \det(tI-A)=t^d+c_1t^{d-1}+\cdots+c_d.
\]
Then
\begin{equation}\label{paper:trace-unit-identity}
 -d\,c_d
   =\operatorname{tr}(A^d)+c_1\operatorname{tr}(A^{d-1})
      +\cdots+c_{d-1}\operatorname{tr}(A).
\end{equation}
If $d$ and $\det A$ are units, the first $d$ positive traces generate
the unit ideal.  In particular, if $A$ is invertible over a field
whose characteristic does not divide $d$, then
$\operatorname{tr}(A^j)\ne0$ for at least one $1\le j\le d$.
\end{lemma}
\begin{proof}
Taking the trace of the Cayley--Hamilton identity gives
\eqref{paper:trace-unit-identity}.  Its left side is a unit under
the stated hypotheses, since $c_d=(-1)^d\det A$.
\end{proof}

\begin{proof}[Proof of Theorem~\ref{expl:threshold}]
Set $q=\lfloor p/h\rfloor$.  The hypothesis gives $q\ge d_h$ and
$q\ge2$, so
\[
                     d_h<p,\qquad p>h+1.
\]
By Lemma~\ref{expl:transfer-invertible}, the endomorphism
$A=T_h^h$ of $W_{h,\mathbb Z}\otimes\mathbb F_p$ is invertible.
Lemma~\ref{expl:short-trace} supplies an integer $j$ with
$1\le j\le d_h$ and
\[
                         \operatorname{tr}(T_h^{hj})\ne0
                                      \quad\text{in }\mathbb F_p.
\]
The cyclic trace identity \eqref{eq:aux-cyclic-trace} and
Lemma~\ref{lem:aux-det-power-coefficient} give a nonzero balanced
coefficient of $\det(Z)^h$ for a $jh\times jh$ matrix $Z$.

If $j\ge2$, take $k=j$.  If $j=1$, take two disjoint copies of
the auxiliary graph and put $k=2$.  The signed contraction of this
disjoint union is the square of the original nonzero contraction.
It gives a nonzero balanced coefficient for a $2h\times2h$ matrix:
group together the two rows corresponding to each original row
group.  Every column then selects exactly one row from each group,
and every row still has degree $h$.  Equivalently, setting the
off-diagonal blocks of the generic matrix to zero factors its
determinant, so the coefficient of the union monomial is the square
of the original coefficient, up to the fixed sign of a row
reordering.  In both cases we obtain the lower coefficient required
by \eqref{mod:lower-coefficient}, with
\begin{equation}\label{expl:chosen-multiplicity}
                         2\le k\le d_h\le q.
\end{equation}
Here $d_h\ge2$, including $d_2=2$.

Since $h,k\ge2$ and $p$ is prime, \eqref{expl:chosen-multiplicity}
also implies $kh<p$: it gives $kh\le p$, and equality would make
$p$ composite.  Moreover
\[
       \left\lfloor\frac{p}{kh}\right\rfloor
                      =\left\lfloor\frac qk\right\rfloor.
\]
If $k\ge C_h$, then $q\ge k$ gives
$k\lfloor q/k\rfloor\ge k\ge C_h$.  If $k<C_h$, the integer
remainder on division of $q$ by $k$ is at most $k-1$, and hence
\[
 k\left\lfloor\frac qk\right\rfloor
       \ge q-k+1
       \ge (2C_h-2)-(C_h-1)+1=C_h.
\]
Thus every hypothesis of Theorem~\ref{thm:general-prime-offset}
holds for this choice of $k$, proving the twofold identity and its
arrangement consequence.
\end{proof}

\subsection{Primes in almost all short intervals}

We use the following consequence of Jia's main theorem.

\begin{theorem}[Jia~\cite{Jia}]\label{thm:jia}
For every $\theta>1/20$ and every $A>0$, there are constants
$C_{\theta,A}$ and $Y_{\theta,A}$ such that, for $Y\ge Y_{\theta,A}$,
\[
 \#\{u\in(Y,2Y)\cap\Z:
          (u,u+u^\theta)\text{ contains no prime}\}
       \le C_{\theta,A}\frac{Y}{(\log Y)^A}.
\]
\end{theorem}

Jia proves more: for sufficiently small fixed $\epsilon>0$ and
arbitrarily large fixed $B$, all but $O_{\epsilon,B}(Y/(\log Y)^B)$
integers $u\in(Y,2Y)$ have at least
$0.005u^{1/20+\epsilon}/\log u$ primes in the corresponding interval.
Choosing $0<\epsilon<\theta-1/20$ and $B\ge A$ gives the stated
form, since this lower bound exceeds one for sufficiently large $Y$.

Fix once and for all
\begin{equation}\label{eq:prime-theta}
                  \frac1{20}<\theta<\frac15.
\end{equation}
For a large real number $X$, put
\begin{equation}\label{eq:offset-window}
                  H=\lfloor X^{1/5}\rfloor.
\end{equation}
If $n\in[X,2X]\cap\Z$, then $u=n-H$ is an integer in
$[X/2,2X]$ for sufficiently large $X$.  Applying
Theorem~\ref{thm:jia} on the two intervals $(X/2,X)$ and $(X,2X)$
shows that, outside a set of $O_A(X/(\log X)^A)$ values of $n$,
there is a prime $p$ with
\begin{equation}\label{eq:prime-window}
               n-H<p<n-H+(n-H)^\theta<n.
\end{equation}
The last inequality follows from \eqref{eq:prime-theta}, uniformly
for $n\in[X,2X]$.  Endpoints of the two intervals contribute at most
three further integers.

For an even $n$ satisfying \eqref{eq:prime-window}, the prime $p$ is
odd once $X$ is large.  Hence
\begin{equation}\label{eq:offset-from-prime}
                 h=n-p+1\quad\text{is even},\qquad 2\le h\le H.
\end{equation}
Moreover $p>X-H$ and $h^3\le H^3\le X^{3/5}$, so
Lemma~\ref{lem:offset-numerics} applies uniformly to every such pair.

\subsection{Prime divisors of the auxiliary integers}

The remaining condition is $p\nmid a_h$.  Its failures can be
counted before choosing any input bases.

\begin{lemma}\label{lem:bad-prime-count}
With $H$ as in \eqref{eq:offset-window}, the number of pairs $(h,p)$
such that $2\le h\le H$ is even, $p\in[X/2,2X]$ is prime, and
$p\mid a_h$ is $O(X^{4/5})$.
\end{lemma}

\begin{proof}
Let $r_h(X)$ be the number of distinct prime divisors of $a_h$ in
$[X/2,2X]$.  The product of these distinct primes divides $|a_h|$,
so
\[
 r_h(X)\log(X/2)\le\log|a_h|
       \le hk_h\log(h!)\le h^3\log h.
\]
This also holds when $|a_h|=1$, in which case $r_h(X)=0$.
Consequently
\begin{equation}\label{eq:bad-prime-count}
 \sum_{\substack{2\le h\le H\\ h\ \mathrm{even}}}r_h(X)
   \le\frac{1}{\log(X/2)}\sum_{h=2}^{H}h^3\log h
   \ll\frac{H^4\log H}{\log X}
   \ll X^{4/5}.
\end{equation}
\end{proof}

\begin{theorem}\label{thm:logarithmic-density}
There is a fixed set $\mathcal E$ of even ranks, supplied by the
prime-offset graph construction, such that $D_n^2\in R_n$ for every
$n\in\mathcal E$ and
\[
\#\bigl(([X,2X]\cap2\Z)\setminus\mathcal E\bigr)
       =O_A\left(\frac{X}{(\log X)^A}\right)
       \qquad(A>0).
\]
\end{theorem}

\begin{proof}[Proof of Theorem~\ref{thm:logarithmic-density}]
Let $\mathcal E$ be the set of even positive integers $n$ for which
there are an even $h\ge2$ and an odd prime $p$ satisfying
$n=p+h-1$ and all conditions in
\eqref{eq:intro-offset-criterion}.  Theorem~\ref{thm:variable-offset}
gives $D_n^2\in R_n$ in every rank $n\in\mathcal E$.

Fix $A>0$ and take $X$ sufficiently large.  Outside the exceptional
set for \eqref{eq:prime-window}, every even $n\in[X,2X]$ has a pair
$(h,p)$ as in \eqref{eq:offset-from-prime}, and the numerical
conditions hold.  If such a rank is absent from $\mathcal E$, this
pair must satisfy $p\mid a_h$.  Each pair determines exactly one
rank $n=p+h-1$, so Lemma~\ref{lem:bad-prime-count} bounds the number
of these further exceptional ranks by $O(X^{4/5})$.  Therefore
\[
 \#\bigl(([X,2X]\cap2\Z)\setminus\mathcal E\bigr)
   \ll_A\frac{X}{(\log X)^A}+X^{4/5}
   \ll_A\frac{X}{(\log X)^A}.
\]
The set $\mathcal E$ is fixed independently of $X$ and $A$.
Its definition is also independent of the input bases, so the
arrangement conclusion is uniform over all inputs in each covered
rank and over all fields of characteristic zero.
\end{proof}

\begin{corollary}\label{cor:relative-density}
The set $\mathcal E$ has relative natural density one among the even
positive integers.  The set of all positive ranks admitting a
uniform balanced twofold arrangement theorem has lower natural
density at least $1/2$.
\end{corollary}

\begin{proof}
Sum the estimate of Theorem~\ref{thm:logarithmic-density} over dyadic
intervals between $\sqrt T$ and $T$, and bound the remaining ranks
by $\sqrt T$.  For every fixed $A>0$ this gives
\[
 \#\bigl(([1,T]\cap2\Z)\setminus\mathcal E\bigr)
                  \ll_A\frac{T}{(\log T)^A}+\sqrt T=o(T).
\]
There are $T/2+O(1)$ even positive integers at most $T$, which proves
both assertions.
\end{proof}

\subsection{Twofold auxiliary graphs and their heights}
\label{sec:power-saving-even-ranks}

We use the preceding density theorem in the auxiliary dimension as well
as in the dimension of the final arrangement.  This provides coefficients
of smaller height and improves the estimate for the exceptional ranks.

Let $\mathcal S$ be the set of even positive integers $h$ for which there
is a simple $h$-regular bipartite graph with $2h$ vertices on each side,
having the basis-copy condition of Proposition~\ref{mod:graph-identity},
whose signed factorization count is nonzero.  Thus the $2h$ vertices on
the basis side form $h$ labelled pairs, and every vertex on the other
side is adjacent to exactly one vertex of each pair.  The construction above gives such graphs.  Consequently,
for every fixed $A>0$,
\begin{equation}\label{eq:aux-twofold-density}
 \#\{2\le h\le H:h\in2\mathbb Z,\ h\notin\mathcal S\}
       \ll_A \frac{H}{(\log H)^A}.
\end{equation}
Here and below finitely many small values can be absorbed into the
implicit constants.  The estimate follows from the preceding dyadic estimate by summing dyadic intervals.

For each $h\in\mathcal S$ choose one such graph $G_h$ and put
$b_h=A(G_h)$.  No choice depends on the input bases.  The colours on the
edges incident to the $2h$ vertices on the first side determine the
entire colouring, so
\begin{equation}\label{eq:aux-twofold-height}
 0<|b_h|\le (h!)^{2h},\qquad
 \log|b_h|\le 2h^2\log h.
\end{equation}
After transposition, the graph is precisely a lower balanced monomial
of the form~\eqref{mod:lower-coefficient}, with $k=2$.  Indeed its rows
form $h$ groups of two, each column meets every group once, and all row
and column degrees equal $h$.  Formula~\eqref{mod:matching-coefficient}
identifies its coefficient in the appropriate determinant power with
$b_h$, up to the fixed sign of a row or column ordering.

\subsection{Counting all possible primes}

A missing rank with $\gg H/\log X$ nearby primes at available offsets
accounts for that many failed pairs $(h,p)$.
A fixed pair determines only one rank, $p+h-1$. Thus the total number
of pairs with $p\mid b_h$ bounds the number of missing ranks after
division by the number of candidates per rank
(Figure~\ref{fig:divisor-incidences}).

\begin{lemma}\label{lem:coefficient-divisor-transfer}
Let $\mathcal S_0$ be a set of even auxiliary ranks and suppose that for
each $h\in\mathcal S_0$ there is a nonzero integer balanced coefficient
$b_h$ satisfying
\[
 \log|b_h|\le C h^a(\log(2h))^\beta,
 \qquad a>0,\quad\beta\ge0.
\]
Suppose that a prime-offset construction places $p+h-1$ in a set of
covered even ranks $\mathcal T$ whenever
\[
 h\in\mathcal S_0,\qquad p\nmid b_h,\qquad p\ge C_0h^\gamma,
\]
where $p$ is an odd prime and the constants are fixed.  Let $H$ be an
integer such that $H=o(X)$ and $C_0H^\gamma\le X/2$, and set
\[
 B(H)=\#\{2\le h\le H:h\in2\mathbb Z,\ h\notin\mathcal S_0\}.
\]
For fixed $c>0$, let $P(X,H)$ count the even $n\in[X,2X]$ for which
$(n-H,n)$ contains fewer than $cH/\log X$ primes.  If
\[
 B(H)\le\frac{cH}{2\log X},
\]
then
\begin{equation}\label{eq:coefficient-divisor-transfer}
 \#\bigl(([X,2X]\cap2\mathbb Z)\setminus\mathcal T\bigr)
 \ll P(X,H)+H^a(\log(2H))^\beta.
\end{equation}
Without the displayed restriction on $B(H)$, one still has
\begin{equation}\label{eq:coefficient-divisor-transfer-general}
 \#\bigl(([X,2X]\cap2\mathbb Z)\setminus\mathcal T\bigr)
 \ll P(X,H)+\frac{XB(H)}H+H^a(\log(2H))^\beta.
\end{equation}
The implicit constants may depend on the fixed parameters in the
hypotheses.
\end{lemma}

\begin{proof}
Consider a missing rank $n$ outside the set counted by $P(X,H)$.  Every
prime $p\in(n-H,n)$ gives an even integer $h=n-p+1$ with $2\le h\le H$.
For sufficiently large $X$ one has $p\ge X/2\ge C_0h^\gamma$.
At most $B(H)$ of these candidates have $h\notin\mathcal S_0$.
Under the additional restriction on $B(H)$, at least
$cH/(2\log X)$ candidates therefore have $h\in\mathcal S_0$ and
$p\mid b_h$.

For fixed $h$, the product of the distinct prime divisors of $b_h$ in
$[X/2,2X]$ divides $|b_h|$.  Hence their number is at most
$\log|b_h|/\log(X/2)$.  Summing gives
\[
 \sum_{\substack{h\le H\\h\in\mathcal S_0}}
    \#\{p\in[X/2,2X]:p\text{ prime},\ p\mid b_h\}
 \ll \frac{H^{a+1}(\log(2H))^\beta}{\log X}.
\]
Each pair $(h,p)$ determines exactly one rank $n=p+h-1$.  Dividing by
the number of candidates used by each missing rank proves
\eqref{eq:coefficient-divisor-transfer}.

For the last assertion, count pairs with $h\notin\mathcal S_0$ as well.
The elementary estimate $\pi(2X)\ll X/\log X$ bounds their total by
$O(XB(H)/\log X)$.  Every missing rank outside $P(X,H)$ uses at least
$cH/\log X$ pairs of one of these two kinds.  Division proves
\eqref{eq:coefficient-divisor-transfer-general}.
\end{proof}

\begin{figure}[bp]
\centering
\begin{minipage}[c]{.48\textwidth}
\centering
\begin{tikzpicture}[x=.65cm,y=.58cm,font=\small]
 \fill[figBlue!8] (3,0) rectangle (4,-5);
 \fill[figInk!9] (0,-2) rectangle (6,-3);
 \draw[step=1,figInk!22,very thin] (0,0) grid (6,-5);
 \draw[figInk,thin] (0,0) rectangle (6,-5);
 \foreach \x/\lab in {0/1,1/2,2/3,3/4,4/5,5/6}
   \node at (\x+.5,.43) {$p_{\lab}$};
 \foreach \y/\lab in {0/1,1/2,2/3,3/4,4/5}
   \node[anchor=east] at (-.14,-\y-.5) {$h_{\lab}$};
 \foreach \x/\y in {0/0,4/0,1/1,3/1,3/3,5/3,2/4}
   \draw[figRust,semithick]
        (\x+.34,-\y-.34)--(\x+.66,-\y-.66)
        (\x+.34,-\y-.66)--(\x+.66,-\y-.34);
 \node[text=figInk!70,font=\footnotesize] at (3,-2.5)
          {$h_3\notin\mathcal S$};
 \draw[figBlue,semithick] (3,0) rectangle (4,-5);
 \node[anchor=north,font=\footnotesize,align=center]
       at (3,-5.4)
       {Each marked pair has \(p\mid b_h\).\\
        Its ambient rank is \(n=p+h-1\).};
\end{tikzpicture}
\end{minipage}\hfill
\begin{minipage}[c]{.48\textwidth}
\centering
\begin{tikzpicture}[x=.91cm,y=.91cm,font=\small,>=Stealth]
 \draw[->,figInk] (0,0)--(4.9,0);
 \draw[->,figInk] (0,0)--(0,4.55);
 \draw[figInk!40,densely dotted] (4.4,0)--(4.4,4.15);
 \draw[figInk!40,densely dotted] (0,2.6667)--(4.4,2.6667);
 \draw[figBlue,line width=1pt] (0,4)--(4.4,2.6667);
 \draw[figRust,line width=1pt] (0,0)--(4.4,2.6667);
 \fill[figInk] (4.4,2.6667) circle[radius=2.7pt];
 \node[anchor=east] at (-.12,4) {$1$};
 \node[anchor=east] at (-.12,2.6667) {$2/3$};
 \node[anchor=north] at (0,-.12) {$0$};
 \node[anchor=north] at (4.4,-.12) {$1/3$};
 \node[figBlue,fill=white,inner sep=1pt] at (1.7,3.68) {$1-\theta$};
 \node[figRust,fill=white,inner sep=1pt] at (2.7,1.35) {$2\theta$};
 \node[anchor=south,font=\footnotesize] at (2.15,4.5)
              {Exceptional-rank exponent};
 \node[anchor=north,font=\footnotesize] at (2.2,-.65)
              {$H=X^\theta,\quad 0<\theta\le1/3$};
\end{tikzpicture}
\end{minipage}
\medskip
\[
 \sum_{\substack{h\le H\\h\in\mathcal S}}
       \#\{p\asymp X:p\mid b_h\}
       \ll\frac{H^3\log(2H)}{\log X}.
\]
\caption{The divisor count controls both ranks and characteristics.
The grid depicts incidences schematically, with one fixed prime
highlighted. A missing rank with sufficiently many nearby primes
accounts for \(\gg H/\log X\) marked pairs; a prime losing \(u\)
eligible offsets accounts for \(u\) such pairs. Under the
RH mean-square estimate, the two contributions to the
exceptional-rank bound have exponents \(1-\theta\) and \(2\theta\),
up to logarithms. They meet at the largest window permitted by the
algebraic capacity inequality. The plotted optimum is the best
exponent furnished by these two upper-bound estimates.}
\label{fig:divisor-incidences}
\end{figure}

\section{Short prime intervals and the exceptional ranks}
\label{sec:rota-prime-progressions}

We retain the same fixed set $\mathcal S$ and the same integral
coefficients $b_h$ from Section~\ref{sec:power-saving-even-ranks}.
In this section the Riemann hypothesis (RH) for the Riemann zeta
function is the analytic hypothesis in the unweighted estimates.
The progression estimates use the generalized Riemann hypothesis
(GRH) for Dirichlet $L$-functions, for all moduli and characters.
Alp\"oge announced formal proofs of both statements in November 2026
\cite{Alpoge}. Rubinstein records independent checks and the precise
Dirichlet theorem statements \cite{Rubinstein}. We indicate RH or
Dirichlet GRH at each use so that the analytic input to each estimate
is explicit.

For $X$ sufficiently large put
\[
 H=\left\lfloor\frac{X^{1/3}}4\right\rfloor,\qquad
 B(Y)=\#\{2\le h\le Y:h\in2\Z,\ h\notin\mathcal S\}.
\]
For even $n\in[X,2X]$, define the set of retained prime characteristics
\begin{equation}\label{eq:retained-prime-characteristics}
 \mathcal P_X(n)=\{p\text{ prime}:n-H<p<n,\quad
             n-p+1\in\mathcal S,\quad p\nmid b_{n-p+1}\}.
\end{equation}
This set depends only on the rank and on the fixed coefficient choices.
Every retained prime satisfies, with $h=n-p+1$,
\[
 2\le h\le H,\quad h\in2\Z,\quad
 p>X-H\ge X/2\ge H^3\ge h^3,\quad p\ge11.
\]
By Theorem~\ref{thm:general-prime-offset} with $k=2$, each
retained $p$ gives a normalized twofold graph coefficient that is a
unit modulo $p$. Its integral identity works in characteristic $p$
and in characteristic zero, so $n\in\mathcal S$.

\begin{theorem}\label{thm:rota-logarithmic-exception}
Assume RH. For every fixed $0<\epsilon<1$, outside a set of
\[
                       O_\epsilon(X^{2/3}\log^2X)
\]
even ranks in $[X,2X]$, one has
\begin{equation}\label{eq:near-full-retained-primes}
 (1-\epsilon)\frac{H}{\log n}
 \le |\mathcal P_X(n)|
 \le(1+\epsilon)\frac{H}{\log n}.
\end{equation}
In particular,
\begin{equation}\label{eq:strong-auxiliary-density}
                         B(Y)\ll Y^{2/3}\log^2(2Y).
\end{equation}
Thus $D_n^2\in R_n$ and the characteristic-zero balanced twofold
conclusion hold outside $O(X^{2/3}\log^2X)$ even ranks in $[X,2X]$.
\end{theorem}

\begin{theorem}\label{thm:rota-characteristic-progressions}\label{dens:progressions-log-two}
Assume GRH for Dirichlet $L$-functions. Fix $0<\epsilon<1$ and $0\le\kappa<1/6$.
Uniformly for every integer $q\le X^\kappa$ and every reduced residue
$a\pmod q$, all but
\begin{equation}\label{eq:prescribed-progression-exceptions}
                  O_{\epsilon,\kappa}(X^{2/3+2\kappa}\log^2X)
\end{equation}
even ranks $n\in[X,2X]$ satisfy
\begin{equation}\label{eq:near-full-progression-primes}
 (1-\epsilon)\frac{H}{\varphi(q)\log n}
 \le\#\{p\in\mathcal P_X(n):p\equiv a\pmod q\}
 \le(1+\epsilon)\frac{H}{\varphi(q)\log n}.
\end{equation}
The exceptional set in this assertion may depend on $(q,a)$.
For every fixed $q$, one exceptional set of
$O_{\epsilon,q}(X^{2/3}\log^2X)$ ranks works for all its reduced
residue classes.

More generally, if
\begin{equation}\label{eq:simultaneous-modulus-condition}
              1\le Q\le c_\epsilon\frac{X^{1/9}}{\log^3X}
\end{equation}
for a sufficiently small fixed $c_\epsilon>0$, one exceptional set
of size
\begin{equation}\label{eq:all-progressions-exceptions}
                   O_\epsilon(X^{2/3}Q^3\log^2X)
\end{equation}
works simultaneously for every $q\le Q$ and every reduced $a\pmod q$.
In particular every fixed $\kappa<1/9$ permits $Q\le X^\kappa$.

For every fixed $\delta>0$, the individual-class statement has
$O_{\epsilon,\delta}(X/\log^{2\delta}X)$ exceptions uniformly for
\[
                  q\le\frac{X^{1/6}}{\log^{1+\delta}X}.
\]
The simultaneous statement holds with
\begin{equation}\label{eq:simultaneous-log-endpoint}
 Q=\left\lfloor\frac{X^{1/9}}{\log^{3+\delta}X}\right\rfloor,
 \qquad O_{\epsilon,\delta}\!\left(
                \frac{X}{\log^{7+3\delta}X}\right)
 \quad\text{exceptions}.
\end{equation}
Every field conclusion above holds for the same original rank and
for all input basis lists; the prime lists for different progressions
may overlap.
\end{theorem}

\subsection{A uniform mean-square estimate}

The logarithmic factor in the progression theorem comes from the
spacing of zero ordinates. On the critical line, Gaussian smoothing
bounds the zero-frequency Gram matrix by its unit-strip row sums.
The same argument applies to every Dirichlet character.

\begin{lemma}[A uniform mean-square estimate on the critical line]
\label{dens:dirichlet-log-two}
Assuming GRH for Dirichlet $L$-functions, for every Dirichlet character $\chi$ modulo $q$, every $X\ge2$, and
$2\le H\le X$, one has
\begin{equation}\label{dens:dirichlet-log-two-estimate}
 \int_X^{2X}\left|\psi(x+H,\chi)-\psi(x,\chi)-\delta_\chi H\right|^2dx
 \ll XH\log^2(2qX)+X\log^4(2qX).
\end{equation}
The implied constant is absolute. In particular the last term is
absorbed whenever $H\ge\log^2(2qX)$.
\end{lemma}

\begin{proof}
We first record an elementary bound for an exponential sum. Suppose a
finite multiset of real frequencies $\Gamma$ has at most $M$ elements,
counted with multiplicity, in every interval of length one. For every
fixed bounded interval $I$ and all complex numbers $a_\gamma$,
\begin{equation}\label{dens:gaussian-frequency-bound}
 \int_I\left|\sum_{\gamma\in\Gamma}a_\gamma e^{i\gamma u}\right|^2du
 \ll_I M\sum_{\gamma\in\Gamma}|a_\gamma|^2.
\end{equation}
Indeed, translate $I$ into a fixed interval centred at zero and majorize
its indicator by a constant times $e^{-u^2}$. Fourier transformation of
the Gaussian bounds the integral by a constant times
\[
 \sum_{\gamma,\gamma'}a_\gamma\overline{a_{\gamma'}}
             e^{-(\gamma-\gamma')^2/4}.
\]
Each absolute row sum of this matrix is $O(M)$: divide the frequencies
into unit intervals about $\gamma$ and sum the resulting Gaussian tail.
The inequality $2|ab|\le|a|^2+|b|^2$ proves
\eqref{dens:gaussian-frequency-bound}. Multiplicities cause no change.

Write the nontrivial zeros as $\rho=1/2+i\gamma$. The standard uniform
unit-strip bound and truncated explicit formula are respectively
\cite[Lemmas 2 and 5]{BhowmikProgressions}. The first says that the
zeros with $|\gamma|\le X$ have at most $C\log(2qX)$ ordinates in every
unit interval. Put $L=\log(2qX)$. With the same truncation $T=X$ at both
endpoints, the second gives, uniformly for $x\in[X,2X]$,
\begin{equation}\label{dens:truncated-zero-increment}
 \psi(x+H,\chi)-\psi(x,\chi)-\delta_\chi H
 =-\sum_{|\gamma|\le X}\frac{(x+H)^\rho-x^\rho}{\rho}
      +O(L^2).
\end{equation}
The constant term in the explicit formula cancels. The formula includes
imprimitive characters, with their omitted Euler factors accounted for
in its stated error. Endpoints at prime powers do not affect the
integral.

Set $Y=X/H\ge1$. For the zeros with $|\gamma|\le Y$, write the increment
as an integral. Cauchy--Schwarz and then Fubini give
\begin{align*}
 &\int_X^{2X}\left|
       \int_x^{x+H}\sum_{|\gamma|\le Y}t^{-1/2+i\gamma}\,dt
                       \right|^2dx\\
 &\qquad\le H^2\int_X^{3X}
         \left|\sum_{|\gamma|\le Y}t^{-1/2+i\gamma}\right|^2dt
 \ll H^2 Y L^2=XH L^2.
\end{align*}
For the last inequality set $t=Xe^u$; the factor $t^{-1}$ cancels
$dt=t\,du$. Apply \eqref{dens:gaussian-frequency-bound} and the zero
count $\#\{|\gamma|\le Y\}\ll YL$.

For a remaining band $U<|\gamma|\le2U$, restricted also to
$|\gamma|\le X$, put
\[
 Z_U(t)=\sum_{U<|\gamma|\le2U}\frac{t^{1/2+i\gamma}}{1/2+i\gamma}.
\]
The same change of variables and
\eqref{dens:gaussian-frequency-bound} show that
\[
 \int_X^{3X}|Z_U(t)|^2dt
 \ll X^2 L\sum_{U<|\gamma|\le2U}\frac1{1/4+\gamma^2}
 \ll \frac{X^2L^2}{U}.
\]
Consequently the $L^2([X,2X])$ norm of
$Z_U(x+H)-Z_U(x)$ is $O(XL/\sqrt U)$. Partition
$Y<|\gamma|\le X$ into the bands $U=2^jY$ and use the triangle
inequality in $L^2$. The geometric sum gives a norm
$O(XL/\sqrt Y)=O(\sqrt{XH}\,L)$. Its square is $O(XHL^2)$.
Finally the error in \eqref{dens:truncated-zero-increment} contributes
$O(XL^4)$. Combining the low and high bands proves the estimate.
\end{proof}

For $H=\lfloor X^{1/3}/4\rfloor$ and $q\le X^{1/6}$, the remainder
in Lemma~\ref{dens:dirichlet-log-two} is absorbed. Thus
\begin{equation}\label{eq:selberg-dirichlet-log-two}
 \int_X^{2X}|\psi(x+H,\chi)-\psi(x,\chi)-\delta_\chi H|^2\,dx
 \ll XH\log^2(2qX).
\end{equation}
For $q=1$ this is
\begin{equation}\label{eq:selberg-zeta-log-two}
 \int_X^{2X}|\psi(x+H)-\psi(x)-H|^2\,dx\ll XH\log^2X.
\end{equation}
For $F=\varphi(q)$, character orthogonality gives the full identity
\begin{align}
 &\sum_{(a,q)=1}\int_X^{2X}
 \left|\psi(x+H;q,a)-\psi(x;q,a)-\frac HF\right|^2dx\notag\\
 &\quad=\frac1F\sum_{\chi\bmod q}\int_X^{2X}
 |\psi(x+H,\chi)-\psi(x,\chi)-\delta_\chi H|^2dx
 \ll XH\log^2(2qX).
 \label{eq:progression-orthogonality}
\end{align}
Thus the estimate controls all reduced classes at a fixed modulus
without adding a factor $F$.

For $q\le X^{1/6}$, prime powers with exponent at least two contribute
$O(\log^2X)$ in every interval of length $H$ near $X$.  Indeed there
are a bounded number of powers of each fixed exponent, and at most
$O(\log X)$ exponents.  This is negligible compared with $H/F$.
Also $\log p=\log n+O(H/X)$ uniformly for $p\in(n-H,n)$.
Consequently, if the unweighted prime count in a reduced class differs
from $H/(F\log n)$ by a fixed fraction of its main term, the
corresponding $\psi$ increment differs from $H/F$ by a comparable
fraction.  Moving the left endpoint by at most $1/4$ changes the
increment by $O(\log X)$.  A fixed fraction of this deficit or excess
therefore persists on an interval of length $1/2$.  Such intervals
are disjoint for distinct even $n$.

Applying the displayed integrals on two dyadic intervals, with threshold
proportional to $\epsilon H/F$, proves that the sum over reduced classes
of the numbers of exceptional ranks is
\begin{equation}\label{eq:all-class-prime-deficits}
                  \ll_\epsilon\frac{F^2X}{H}\log^2(2qX).
\end{equation}
For $q=1$, this becomes
$O_\epsilon((X/H)\log^2X)$.

The uniform explicit formula in \cite{BhowmikProgressions}, together
with its unit-strip zero count and GRH for Dirichlet $L$-functions,
also gives
\[
 \psi(2X;q,a)-\psi(X/2;q,a)
 =\frac{3X}{2F}+O(\sqrt X\log^2(2qX)).
\]
For $q\le X^{1/6}$ its error is smaller than its main term.  Removing
prime powers and using $\log p\asymp\log X$ gives
\begin{equation}\label{eq:long-progression-prime-bound}
 \#\{p\in[X/2,2X]:p\text{ prime},\ p\equiv a\pmod q\}
                         \ll\frac{X}{F\log X}.
\end{equation}

\subsection{Counting failures over all candidate primes}

The integral height bound \eqref{eq:aux-twofold-height} gives
\begin{align}
 D(X,H)&=\sum_{\substack{h\in\mathcal S\\2\le h\le H}}
       \#\{p\in[X/2,2X]:p\text{ prime},\ p\mid b_h\}\notag\\
 &\le\frac1{\log(X/2)}\sum_{h\le H}\log|b_h|
       \ll\frac{H^3\log(2H)}{\log X}.
 \label{eq:all-offset-divisor-pairs}
\end{align}
Each pair $(h,p)$ gives just one rank $n=p+h-1$; for a fixed modulus it
also gives at most one reduced residue class.  Repeated prime divisors
of different coefficients are counted as different pairs.

Consider ranks whose initial prime count is within a fraction
$\epsilon/4$ of its expected value.  If the lower bound in
\eqref{eq:near-full-progression-primes} fails, at least a constant
multiple of $\epsilon H/(F\log X)$ candidates have failed through
$h\notin\mathcal S$ or $p\mid b_h$.
For one prescribed class, the first kind contributes at most
$B(H)$ times \eqref{eq:long-progression-prime-bound} pairs.
The second kind satisfies \eqref{eq:all-offset-divisor-pairs}.
Dividing by the candidates used per deficient rank gives
\begin{equation}\label{eq:progression-general-transfer}
 E_{q,a}(X)\ll_\epsilon
 \frac{F^2X}{H}\log^2(2qX)+\frac{XB(H)}H
                         +FH^2\log(2H).
\end{equation}
An upper deviation for retained primes already implies an upper
deviation for the initial prime count, so the same bound controls both
sides of \eqref{eq:near-full-progression-primes}.

If instead
\begin{equation}\label{eq:pointwise-offset-deletion}
                    B(H)\le c\epsilon\frac{H}{F\log X}
\end{equation}
for a sufficiently small absolute $c>0$, all missing offsets can be
deleted separately at each rank.  Summing across the reduced classes
then does not multiply the divisor count by $F$.  One exceptional set
for all classes at this modulus has size
\begin{equation}\label{eq:progression-all-class-transfer}
 E_q^{\rm all}(X)\ll_\epsilon
       \frac{F^2X}{H}\log^2(2qX)+FH^2\log(2H).
\end{equation}
For $q=1$, $\log^2(2qX)\asymp\log^2X$.

\begin{proof}[Proof of Theorem~\ref{thm:rota-logarithmic-exception}]
The preceding logarithmic-density theorem
\eqref{eq:aux-twofold-density}, with any fixed exponent greater than
one, gives $B(H)=o(H/\log X)$.  This establishes
\eqref{eq:pointwise-offset-deletion} for $q=1$ before the stronger
estimate is used.  The last paragraph and the zeta mean-square estimate
give
\[
 E_1^{\rm all}(X)\ll_\epsilon
               \frac XH\log^2X+H^2\log(2H)
               \ll_\epsilon X^{2/3}\log^2X.
\]
Every other rank has retained primes and hence belongs to the same
$\mathcal S$.  Sum this bound over dyadic intervals, using for example
$\epsilon=1/2$, to obtain \eqref{eq:strong-auxiliary-density}.

\end{proof}

\begin{proof}[Proof of Theorem~\ref{thm:rota-characteristic-progressions}]
Substitute \eqref{eq:strong-auxiliary-density} into
\eqref{eq:progression-general-transfer}.  Since $H\asymp X^{1/3}$,
\begin{equation}\label{eq:progression-bootstrapped-transfer}
 E_{q,a}(X)\ll_\epsilon
     F^2X^{2/3}\log^2X+X^{8/9}\log^2X+FX^{2/3}\log X.
\end{equation}
For $1/9\le\kappa<1/6$ and $q\le X^\kappa$, this proves
\eqref{eq:prescribed-progression-exceptions}.  For $\kappa<1/9$,
the same auxiliary estimate implies
\eqref{eq:pointwise-offset-deletion}; use
\eqref{eq:progression-all-class-transfer} instead.  This also proves
the fixed-modulus simultaneous assertion.

Condition \eqref{eq:simultaneous-modulus-condition} implies
\eqref{eq:pointwise-offset-deletion} for all $q\le Q$.
Summing \eqref{eq:progression-all-class-transfer}, with
$\sum_{q\le Q}\varphi(q)^2\ll Q^3$ and
$\sum_{q\le Q}\varphi(q)\ll Q^2$, gives
\[
 \sum_{q\le Q}E_q^{\rm all}(X)
 \ll_\epsilon X^{2/3}Q^3\log^2X
                   +X^{2/3}Q^2\log X.
\]
This proves the common exceptional-set bound.
At the individual logarithmic endpoint, the three terms of
\eqref{eq:progression-bootstrapped-transfer} are bounded respectively
by
\[
 \frac{X}{\log^{2\delta}X},\qquad
 X^{8/9}\log^2X,\qquad
 \frac{X^{5/6}}{\log^{1+\delta}X}.
\]
The last two are absorbed by the first.  Substitution of the value of
$Q$ in \eqref{eq:simultaneous-log-endpoint} gives its displayed bound.
\end{proof}

For $a=1$ in a prescribed progression, every retained prime satisfies
$q\mid p-1$, so its prime field contains all $q$th roots of unity.
Thus the same basis-arrangement conclusions are compatible with the
specified cyclic character data over those prime fields.
The construction uses only Dirichlet $L$-functions.

\subsection{Two ordinary-size squares in short prime intervals}
\label{sec:short-interval-squares}
\begin{corollary}\label{cor:log-squares}
Assume RH and fix $\eta>0$. In almost every even rank $n$,
Corollary~\ref{cor:two-squares} holds with
$h\le(\log n)^{2+\eta}$ in characteristic zero and in at least one
prime characteristic. More generally the power $(\log n)^\eta$
can be replaced by any eventually nondecreasing $L(n)\to\infty$.
In particular each of the two lists omits at most
$(n-1)(\log n)^2 L(n)$ labels, and together the lists use every label
exactly twice.
\end{corollary}
\begin{proof}
On $[X,2X]$ take
$H=\lfloor(\log X)^2\min(L(X),\log X)\rfloor$.
For large $X$ the cubic capacity inequality holds. At modulus $1$,
\eqref{dens:dirichlet-log-two-estimate} uses only RH. Its second
error term is absorbed since $H/\log^2 X\to\infty$. Apply it on
the two dyadic intervals beginning at $X/2$ and $X$ to cover the
left endpoints $n-H$. In an interval of length $H\le\log^3 X$,
each exponent at least two contributes at most one prime power,
so their total weight is $O(\log^2 X)=o(H)$. Moving an endpoint
by at most $1/4$ costs $O(\log X)$. The mean-square bound thus
leaves $O(X\log^2 X/H)$ even ranks with fewer than $H/(2\log X)$
primes in $(n-H,n)$.

Let $B(H)$ count the positive even $h\le H$ outside $\mathcal S$.
Apply \eqref{eq:coefficient-divisor-transfer-general} to the pairs
$h=n-p+1$, with the height bound on $b_h$. The number of ranks
left without an eligible pair is
\[
 O\!\left(\frac{X\log^2 X}{H}+\frac{XB(H)}{H}
            +H^2\log(2H)\right)=o(X),
\]
since $B(H)=o(H)$ by \eqref{eq:aux-twofold-density}. At each
retained pair the graph has $p\nmid U$, so
Theorem~\ref{thm:prescribed-destinations} gives the two squares.
Summing the dyadic estimates proves the density assertion.
\end{proof}

The single-list conclusion has a different range. In both parities,
the same mean-square estimate and Theorem~\ref{thm:prime-defect-packing}
give an ordinary-size square with every prescribed set of
$n-O((\log n)^2 L(n))$ labels per row covered, in almost every rank.
With the priorities left free one obtains the online rule in that
theorem. Without RH, for every fixed $\epsilon>0$, Jia's
Theorem~\ref{thm:jia} gives the corresponding per-row bound
$O_\epsilon(n^{1/20+\epsilon})$ outside $O_{A,\epsilon}(X/(\log X)^A)$
ranks in $[X,2X]$, for every fixed $A>0$. To see this, take
$H=\lfloor X^{1/20+\epsilon}\rfloor$ for small $\epsilon>0$
and apply Jia with a strictly smaller exponent to $u=n-H$.
The resulting prime lies in $(n-H,n)$, so the largest prime below
$n+2$ does at least as well.

\section{Intervals of ranks in one prime characteristic}
\label{dens:characteristic-windows-section}

The same coefficient count can be read with the prime fixed and the
rank varying. This gives intervals of admissible ranks at the full
scale permitted by the algebraic construction.

For each even $h\in\mathcal S$, let $\mathscr C_h$ be a fixed finite
family of admissible balanced auxiliary coefficients, containing at least
one nonzero coefficient, and write
\[
 c_h=\gcd\{|c|:c\in\mathscr C_h\}>0,
 \qquad
 \mathcal L(H)=\sum_{\substack{h\in\mathcal S\\2\le h\le H}}\log c_h.
\]
The greatest common divisor is the positive generator of the coefficient
ideal. A prime $p$ does not divide $c_h$ if and only if at least one
coefficient in $\mathscr C_h$ remains nonzero modulo $p$.
The original prime-offset construction may use that coefficient.
One may take a single previously chosen coefficient $b_h$, or retain
the entire admissible coefficient family. In the latter case no prime is
lost merely because it divides a particular choice of $b_h$.
The graph count still gives
\begin{equation}\label{dens:content-height-budget}
 0\le\mathcal L(H)
 \le\sum_{\substack{2\le h\le H\\h\ \mathrm{even}}}2h\log(h!)
 \ll H^3\log(2H).
\end{equation}
The family here has the original lower multiplicity two. Taking all
auxiliary multiplicities changes the capacity hypothesis and is not
part of this height estimate.

\begin{lemma}[Counting the two ends of the divisibility incidences]
\label{dens:incidence-transfer}
Let $\mathcal H$ be a finite set, let $c_h$ be a positive integer for
$h\in\mathcal H$, and let $\mathcal P$ be any set of primes at least
$P>1$. Put
\[
 \mathcal D=\{(h,p)\in\mathcal H\times\mathcal P:p\mid c_h\},
 \qquad L=\sum_{h\in\mathcal H}\log c_h.
\]
Then
\begin{equation}\label{dens:incidence-budget}
 |\mathcal D|\le\frac L{\log P}.
\end{equation}
For every $u>0$, at most $L/(u\log P)$ primes are incident with at
least $u$ elements of $\mathcal H$. More generally, if a map
$\nu:\mathcal D\longrightarrow\mathcal N$ is fixed, at most
$L/(u\log P)$ elements of $\mathcal N$ have at least $u$
preimages.
\end{lemma}

\begin{proof}
For each $h$, the product of its distinct prime divisors belonging to
$\mathcal P$ divides $c_h$. If there are $d_h$ such primes, then
$d_h\log P\le\log c_h$. Sum over $h$ to obtain
\eqref{dens:incidence-budget}. Every prime of degree at least $u$
uses at least $u$ incidences. The same count applies to the fibres of
$\nu$.
\end{proof}

The map $\nu(h,p)=p+h-1$ recovers the earlier exceptional-rank count.
Counting at the prime end instead retains the whole interval of
possible offsets in one characteristic.

\begin{theorem}[The full cubic window in almost every characteristic]
\label{dens:critical-characteristic-window}
The second and third numerical estimates below use RH through
\eqref{eq:strong-auxiliary-density}.
Let $X$ be sufficiently large, and put $H=\lfloor X^{1/3}\rfloor$.
For every $u>0$, outside at most
\begin{equation}\label{dens:prime-window-general-exceptions}
                       \frac{\mathcal L(H)}{u\log X}
\end{equation}
primes $p\in[X,2X]$, all but at most $B(H)+u$ even offsets
$2\le h\le H$ have the following property: every list of $p+h-1$
labelled bases in that rank has a balanced twofold arrangement over
every field of characteristic $p$, and over every characteristic-zero
field. The same conclusion holds for invertible input frames over
every commutative local ring with residue characteristic $p$.

In particular:
\begin{enumerate}
\item for every fixed $0<\epsilon<1$, all but
$O_\epsilon(X^{2/3})$ primes have the conclusion for at least
$(1-\epsilon)\lfloor H/2\rfloor$ offsets;
\item all but $O(X^{7/9}/\log^2X)$ primes have the conclusion for all
but $O(X^{2/9}\log^2X)$ offsets;
\item for each fixed $0<\alpha<1/9$, all but
$O_\alpha(X^{2/3+\alpha})$ primes have the conclusion for all but
$O_\alpha(X^{1/3-\alpha})$ offsets.
\end{enumerate}
All exceptional prime sets depend only on the fixed coefficient
families and the displayed parameters, not on the original inputs.
\end{theorem}

\begin{proof}
For $p\in[X,2X]$ and $h\le H$, one has $p\ge h^3$, so the numerical
requirements of the prime-offset construction hold, uniformly for
large $X$. If $h\in\mathcal S$ and $p\nmid c_h$, choose an explicit
coefficient in $\mathscr C_h$ that is nonzero modulo $p$. The
construction and its normalized integral identity give the asserted
arrangements. The normalized coefficient is a unit in every local
ring of residue characteristic $p$, which also proves the local-ring
statement.

There are $B(H)$ unavailable auxiliary ranks. Lemma~\ref{dens:incidence-transfer}
shows that, apart from the primes counted in
\eqref{dens:prime-window-general-exceptions}, fewer than $u$ additional
offsets fail by divisibility. This proves the parameterized assertion.

Now $B(H)\ll H^{2/3}\log^2(2H)=o(H)$, while
$\mathcal L(H)\ll H^3\log H\ll X\log X$.
For the first assertion take $u=\epsilon\lfloor H/2\rfloor/2$ and
then take $X$ large enough that $B(H)\le u$. For the second take
$u=H^{2/3}\log^2(2H)$. The prime exception bound is then
\[
 \ll\frac{H^{7/3}}{\log X\log(2H)}
 \ll\frac{X^{7/9}}{\log^2X}.
\]
For the third take $u=X^{1/3-\alpha}$; the auxiliary omissions are
smaller because $\alpha<1/9$.
\end{proof}

\begin{remark}\label{dens:explicit-prime-exception-constant}
The first bound has an explicit leading upper constant from the
coefficient height alone. Stirling's estimate gives
\[
 \sum_{\substack{2\le h\le H\\h\ \mathrm{even}}}2h\log(h!)
       =\frac{H^3}{3}\log H+O(H^3).
\]
Thus the total number of divisibility incidences at the full window is
at most $(1/9+o(1))X$. Taking
$u=\epsilon\lfloor H/2\rfloor-B(H)>0$ shows that the number of primes
with more than an $\epsilon$ proportion of omitted offsets is at most
\[
                 \left(\frac{2}{9\epsilon}+o(1)\right)X^{2/3}.
\]
Replacing selected coefficients by their whole coefficient ideals can
only decrease this bound.
\end{remark}

\begin{corollary}[Every eligible offset in a near-cubic window]
\label{dens:all-eligible-log-window}
For every fixed $\delta>0$, put
\[
 H_\delta=\left\lfloor
          \frac{X^{1/3}}{\log^{1/3+\delta}X}\right\rfloor.
\]
Outside $O_\delta(X/\log^{1+3\delta}X)$ primes $p\in[X,2X]$, every
even $h\in\mathcal S\cap[2,H_\delta]$ gives unrestricted twofold in
rank $p+h-1$ in characteristic $p$ and characteristic zero, with the
same local-ring extension.
\end{corollary}

\begin{proof}
The number of primes incident with even one divisibility pair is at
most $\mathcal L(H_\delta)/\log X$. By
\eqref{dens:content-height-budget}, this is
$O(H_\delta^3\log(2H_\delta)/\log X)
 =O_\delta(X/\log^{1+3\delta}X)$. The capacity inequality still holds.
\end{proof}

The corollary preserves the quantifier that every eligible auxiliary rank works.
Theorem~\ref{dens:critical-characteristic-window} reaches the full
cubic window by allowing a controlled set of omitted offsets.

\begin{corollary}[Characteristic windows in every small progression]
\label{dens:progression-characteristic-windows}
Assume GRH for Dirichlet $L$-functions. Fix $0<\epsilon<1$ and $\delta>0$. Let $\mathcal Q_{X,\epsilon}$
be the set of primes in the first part of
Theorem~\ref{dens:critical-characteristic-window}, so each of them
works for at least $(1-\epsilon)\lfloor H/2\rfloor$ even offsets.
Uniformly for all
\[
 q\le \frac{X^{1/3}}{\log^{1+\delta}X},\qquad (a,q)=1,
\]
one has
\begin{equation}\label{dens:prime-aspect-progressions}
 \#\{p\in\mathcal Q_{X,\epsilon}:p\equiv a\pmod q\}
 =\frac{\operatorname{Li}(2X)-\operatorname{Li}(X)}{\varphi(q)}
       \bigl(1+O_{\epsilon,\delta}(\log^{-\delta}X)\bigr).
\end{equation}
The same set $\mathcal Q_{X,\epsilon}$ works for every modulus and
class in this assertion.

For the stronger omission bound $O(X^{2/9}\log^2X)$ in the second
part of that theorem, the same assertion holds uniformly up to
\[
                       q\le X^{2/9}\log^{1-\delta}X.
\]
For the third part, with fixed $0<\alpha<1/9$, the range is
$q\le X^{1/3-\alpha}/\log^{1+\delta}X$.
\end{corollary}

\begin{proof}
GRH for Dirichlet $L$-functions and the uniform explicit formula
imply, by partial summation,
\[
 \pi(2X;q,a)-\pi(X;q,a)
 =\frac{\operatorname{Li}(2X)-\operatorname{Li}(X)}{\varphi(q)}
       +O(\sqrt X\log^2(2qX)).
\]
The weaker logarithmic exponent displayed here suffices. If a set of
exceptional primes has size $E(X)$, deleting it changes any one of
these counts by at most $E(X)$. Relative to the main term the error is
therefore
\begin{equation}\label{dens:global-exception-progression-error}
 O\!\left(\frac{\varphi(q)\log^3X}{\sqrt X}
            +\frac{\varphi(q)E(X)\log X}{X}\right)
\end{equation}
throughout the stated polynomial modulus ranges.
Substitute respectively
\[
 E(X)\ll_\epsilon X^{2/3},\qquad
 E(X)\ll X^{7/9}/\log^2X,\qquad
 E(X)\ll_\alpha X^{2/3+\alpha}.
\]
The second term of \eqref{dens:global-exception-progression-error} is
$O(\log^{-\delta}X)$ in each stated range; the first is smaller.
No union over moduli or residue classes is needed, because the same
global exceptional prime set has been deleted throughout.
\end{proof}

\subsection{Primes that retain every eligible offset}

For a smaller power of $X$, the incidence bound gives an interval
in which every eligible offset works.

\begin{theorem}\label{thm:prime-characteristic-offset-intervals}
Fix $0<\theta<1/3$ and put $H=\lfloor X^\theta\rfloor$.
Apart from $O_\theta(X^{3\theta})$ primes $p\in[X,2X]$, every even
$h\in\mathcal S\cap[2,H]$ has the following property: every list of
$p+h-1$ labelled bases in that dimension over every field of
characteristic $p$ has a balanced twofold arrangement.

Under RH, the number of offsets omitted from each such interval is
\[
                         O(H^{2/3}\log^2(2H)).
\]
\end{theorem}

\begin{proof}
Apply Lemma~\ref{dens:incidence-transfer} with
$\mathscr C_h=\{b_h\}$ and discard every prime incident with a
divisibility pair. By \eqref{dens:content-height-budget}, their number is
\[
 \ll \frac{H^3\log(2H)}{\log X}\ll_\theta X^{3\theta}.
\]
For all remaining primes every eligible offset works, since
$H^3=o(X)$ gives the numerical hypotheses of
Theorem~\ref{thm:general-prime-offset}. The omitted auxiliary ranks are
counted by $B(H)\ll H^{2/3}\log^2(2H)$.
\end{proof}

\subsection{An interval for every sufficiently large prime}

There is also a shorter interval with no exceptional characteristics
and no restriction to $h\in\mathcal S$. It follows from the explicit
threshold using variable auxiliary multiplicity.

\begin{corollary}\label{dens:every-prime-logarithmic-window}
For every sufficiently large prime $p$, every even integer
\[
 2\le h\le
 \left\lfloor\sqrt{2\log p-\log(2\log p)}\right\rfloor
\]
gives unrestricted balanced twofold in rank $p+h-1$ over every field
of characteristic $p$ and every characteristic-zero field. The same
local-ring conclusion holds in residue characteristic $p$.
Thus every sufficiently large prime supports all even ranks in the
stated offset interval of length $(\sqrt2-o(1))\sqrt{\log p}$.
\end{corollary}

\begin{proof}
Recall
\[
 d_h=\prod_{i=1}^{h-1}\binom hi,\qquad
 C_h=(h-1)^2+h,\qquad M_h=\max\{2C_h-2,d_h,2\}.
\]
For even $h\ge4$, the factors at $i=1,2,h-1$ show that
$d_h\ge h^2\binom h2>2C_h-2$, so $M_h=d_h$.
Let $\mathcal H(t)=-t\log t-(1-t)\log(1-t)$.
The binomial theorem gives
$\log\binom hi\le h\mathcal H(i/h)$.
Since $\mathcal H$ is concave, vanishes at both endpoints, and has
integral $1/2$ on $[0,1]$, the trapezoidal estimate yields
\[
 \log d_h\le h\sum_{i=1}^{h-1}\mathcal H(i/h)
                       \le h^2/2.
\]
For the displayed range of $h$,
\[
 \log(hM_h)\le\log h+h^2/2
 \le\tfrac12\log(2\log p)
       +\log p-\tfrac12\log(2\log p)=\log p.
\]
Hence $p\ge hM_h$, exactly the hypothesis of the explicit-threshold
theorem. The case $h=2$ requires only $p\ge11$. The normalized graph
identity retains characteristic $p$ and the local-ring conclusion.
\end{proof}

\subsection{A shorter recurrence for the auxiliary multiplicity}
\label{sec:shorter-prime-threshold}

In the trace decomposition \eqref{eq:aux-trace-decomposition}, copies
of the same multiplicity operator satisfy the same recurrence. Keeping
one copy for each partition gives a smaller uniform threshold for
the prime.

\begin{theorem}\label{thm:schur-prime-window}\label{intro:characteristic-windows}
For even $h\ge2$, write
\[
   r_h=\sum_{\mu}\dim H_\mu,
   \qquad C_h=(h-1)^2+h,
\]
where the partitions are those in \eqref{eq:aux-cauchy-weight}.
In Theorem~\ref{expl:threshold} one may replace $d_h$ by $r_h$.
Consequently, for every sufficiently large prime $p$, every even
$2\le h\le\tfrac{31}{20}\sqrt{\log p}$ gives a twofold graph with
normalized coefficient nonzero modulo $p$ in rank $p+h-1$.
\end{theorem}

\begin{proof}
Let $P(t)=\prod_\mu\det(tI-T_\mu^h)$. The integral multiplicity
lattices in the proof of Proposition~\ref{prop:aux-trace-congruence},
together with the staircase line, give $P\in\mathbb Z[t]$ of
degree $r_h$. Each determinant factor of $P(0)$ divides, up to sign,
$\det(T_h^h)$ by \eqref{eq:aux-cauchy-weight}.
Lemma~\ref{expl:transfer-invertible} implies that $P(0)$ is a unit
modulo every prime $p>h$. Also $d_h=\prod_{i=1}^{h-1}\binom hi$
is a unit modulo $p$, since the prime factors of every binomial
coefficient $\binom hi$ are at most $h$.
Cayley--Hamilton on each multiplicity space yields $P(T_h^h)=0$
over $\mathbb Q$, hence on the integral lattice $W_{h,\mathbb Z}$.
Taking the trace shows that the traces
$\operatorname{tr}(T_h^{hj})$ for $1\le j\le r_h$ cannot all vanish
modulo $p$, since their integral linear combination equals
$-P(0)d_h$. Use this $j$ in the proof of
Theorem~\ref{expl:threshold}, doubling the auxiliary graph when
$j=1$. The condition $\lfloor p/h\rfloor\ge\max\{2C_h-2,r_h,2\}$
then provides the required capacity.

To estimate $r_h$, let $s_\mu$ denote the Schur polynomial of $h$
variables. Its coefficient at $x^{\delta_h}$ is $\dim H_\mu$.
Allowing all shapes and using the Schur--Littlewood identity gives
\[
 r_h\le [x^{\delta_h}]\sum_\mu s_\mu(x)
   =[x^{\delta_h}]
      \prod_i(1-x_i)^{-1}\prod_{i<j}(1-x_ix_j)^{-1}.
\]
Indeed the Robinson--Schensted--Knuth correspondence identifies a
single semistandard tableau with a symmetric nonnegative integer
matrix. The diagonal entries of the matrix contribute $x_i$ and
its symmetric pairs contribute $x_ix_j$.

Partition the $h$ variables in their staircase order into $s$ consecutive
groups with sizes differing by at most one. Set every variable in
group $i$ to $0<u_i<1$, with $s$ and the $u_i$ fixed. Positivity
bounds the desired coefficient by the product evaluated there divided
by $x^{\delta_h}$. The sum of the staircase entries in group $i$ is
$(2s-2i+1)h^2/(2s^2)+O_s(h)$. Counting the pairs in the product gives
\[
 \log r_h\le c(u)h^2+O_u(h),\qquad
 c(u)=-\frac{1}{2s^2}\log\!\left[
  \prod_{i=1}^{s}u_i^{2s-2i+1}\,
  \prod_{i,j=1}^{s}(1-u_i u_j)\right].
\]
Consequently every fixed $\lambda<c(u)^{-1/2}$ gives the simultaneous
range $h\le\lambda\sqrt{\log p}$: there
$h\max\{2C_h-2,r_h,2\}\le p$ for all sufficiently large $p$.
For the displayed constant use
\[
 s=8,\qquad u=(4/5,3/4,7/10,5/8,8/15,3/7,2/7,1/9).
\]
Writing $P$ for the rational product in brackets gives
$c(u)<400/961$. This comparison uses only integers: with
$z=51200/961$, one has $P\sum_{j=0}^{100} z^j/j!>1$.
The accompanying exact-arithmetic check reproduces the inequality.
\end{proof}

\section{Arrangements with a prescribed label in a repeated transversal}
\label{sec:marked-rank-step}

Fix a label in one input basis. To use the same transversal $k$ times,
we must place all $k$ copies of each of its labels in those $k$
columns. The other $k(n-1)$ columns must use only the complementary
labels. In rank $n=m+1$ a determinant identity in rank $m$ constructs
those columns in a quotient by one variable vector. Extracting a
single coefficient then returns them to the original space.

A homogeneous $k$-fold determinant certificate in rank $m$ expresses
$c(\prod_{i=1}^m\det B_i)^k$, with $c\ne0$, as a linear combination
of products of $km$ transversal determinants in which every input
label occurs $k$ times. We specify the field of the identity when
the scalar $c$ depends on the characteristic.

A tuple of bases over a characteristic-zero field $K$ has
\emph{common good reduction at $p$} if a simultaneous change of ambient
coordinates and individual nonzero vector rescalings put every basis
matrix in $\mathrm{GL}_n(A)$ for a local subring $A\subset K$ with
residue characteristic $p$. These changes preserve independence of
every set of labelled vectors.

\begin{theorem}\label{thm:marked-rank-step}
Let $n=m+1$, with $m\ge2$, and suppose rank $m$ has a homogeneous
$k$-fold determinant certificate in characteristic zero. Let the $n$
input bases have common good reduction at a prime $p$ for which each
base-$p$ digit of $k\ge1$ is $0$ or $p-1$. Through any prescribed
label there is a transversal basis $T$ such that a balanced $k$-fold
arrangement contains $k$ copies of $T$. Equivalently, removing one
copy of each label of $T$ from the original input leaves $m$ labels
per colour whose $k$ copies partition into $km$ transversal bases
of rank $n$. If the input field itself has characteristic $p$ and the
rank-$m$ determinant certificate has nonzero scalar in that field,
the same conclusion holds for every tuple of bases in rank $m+1$.
For a fixed input, prescribed label and residue model, the same
$T$ works simultaneously for all such multiplicities $k$.
\end{theorem}

The coefficient that determines the use of the remaining labels is
a polynomial in an $m\times m$ matrix $F$, given by
\[
 H_{m,k}(F)=[x_1^k\cdots x_m^k]
                \prod_{i=1}^m\Big(\sum_{l=1}^m F_{il}x_l\Big)^k.
\]

\begin{lemma}\label{lem:marked-digits}
For $m\ge2$ the polynomial identity $H_{m,k}(F)=\det(F)^k$ holds in
characteristic $p$ exactly when each base-$p$ digit of $k$ is $0$
or $p-1$.
\end{lemma}
\begin{proof}
On the degree-$m(p-1)$ line of
$K'[x_1,\ldots,x_m]/(x_1^p,\ldots,x_m^p)$ over a field $K'$ of
characteristic $p$, linear substitution by $F$ acts by
$\det(F)^{p-1}$. Indeed transvections fix the top monomial, and
diagonal and permutation matrices act by the stated character.
These matrices generate $\mathrm{GL}_m$. Extension to the algebraic
closure gives the identity on the full matrix space by density.

Now write $k=pk'+r$ with $r=0$ or $p-1$ and factor the substituted
product by Frobenius. The exponents contributed by the degree-$mr$
factor must all be congruent to $r$ modulo $p$ to reach the target
monomial. Their sum is $mr$, so each is $r$. Thus
$H_{m,k}=H_{m,r}H_{m,k'}^p$, and induction on the digits proves
sufficiency. Conversely restrict $F$ to a generic two-by-two block
$\left(\begin{smallmatrix}a&b\\c&d\end{smallmatrix}\right)$
and an identity complement. Comparing coefficients of
$(ad)^{k-j}(bc)^j$ gives
$\binom kj^2=(-1)^j\binom kj$ in the prime field.
For odd $p$ take $j=p^s\le k$. By Frobenius, $\binom{k}{p^s}$
equals the $s$th digit $k_s$ modulo $p$, whence $k_s(k_s+1)=0$.
At $p=2$ both possible digits are allowed.
\end{proof}

\begin{lemma}\label{lem:marked-rank-one}
Let $W$ have dimension $d$ over any field. Suppose each of $d$
colour classes consists of pairs $(u,f)\in W\times W^*$ and the
spans of the rank-one operators $u f$ in the classes contain a
common invertible operator. There is one pair per colour for which
the selected vectors form a basis of $W$ and the selected covectors
form a basis of $W^*$.
\end{lemma}
\begin{proof}
Write the common operator as a linear combination in each class,
absorb its coefficients in the vectors, and apply its inverse to
all vectors. Discard zero pairs. Each class now satisfies
$\sum u f=I_W$, so its vectors span $W$.

Draw an edge $e\to g$ when $f_e(u_g)\ne0$, including loops.
There is a directed cycle using distinct colours. Otherwise build a
path $e_1,\ldots,e_d$ through successively unused colours, extending
at each step because the next colour spans $W$. An edge back
to an earlier vertex, or a loop, would close a cycle, so
$f_{e_j}(u_{e_i})=0$ for $i\le j$, whereas
$f_{e_j}(u_{e_{j+1}})\ne0$. In a relation among the $u_{e_i}$,
evaluation successively by $f_{e_{d-1}},\ldots,f_{e_1}$ eliminates
all coefficients except the first, which vanishes since $u_{e_1}\ne0$.
Then the nonzero $f_{e_d}$ annihilates a basis, a contradiction.

Shorten the resulting cycle along any additional edge among its
vertices until no such edge remains. The pairing matrix then has one nonzero entry in every row and
column. Let $U$ span the cycle vectors and $W'$ be the common
kernel of its covectors. Their pairing gives $W=U\oplus W'$.
For the projection $P$ onto $W'$ along $U$, the pairs
$(Pu,f|_{W'})$ in every unused colour resolve $I_{W'}$. There are
$\dim W'$ such colours. Induction gives independent projected
vectors and independent restricted covectors in $W'$, which join the
cycle pairs to give the two bases in $W$. This argument constructs the
selection by path extension, chord removal and linear elimination.
\end{proof}

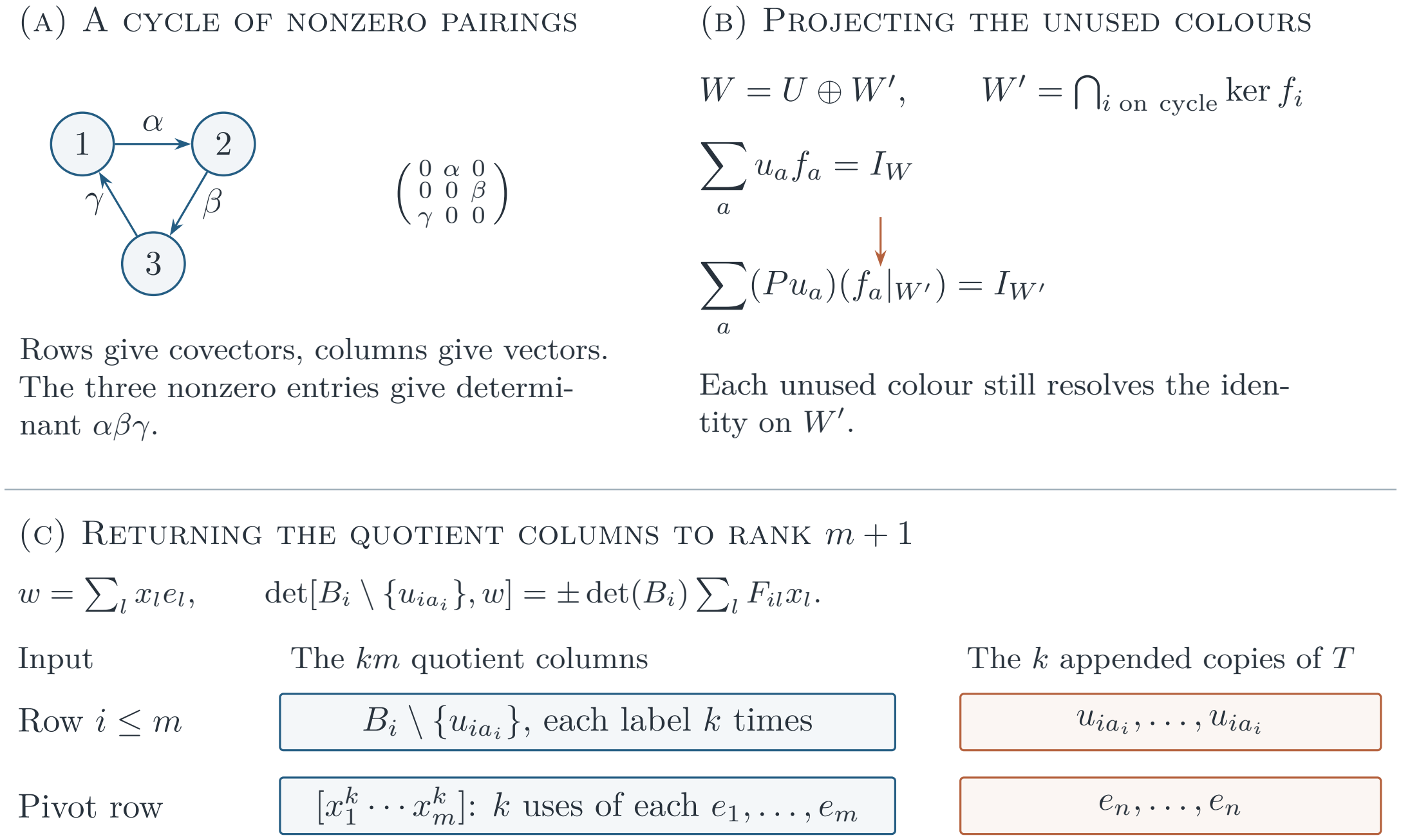
\begin{figure}[!htbp]
\centering
\begin{tikzpicture}[x=1cm,y=1cm,font=\small,text=figInk]
\node[ls panel] at (0,.65) {(a) A cycle of nonzero pairings};
\foreach \i/\x/\y in {1/0.8/-0.6,2/2.25/-0.6,3/1.53/-1.83}{
 \node[draw=figBlue,circle,line width=.65pt,minimum size=.52cm,fill=figBlue!6] (p\i) at (\x,\y) {$\i$};
}
\draw[ls arrow,draw=figBlue] (p1)--node[above] {$\alpha$} (p2);
\draw[ls arrow,draw=figBlue] (p2)--node[right] {$\beta$} (p3);
\draw[ls arrow,draw=figBlue] (p3)--node[left] {$\gamma$} (p1);
\node at (4.6,-1.11) {$\left(\begin{smallmatrix}
0&\alpha&0\\0&0&\beta\\\gamma&0&0
\end{smallmatrix}\right)$};
\node[ls fine,anchor=north west,text width=6.0cm] at (.02,-2.46)
 {Rows give covectors, columns give vectors. The three nonzero
 entries give determinant $\alpha\beta\gamma$.};
\node[ls panel] at (7.0,.65) {(b) Projecting the unused colours};
\node[anchor=west] at (7,-.1) {$W=U\oplus W',\qquad W'=\bigcap_{i\;\mathrm{on\ cycle}}\ker f_i$};
\node[anchor=west] at (7,-.95) {$\displaystyle\sum_a u_a f_a=I_W$};
\draw[ls arrow,draw=figRust] (9,-1.35)--(9,-1.86);
\node[anchor=west] at (7,-2.18) {$\displaystyle\sum_a(Pu_a)(f_a|_{W'})=I_{W'}$};
\node[ls fine,anchor=north west,text width=6.1cm] at (7,-2.82)
 {Each unused colour still resolves the identity on $W'$.};
\draw[draw=figSlate!60,line width=.4pt] (0,-4.15)--(14.3,-4.15);
\node[ls panel] at (0,-4.62) {(c) Returning the quotient columns to rank $m+1$};
\node[anchor=west,font=\footnotesize] at (0,-5.24)
 {$w=\sum_l x_l e_l,\qquad
 \det[B_i\setminus\{u_{ia_i}\},w]
  =\pm\det(B_i)\sum_l F_{il}x_l$.};
\node[anchor=west,font=\footnotesize] at (0,-5.91) {Input};
\node[anchor=west,font=\footnotesize] at (2.8,-5.91) {The $km$ quotient columns};
\node[anchor=west,font=\footnotesize] at (9.75,-5.91) {The $k$ appended copies of $T$};
\foreach \y in {-6.54,-7.40}{
 \draw[draw=figBlue,line width=.6pt,rounded corners=1pt,fill=figBlue!5]
 (2.83,\y-.29) rectangle (9.15,\y+.29);
 \draw[draw=figRust,line width=.6pt,rounded corners=1pt,fill=figRust!6]
 (9.82,\y-.29) rectangle (14.14,\y+.29);
}
\node[anchor=west] at (0,-6.54) {Row $i\le m$};
\node at (5.99,-6.54) {$B_i\setminus\{u_{ia_i}\}$, each label $k$ times};
\node at (11.98,-6.54) {$u_{ia_i},\ldots,u_{ia_i}$};
\node[anchor=west] at (0,-7.40) {Pivot row};
\node at (5.99,-7.40) {$[x_1^k\cdots x_m^k]$: $k$ uses of each $e_1,\ldots,e_m$};
\node at (11.98,-7.40) {$e_n,\ldots,e_n$};
\end{tikzpicture}
\caption{The same cycle selects independent vectors and independent covectors.
After reduction, the vectors give a basis $T$ and the covectors give
an invertible matrix $F$. In the quotient calculation each factor of
$x_l$ records one occurrence of pivot label $e_l$. The coefficient of
$x_1^k\cdots x_m^k$ places the complementary labels exactly $k$ times.}
\label{fig:marked-rank-step}
\end{figure}

\begin{proposition}[A coefficient for a fully specified transversal]
\label{prop:fixed-transversal-coefficient}
Let $n=m+1$ and suppose rank $m$ has a homogeneous $k$-fold
determinant certificate with nonzero scalar over $K$. Take the input
containing the prescribed label as coordinates, with that label
at $e_n$. In the other bases $B_i=(u_{ia})_{a=1}^n$ let $f_{ia}$
be dual to $u_{ia}$. For a specified transversal basis
$T=(u_{1a_1},\ldots,u_{ma_m},e_n)$ set
\[
             F_{il}=f_{ia_i}(e_l)\qquad(1\le i,l\le m).
\]
If $H_{m,k}(F)\ne0$, a balanced $k$-fold arrangement contains $k$
copies of this particular $T$. At $k=1$ the condition is
$\operatorname{per}(F)\ne0$.
\end{proposition}
\begin{proof}
Set $w=\sum_{l=1}^m x_l e_l$ and endow $K(x_1,\ldots,x_m)^n/
\langle w\rangle$ with volume induced by
$(v_1,\ldots,v_m)\mapsto\det[v_1,\ldots,v_m,w]$. Omitting
$u_{ia_i}$ from $B_i$ gives the quotient determinant
\[
   \det[B_i\setminus\{u_{ia_i}\},w]
        =\pm\det(B_i)\,f_{ia_i}(w)
        =\pm\det(B_i)\sum_{l=1}^m F_{il}x_l .
\]
Here the sign depends only on the position of the omitted column.
Evaluate the lower-rank identity on these $m$ lists and multiply by
$h^k$, where $h=\det T$. All the quotient determinants are linear
in $w$, so we may take the coefficient of $x_1^k\cdots x_m^k$.
On the product of the input determinants this gives
\[
       \pm c\,h^k\Big(\prod_{i=1}^m\det B_i\Big)^k H_{m,k}(F)\ne0 .
\]
In a surviving term on the other side, each complementary label of
every $B_i$ occurs $k$ times. Expanding $w$ places each of
$e_1,\ldots,e_m$ exactly $k$ times among these $km$ columns.
The factor $h^k$ restores the selected label of each $B_i$ and
$e_n$ in $k$ identical columns. Figure~\ref{fig:marked-rank-step}
shows both sets of columns. At $k=1$ the indicated coefficient
is the permanent by its permutation expansion.
\end{proof}

\begin{proof}[Proof of Theorem~\ref{thm:marked-rank-step}]
Work in the good model over $A$ and reduce in its residue field.
Project along $e_n$ onto $W=\langle e_1,\ldots,e_m\rangle$.
For each $B_i$, its dual basis identity $\sum_a u_{ia}f_{ia}=I$
restricts and projects to the identity of $W$.
Lemma~\ref{lem:marked-rank-one} selects labels for which the projected
vectors and the restricted covectors both form bases of $W$ and
$W^*$, respectively. Consequently $h=\det T$ and $\det F$ are
units in $A$. At every admissible $k$,
$H_{m,k}(F)\equiv\det(F)^k$ in the residue field by
Lemma~\ref{lem:marked-digits}. The coefficient is therefore nonzero
in $K$, and Proposition~\ref{prop:fixed-transversal-coefficient}
applies with the same $T$ throughout. In characteristic $p$ take
$A=K$ and use the lower-rank identity with scalar nonzero in $K$.
\end{proof}

By Corollary~\ref{cor:linear-saturation}, common good reduction at
$2$ gives Theorem~\ref{thm:marked-rank-step} for every
$k\ge\lceil(n-1)/2\rceil$. For fixed good reduction at another
prime, the same conclusion holds whenever $k$ also passes
Lemma~\ref{lem:marked-digits}. At $k=2$ the admissible primes are
exactly $2$ and $3$, so every lower-rank twofold certificate yields
a repeated transversal in the next rank on either class of inputs.

\begin{corollary}\label{cor:finite-characteristic-marked-tail}
Let $n=m+1$ with $m\ge2$, and put $N_2=1$, $N_3=2$ and
\[
 N_m=(m^3-2m+1)(m-1)(m-2)(m+1)\qquad(m\ge4).
\]
For inputs over any field of characteristic two, hence in particular
for every binary matroid of rank $n$, through any prescribed label
there is one transversal basis $T$ such that for every $k\ge N_m$
a balanced $k$-fold arrangement contains $k$ copies of $T$.
More generally, for representations over any field of characteristic
$p$, one $T$ has this property for every sufficiently large multiple
of $p-1$. Write $d=p-1$ and let $t$ be the least power of $p$
with $dt\ge N_m$, allowing $t=1$. Every multiple $k$ of $d$ with
$k\ge d^2t$ is covered. If $t=1$, every positive multiple of $d$
is covered.
\end{corollary}
\begin{proof}
The integral conductor in square format supplies a balanced identity
for $D_m^k$ with scalar one for each $k\ge N_m$
\cite[Sections~3 and~5]{ErcanIntegral}. In rank two the three-term
Pl\"ucker relation gives such an identity already for $D_2$.
Apply Theorem~\ref{thm:marked-rank-step} in characteristic two,
where all digits pass. For general $p$, choose the same $T$ for every
admissible multiplicity at least $N_m$. If $t=1$, multiplicity $d$
itself is admissible and its arrangement can be repeated. Otherwise
write $k/d=qt+r$, with $0\le r<t$. For $1\le j\le d$, form $v_j$
by putting a $1$ in each base-$p$ position where the digit of $r$
is at least $j$, and $0$ elsewhere. Then $r=\sum_{j=1}^d v_j$ and
each $v_j<t$. If $q\ge d$, pad this list by zeros to length $q$.
Every $d(t+v_j)$ has base-$p$ digits $0$ or $p-1$ and is at least
$N_m$. The sum of these $q$ multiplicities is $k$, so their
arrangements concatenate with $k$ copies of $T$. For fixed $p$
the bound has order $O_p(m^6)$ since $dt<pN_m$ when $t>1$.
\end{proof}

\begin{corollary}\label{cor:regular-rota}
If the ordinary Alon--Tarsi count in even order $m$ is nonzero,
Rota's basis conjecture holds for all regular matroids of ranks
$m$ and $m+1$. The even-order Alon--Tarsi conjecture therefore
implies the ordinary Rota conjecture in every rank for regular
matroids, including graphic and cographic matroids. Unconditionally,
the ordinary conclusion holds through rank $121$ and in ranks $q$
and $q+2$ for every odd prime $q$.

More generally, whenever rank $m$ has a homogeneous $k$-fold
determinant certificate in characteristic zero, every rank-$(m+1)$
regular matroid admits the arrangement of
Theorem~\ref{thm:marked-rank-step} through any prescribed label.
\end{corollary}
\begin{proof}
A regular matroid has a totally unimodular integral representation
\cite[Theorem~6.6.3]{OxleyRegular}. Every basis determinant is
$\pm1$, so all supplied bases lie in $\mathrm{GL}_n(\mathbb Z_{(2)})$
in this representation. An even order with nonzero ordinary count
gives a onefold certificate from the complete bipartite graph.
Use that certificate directly in rank $m$, and apply
Theorem~\ref{thm:marked-rank-step} with $k=1$ in rank $m+1$.
All even orders through $120$ have nonzero ordinary count by \eqref{eq:even-range}.
For an odd prime $q$ the even orders $q-1$ and $q+1$ have nonzero
count by Glynn and Drisko, respectively~\cite{Glynn,Drisko1997}.
Rank one is immediate. Finally every $k$ passes
the digit test at $2$, so the transversal selected there works
simultaneously for all multiplicities having a lower-rank certificate.
\end{proof}

\begin{corollary}\label{cor:regular-density}
For each $\epsilon>0$, outside $O_\epsilon(X^{9/10+\epsilon})$
odd ranks $n\in[X,2X]$, every tuple of characteristic-zero bases
with common good reduction at $2$ or at $3$ has a balanced twofold
arrangement in which a basis through any prescribed label occurs
twice. Consequently every regular matroid has a balanced twofold
arrangement outside $O_\epsilon(X^{9/10+\epsilon})$ exceptional ranks
of either parity in $[X,2X]$. In the covered odd ranks the repeated
basis may be required through any prescribed label. Under the Riemann
hypothesis each exceptional-set bound is $O(X^{2/3}\log^2 X)$.
\end{corollary}
\begin{proof}
For even $m$, Theorem~\ref{thm:main-density} provides a twofold
graph certificate outside the stated exceptional set. Its placement
is online, with two independent inputs per colour. For odd $n$ use
that certificate at $m=n-1$ in Theorem~\ref{thm:marked-rank-step}.
The shift changes the dyadic endpoints by one. The resulting
arrangement in the odd rank is pointwise and uses two copies of each
original basis. A totally unimodular representation supplies the
common good reduction for every input of a regular matroid.
\end{proof}

For real inputs Aharoni and Loebl obtained $n-1$ disjoint transversal
bases from the order-$(n-1)$ count, and an ordinary square when
one matrix and the inverses of the others are entrywise nonnegative
\cite[Theorems~1.4--1.5]{AharoniLoebl}. In rank $119$, the order-$118$
count gives an ordinary square under common good reduction at $2$.
A lower-rank twofold identity gives two copies of a transversal
through any prescribed label under common good reduction at $2$ or $3$.

\subsection{One repeated transversal throughout an even tail}
\begin{theorem}[One transversal at every sufficiently large even multiplicity]
\label{thm:uniform-marked-tail}
Fix $n\ge2$. Given $n$ labelled bases of an $n$-space over a
characteristic-zero field and any prescribed label, there is a
transversal basis $T$ through that label with the following property.
For every even $k\ge K(n)$, a balanced $k$-fold arrangement contains
$k$ copies of this same $T$. One may take
\[
 K(n)=M_n^2,\qquad
 M_n=\left\lceil\big((n-1)^n+1\big)n^{(n-1)^2/2}\right\rceil .
\]
For this $T$, if one odd multiplicity admits the prescribed copies,
then every integer $k\ge K(n)$ does. Lemma~\ref{lem:marked-period}
decides which parities occur from the labelled matroid. The same
theorem holds over every field of sufficiently large characteristic
depending only on $n$.
\end{theorem}

Given $h$ label-disjoint transversal bases to be repeated, remove their
labels and put $u=n-h\ge1$. Index the rows of $A$ by the $nu$
remaining labels and its columns by the remaining transversal bases,
with entries $0$ or $1$ recording incidence. Write
\[
 P=\{x\ge0:Ax=\mathbf1\},\qquad
 S=\{k\in\mathbb N_0:Az=k\mathbf1\text{ for some }z\in\mathbb N_0^{\ell}\},
\]
where $\ell$ is the number of columns. Each $k\in S$ gives exactly
the desired completion after the $k$ copies of the prescribed bases
are appended.

\begin{lemma}[The period of a prescribed completion]\label{lem:marked-period}
Suppose $P\ne\varnothing$. Retain in $A_*$ the columns $j$ with
$x_j>0$ at some point of $P$, and let $L$ be their integer span.
The class of $\mathbf1$ in $\mathbb Z^{nu}/L$ has finite order $g$.
Every $k\in S$ is divisible by $g$, and every multiple of $g$ at
least $M^2$ belongs to $S$, where
\[
 D=\left\lfloor n^{(n(u-1)+1)/2}\right\rfloor,\qquad
 M=(\ell+1)D .
\]
Some positive $d\le D$ already belongs to $S$.
\end{lemma}
\begin{proof}
Within each colour the sum of the rows of $A$ is the all-ones row.
The resulting $n-1$ independent equalities give
$\operatorname{rank}A\le n(u-1)+1$. Each column has $n$ ones.
The polytope $P$ is bounded, since every variable occurs in an
equation with right-hand side $1$. Its vertices have independent
support columns. Cramer's rule and Hadamard's inequality therefore
give each vertex $x$ a common denominator $d\le D$, so $dx$ is
integral and $d\in S$.

Averaging the vertices gives a rational point positive in every
position of $A_*$. Clearing denominators gives an integral
$z_0>0$ with $A_*z_0=k_0\mathbf1$. Thus whenever
$A_*z=j\mathbf1$ with $z$ integral, adding a sufficiently large
multiple of $z_0$ expresses $j$ as a difference of members of $S$.
Conversely every solution with positive multiplicity is supported
on $A_*$. Hence
\[
             S-S=\{j\in\mathbb Z:j\mathbf1\in L\}=g\mathbb Z .
\]
In particular $g$ is computable from the Smith normal form of $A_*$.

If $Az=k\mathbf1$ with $z$ nonnegative integral and $k>M$, write
$z/k$ as a convex combination of at most $\ell+1$ vertices. Lifting
these vertices to integral vectors $(dx,d)$ gives
$(z,k)=\sum_i\lambda_i(d_i x_i,d_i)$ with $\lambda_i\ge0$.
Some $\lambda_i\ge1$ since $k>(\ell+1)D$. Subtracting that lift
leaves a smaller nonnegative integral solution. Thus $S$ is generated
in degrees at most $M$. Divide by $g$ and let $b$ be the smallest
positive generator. The residues of the generators modulo $b$ generate
the whole cyclic group. A shortest path from zero to any residue uses
at most $b-1$ additions, giving a representative at most
$(b-1)M/g$. Adding copies of $b$ proves the claimed bound.
\end{proof}

\begin{proof}[Proof of Theorem~\ref{thm:uniform-marked-tail}]
In rank two, write the prescribed input as $(v,w)$. One of the two
assignments of the other basis $(u,z)$ gives two nonzero output
determinants, since
$\det(v,u)\det(w,z)-\det(v,z)\det(w,u)
=\det(v,w)\det(u,z)\ne0$. Repeat that square. Now take $n=m+1\ge3$,
put the prescribed label at $e_n$ as in
Theorem~\ref{thm:marked-rank-step}, and apply
Lemma~\ref{lem:marked-rank-one} over the given field. Fix its choice
of labels $T$. The determinant $h$ of $T$ and the determinant of the
matrix $F$ of selected restricted covectors are both nonzero.
Let $S_T$ consist of $0$ and all multiplicities admitting the
asserted arrangement for this $T$. Concatenation makes it an additive
submonoid of $\mathbb N_0$.

Form the finitely generated $\mathbb Z$-subalgebra of the ground
field containing the input entries, the inverse basis determinants,
$h^{-1}$ and $(\det F)^{-1}$. For every sufficiently large rational
prime $p$ it has a prime ideal of residue characteristic $p$. Indeed
a closed point of its generic fibre specializes the generators into
a number field $L$. Their images all lie in $\mathcal O_L[1/D]$
for some positive integer $D$. The inverse image of a prime above
$p\nmid D$ is as required. Localizing the original subalgebra there
gives a good model in which the same $h$ and $\det F$ are units.

For any such odd $p$, choose $a\ge1$ with
$(p-1)p^a\ge\lceil m/2\rceil$. The two integers
\[
          (p-1)p^a,\qquad (p-1)(p^a+1)
\]
have only $0,p-1$ as base-$p$ digits and lie in the lower-rank
certificate range of Corollary~\ref{cor:linear-saturation}. The proof
of Theorem~\ref{thm:marked-rank-step} uses the selected labels through
the units $h,\det F$, so both integers belong to $S_T$ for the
\emph{fixed} $T$. Their gcd is $p-1$. Thus $g=\gcd S_T$ divides
$p-1$ for every sufficiently large prime $p$. To see $g\mid2$,
choose a positive multiple $B$ of $g$ and of all the excluded primes,
with $B-1>1$. Every prime divisor of $B-1$ is $1$ modulo $g$, so
$-1\equiv B-1\equiv1\pmod g$.

For the residual problem $h=1$ and $u=n-1$, so
$\ell\le(n-1)^n$. Lemma~\ref{lem:marked-period} identifies
$g$ with the order of $\mathbf1$ modulo the lattice of supported
columns and bounds the threshold by $M_n^2$. As $g\mid2$,
every even $k$ beyond this bound occurs. The presence of an odd
multiplicity forces $g=1$, giving all $k$ beyond the same bound.

Only finitely many labelled matroids occur on these
$n^2$ positions. For any one, its realization conditions over
$\mathbb Z$ are the vanishing of its nonbasis determinants and the
invertibility of its basis determinants. If the resulting
finite-type algebra has zero generic fibre, some nonzero integer
vanishes in it, so it has points only in finitely many
characteristics. Outside the union of these finite sets, each
realizable matroid therefore has a characteristic-zero realization.
A choice of $T$ and every arrangement transfer on its original
labels, since all their columns are bases of that same matroid.
\end{proof}

\subsection{How often a specified transversal can occur}

Let $E$ be the $n^2$ input labels of a rank-$n$ matroid. Distinct
labels of the same element are treated as parallel copies. For a
transversal basis $T$ its frequency below is the number of its copies
divided by $k$ in a balanced $k$-fold arrangement. Since each of
its labels occurs $k$ times, this frequency lies in $[0,1]$.

\begin{proposition}[Prescribing multiplicities of transversal bases]
\label{prop:transversal-frequencies}
Fix distinct transversal bases $T_1,\ldots,T_h$, allowing common
labels, and nonnegative rational numbers $\alpha_j$. Some balanced
$k$-fold arrangement contains at least $k\alpha_j$ copies of each
$T_j$, with all $k\alpha_j$ integral, if and only if
\begin{align}
 \sum_{j:e\in T_j}\alpha_j&\le1 &&(e\in E),\nonumber\\
 \sum_j\alpha_j\big(r(F)-|F\cap T_j|\big)&\le n r(F)-|F|
                                    &&(F\text{ a flat}).\label{eq:marked-frequencies}
\end{align}
\end{proposition}
\begin{proof}
After setting aside the indicated copies, each label $e$ has residual
demand $b_e=1-\sum_{j:e\in T_j}\alpha_j$ per unit of multiplicity.
Each colour has the same remaining total $v=n-\sum_j\alpha_j$.
A completion requires $b_e\ge0$ and $\sum_{e\in F}b_e\le v r(F)$,
which are precisely the stated inequalities. If $v=0$ all demands
vanish, so clearing the denominators suffices.

Suppose $v>0$. The inequalities on flats give the rank inequalities
on every subset by taking its closure, since $b$ is nonnegative.
Thus $b/v$ lies in the matroid base polytope. Its unit sum in each
colour also places it in the base polytope of the partition matroid.
Edmonds' intersection-polytope theorem expresses it as a rational
convex combination of incidence vectors of common independent sets
\cite[Corollary~41.12b]{SchrijverIntersection}. Every set in this
combination has size $n$ since its average size is $n$. Multiplying
the coefficients by $v$ gives the missing transversal bases with
exactly the required label multiplicities. Clear all denominators.
\end{proof}

\begin{corollary}[Maximum frequency of a specified transversal]
\label{cor:maximum-mark-frequency}
For $n\ge2$, the greatest frequency of a specified transversal basis
$T$ in a balanced arrangement, over all positive multiplicities, is
\[
 \min\!\left(\{1\}\ \cup \left\{\frac{n r(F)-|F|}{r(F)-|F\cap T|}:
      F\text{ a flat},\ |F\cap T|<r(F)\right\}\right).
\]
This value is attained. In particular $T$ occurs in some balanced
arrangement if and only if $|T\cap F|=r(F)$ for every flat with
$|F|=nr(F)$. Whenever the maximum is positive its reduced
denominator is at most $n-1$ and it is at least $1/(n-1)$.
Across all inputs and all specified $T$, the possible maxima are
exactly the fractions in $[0,1]$ of reduced denominator at most
$n-1$. Every such fraction already occurs over $\mathbb Q$.
\end{corollary}
\begin{proof}
Apply \eqref{eq:marked-frequencies} with one specified basis.
The numerators are nonnegative because each input basis meets $F$
in at most $r(F)$ labels. The minimum is rational, so the
proposition attains it. It is positive precisely under the stated
condition on the flats of equality. A flat giving a positive
denominator in the formula is proper, so that denominator is
at most $n-1$. This proves the lower bound.

To realize $a/b$ with $1\le b\le n-1$ and $0\le a\le b$, fix a $b$-dimensional
subspace $H$ in $\mathbb Q^n$. Prescribe $b-1$ vectors in $H$ for
each of $a$ input bases and $b$ vectors there for each other basis.
Choose all vectors generically subject to these incidences. The
$nb-a$ labels in $H$ form a flat, and one outside label from each
input gives an independent transversal $T$. The flat $H$ gives
ratio $a/b$.

To check all other flats, observe that any list of at most $n$
vectors with at most $b$ in $H$ is generically independent.
A proper flat not spanning $H$ therefore has at most its rank in
labels. A proper flat spanning $H$ and containing $t$ outside
labels has rank $b+t$, since those outside vectors are generic
modulo $H$. Its numerator is $a+(n-1)t$ and its denominator is
at most $b+t$, so its ratio is at least $a/b$ whenever defined.
This proves the claimed range. For example, at $n=3$, $a=1$, $b=2$,
five labels lie in a plane and the largest frequency of $T$ is $1/2$.
\end{proof}

Suppose the input bases are spanning trees in a connected graph
on $n+1$ vertices and $T$ is a specified transversal spanning tree.
Write $\delta(\mathcal P)$ for the input edge labels crossing
a vertex partition $\mathcal P$. A frequency at least $\alpha\in[0,1]\cap\mathbb Q$ is
attainable precisely when every partition satisfies
\[
 |\delta(\mathcal P)|-\alpha|T\cap\delta(\mathcal P)|
                 \ \ge\ (n-\alpha)(|\mathcal P|-1).
\]
Indeed a graphic flat consists of all edges internal to its connected
parts. Refining disconnected parts into their connected components
leaves the crossing edges unchanged and gives the stronger inequality.

\begin{proposition}[Extending prescribed transversal bases in a matroid]
\label{prop:partial-marked-matroid}
In a rank-$n$ matroid let $T_1,\ldots,T_h$, $1\le h<n$, be
label-disjoint transversal bases of the $n$ input bases. Write
$E'$ for the remaining labels and $u=n-h$. A balanced arrangement
at some positive multiplicity $k$ contains $k$ copies of each $T_i$
if and only if
\[
                 |S|\le u\,r(S)\qquad(S\subseteq E').
\]
Equivalently, $E'$ can be partitioned into $u$ ordinary bases.
When this condition holds, every multiple of some
$d\le\lfloor n^{(n(u-1)+1)/2}\rfloor$ admits the prescribed copies.
\end{proposition}
\begin{proof}
Take $\alpha_j=1$ in Proposition~\ref{prop:transversal-frequencies}.
The residual demand is the indicator of $E'$, with $u$ labels of
each colour. Its rank inequalities are exactly the displayed
condition on subsets of $E'$. Edmonds' matroid partition theorem
identifies these inequalities with a partition into $u$ independent
sets, which must all be bases because $|E'|=nu$
\cite[Chapter~42]{SchrijverIntersection}. When they hold, the same
proposition makes $P$ feasible. Lemma~\ref{lem:marked-period} supplies
the stated denominator $d$, and concatenation covers all its multiples.
\end{proof}

\begin{corollary}[A repeated transversal in an arbitrary matroid]
\label{cor:all-matroid-mark}
For $n\ge2$ put $D'_n=\lfloor n^{(n-1)^2/2}\rfloor$. Given $n$
labelled bases of any rank-$n$ matroid and a prescribed label, there
are a transversal basis $T$ through it and $1\le d\le D'_n$ such
that at every multiple $k$ of $d$ a balanced arrangement contains
$k$ copies of $T$. Every multiple of
$\operatorname{lcm}(1,\ldots,D'_n)$ works uniformly over all rank-$n$
matroids.
\end{corollary}
\begin{proof}
Start with the input basis of the prescribed label. For each untouched
input basis swap one remaining original label other than the prescribed
one for a label of the new colour, preserving both bases. Such a
symmetric exchange exists for any chosen outgoing element $e$: its
fundamental cocircuit in the first basis and its fundamental circuit
in the second meet at $e$ and must meet at a second element. After
$n-1$ swaps the first basis is a transversal $T$ through the prescribed
label, and the other $n-1$ bases partition its complement. Apply
Proposition~\ref{prop:partial-marked-matroid} with $h=1$.
\end{proof}

\section{Onefold squares from a balanced identity}\label{sec:lift}
A graph that places $a$ independent bases of each colour in dimension
$d$ can be used $a$ times, once in each successive quotient of a
flag. Cyclically translating its input vertices makes these placements
occupy disjoint cells of a single square.

\begin{theorem}\label{thm:flag-lift}
Put $N=ad$. Let a rank-$N$ matroid have a flag of flats
$\varnothing\subseteq F_0\subset F_1\subset\cdots\subset F_a$
with $r(F_0)=0$, $r(F_i)=id$, and with each restriction-contraction
$(M|F_i)/F_{i-1}$ representable over a characteristic-zero field.
Assume $D_d^a\in R_d$. Fix any partition of the $N$ input rows into
$d$ groups of size $a$. Each of $N$ bases adapted to the flag can be
placed on arrival in a onefold Rota square. In every column, each
grade uses one row from each group, with all grade positions fixed
before the bases arrive. In a vector space the first $N-1$ bases can
be placed this way and the last basis may be arbitrary.
\end{theorem}
\begin{proof}
Use the graph of Proposition~\ref{prop:balanced-invariant-frames},
and number the $a$ rows within each group cyclically. On grade $i$
translate the graph by $i$ in every group of rows. At each column
the translates of its one neighbour in a group exhaust that group.
The $a$ graphs therefore partition the cells of the square.
On arrival each basis gives a $d$-element basis in each successive
minor. Lemma~\ref{lem:frame-residual} places its grade bases on
their respective translates. In each column the successive minor
bases lift to an independent set of size $N$, by the definition
of contraction.

For the last assertion let $V_i=F_i$ denote the given subspaces.
After $N-1$ rows, each column spans a hyperplane $H_t$. In each
grade $W_i=V_i/V_{i-1}$ there are $d$ columns missing one entry in
that grade. Their spans in $W_i$ are hyperplanes $L_1,\ldots,L_d$.
Their intersection is zero. Indeed, any nonzero vector in the
intersection could be included in a final basis of $W_i$, and the
online rule on the board would have no place for it. Their $d$
normal covectors are therefore independent. A covector defining
$H_t$ for a column deficient in grade $i$ vanishes on $V_{i-1}$
and restricts on $V_i/V_{i-1}$ to a normal of the corresponding
$L_j$. To see this, the earlier grades span $V_{i-1}$ and the
vectors in all higher grades are jointly independent modulo $V_i$.
Thus the $N$ global normal covectors are independent, by restricting
a relation successively to $V_1,V_2,\ldots,V_a$. Their evaluation
matrix on an arbitrary final basis is invertible. A nonzero term in
its determinant matches the basis to the deficient columns.
\end{proof}

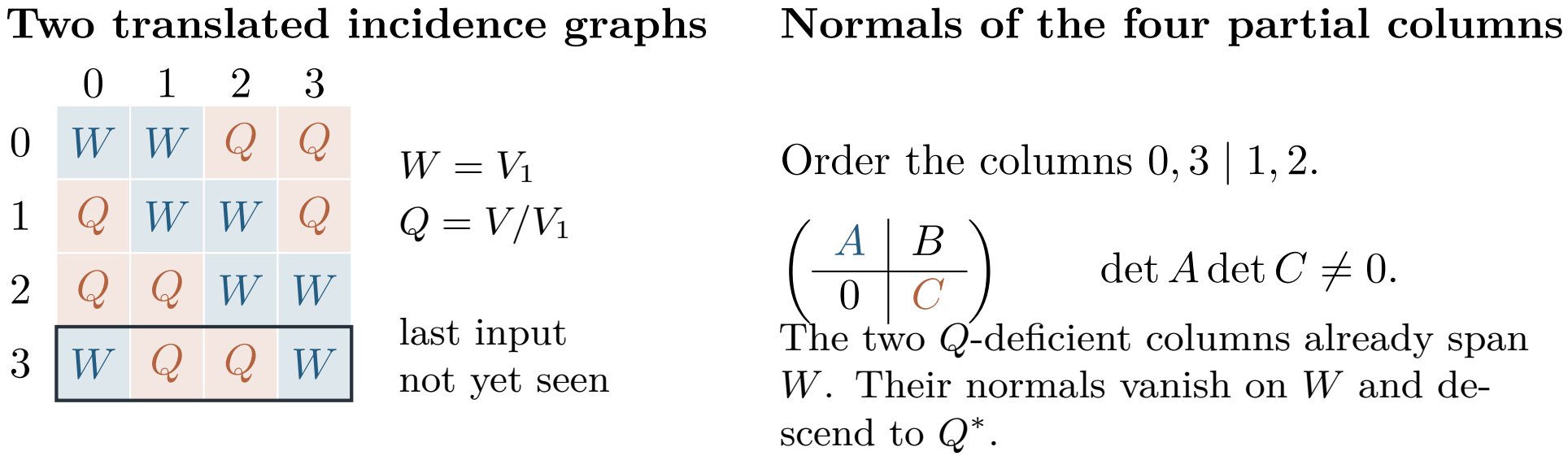
\begin{figure}[tbp]
\centering
\begin{tikzpicture}[font=\small,x=1cm,y=1cm]
\node[anchor=west,font=\bfseries\small] at (-.1,.64) {Two translated incidence graphs};
\foreach \i in {0,...,3} {
 \node[anchor=east] at (.38,-.6*\i-.3) {$\i$};
 \node at (.75+.6*\i,.18) {$\i$};
 \foreach \j in {0,...,3}{
 \pgfmathtruncatemacro{\dd}{mod(\j-\i+4,4)}
 \ifnum\dd<2
  \filldraw[fill=figBlue!15,draw=white] (.45+.6*\j,-.6*\i) rectangle ++(.6,-.6);
  \node[text=figBlue] at (.75+.6*\j,-.6*\i-.3) {$W$};
 \else
  \filldraw[fill=figRust!15,draw=white] (.45+.6*\j,-.6*\i) rectangle ++(.6,-.6);
  \node[text=figRust] at (.75+.6*\j,-.6*\i-.3) {$Q$};
 \fi}}
\draw[figInk,line width=.8pt] (.45,-1.8) rectangle (2.85,-2.4);
\node[align=left,anchor=west,font=\footnotesize] at (3.1,-.75)
 {$W=V_1$\\[2pt]$Q=V/V_1$};
\node[align=left,anchor=west,font=\footnotesize] at (3.1,-2.06)
 {last input\\not yet seen};
\node[anchor=west,font=\bfseries\small] at (6.2,.64) {Normals of the four partial columns};
\node[align=left,anchor=west] at (6.2,-.47) {Order the columns $0,3\mid 1,2$.};
\node[align=left,anchor=west] at (6.2,-1.35)
 {$\left(\begin{array}{c|c} {\color{figBlue}A} & B\\ \hline 0 & {\color{figRust}C}\end{array}\right)$
 \qquad $\det A\det C\ne0$.};
\node[align=left,anchor=west,font=\footnotesize,text width=6.1cm] at (6.2,-2.3)
 {The two $Q$-deficient columns already span $W$.
 Their normals vanish on $W$ and descend to $Q^*$.};
\end{tikzpicture}
\caption{The ordinary square in dimension four. The first cyclic graph
has neighbours $s,s+1$; translating the input rows by two gives its
complement. The outlined row shows which columns are deficient in
each grade. With the normals as rows of the displayed matrix and a
basis adapted to $W$ as its columns, the zero block and the two
invertible diagonal blocks certify completion for an arbitrary last
basis.}\label{fig:rotated-graphs}
\end{figure}

Figure~\ref{fig:rotated-graphs} gives the two-grade calculation in dimension four.
\begin{corollary}\label{cor:one-half-flat}
Theorem~\ref{thm:flag-lift} holds for every $a\ge\lceil d/2\rceil$.
Whenever dimension $d$ has a twofold graph, $2d-1$ arbitrary bases
adapted to a common $d$-plane in dimension $2d$ can be placed on
arrival in a onefold square that accepts every last basis. This holds
for a density-one set of even $d$, and throughout the finite and
prime families in Section~\ref{arch:range}.
\end{corollary}
\begin{proof}
Apply Corollary~\ref{cor:linear-saturation} and
Theorem~\ref{thm:main-density} to the successive minors. In the
two-grade case the flag consists of $0\subset W\subset V$.
\end{proof}

The argument also admits separate fields of positive characteristic
on the grades if the same graph has $U(G)$ nonzero in each field.
For a refinement into smaller grades over fields of characteristic
zero, partition the ordered matchings of each translated graph into
blocks of the required sizes. Summing first over their edge sets
expresses $A(G)$ as a sum of products of signed subgraph counts.
Some product is nonzero. Its regular subgraphs give the grade
positions, and the last-basis argument applies at their respective
degrees. The smaller grades assigned to one translate may be
nonconsecutive provided their dimensions sum to $d$.

\subsection{Rectangles of arbitrary width}\label{sec:rectangles}
Let $r$ be the dimension, $m$ the number of input colours and $k$ the
number of bases of each colour. A rectangle has $k\max(m,r)$ outputs,
each with $\min(m,r)$ independent entries of different colours,
and uses each labelled input occurrence once.
\begin{corollary}\label{cor:allwidth}
Over a field of characteristic zero, let $p$ be the first prime
strictly larger than $r$. Independently chosen inputs of each colour
can be placed on arrival at all of the following multiplicities:
\[
\begin{array}{c|c}
\text{width} & \text{multiplicity}\\ \hline
m<r & k\ge\lceil r/2\rceil\\
r\le m<p-1 & k\ge\lceil m/2\rceil\\
m\ge p-1 & k\ge1 .
\end{array}
\]
The last row holds also in characteristic $p$. If $r=p-1$, every
width admits $k=1$ in both characteristics. If $r$ itself is prime,
each width $m>r$ admits every $k\ge1$ in characteristics zero
and $r$.
\end{corollary}
\begin{proof}
When $m<r$, add $r-m$ colours of fixed coordinate bases to the
rank-$r$ graph, place them first, and erase their occurrences in
the outputs. If $r\le m<p-1$, extend every input basis by $m-r$
fixed independent vectors in a complementary space. Apply
Theorem~\ref{intro:linear-saturation} in dimension $m$ and erase
the new vectors. Every output basis uses the complementary directions
once each. In both constructions all decisions about original
occurrences are made on arrival.

For $m\ge d=p-1$ start from any simple $d$-regular graph on
$m+m$ vertices. Proposition~\ref{prop:split-donor} with the two
parts $r,d-r$ (the sole part $d$ when $r=d$) fixes exactly $r$
destinations for each original input before arrival. Use $k$ disjoint
copies for multiplicity $k$.
If $r=p-1$ and $m<r$, delete dummy colours from the same construction
at width $r$. If $r$ is prime and $m>r$, use
Corollary~\ref{arch:all-prime-widths} on $k$ disjoint boards.
Rank one follows directly.
\end{proof}

\subsection{Onefold placement before the partners are chosen}
\label{sec:ordered-partners}
\begin{theorem}\label{thm:ordered-partners}
Let $F$ be an ordered field, let $\dim_F V=2m$, and fix
$J\in\operatorname{End}_F(V)$ with $J^2=-I$. Suppose $D_m^2\in R_m$.
Then $m+1$ arbitrary labelled $F$-bases can be placed on arrival in
a onefold square before the last $m-1$ rows are known. For each label
$v$ of each of the first $m-1$ bases the corresponding later row
may supply any partner $av+bJv$, $a,b\in F$, $b\ne0$, in the column
already occupied by $v$. For a square of bases, the supplied labels
in each later row form its input basis. Column independence holds for
every allowed choice of the individual partners. More generally, if $E_c$ is the span of the $m+1$
early entries of column $c$, its partner for $v$ may be chosen
anywhere in $(E_c+FJv)\setminus E_c$.
\end{theorem}
\begin{proof}
Put $L=F(i)$ and give $V$ its $L$-structure by $iv=Jv$.
Every $F$-basis splits into two $L$-bases. Indeed, if its columns
in $L$-coordinates form $X$, the matrix obtained by stacking $X$
over $\bar X$ is invertible: it is the real coordinate matrix of
the basis followed by the invertible change from real and imaginary
parts to a coordinate and its conjugate. Laplace expansion in its
first $m$ rows gives complementary nonzero maximal minors of $X$.

Use Proposition~\ref{prop:balanced-invariant-frames} in dimension $m$
at multiplicity two. Split each of the first $m-1$ arriving bases
as above, give its two lists to the two input vertices of its colour,
and place both by preserving the alternating residual. A last colour
with two unfilled lists remains. Thus in every column $c$ the $m-1$
early vectors span an $L$-hyperplane. Choose a normal $u_c$ by
adjoining a final argument to their determinant. The residual for
the two last lists is the product, up to sign, of the determinants
of the $m$ normals on each of their two destination sets. Both sets
therefore give bases in the dual $L$-space.

Provisionally give each early entry $v$ the partner $Jv$. The $m-1$
pairs in column $c$ span its complex hyperplane over $F$, and the
two vacant slots test independence by an alternating form $A_c$ on
its two-dimensional quotient. In real coordinates choose a matrix
for each pulled-back form. We claim
\[
       [z_1\cdots z_{2m}]\det\!\left(\sum_{c=1}^{2m}z_c A_c\right)
                        \ne0 .
\]
After extension to $L$, the kernel of $A_c$ is the direct sum of the
hyperplanes cut out by $u_c$ and $\bar u_c$ in the two eigenspaces of
$J$. Hence $A_c$ is proportional to $u_c\wedge\bar u_c$.
In eigenspace coordinates the skew matrix has off-diagonal blocks
$M,-M^{\mathsf T}$ and determinant $(\det M)^2$, where, on writing
$U=(u_1,\ldots,u_{2m})$, one has
$M=U\operatorname{diag}(\alpha_c z_c)\bar U^{\mathsf T}$ with
$\alpha_c\ne0$. Cauchy--Binet now gives the coefficient up to a
single nonzero factor as
\[
    \sum_{|I|=m}
        N_{L/F}(\det U_I)N_{L/F}(\det U_{I^c}).
\]
Every norm is a sum of two squares. The complementary bases of
normals give a positive summand in the ordered field.

On arrival of the next $F$-basis $B=(b_j)$ multiply the pencil
on the left by $B^{\mathsf T}$. Its squarefree coefficient remains
nonzero. Multilinearity in the rows expands that coefficient over
bijections between labels and columns. Consequently some bijection
$j(c)$ makes the covectors $x\mapsto A_c(b_{j(c)},x)$ a basis.
Make this assignment immediately. Evaluating the covectors on the
next arbitrary basis gives an invertible matrix, so a nonzero
determinant term places that basis as well. Every provisional column
is now a basis. Its early span $E_c$ has dimension $m+1$, and the
classes of its $m-1$ provisional partners form a basis modulo $E_c$.
Each class may independently be rescaled by any nonzero scalar
and lifted arbitrarily, which gives the stated choices.
\end{proof}

\begin{corollary}\label{cor:ordered-partners-flag}
The conclusion of Theorem~\ref{thm:ordered-partners} holds in every
dimension $2m$, over every ordered field if the first
$\lfloor m/2\rfloor$ of the $m-1$ prototype bases are adapted over
$F$ to a given flag of $J$-invariant subspaces of dimensions
$2,4,\ldots,2m$. The remaining $\lceil m/2\rceil+1$ early bases
are arbitrary.
\end{corollary}
\begin{proof}
In each structured prototype the two real labels at each grade
give two nonzero vectors in its one-dimensional $L$-quotient.
Give one to each of two lists. Both resulting $L$-bases respect the
complete complex flag. Apply the fixed table and alternating
residual in the proof of Corollary~\ref{cor:half-flag-independent}
with $n=m$, $e=\lceil m/2\rceil$, keeping one arbitrary colour
unfilled. Its residual still alternates two full lists on their
disjoint sets of $m$ columns. Their normals therefore form two
bases, exactly as in Theorem~\ref{thm:ordered-partners}, whose
coefficient argument completes the proof.
\end{proof}

\subsection{Fixed placements for the copies of a common basis}
\label{sec:exceptional-composition}
Suppose $e$ colours consist of arbitrary input bases, while every
basis of each of the other $n-e$ colours has the same set of
projective points as a known basis $A$. The vectors in these common
colours may be rescaled and their labels permuted independently.

\begin{theorem}\label{thm:exceptional-online}
Partition $n=r_1+\cdots+r_t$ with $r_i\ge e\ge1$. Suppose each
$r_i$ has a multiplicity-$k$ graph with normalized count nonzero in
$K$. There is a fixed set of destinations for each of $k$ independent
bases of each colour, permitting irrevocable placement in any arrival
order. Every output is a basis, contains every colour once, and uses
each original occurrence only in its prescribed input copy.
The destinations of the individual projective points in the common
colours can also be fixed before the arbitrary bases arrive.
\end{theorem}
\begin{proof}
Use $A$ as coordinates and partition it into $S_i$ of sizes $r_i$.
Each arriving arbitrary basis $B$ can be partitioned into $B_i$ such
that its projections to the coordinate spaces $K^{S_i}$ are bases.
Indeed in the Laplace expansion of $\det B$ by these row blocks
at least one product of complementary minors is nonzero.

In dimension $r_i$ use the graph for $e$ arbitrary colours and
$r_i-e$ common colours. Run its common inputs first as coordinate bases,
fixing them once for all. Its $kr_i$ outputs each contain $e$
positions for the arbitrary colours. Enlarge every such column by
all coordinate directions outside $S_i$. In the eventual full column,
the fixed $n-e$ coordinate points together with the $e$ arbitrary
vectors are a basis, because after contracting the outside coordinates
the local column is a basis. Each arbitrary input copy has
$\sum_i r_i=n$ destinations. Partition it by Laplace expansion and
use the online rule of each local graph on its projected input.

It remains to assign the fixed points to the $k(n-e)$ common inputs.
In the incidence graph between the $kn$ columns and $A$, a column
has $n-e$ neighbours. A point of $S_i$ is used $k(r_i-e)$ times
inside its block and $k(n-r_i)$ times elsewhere. Split it into $k$
vertices of degree $n-e$. The resulting regular bipartite graph on
$kn+kn$ vertices splits into $n-e$ perfect matchings, by Hall's
theorem. Give one matching to each common colour. Each of the $k$
clones of a point is used once in that colour, so its clone index
can specify the input copy. This assignment uses only the preplaced
coordinate points. The cases $n=e$ and $r_i=e$ use the same argument
with empty sets of common positions where appropriate.
\end{proof}

\begin{corollary}\label{cor:exceptional-m}
For every $n\ge e$, every
\[
 k\ge\left\lceil\frac{n}{2\lfloor n/e\rfloor}\right\rceil
\]
suffices in Theorem~\ref{thm:exceptional-online} over characteristic
zero and outside one finite set of primes depending only on $e$.
In particular every $k\ge e$ works, uniformly in $n$.
In characteristic zero $k=2$ works for every $e\le61$ in every
ambient dimension $n\ge e$. For $e=62$ the same conclusion holds
in every $n\ge62$ except possibly $121$. For any odd prime $p\ge e+2$, it also
works for every $n\ge(p-2)\lceil(p-3)/6\rceil$ with $n\ge p-2$.
\end{corollary}
\begin{proof}
Choose $t=\lfloor n/e\rfloor$ blocks as equal as possible. Their
sizes lie in $[e,2e-1]$ and the largest is $\lceil n/t\rceil$.
Use Corollary~\ref{cor:linear-online-characteristics} in this finite
range. If $n\ge2e-1$, Corollary~\ref{cor:half-flag-independent}
gives the twofold assertion in every characteristic, for every $e$.
For $e\le61$ the remaining ranks satisfy $n\le 2e-2\le120$,
where Theorem~\ref{arch:families} gives an unrestricted twofold graph.
For $e=62$ the remaining ranks are at most $122$, and the same theorem
includes $122=2\cdot61$. For the last
claim, every rank in $[p-2,p+4]$ works. The sums of $j$ such
integers fill $[j(p-2),j(p+4)]$; these intervals meet or are
consecutive once $6j\ge p-3$.
\end{proof}

\subsection{Onefold schedules for independent bases adapted to a flag}
\label{subsec:onefold-flag-composition}

\begin{proposition}\label{prop:onefold-flag-schedule}
Let $n=\sum_{i=1}^t r_i$ with each $r_i\ge e\ge1$.
Suppose the Alon--Tarsi difference in each order $r_i$ is nonzero
in the field $K$. In dimension $n$, give $n-e$ bases independently
adapted to one complete flag, followed by $e$ arbitrary bases.
There is a onefold online arrangement in which the destinations of
all adapted labels, ordered by flag level, are fixed before any basis
arrives. The arbitrary suffix can be chosen adaptively.
\end{proposition}
\begin{proof}
In coordinates adapted to the flag, partition the coordinate indices
into consecutive blocks $S_i$ of sizes $r_i$. On the complete board of
order $r_i$, fix the assignments of $r_i-e$ coordinate rows so that
the alternating sum over the remaining rows, evaluated at coordinate
bases, has nonzero value $c_i$. Such an assignment exists because
the complete signed sum is the nonzero Alon--Tarsi difference.
Adjoin all outside coordinates in each block's columns and use the
perfect matchings of Theorem~\ref{thm:exceptional-online} to assign
these coordinates and the locally fixed coordinates to the $n-e$
global adapted rows. This fixes one destination for every flag level
in every adapted row.

Keep these positions fixed. Alternate the product of the $n$ output
determinants over all permutations in each of the $e$ arbitrary rows.
For arbitrary-row matrices $B_j$ and adapted-row matrices $C_s$ the
result factors as
\[
             \Bigl(\prod_{j=1}^e\det B_j\Bigr)F(C_1,\ldots,C_{n-e}).
\]
If every input is the coordinate basis, the outside coordinates already
occupy their columns. In any nonzero term each arbitrary row must
therefore send its labels in $S_i$ to the $r_i$ columns of that block.
The remaining signs factor by blocks up to a fixed shuffle sign,
giving $F(I,\ldots,I)=\pm\prod_i c_i\ne0$.

Every adapted label occurs once. Under a simultaneous change of ambient
coordinates, $F$ has character $\det^{n-e}$. Thus every monomial of
$F$ uses each coordinate row index $n-e$ times, and by multilinearity
uses each column index $n-e$ times. On upper-triangular $C_s$ every
surviving entry has row index at most its column index. The two sums
of all indices agree, so only diagonal entries survive. Hence
$F(C)=F(I,\ldots,I)\prod_s\det C_s$. This weight argument is an
identity of polynomials and also applies over finite fields by using
indeterminate diagonal scalings. After the fixed adapted rows arrive,
the alternating sum with coordinate placeholders for the arbitrary
rows is nonzero. Substitution of each arriving basis multiplies it by
the determinant of that basis; expanding its permutations retains
a nonzero residual until all rows have been placed.
\end{proof}

\begin{corollary}\label{cor:mms-onefold}
Over every characteristic-zero field, every even rank $n$ admits
the schedule of Proposition~\ref{prop:onefold-flag-schedule} for
$e\le\min(n,60)$. For every fixed $11/20<\theta<1$, every sufficiently
large even $n$ admits it for
\[
                   e\le\left\lfloor n/3-(n-3)^\theta\right\rfloor .
\]
\end{corollary}
\begin{proof}
For the first assertion let $d$ be the least even integer at least $e$.
Every even $n\ge d$ is a sum of even integers in $[d,2d-2]$:
subtract $d$ while the remainder is at least $2d$.
These orders are at most $118$, so use \cite[Corollary~8.1]{Juenemann}.
For the second assertion Matom\"aki, Maynard and Shao
\cite[Theorem~1.1]{MMS} represent $n-3$ as a sum of three primes
$p_i$ with $|p_i-(n-3)/3|\le(n-3)^\theta$. Set $r_i=p_i+1$.
Then $\sum_i r_i=n$, $r_i\ge e$, and Drisko's theorem gives the
required onefold coefficient in each block.
\end{proof}

\begin{corollary}\label{cor:explicit-onefold-206}
In characteristic zero the onefold schedule of
Proposition~\ref{prop:onefold-flag-schedule} permits every row to
be arbitrary in every even rank through $120$.
It permits up to $\min(n,62)$ arbitrary rows in every even rank
except possibly $122$, and up to $206$ in every even rank $n\ge330$.
\end{corollary}
\begin{proof}
For the first assertion use the complete board in the certified
even order. Every even size from $62$ to $120$ is an available block
by \eqref{eq:even-range}. Sums of $j$ such
blocks fill the even interval $[62j,120j]$. For $j\ge2$ these
intervals overlap, covering every even $n\ge124$.

For the final assertion all even orders from $330$ through $400$ are
available. The even orders from $402$ to $414$ are obtained from
$401+1,401+3,401+5$ and $409-1,409+1,409+3,409+5$, by
\cite[Theorems~1.1 and~7.14, Section~8]{Juenemann} and the
prime-neighbour theorems. From $416$ through $438$ use the two blocks
$206,n-206$, taking $210,216$ at $426$. For $440\le n\le534$ choose
one of the seven even first blocks in $[222,234]$. Their distinct
complements are even and in $[206,312]$, where only $208,220,302,304$
are absent from the donor list. There is therefore an admissible
choice. For $n\ge536$ subtract the available block $206$ and use
induction. Every block has size at least $206$.
\end{proof}

\section{Twofold arrangements with half the bases arbitrary}
\label{cf:section}

A basis is adapted to a complete flag if it can be ordered
so that its first $j$ vectors span the $j$-dimensional member of the
flag. Different adapted bases need not contain the same vectors.
In this section $D=\prod_i\det B_i$.

\begin{theorem}\label{cf:main}
Let $V$ have dimension $n$ over any field. If
$\lfloor n/2\rfloor$ of $n$ labelled bases are adapted to one common
complete flag, then they admit a balanced twofold arrangement together
with the other $\lceil n/2\rceil$ arbitrary bases.

More precisely, on the universal input in which the adapted bases are
upper triangular in a fixed ordered coordinate frame, there is an
integral identity
\begin{equation}\label{cf:integral-identity}
 \sum_{\boldsymbol\sigma}\varepsilon_{\boldsymbol\sigma}
       R_{\boldsymbol\sigma}=D^2,
 \qquad \varepsilon_{\boldsymbol\sigma}\in\{1,-1\},
\end{equation}
where every $R_{\boldsymbol\sigma}$ is a balanced twofold product.
The summands are indexed before any equal products are collected.
Every summand uses the same assignment of the adapted vectors to
columns. With each adapted basis labelled by its flag levels, this
assignment can be chosen using $n$ alone. Thus its partial table
can be fixed before any of the other $\lceil n/2\rceil$ bases are
supplied, and admits a completion for every choice of those bases.
Consequently $m$ arbitrary bases and $n-m$ bases adapted to one
complete flag suffice whenever $n\ge 2m-1$.
\end{theorem}

The proof constructs a partial contraction with one coefficient
$\pm1$, and then schedules the adapted bases in the remaining
positions. All alternating inclusions are unnormalised:
\[
 \iota_d(v_1\wedge\cdots\wedge v_d)
 =\sum_{\sigma\in S_d}\operatorname{sgn}(\sigma)
       v_{\sigma(1)}\otimes\cdots\otimes v_{\sigma(d)}.
\]
For symmetric inputs we use the integral divided powers
$\Gamma^d V=(V^{\otimes d})^{S_d}$. Their orbit-sum basis contains
each distinct ordered tensor once. In particular, a pure power
contains one tensor. These conventions ensure that no factorial is
introduced or divided out.

\subsection{A unit coordinate in one half of the columns}

Work first over the coordinate lattice $V=\mathbb Z^n$, and write
$n=2m$ or $n=2m+1$. Assume $n\ge2$. Index both the rows and the
times of one half by $0,\ldots,n-1$. In row $s$, put time $t$ in
the first compartment when $s+t<n$, and in the second compartment
otherwise. Their sizes are $n-s$ and $s$. Empty compartments contribute
the ground ring. At every time take the determinant of the $n$ row
entries in their original row order.

\begin{lemma}\label{cf:cyclic-unit}
Give each nonempty compartment either alternating or symmetric type.
The resulting half-column functional has an integral coefficient
equal to $1$ or $-1$.
\end{lemma}

\begin{proof}
Prescribe the colour
$c_{s,t}=(s+t)\bmod n$, with colours represented by the integers
$0,\ldots,n-1$. Feed each compartment the alternating or symmetric
orbit sum of its prescribed list. Those lists have distinct entries.
A contributing filling has the prescribed colour multiset in every
compartment and all $n$ colours at every time.

On each compartment--time incidence the displayed colour has the
additive form $c_{s,t}=p_o+t$, where $p_o=s$ on the first compartment
and $p_o=s-n$ on the second. If $c'$ is another contributing filling,
its compartment multisets give $\sum(c')^2=\sum c^2$. Its sums in
each compartment and at each time give
\[
 \sum c'c=\sum c'(p_o+t)=\sum c(p_o+t)=\sum c^2.
\]
Thus $\sum(c'-c)^2=0$ as an equality of ordinary integers. Every
entry agrees with the prescribed filling. Its single surviving term
has coefficient $1$ or $-1$, according to the fixed orders. The
integer argument establishes the coefficient before any field
specialization.
\end{proof}

We henceforth number the coordinate vectors $e_1,\ldots,e_n$.
In odd rank put row zero in its own volume tensor. Take shifts
$1,\ldots,m$ as the set $A$ and shifts $n-1,\ldots,n-m$ as $B$.
In even rank take the odd shifts as $A$ and the even shifts, including
zero, as $B$. Give both compartments of each $A$ row alternating
type and both compartments of each $B$ row symmetric type. Write
\[
 E=\bigotimes_a\Lambda^{d_a}V,\qquad
 U=\bigotimes_b\Gamma^{e_b}V,
 \qquad
 w=\begin{cases}n-1,&n\text{ odd},\\ n,&n\text{ even},\end{cases}
\]
where the $d_a$ and $e_b$ are the nonempty compartment sizes in
$A$ and $B$, respectively. The half-column functional is a bilinear
relative invariant $K:E\times U\longrightarrow(\det V)^w$.
In odd rank there are $n$ determinants at the times, while the
inserted row-zero volume contributes one determinant character.
Thus the remaining functional has character $(\det V)^{n-1}$,
as stated.

The decreasing list of the $e_b$ is the row-length list of
\[
 \lambda=
 \begin{cases}
 (n-1,n-2,\ldots,1,0),&n\text{ odd},\\
 (n,n-2,n-2,n-4,n-4,\ldots,2,2,0),&n\text{ even}.
 \end{cases}
\]
For $n=2$ the interior list is empty. The $d_a$ are exactly its
column heights. Here $S_\lambda V_{\mathbb Q}$ denotes the rational
Schur module of highest weight $\lambda$. Each displayed partition
is self-complementary in the rectangle with $n$ rows and $w$ columns:
$\lambda_i+\lambda_{n+1-i}=w$.

Let $S:U\to E$ be the integral tableau map which places a symmetric
packet in every tableau row and wedges every tableau column. Fix
orders when equal row lengths or column heights occur. Let
$H:E\times E\to(\det V)^w$ pair every compartment from an $A$ row
with the complementary compartment of the same row in the other
copy, by wedge product into $\det V$. There are two such wedges
per $A$ row. This pairing is perfect on the integral coordinate
lattices.

\begin{lemma}\label{cf:half-map}
For the fixed orientations,
\[
                     K(x,y)=cH(x,Sy),\qquad c\in\{1,-1\}.
\]
Over $\mathbb Q$, the image of $S$ is the unique copy of $S_\lambda V$
in $E$, and the restriction of $H$ to that copy is nondegenerate.
\end{lemma}

\begin{proof}
Work over $\mathbb Q$ for this representation-theoretic comparison.
The exterior Pieri rule places every constituent $S_\alpha V$ of
$E$ below $\lambda$ in dominance, with multiplicity one at
$\alpha=\lambda$. The symmetric Pieri rule places every constituent
$S_\beta V$ of $U$ above $\lambda$, with multiplicity one at
equality; see, for example, \cite{FultonHarris}. A pairing to
$(\det V)^w$ requires complementary partitions. If
$\alpha^c_i=w-\alpha_{n+1-i}$, then
\[
 \sum_{i=1}^j\alpha_i^c
 =jw-|\alpha|+\sum_{i=1}^{n-j}\alpha_i.
\]
Thus rectangle complementation preserves dominance among partitions
of fixed size. Since $\lambda$ is self-complementary,
only $(\lambda,\lambda)$ can contribute. Complete reducibility
over $\mathbb Q$, together with perfection of $H$, shows that its
restriction to this unique summand is nondegenerate.

The tableau map is equivariant. Give tableau row $i$ the pure
power of the coordinate vector $e_i$. Every output column is an
increasing wedge, and $S$ therefore has a unit coordinate.
The dominance argument shows that its image over $\mathbb Q$ is
$S_\lambda V$. Multiplicity one gives $K=cH(-,S-)$ for a rational
scalar $c$. The unit coordinate of $S$ and the perfect integral
pairing $H$ give a unit entry of $H(-,S-)$. Since $K$ is integral,
$c$ is an integer. Lemma~\ref{cf:cyclic-unit} gives a unit entry
of $K$, so this integer is $1$ or $-1$. The equality is an equality
of integral tensors and hence survives every coefficient change.
\end{proof}

\begin{figure}[tbp]
\centering
\begin{minipage}[c]{.48\textwidth}
\centering
\begin{tikzpicture}[x=.61cm,y=.61cm,font=\small]
 \foreach \s in {0,...,4} {
   \foreach \t in {0,...,4} {
     \pgfmathtruncatemacro{\colour}{mod(\s+\t,5)}
     \pgfmathtruncatemacro{\wrap}{\s+\t}
     \ifnum\wrap<5
       \fill[figBlue!10] (\t,-\s) rectangle (\t+1,-\s-1);
     \else
       \fill[figRust!15] (\t,-\s) rectangle (\t+1,-\s-1);
     \fi
     \node at (\t+.5,-\s-.5) {$\colour$};
   }
   \node[anchor=east] at (-.15,-\s-.5) {$\s$};
 }
 \foreach \t in {0,...,4}
   \node at (\t+.5,.4) {$\t$};
 \draw[step=1,figInk!25,very thin] (0,0) grid (5,-5);
 \draw[figInk,thin] (0,0) rectangle (5,-5);
 \draw[figInk,line width=.8pt]
     (5,-1)--(4,-1)--(4,-2)--(3,-2)--(3,-3)
     --(2,-3)--(2,-4)--(1,-4)--(1,-5);
 \node[anchor=west,font=\footnotesize] at (5.18,-.5) {volume};
 \node[anchor=west,font=\footnotesize] at (5.18,-2) {$A$};
 \node[anchor=west,font=\footnotesize] at (5.18,-4) {$B$};
 \draw[decorate,decoration={brace,amplitude=3pt},figInk]
      (5.06,-1.1)--(5.06,-2.9);
 \draw[decorate,decoration={brace,amplitude=3pt},figInk]
      (5.06,-3.1)--(5.06,-4.9);
 \node[anchor=north,font=\footnotesize] at (2.5,-5.4)
          {$c_{st}=s+t\pmod5$};
\end{tikzpicture}
\end{minipage}\hfill
\begin{minipage}[c]{.48\textwidth}
\centering
\begin{tikzpicture}[x=.61cm,y=.61cm,font=\small]
 \foreach \s in {0,...,4} {
   \pgfmathtruncatemacro{\len}{4-\s}
   \foreach \t in {0,...,3} {
     \ifnum\t<\len
       \fill[figBlue!65] (\t,-\s) rectangle (\t+1,-\s-1);
     \else
       \fill[figRust!60] (\t,-\s) rectangle (\t+1,-\s-1);
     \fi
   }
 }
 \draw[step=1,white,line width=.4pt] (0,0) grid (4,-5);
 \draw[figInk,thin] (0,0) rectangle (4,-5);
 \draw[figInk,line width=.8pt]
       (4,-1)--(3,-1)--(3,-2)--(2,-2)--(2,-3)
       --(1,-3)--(1,-4)--(0,-4);
 \node[anchor=east,font=\footnotesize] at (-.15,-2.5) {$n=5$};
 \node[anchor=south,font=\footnotesize] at (2,.22) {$w=4$};
 \node[anchor=north,font=\footnotesize] at (2,-5.4)
        {$\lambda=(4,3,2,1,0)$};
\end{tikzpicture}
\end{minipage}
\[
 \sum_{s,t}(c'_{st}-c_{st})^2=0
 \quad\Longrightarrow\quad c'=c,
 \qquad
 \lambda_i+\lambda_{n+1-i}=w.
\]
\caption{Two integral steps in the half-flag proof. The left panel
shows the cyclic colouring for \(n=5\), split into the prescribed row
compartments. Every competing filling has the prescribed colour
multiset in each compartment and every colour once at each time.
The equality of integer sums of squares forces the displayed
colouring and produces a coefficient of absolute value one before
any reduction to a field. The right panel shows the corresponding
partition and its rotated complement in the \(n\)-by-\(w\)
rectangle. The complementary column heights give the perfect wedge
pairings used to join the two halves. The same arguments apply with
the partitions specified before Lemma~\ref{cf:half-map} for every \(n\).}
\label{fig:half-flag-unit}
\end{figure}

\subsection{Joining two halves and retaining original labels}

Put $h=\lceil n/2\rceil$ and $r=n-h$. Use two copies of the
half-column masks. In each row of $A$, join its first compartment
in either half to its second compartment in the other half.
Each joined pair has $n$ positions and receives an original volume
tensor. In odd rank also use a separate original volume in row zero
in each half. There are $h$ closed rows: the $A$ rows, together with row zero
in odd rank. Each has two volume tensors on complementary $n$-sets
of times, and each volume retains its own set of basis labels.
Wedge the inserted
vectors at every time. Their partial contraction is an integral
tensor
\[
                   P\in(\Lambda^hV)^{\otimes2n}.
\]

\begin{lemma}\label{cf:partial-unit}
The tensor $P$ has a coordinate equal to $1$ or $-1$ in the
ordinary exterior basis. In its coordinate indexing sets
$H_t\subseteq[n]$, $|H_t|=h$, every colour occurs exactly $2h$
times as $t$ ranges over the $2n$ times.
\end{lemma}

\begin{proof}
For a split $a+(n-a)=n$, the original volume is the sum of
$\iota_a(e_I)\otimes\iota_{n-a}(e_{I^c})$ over increasing
$a$-subsets, with the complementary shuffle signs. This is exactly
the integral coevaluation for wedge duality. Therefore joining
the $A$ caps contracts the two half-forms by $H^{-1}$.
On symmetric inputs $y,z$ the result is, up to the fixed sign,
$H(Sy,Sz)$, by Lemma~\ref{cf:half-map}.

Give tableau row $i$ in $y$ the pure power of $e_i$, and tableau
row $i$ in $z$ the pure power of $e_{n+1-i}$. A column of height
$a$ in $Sy$ is the wedge of the first $a$ colours, and its
complementary partner in $Sz$ is the wedge of the last $n-a$
colours. Every volume has value $1$ or $-1$, so
$H(Sy,Sz)=\pm1$. All remaining original slots in this test carry
individual coordinate vectors. At any time their colours are
distinct, since the value is nonzero. The test thus reads a single
coordinate of $P$, up to sign. Every closed row cap contains two
volumes, each using every colour once; hence each colour occurs
$2h$ times in the indexing sets $H_t$.
\end{proof}

\begin{proof}[Proof of Theorem~\ref{cf:main}]
For rank one the assertion is immediate. For $n\ge2$, take the
unit coordinate of Lemma~\ref{cf:partial-unit}. Join each time
$t$ to the colours outside $H_t$. Every time has degree $r$ and
every colour has degree $2r$. Split each colour vertex into two
vertices of degree $r$. The resulting bipartite graph is
$r$-regular with $2n$ vertices on each side. It has a perfect
matching by Hall's theorem: every set of vertices on one side
sends $r$ times its size in edges into vertices of degree at most
$r$. Removing a perfect matching leaves a regular graph of degree
$r-1$, so induction decomposes the graph into $r$ perfect matchings. These matchings schedule the $r$ coordinate
bases: each row uses every label twice, and its entries together
with $H_t$ supply all colours at every time.

Renumber the $h$ closed rows as $1,\ldots,h$, and place the
arbitrary input bases there. Place the adapted input bases in the
$r$ scheduled rows. For each closed row independently permute its
basis labels on its two prescribed volume sets. Let
$\boldsymbol\sigma=(\sigma_i^+,\sigma_i^-)_{i=1}^h$ be those
$2h$ permutations, and retain the scheduled original vectors in
the $r$ adapted rows. Define
\[
 Q=\eta\sum_{\boldsymbol\sigma\in(S_n)^{2h}}
 \left(\prod_{i=1}^h\operatorname{sgn}(\sigma_i^+)\operatorname{sgn}(\sigma_i^-)\right)
 \prod_{t=1}^{2n}\det(v_{1,t},\ldots,v_{n,t}),
\]
where $\eta$ makes the selected coordinate equal to $1$.
Every summand is a balanced twofold product. To perform the
alternation, first keep the two copies of each closed basis
independent. An alternating $n$-linear form in either copy factors
through its determinant over the integral coefficient ring.
Identifying the two copies afterwards gives the integral factorization
\[
 Q=\left(\prod_{i=1}^h\det B_i^2\right)
            Q_0(T_1,\ldots,T_r),
\]
where $T_1,\ldots,T_r$ are the frames in the scheduled rows.
This factorization first holds with those frames arbitrary. We now
restrict them to be upper triangular and prove
$Q_0=\prod_{\ell,j}(T_\ell)_{jj}^2$.

Under a simultaneous spatial transformation $g$, the $2n$
transversal determinants have character $\det(g)^{2n}$, while the
$h$ extracted squared determinants account for $\det(g)^{2h}$.
Cancellation in the integral polynomial domain therefore gives
character $\det(g)^{2r}$ for $Q_0$. Apply this identity to the formal
diagonal matrix $g=\operatorname{diag}(z,z^2,\ldots,z^n)$ over
$\mathbb Z[z,z^{-1}]$. It assigns weight $j$ to coordinate $e_j$. Every selected coordinate
of a level-$j$ upper triangular vector has weight at most $j$.
The schedule uses each label twice, so the sum of these upper
bounds is $2r\sum_jj$, exactly the required character weight.
Every nonzero monomial must attain equality in every position.
Only diagonal entries can occur. Their coefficient is one by
the chosen unit coordinate and schedule. This proves
\eqref{cf:integral-identity} over $\mathbb Z$.

The $r$ adapted rows stay fixed throughout this identity. Their
level schedule is determined by the chosen unit coordinate and
perfect matchings, which can be fixed once for each $n$ before any
vector values are given. Thus the same adapted partial table admits
a completion for every subsequent choice of the $h$ other bases.

For invertible bases over a field, its right side is nonzero,
so some original determinant product is nonzero. Those $2n$
columns give the required arrangement. If fewer than $h$ bases
are arbitrary, include further adapted bases among the $h$
closed rows. The inequality $m\le h$ is equivalent to
$n\ge2m-1$.
\end{proof}

\begin{corollary}[Fixing all adapted rows before completion]
\label{cf:universal-schedule}
Let $n\ge1$ and $0\le m\le\lceil n/2\rceil$. For every characteristic there is
an assignment of the flag levels to $2n$ columns in $n-m$ rows,
using each level exactly twice in each row, with the following
property. Over every field of that characteristic, for every
complete flag and every $n-m$ labelled bases adapted to it, the
resulting partial table admits a balanced twofold completion for
every subsequent choice of the other $m$ bases. The assignment
depends only on $n$, $m$ and the characteristic, and can be chosen
before any vector values are given.

More precisely, there is a finite family of such assignments with
integral identities on the upper-triangular input
\begin{equation}\label{cf:fixed-table-identities}
 Q_\rho=c_\rho D^2,\qquad c_\rho\in\mathbb Z,
 \qquad \sum_\rho\varepsilon_\rho c_\rho=1,
 \quad\varepsilon_\rho\in\{1,-1\}.
\end{equation}
Every product in $Q_\rho$ uses the same entries in all $n-m$
adapted rows. When $m=\lceil n/2\rceil$, this family consists of
one assignment with coefficient $1$, and it works simultaneously
in every characteristic.
\end{corollary}

\begin{proof}
Rank one is immediate. Suppose $n\ge2$, and put
$h=\lceil n/2\rceil$ and $r=n-h$. Use the fixed schedule for the
$r$ adapted rows in Theorem~\ref{cf:main}. Of its $h$ closed rows,
place the $m$ arbitrary bases in the first $m$, and adapted bases
in the remaining $h-m$. For each
$\rho\in(S_n)^{2(h-m)}$, fix the label permutations on the two
prescribed volume sets of every additional adapted row. Let
$Q_\rho$ be the signed sum that alternates only the two copies of
each of the $m$ arbitrary bases, including the fixed orientation
sign $\eta$ from the proof of Theorem~\ref{cf:main}.
Then all $n-m$ adapted rows stay fixed in $Q_\rho$.

The same integral alternation gives
\[
 Q_\rho=\left(\prod_{i=1}^{m}\det B_i^2\right)
               C_\rho(T_1,\ldots,T_{n-m}).
\]
The residual polynomial has determinant character $2(n-m)$,
and every label of every adapted frame occurs twice. Restricting
the $T_\ell$ to upper-triangular matrices and applying
$\operatorname{diag}(z,z^2,\ldots,z^n)$, the sum of the upper
bounds on coordinate weights is exactly
$2(n-m)\sum_j j$. Every nonzero monomial therefore uses only
diagonal entries. Consequently
\[
 C_\rho=c_\rho\prod_{\ell=1}^{n-m}\prod_{j=1}^n
                          (T_\ell)_{jj}^2,
 \qquad c_\rho\in\mathbb Z,
\]
which proves the individual identities in
\eqref{cf:fixed-table-identities}.

Summing over $\rho$ with the products $\varepsilon_\rho$ of its
permutation signs restores all the alternations in
\eqref{cf:integral-identity}. Comparing the coefficients of $D^2$
gives $\sum_\rho\varepsilon_\rho c_\rho=1$.
Thus in characteristic zero some $c_\rho$ is nonzero, and in
characteristic $p$ some $c_\rho$ is not divisible by $p$.
Choose such a $\rho$ once for each characteristic. Its schedule
depends only on $n$, $m$ and that characteristic. For every choice
of the input bases, the right side of its identity is nonzero;
hence a product in $Q_\rho$ gives a completion while preserving
all adapted entries. If $m=h$, there is no $\rho$ choice and the
single coefficient is $1$, as asserted.
\end{proof}

\begin{corollary}\label{cor:half-flag-independent}\label{intro:half-flag}
Let $e\le\lceil n/2\rceil$, and give two independent labelled bases
to each of $n$ colours over any field. Suppose that both bases of
each of $n-e$ designated colours are adapted to a given complete
flag. All $2n$ inputs have prescribed sets of $n$ destinations.
The flag levels in every designated input have prescribed individual
destinations. If the designated inputs arrive first, each input can be
placed irrevocably on arrival so that the $2n$ outputs are bases,
each using one occurrence of every colour.
The schedules depend only on $n,e$ and the characteristic; for
$e=\lceil n/2\rceil$ one schedule works in every characteristic.

If all the designated bases have the same known set of projective
points, the conclusion holds in \emph{every} arrival order. This
applies in every dimension $n\ge2e-1$, over every field.
\end{corollary}
\begin{proof}
In \eqref{cf:fixed-table-identities} keep the two alternating
volumes in each arbitrary colour independent. At each level of
each designated colour, assign its two scheduled occurrences to
distinct copies. Each designated copy then uses each level once.
For the further designated rows fixed by $\rho$, use their two
original volume sets as the copy sets. On these fixed destinations
alternate only the $2e$ arbitrary inputs. The resulting integral
polynomial factors as
\[
 Q_\rho=
 \left(\prod_{j=1}^{e}\prod_{a=1}^2\det B_{ja}\right)
 F_\rho(C_{11},C_{12},\ldots,C_{n-e,2}).
\]
Every column label of each designated copy occurs once. The torus
weight calculation of Corollary~\ref{cf:universal-schedule} gives
$F_\rho=c_\rho\prod_{s,a}\det C_{sa}$ on independent triangular
matrices, since the diagonal coordinate test evaluates both copies
at the identity. Select $c_\rho$ nonzero in the field as in that
corollary. With all designated entries placed, maintain the signed
sum with coordinate placeholders at the unseen arbitrary inputs.
Each new basis multiplies the residual by its determinant before
its assignment is fixed. Expanding that basis and preserving one
nonzero summand proves the first assertion.

For the last assertion choose coordinate representatives of the
known projective basis and insert them at every designated position
before any input arrives. When a designated input is disclosed, put
its points in the prescribed positions. Their independent rescalings
multiply every determinant product by the same nonzero factor,
since each occurrence is used once. The arbitrary inputs can
therefore run the preceding rule as they appear, in any order.
\end{proof}

\begin{remark}\label{rem:adapted-order}
The order restriction for individually prescribed flag levels is
necessary for every $n\ge2$ and every $1\le e<n$.
Give every arbitrary input the basis
$(e_n,e_n+e_1,\ldots,e_n+e_{n-1})$ first. Choose a column
prescribed for a designated vector of flag level $n$. That column
already contains an arbitrary vector $v$ outside
$\langle e_1,\ldots,e_{n-1}\rangle$. Giving every designated input
the basis $(e_1,\ldots,e_{n-1},v)$ now repeats $v$ in that column.
This argument applies at every multiplicity.
\end{remark}

\begin{flagonline}
Let $r=\lfloor n/2\rfloor$ designated bases be adapted to one given
complete flag, and suppose they arrive first, with their labels
ordered by flag level. Over every field the twofold placement can be
made online, including the placements of the subsequent arbitrary
bases. Over $\C$, for every odd $n\ge3$, two is the least positive
multiplicity admitting such a rule for every input in this class.
\end{flagonline}
\begin{proof}
Assign each adapted row its fixed slots from Theorem~\ref{cf:main}.
The proof of that theorem keeps two complete alternating lists in
every remaining row, and its identity has scalar one. With the
adapted slots fixed, putting coordinate bases in the other rows
therefore gives a nonzero test. As in Lemma~\ref{online:normalized},
expand one new row at a time, preserving this test.

For the lower bound, announce the coordinate flag. The adversary of
Bollen and Draisma~\cite[proof of Theorem~2.3]{BollenDraisma} first
supplies $n-2$ copies of the standard basis, and then chooses the
last two bases in response to the placements. Since $r\le n-2$ for
odd $n\ge3$, the first $r$ bases satisfy exactly the prescribed
flag condition. The adversary consequently defeats any onefold rule
even with that flag and those row roles announced in advance.
\end{proof}

\begin{corollary}\label{cf:rings}
The identity~\eqref{cf:integral-identity} survives arbitrary
commutative coefficient change, including nonflat change and
nonreduced coefficient rings. On the globally free ordered-flag
input, where every original basis determinant is a unit, its
admissible products generate the unit ideal. Their principal opens
cover the base, and over a local ring one of them is a unit and
gives an arrangement. The universal-completion statement
of Corollary~\ref{cf:universal-schedule} also holds over local rings,
with a schedule depending only on $n$, $m$ and the residue
characteristic. Raising \eqref{cf:integral-identity} to the $s$th
power gives a scalar-one integral certificate for $D^{2s}$.
For a fixed table in \eqref{cf:fixed-table-identities}, the
corresponding coefficient is $c_\rho^s$.
\end{corollary}

\begin{proof}
The identity is integral before any localization. Divide by the
unit $D^2$ to obtain the unit-ideal assertion. In a local ring a
sum of nonunits cannot be a unit, so one admissible product and each
of its column determinants are units. For the fixed tables in
\eqref{cf:fixed-table-identities}, the relation
$\sum_\rho\varepsilon_\rho c_\rho=1$ gives an index with
$c_\rho$ a unit. This index can be chosen from the residue
characteristic before any input values are given, and its identity
gives the asserted universal completion. Raising the identity to
the $s$th power concatenates $s$ admissible twofold arrays and gives
the certificate for multiplicity $2s$. For flags of projective
bundles the same statements apply on free flag trivializations.
\end{proof}

\section{Completing a whole group of arbitrary bases}
\label{paper:group-completion}

\subsection{Restriction of the full row-cap module}

For a free module $W$ of rank $d$, let $\mathcal C_{d,2}$ be the
$\Z$-span of the two-volume covectors on $2d$ labelled positions:
for each $d$-set $S$ take the determinant in the positions $S$
and the determinant in its complement, both in increasing order.
The determinant line is retained if no volume has been chosen.

\begin{proposition}\label{paper:cap-restriction}\label{stx:cap-restriction}
Let $V=G_1\oplus\cdots\oplus G_k$ with $\dim G_q=s$.
Partition the $2ks$ positions into $k$ blocks of $2s$ positions,
and restrict every position of block $q$ to $G_q$.  Then
\[
 \operatorname{res}:\mathcal C_{ks,2}
       \longrightarrow\bigotimes_{q=1}^k\mathcal C_{s,2}
\]
is surjective over $\Z$.  It has a $\Z$-linear section, and this
section survives every commutative coefficient change.
Every term and lift uses the original positions.
\end{proposition}
\begin{proof}
A cap vanishes on restriction unless each of its two volumes uses
exactly $s$ positions of every block.  A surviving cap restricts to
the product of its lower caps, with the determinant shuffle sign.
Conversely, given one lower cap in every block, unite their first
volume lists and unite their second volume lists.  These are two
complementary $ks$-sets of the upper positions.  Their
upper cap restricts to the required product, up to that fixed sign.
This proves surjectivity on the cap modules, including all their
relations.

Each lower cap module is a subgroup of a finite free tensor lattice
and is therefore free over $\Z$.  Its tensor product is free.
Choose a $\Z$-basis of this target and choose a lift of each basis
element by the proved surjection.  These lifts give a section.
The identity $\operatorname{res}\circ\operatorname{sec}=I$ is
integral, so it remains an identity after every coefficient change.
The particular section need not preserve slot permutation symmetries.
\end{proof}

\begin{remark}
Lifting every free cap generator by unions need not preserve all
relations among the lower generators.  A section on the cap module
is obtained by lifting an integral basis, as in the proof.
\end{remark}

\subsection{A fixed partial table and its integral identity}

A full rank-$s$ twofold cap places, at each of the $s$ input bases,
two volume tensors on complementary $s$-sets of the $2s$ times,
and contracts every time with its transversal determinant.
Its value $c$ on the coordinate frames gives the identity
$cD_s^2$ by Proposition~\ref{mod:graph-identity}.
Integer linear combinations of such caps are allowed.

A frame adapted to a split flag with $k$ quotients of rank $s$
contains $s$ designated original vectors at every grade; their
images form a quotient frame.  Components in lower grades are
unrestricted.

\begin{theorem}\label{paper:integral-group-completion}\label{stx:integral-group-completion}
Let $n=ks$, $k\ge2$.  Suppose $n-s$ original frames are adapted
to one split flag whose $k$ successive quotients have rank $s$.
The other $s$ frames are arbitrary.

If a rank-$s$ full twofold cap has integer scalar $c\ne0$, there
is an integral homogeneous identity on this entire filtered input
family
\begin{equation}\label{paper:group-scalar}
 c^{k^2}D_n^2=\sum_\sigma z_\sigma R_\sigma,\qquad z_\sigma\in\Z,
\end{equation}
with only original balanced twofold products on the right.
If $g=g_{s,2}\ne0$, one may instead take the scalar
\begin{equation}\label{paper:normalized-group-scalar}
 (s!)^k g^{k^2}.
\end{equation}

Over a field in which the indicated donor full-cap scalar is
nonzero, one partial table on the $n-s$ adapted input bases can be
chosen before the $s$ arbitrary frames are supplied.  The same
partial table then admits a balanced completion for every choice
of those frames.
\end{theorem}
\begin{proof}
Divide the input bases into $k$ groups of $s$, numbered modulo $k$,
with the arbitrary input bases in group zero.  Divide the $2n$ times
into $k$ blocks of $2s$.  In time block $q$, assign adapted input basis
group $r\ne0$ to grade $q+r$.  Every old basis visits each grade
exactly once.  Grade $q$ is precisely the missing grade in that
time block.

For every visit $(q,r)$ choose a lower-rank twofold determinant
product on the $s$ quotient frames.  Fix these choices
temporarily, so all old original vectors at all times are fixed.
At each time block $q$ choose a rank-$s$ full cap, allowing an
integer linear combination of such caps.  For every arbitrary
input basis unite the first volume lists of these $k$ caps, and likewise
unite their second lists.  They are two disjoint $n$-sets of
upper times.  Alternating the arbitrary basis's complete labels
on these two lists makes the resulting polynomial a multiple of
that basis's determinant squared.  Do this for all $s$ arbitrary
input bases.

Evaluate the resulting scalar at coordinate arbitrary frames
formed from bases of the flag quotients.  In a nonzero summand,
each output column contains at most $\dim V_j$ vectors in
$V_j$.  Over the entire board, every input basis uses each label twice,
so the sum of these counts is exactly $2n\dim V_j$.  Equality
of the sum forces equality in every output column, for every
$j$.  Since the old columns in time block $q$ already fill every
other grade, all $s$ arbitrary entries in that block must have
grade $q$.

Each column determinant is consequently block triangular in the
flag order.  Its value is the product of its old quotient
determinants and the missing-grade determinant, with a fixed input basis
shuffle sign.  The restriction and union of caps in
Proposition~\ref{paper:cap-restriction} therefore give, for the
fixed old table,
\begin{equation}\label{paper:fixed-old-polynomial}
 \pm c^k
 \left(\prod_{q,r\ne0,t\in q}\Delta_{q,r,t}\right)
 \prod_{f\ {\rm arbitrary}}\det(B_f)^2 .
\end{equation}
This calculation is a polynomial identity over $\Z$: it can first
be performed on the generic input over $\Q$, where alternation
extracts the arbitrary determinant factors, and the original
expressions have integer coefficients.  It retains every lower
component of every old filtered vector.

Now sum over the old quotient arrangements with the coefficients
of the donor identity.  There are $k(k-1)$ old visits, and each
supplies $c$ times the product of the squared quotient
determinants of its frames.  Multiplying these identities into
\eqref{paper:fixed-old-polynomial} gives $c^{k+k(k-1)}=c^{k^2}$.
The product of the quotient determinants of each old basis is its
whole-frame determinant, after fixing one label order.  Squaring
removes these ordering signs.  This proves
\eqref{paper:group-scalar}.

For \eqref{paper:normalized-group-scalar}, use the content identity
of Proposition~\ref{paper:complete-content}, of scalar $g$, at
each old quotient visit.  The same integer combination of full
graph caps has scalar $s!g$, so use that on the $k$ arbitrary
blocks.  The total scalar is
$(s!g)^k g^{k(k-1)}=(s!)^k g^{k^2}$.

Finally suppose $c\ne0$ in a field.  The lower donor identity
chooses, at each old visit, an nonzero quotient determinant
product before the arbitrary frames are supplied.  Fix the
resulting old table.  Formula \eqref{paper:fixed-old-polynomial}
is then nonzero for every arbitrary tuple of bases.  At least one
of its genuine balanced summands completes that same old table.
\end{proof}

\begin{figure}[bp]
\centering
\begin{minipage}[c]{.49\textwidth}
\centering
\small
\begin{tikzpicture}[x=1.18cm,y=.86cm,font=\small]
 \fill[figBlue!10] (0,0) rectangle (3,-1);
 \draw[step=1,figInk!25,very thin] (0,0) grid (3,-3);
 \draw[figInk,thin] (0,0) rectangle (3,-3);
 \foreach \q in {0,1,2} {
   \node at (\q+.5,.42) {$T_{\q}$};
   \foreach \r in {0,1,2} {
     \pgfmathtruncatemacro{\grade}{mod(\q+\r,3)}
     \node at (\q+.5,-\r-.5) {$W_{\grade}$};
   }
 }
 \node[anchor=east,align=right,font=\footnotesize] at (-.13,-.5)
       {arbitrary group\\at the test frame};
 \node[anchor=east,font=\footnotesize] at (-.13,-1.5) {old group 1};
 \node[anchor=east,font=\footnotesize] at (-.13,-2.5) {old group 2};
 \node[anchor=north,font=\footnotesize,align=center] at (1.5,-3.35)
       {Each group has \(s\) input bases.\\
        Each time block has \(2s\) positions.};
\end{tikzpicture}
\end{minipage}\hfill
\begin{minipage}[c]{.47\textwidth}
\small
For one arbitrary input basis, split the original positions
in each time block \(T_q\) into two \(s\)-sets:
\[
 T_q=S_q\sqcup S_q^c .
\]
Their unions give two complementary upper volume lists:
\[
 S=\bigcup_{q=0}^{k-1}S_q,\qquad
 S^c=\bigcup_{q=0}^{k-1}S_q^c,\qquad |S|=|S^c|=ks .
\]
On the prescribed grades, restriction gives
\[
 \operatorname{vol}_{S}\operatorname{vol}_{S^c}
  =\pm\prod_{q=0}^{k-1}
        \operatorname{vol}_{S_q}\operatorname{vol}_{S_q^c}.
\]
\end{minipage}
\medskip
\[
 \underbrace{c^k}_{\text{arbitrary-group blocks}}\,
 \underbrace{c^{k(k-1)}}_{\text{old quotient visits}}
       =c^{k^2}.
\]
\caption{Completion of an entire arbitrary group. Write \(W_q\)
for the \(q\)th flag quotient. The grade schedule
is shown for \(k=3\); old group \(r\) uses grade
\(q+r\bmod k\) in time block \(q\).
The blue row records the coordinate-frame evaluation used to
compute the scalar; the supplied arbitrary frames have no grade
restriction. The lower-dimensional arrangements fix all old entries
before those frames are supplied. The volume lists are chosen
separately for each arbitrary basis. If the donor scalar is nonzero
in the field, the resulting identity supplies a completion for
every tuple of arbitrary frames. The factor count is precisely
the scalar in \eqref{paper:group-scalar}.}
\label{fig:group-completion}
\end{figure}

\begin{corollary}\label{paper:group-rings}\label{stx:group-rings}
If the scalar in \eqref{paper:group-scalar} or
\eqref{paper:normalized-group-scalar} is a unit in a commutative ring
and all original frames are invertible, the corresponding admissible
products generate the unit ideal.  The arrangements exist locally
on a finite principal-open cover, and globally over a local ring.
The old partial tables may be chosen on a finite cover depending
only on the adapted frames.  The conclusion holds for every
positive even multiplicity by concatenation.

For fixed donor rank $s$, the necessary donor prime exclusions in
this construction are independent of the number $k$ of flag
quotients.
\end{corollary}
\begin{proof}
Apply the unit-ideal argument to the upper identity.  To make the
precommitment explicit, apply the donor identity separately to the
$k(k-1)$ old quotient tuples.  Their admissible products give finite
principal-open covers depending only on the old data.  On a common
refinement one old product at every visit is invertible.  Fixing
those visits gives \eqref{paper:fixed-old-polynomial}, whose right
side is a unit for all supplied invertible arbitrary frames.
Thus their possible completions again generate the unit ideal.
Concatenation repeats both the old table and its completion.
The displayed upper scalar has precisely the donor prime
support, irrespective of $k$.
\end{proof}

\begin{corollary}\label{paper:group-all-multiplicities}\label{stx:group-all-multiplicities}
The integral group-completion theorem holds at any positive
multiplicity $a$ for which a nonzero full rank-$s$ cap is supplied.
Its two scalar choices are
\[
 c^{k^2}D_{ks}^{\,a}
 \qquad\hbox{and}\qquad
 (s!)^k g_{s,a}^{\,k^2}D_{ks}^{\,a},
\]
respectively.  The same precommitment and ring conclusions hold
under the corresponding nonzero or unit hypotheses.
\end{corollary}
\begin{proof}
Use $as$ times in each block and join the $a$ separate lower
volume lists into $a$ upper lists for each arbitrary input basis.
Each original label now occurs $a$ times.  In the grade-count
argument, the total number of vectors in $V_j$ is
$an\dim V_j$, so equality in every column is again forced.
There are still $k$ free blocks and $k(k-1)$ old quotient visits.
Thus the donor scalar exponent remains $k^2$, and every squared
frame determinant in the proof is replaced by its $a$th power.
The normalized graph identity has the same factor $s!$
independently of $a$.
\end{proof}

\begin{corollary}\label{paper:density-free-group}\label{stx:density-free-group}\label{intro:half-subspace}
Let $\mathcal S$ be the even donor ranks with a characteristic-zero
homogeneous twofold graph certificate.  For every $s\in\mathcal S$
and every $k\ge2$, Theorem~\ref{paper:integral-group-completion}
holds in rank $ks$.  In particular, for almost every rank divisible
by four, half of the input bases may be arbitrary and the other
half need only share one coordinate subspace of half the ambient
dimension.  Their partial table can be fixed before the arbitrary
half is supplied.

If the donor exceptional count on $[Y,2Y]$ is $E(Y)$, the
exceptional count for these inputs on ranks divisible by $2k$
in $[X,2X]$ is at most $E(X/k)$. Under RH,
Theorem~\ref{thm:rota-logarithmic-exception} gives
$O_k(X^{2/3}\log^2X)$ exceptional ambient ranks for every fixed $k$.
\end{corollary}
\begin{proof}
Use the nonzero full graph scalar in characteristic zero and apply
Theorem~\ref{paper:integral-group-completion}.  The map $s\mapsto ks$
identifies the relevant donor and ambient rank sets.
\end{proof}

\begin{remark}\label{paper:characteristic-boundary}\label{stx:characteristic-boundary}
For a normalized donor coefficient $U(G)$, the full cap has
scalar $s!U(G)$.  Thus the normalized-content formulation of
Theorem~\ref{paper:integral-group-completion} requires
$s!g_{s,2}$ to be a unit.  A detection prime $p$ for a donor
rank $s=p+h-1$ satisfies $p\le s$, so it does not meet this
full-cap hypothesis.
\end{remark}

\section{One common subspace and prescribed partial arrangements}
\label{sec:one-subspace}

In a partial arrangement one can prescribe both the positions occupied by
each basis and the labels available there. This lets a certificate in a
subspace or its quotient fix part of the table before the other bases arrive.

\subsection{Prescribing the positions and the available labels}

Fix $1\le d\le n$ and an integer $k\ge1$. A \emph{mask of width $d$}
is a selection of $d$ different rows in each of $kn$ columns, with
each of the $n$ rows selected $kd$ times. The mask prescribes the
positions to be filled. In each row we may also prescribe the set of
available labels, while the assignment of those labels to the positions
is part of the construction.

\begin{theorem}\label{shared:mask}
Let $d=p-1\le n$, with $p$ prime, and let the field have characteristic
zero or $p$. In each of $n$ given bases of an $n$-dimensional space,
choose any $d$ original labels. On every mask of width $d$, the
selected labels can be placed so that each is used $k$ times and the
$d$ entries in every column are independent. For each row its $kd$
positions may first be partitioned arbitrarily into $k$ lists of
size $d$; each list then uses its $d$ selected labels once.
\end{theorem}

\begin{proof}
First suppose each selected list is a basis $C_i$ of a common
$d$-dimensional space. Form a bipartite graph with one vertex for each
of the $kn$ lists and one for each of the $kn$ columns. Each slot gives
one edge. This is a simple $d$-regular graph, since a row occurs at most
once in a column. Assign the $d$ labels bijectively to the slots of each
list, alternate over the assignments independently, and at each column
take the determinant in a fixed order of its rows. Multilinearity and
alternation in each list give an integral identity
\[
 \sum_{\text{assignments}}(\pm1)\prod_{t=1}^{kn}\det(C_{i,t}:i
 \text{ selected at }t)=c_G\prod_{i=1}^n\det(C_i)^k .
\]
On coordinate bases the assignments that survive are precisely the
proper edge colourings of $G$ with $d$ colours. The port-order
calculation in Proposition~\ref{mod:graph-identity} identifies $c_G$
with $\pm A(G)$: reordering the edges by colour at the two ends leaves
the sign of one matching permutation per colour. Glynn's coefficient
identity, Lemma~\ref{mod:glynn}, gives $c_G\equiv\pm1\pmod p$.
For $p=2$ the graph is a matching and the scalar is $\pm1$ directly.

For the original lists, compose with a single generic linear map into
a $d$-space, over the rational function field of its matrix entries.
The determinant of the image of each selected list is a nonzero
polynomial, since its vectors are independent, so the product of
these determinants is nonzero. The identity supplies an assignment
with every projected column independent. Those same original entries
are independent over the given field, as any dependence would persist
under the map and scalar extension. With the mask and this single
generic projection fixed in advance, each arriving row can also
choose its $d$ labels and place them irrevocably: their symbolic
projection determinant is nonzero for every independent input list,
so successive expansion of the full alternating lists preserves the
nonzero coordinate-frame test of Lemma~\ref{online:normalized}, and
the chosen original positions descend unchanged.
\end{proof}

\begin{corollary}\label{shared:partial}
For every rank $n$, let $p_n$ be the greatest prime at most $n+1$ and
$d=p_n-1$. Over characteristic zero, and also in characteristic
$p_n$, any $d$ chosen labels in every original basis can fill any
prescribed onefold mask of width $d$ with independent columns. The
number of unfilled slots per row and per column is $n+1-p_n$,
which is $O(n^{0.52})$ by Li.
\end{corollary}
\begin{proof}
Take $k=1$ in Theorem~\ref{shared:mask}. Li gives a prime in
$[x-x^{0.52},x]$ for every sufficiently large $x$ \cite{Li};
the published bound of Baker, Harman and Pintz gives exponent
$0.525$ \cite{BakerHarmanPintz}.
Under the Riemann hypothesis, Cram\'er's consecutive-prime bound
\cite{CramerGaps} gives $n+1-p_n=O(\sqrt n\log n)$.
\end{proof}

\subsection{A subspace of either complementary dimension}

Call a basis adapted to $W$ if it contains a basis of $W$. We use
a homogeneous determinant certificate in dimension $s$ in the
following explicit sense: there are $ks$ output columns and $s$
rows, and in each row the positions split into $k$ lists of size $s$.
Alternating the labels in each list and taking the product of the
output determinants gives a nonzero value on coordinate frames.
A nonzero linear combination of these contractions suffices, since
at least one summand has nonzero coordinate value. In particular,
each nonzero graph certificate of
Proposition~\ref{mod:graph-identity} has this property.

\begin{theorem}\label{shared:return}
Let $n=s+r$, where $1\le s\le r=p-1$ and $p$ is prime. Suppose a
homogeneous determinant certificate of multiplicity $k$ exists in
dimension $s$ over a characteristic-zero field. If $r$ of the input
bases are adapted to one subspace $W$ of dimension $s$ or $r$, they
admit a balanced $k$-fold arrangement with every choice of the other
$s$ original bases. When $W$ and the row roles are given in advance, the $r$ designated
adapted bases may arrive one at a time, followed by the $s$ arbitrary
bases. The placement of every row is irrevocable on arrival.
\end{theorem}

\begin{proof}
The two graded spaces $W,V/W$ have dimensions $s,r$; call them $E,F$
in that order of dimensions. If the dimensions agree, take $E=W$.
Each adapted input gives a basis of $W$ from its labels in $W$ and a
basis of $V/W$ from the images of its remaining labels. Choose a
splitting to construct auxiliary adapted frames for the $s$ other
rows.

Reserve $ks$ columns for all $s$ other rows to occupy the $E$-positions,
with the lists supplied by the rank-$s$ certificate. To fix all
remaining grade positions before any row arrives, use $K_{r,r}$,
whose sides represent the $r$ designated adapted rows and a block of
$r$ unreserved columns. Its signed ordered factorization count is
nonzero by Lemma~\ref{mod:glynn} (and directly when $r=1$). Group
the ordered factorizations according to the union $M$ of the first
$s$ matchings. In the matching-permutation sign convention this gives
\[
          A(K_{r,r})=\sum_M A(M)A(K_{r,r}\setminus M).
\]
Indeed, concatenating a factorization of each of the two subboards
recovers the ordered factorization with these first $s$ colours.
Use $A(\varnothing)=1$ if $s=r$. Select one $s$-regular $M$ with
nonzero summand. In each of $k$ copies of the block use $M$ for the
$E$-positions. Alternating the $s$ true $E$-labels in each adapted
row of a block gives, by the same port-order calculation as in
Theorem~\ref{shared:mask}, a scalar $\pm A(M)$ times the product of
the adapted $E$-determinants.

The complementary $F$-mask has width $r$ at every column and $kr$
positions in every row. Partition these positions into $k$ lists of
size $r$ per row. Theorem~\ref{shared:mask} supplies a nonzero scalar
$c_F$ on coordinate $F$-frames. On auxiliary adapted frames for the
other $s$ rows, keep the $E$- and $F$-lists independently alternating.
The graded sum is a product, since each determinant and each list
belongs to just one grade. On coordinate frames its scalar is, up
to sign, $c_s A(M)^k c_F\ne0$, where $c_s$ is the coordinate
evaluation of the rank-$s$ certificate.

Now place the designated adapted rows as they arrive. At each stage
evaluate this graded sum with coordinate frames in all unseen rows.
The current row still has $k$ full lists in each grade, so substituting
its genuine graded frames $E_i,F_i$ multiplies the test by
$(\det E_i\det F_i)^k$. Expand the lists of that row and retain any
placement leaving the residual test nonzero. This fixes all its
labels in their respective grade positions before any later input is
known. After $r$ stages the adapted placements are fixed and the
remaining graded contraction on the auxiliary frames is nonzero.

In each of the other rows, join the $j$th $E$-list to the $j$th
$F$-list for $1\le j\le k$, and alternate now on each full list of
length $n$. To check the value, use the auxiliary adapted frames.
Each nonzero summand has at most $\dim W$ vectors from $W$ in a
column. Their total is $kn\dim W$, so every column attains equality.
Its adapted slots are already fixed. In a reserved column all the
other rows must give grade $E$, and in each remaining column all must
give grade $F$. This holds in either filtration order, by counting the
fixed $W$-slots. Consequently, in each joined list the shuffles of
the two grades have fixed sign, and each surviving full determinant
is the product of its graded determinants up to the fixed column
order sign. The resulting evaluation equals the nonzero sum just
chosen up to sign. A change to any supplied basis in an arbitrary
row multiplies a full alternating list by the determinant of the
change, hence the value by its $k$th power. After fixing the adapted
placements, evaluate all unseen full lists at coordinate frames. The
residual test of Lemma~\ref{online:normalized} applies to the $s$
arbitrary rows since all of their lists carry full alternations. It
therefore places each arriving basis irrevocably and gives a nonzero
product of the original column determinants.
\end{proof}
\begin{corollary}\label{arch:modular-subspace}
Let $n=s+p-1$ with $p$ prime and $1\le s\le p-1$. Over a field of
characteristic $p$, suppose the rank-$s$ full homogeneous determinant
certificate of Theorem~\ref{shared:return} has nonzero coordinate
value. Then all conclusions of that theorem hold, including irrevocable
placement as each of the designated $p-1$ adapted rows arrives.
In particular, in dimension $2(p-1)$ a onefold arrangement exists
over every field of characteristic zero or $p$ when $p-1$ input
bases contain bases of one common $(p-1)$-dimensional subspace. The
adapted rows may arrive first, followed by the arbitrary rows.
\end{corollary}
\begin{proof}
In the proof of Theorem~\ref{shared:return}, Lemma~\ref{mod:glynn}
gives $A(K_{p-1,p-1})\equiv(-1)^{p-1}\pmod p$. The factorization
partition therefore has a summand $A(M)A(K_{p-1,p-1}\setminus M)$
nonzero in the ground field. The complementary mask coefficient
$c_F$ is also a unit by the same lemma. Thus the initial graded
scalar $\pm c_s A(M)^k c_F$ is nonzero, and the successive alternating
expansions in the proof proceed over this field. For the last assertion
take $s=p-1$ and $k=1$. The lower-rank certificate is the complete
board itself and has the same nonzero residue, hence also nonzero
integer value.
\end{proof}

\begin{corollary}\label{arch:independent-subspace}
Under the hypotheses of Theorem~\ref{shared:return} or
Corollary~\ref{arch:modular-subspace}, supply $k$ independent input
frames per colour: every frame in each of $r=p-1$ colours is
adapted to $W$, and all frames of the remaining $s$ colours are
arbitrary. There are $kn$ transversal bases, each using one label
from every colour and together using every original label exactly
once. With $W$ and the roles of the colours given, the adapted
frames may arrive in any order, followed by the arbitrary frames
in any order. Each frame is placed irrevocably on arrival.
\end{corollary}
\begin{proof}
Fix the masks and lists as in Theorem~\ref{shared:return}. In each
adapted colour, pair its $k$ full $E$-lists bijectively with its $k$
full $F$-lists before any input arrives. Give each arriving frame
of that colour the next pair. In each arbitrary colour, give each
frame one of the $k$ joined full lists of size $n$. These assignments
partition the positions of each colour, and each column has one
position of every colour.

At coordinate frames the initial graded contraction still has value
$\pm c_s A(M)^k c_F$. Each unused adapted pair has its own full
alternation in each grade. Substituting its arriving frame
multiplies the test with coordinate entries in that pair by
$\det E_{i,a}\det F_{i,a}$, where $E_{i,a},F_{i,a}$ are its two
graded basis matrices. Expand those alternations and fix a placement
with nonzero residual value. This argument applies in any order
among the adapted frames. Once all these placements are fixed,
saturation of $W$ in the auxiliary evaluation identifies the graded
test, up to sign, with the alternating evaluation on the joined
lists, exactly as in Theorem~\ref{shared:return}. Each remaining
list carries its own full alternation. Substituting its arriving
basis multiplies the coordinate test by that basis determinant,
so the same successive choice places all arbitrary frames in any
order within their phase. Every list uses its assigned labels once.
\end{proof}

The order restriction matters for these fixed grade positions even
when $s=r=k=1$. Take $W=\langle e_1\rangle$ and let the arbitrary
frame $(e_2,e_1+e_2)$ arrive first. If it places $v$ in the column
reserved for the adapted quotient label, the later adapted frame
$(e_1,v)$ makes that column dependent. This obstruction concerns a
schedule fixing the grade positions in advance.

Corollary~\ref{cor:odd-optimal-online-invariant} gives the
homogeneous twofold certificate in rank $q-2$ for every odd prime $q$.
Its online lower bound also applies to the structured online conclusion of
Theorem~\ref{shared:return} in odd dimension whenever $k=2$ and
$s\ge2$. Announce a coordinate subspace of the prescribed dimension
and take the first $r=n-s\le n-2$ adapted inputs to be standard
bases. Even if their placements are chosen jointly, the adversary
can supply the remaining standard bases and then its final two
unrestricted bases. The online twofold upper bound from the theorem
is therefore sharp over $\C$ on this class.

\subsection{Ranks with almost half of the bases arbitrary}

\begin{corollary}\label{shared:near}
Fix $0<\epsilon<5/12$. For each parity there is a set of ranks whose
complement in that parity in $[X,2X]$ has size
$O_{\epsilon,A}(X(\log X)^{-A})$ for every $A>0$. In each covered
rank there are dimensions $s\le r$, $s+r=n$, depending only on $n$
and $\epsilon$, for which
\[
                       s\ge n/2-O_\epsilon(n^{7/12+\epsilon}).
\]
Over every characteristic-zero field, $r$ bases adapted to one
subspace of either dimension extend to an arrangement with any $s$
other original bases. The arrangement is onefold for even $n$ and
balanced twofold for odd $n$.
\end{corollary}
\begin{proof}
Coppola and Laporta \cite[Theorem 2, $A=B=1$]{CoppolaLaporta}
give, outside the stated exceptional set of even $N$, a representation
$N=p+q$ by primes $q\le p$ with both within $N^{7/12+\epsilon}$
of $N/2$. Apply the result to $N=n+2$ for even $n$ and $N=n+3$
for odd $n$. A fixed translation of a dyadic interval is covered by
a bounded number of dyadic intervals. The good set may be defined by
the indicated representation, independently of the logarithmic saving.
For large $n$ the primes are odd. In both cases set $r=p-1$.
For even $n$ take $s=q-1$: the complete width-$s$ board gives a
onefold certificate by Theorem~\ref{shared:mask}. For odd $n$ take
$s=q-2$ and use Corollary~\ref{shared:odd-donor}. In each case
$s+r=n$, and the asserted lower bound for $s$ follows from the
prime interval. Apply Theorem~\ref{shared:return}.
\end{proof}

\begin{corollary}\label{shared:all-even}
For every $0<\delta<1/10$ and all sufficiently large even $n$ there
are dimensions $s\le r$ with $s+r=n$ and
\[
                      s\ge n/2-n^{9/10+\delta}
\]
such that $r$ bases adapted to one subspace
of dimension $s$ or $r$ have a balanced twofold arrangement with
every choice of the other $s$ bases over every characteristic-zero
field. The adapted placements can be fixed as in
Theorem~\ref{shared:return}. Under the Riemann hypothesis one can take
$s\ge n/2-Cn^{2/3}\log^3(2n)$ with an absolute constant $C$.
\end{corollary}
\begin{proof}
First put $x=n/2+1$ and $H=n^{9/10+\delta}$. The prime number
theorem in short intervals \cite{HuxleyShort} gives
$(1+o(1))H/\log x$ primes in $(x,x+H]$. Each yields a distinct
even $s=n+1-p$ between $n/2-H$ and $n/2$. All these integers lie
in a bounded number of dyadic intervals of size comparable with $n$.
Theorem~\ref{thm:power-saving-twofold}, applied with
$\varepsilon=\delta/2$, bounds the candidates outside $\mathcal S$
by $O_\delta(n^{9/10+\delta/2})=o(H/\log x)$.
Thus some candidate has the required twofold graph certificate. With
$r=p-1$, Theorem~\ref{shared:return} proves the unconditional assertion.

For the smaller deficit apply the RH estimate \eqref{eq:strong-auxiliary-density}.
Let $C_0$ be its implied constant, take
$H=D n^{2/3}\log^3(2n)$ with $D$ sufficiently large in terms of
$C_0$, and set $x=n/2+1$. The short-interval prime number theorem
\cite{HuxleyShort} gives
$\pi(x+H)-\pi(x)=(1+o(1))H/\log x$. Indeed
$x^{7/12+\delta}\le H=o(x)$ for any fixed $0<\delta<1/12$ and all
sufficiently large $n$. Each candidate $p$ gives a distinct even
$s=n-p+1$ with $n/2-H\le s\le n/2$. At most
$C_0 n^{2/3}\log^2(2n)$ such $s$ lie outside $\mathcal S$,
whereas the displayed prime count exceeds this bound. Choose a
remaining $p$ and put $r=p-1$. By the definition of $\mathcal S$
in Section~\ref{sec:power-saving-even-ranks}, dimension $s$ has a
nonzero twofold graph certificate. Theorem~\ref{shared:return}
completes the proof.
\end{proof}

\appendix
\section{The unconditional exceptional-set estimate}
\label{sec:zero-density-alternative}

Write $\psi(x)=\sum_{m\le x}\Lambda(m)$.  Following
Gafni--Tao~\cite{GafniTao}, let $\mu(\theta)$ be the infimum
exceptional-measure exponent for the prime number theorem in intervals
of length $x^\theta$.  More precisely, for every fixed $\delta>0$ and
$\eta>0$ the real set
\[
 \{x\in[X,2X]:
    |\psi(x+x^\theta)-\psi(x)-x^\theta|\ge\delta x^\theta\}
\]
has measure $O_{\delta,\theta,\eta}(X^{\mu(\theta)+\eta})$.
Let $A(\sigma)$ denote the zeta zero-density exponent, defined by
\[
 N(\sigma,T)\le T^{A(\sigma)(1-\sigma)+o(1)}
 \quad(T\longrightarrow\infty),
\]
where $N(\sigma,T)$ counts nontrivial zeros with real part at least
$\sigma$ and imaginary part of absolute value at most $T$.
Theorem~1.2 of~\cite{GafniTao} gives
\begin{equation}\label{eq:gafni-tao-input}
 \mu(\theta)\le
 \inf_{\eta>0}\sup_{\substack{0\le\sigma<1\\
                   A(\sigma)\ge(1-\theta)^{-1}-\eta}}
 \bigl((1-\theta)(1-\sigma)A(\sigma)+2\sigma-1\bigr).
\end{equation}

\begin{lemma}\label{lem:explicit-short-interval-exponent}
For $3/10\le\theta\le1/3$,
\[
                    \mu(\theta)\le\frac{11-6\theta}{10}.
\]
\end{lemma}

\begin{proof}
We use the following classical bounds, recorded in Table~1 and
Section~3 of~\cite{GafniTao}:
\[
 \begin{array}{ll}
 A(\sigma)\le\min\{3/(2-\sigma),3/(3\sigma-1)\},
                  &1/2<\sigma<1,\\[2pt]
 A(\sigma)\le3/(2\sigma),&4/5\le\sigma<1,\\[2pt]
 A(\sigma)\le3/(10\sigma-7),&7/8\le\sigma<1.
 \end{array}
\]
These are the Ingham--Huxley, Ivi\'c, and Heath-Brown estimates.
Put $M_\theta=(11-6\theta)/10$.  For $\sigma\le1/2$, the expression
in~\eqref{eq:gafni-tao-input} is at most $1-\theta<M_\theta$.
After substitution of the Ingham estimate it increases on
$[1/2,3/4]$.  After substitution of the Huxley estimate it decreases
on $[3/4,4/5]$.  Their common value at $3/4$ is $M_\theta$.

On $[4/5,7/8]$ the Ivi\'c expression
\[
 \frac{3(1-\theta)(1-\sigma)}{2\sigma}+2\sigma-1
\]
is convex.  Its endpoint values are $(39-15\theta)/40$ and
$(27-6\theta)/28$.  For $\sigma\ge7/8$, the threshold
in~\eqref{eq:gafni-tao-input} and the Heath-Brown estimate imply
$\sigma\le s_\theta+o_\eta(1)$, where $s_\theta=1-3\theta/10$.
Retain $\eta$ until this restriction has been made and then let it
tend to zero.  The Heath-Brown expression is convex on
$[7/8,s_\theta]$, with endpoint values $(27-6\theta)/28$ and
$s_\theta$.  The differences between $M_\theta$ and these candidate
values are
\[
 \frac{5-9\theta}{40},\qquad
 \frac{19-54\theta}{140},\qquad
 \frac{1-3\theta}{10},
\]
respectively.  They are nonnegative throughout the stated interval
of $\theta$.  This proves the claim directly from the proved
Gafni--Tao theorem.
\end{proof}

\begin{lemma}\label{lem:integer-prime-window-count}
Fix $3/10\le\theta<1/3$ and put $H=\lceil3X^\theta\rceil$.
For a sufficiently small absolute $c>0$, the counting function in
Lemma~\ref{lem:coefficient-divisor-transfer} satisfies
\[
 P(X,H)\ll_{\theta,\eta}
                  X^{(11-6\theta)/10+\eta}
 \qquad\text{for every }\eta>0.
\]
\end{lemma}

\begin{proof}
For an even $n\in[X,2X]$, put $u=n-H$.  The interval
$(u,u+u^\theta]$ is contained in $(n-H,n)$ for large $X$.
If the latter interval contains fewer than $cH/\log X$ primes,
the contribution of primes to $\psi(u+u^\theta)-\psi(u)$ is at
most $u^\theta/4$, once $c$ is sufficiently small.
Prime powers of exponent at least two contribute $O(\log^2X)$
uniformly: since $H\ll X^{1/3}$, at most a bounded number of powers
of each fixed exponent occur, and only $O(\log X)$ exponents can
occur.  For large $X$ the entire increment is therefore less than
$u^\theta/3$.

Changing $u$ by at most $1/4$ changes the two $\psi$ endpoints by
$O(\log X)$ and the interval length by $o(1)$.  Thus the interval
$[u-1/4,u+1/4]$ lies in the real exceptional set with
$\delta=1/2$ for all sufficiently large $X$.  These intervals are
disjoint for distinct even $n$, since the corresponding $u$'s differ
by at least two.  Their union lies in $[X/2,2X]$, up to harmless
endpoints.  Apply Lemma~\ref{lem:explicit-short-interval-exponent}
on two dyadic intervals to bound their total measure and hence
their number.
\end{proof}

\subsection{Using the twofold theorem in the auxiliary rank}

\begin{theorem}[The zero-density estimate]\label{thm:power-saving-twofold}
For every $\varepsilon>0$,
\begin{equation}\label{eq:power-saving-twofold}
 \#\bigl(([X,2X]\cap2\Z)\setminus\mathcal S\bigr)
                     =O_\varepsilon(X^{9/10+\varepsilon}).
\end{equation}
This proof uses the classical zero-density bounds and the
Gafni--Tao exceptional-interval theorem.
\end{theorem}

\begin{proof}[Proof of Theorem~\ref{thm:power-saving-twofold}]
Fix $3/10\le\theta<1/3$ and set $H=\lceil3X^\theta\rceil$.
Equation~\eqref{eq:aux-twofold-density}, with $A=2$, gives
$B(H)=o(H/\log X)$.  For $h\in\mathcal S$ use the full lower
coefficient $b_h$ from~\eqref{eq:aux-twofold-height}, with $k=2$,
in Theorem~\ref{thm:general-prime-offset}.

Lemma~\ref{lem:offset-numerics}, with $k=2$, gives the numerical
requirements whenever $p\ge\max\{11,h^3\}$. Since $H^3=o(X)$,
they hold uniformly for $p\in(n-H,n)$ and $h=n-p+1\le H$.
Theorem~\ref{thm:general-prime-offset} supplies a nonzero graph in
rank $n$, so its conclusion puts $n$ in the same set $\mathcal S$.

Apply Lemma~\ref{lem:coefficient-divisor-transfer} with
$a=2$, $\beta=1$, and $\gamma=3$, and then
Lemma~\ref{lem:integer-prime-window-count}.  We obtain
\[
 \#\bigl(([X,2X]\cap2\mathbb Z)\setminus\mathcal S\bigr)
 \ll_{\theta,\eta}
       X^{(11-6\theta)/10+\eta}+X^{2\theta}\log X.
\]
Given $\varepsilon>0$, choose $\theta<1/3$ sufficiently close
to $1/3$, and then choose $\eta>0$ sufficiently small.  The first
exponent is below $9/10+\varepsilon$, while $2\theta<2/3$.
This proves~\eqref{eq:power-saving-twofold}.  The graph identity
gives all the stated algebraic and arrangement consequences.
\end{proof}

\subsection{Many characteristics from zero-density estimates}
\begin{corollary}\label{cor:many-characteristics-per-rank}
For every $0<\varepsilon<1/30$, all but
$O_\varepsilon(X^{9/10+\varepsilon})$ even ranks $n\in[X,2X]$
have the following property.  There are at least
\[
                 c_\varepsilon\frac{X^{1/3-\varepsilon}}{\log X}
\]
distinct primes $p$ with
\[
          n-\lceil3X^{1/3-\varepsilon}\rceil<p<n
\]
such that every list of $n$ labelled bases over every field of
characteristic $p$ has a balanced twofold arrangement.  The same
ranks also have the uniform characteristic-zero conclusion.
\end{corollary}

\begin{proof}
In the proof of Theorem~\ref{thm:power-saving-twofold}, take
$\theta=1/3-\varepsilon$ and $H=\lceil3X^\theta\rceil$.
Outside the prime-window exceptional set there are at least
$cH/\log X$ candidate primes.  The excluded auxiliary offsets
remove $o(H/\log X)$ of them.  If fewer than $cH/(4\log X)$
remaining candidates have $p\nmid b_h$, the rank uses at least
$cH/(4\log X)$ divisor pairs.  The same double count bounds the
number of these ranks by $O(H^2\log H)$.  The prime-window
exceptional exponent is
$9/10+3\varepsilon/5+\eta$; take $\eta=\varepsilon/5$.
Every retained candidate gives a graph with $U(G)$ a unit modulo
$p$, so Theorem~\ref{thm:normalized-integral-graph} gives the
asserted field conclusions.
\end{proof}

\subsection{The full cubic scale from zero-density estimates}
\label{sec:cubic-without-critical-line}

The zero-density theorem controls the same interval length as the
critical-line estimate. Passing to that scale requires averaging the
shorter intervals in its proof.

\begin{theorem}\label{thm:cubic-without-critical-line}
Fix $0<\epsilon<1$ and $\eta>0$, and put
$H=\lfloor X^{1/3}/4\rfloor$.
For all but $O_{\epsilon,\eta}(X^{9/10+\eta})$ even integers
$n\in[X,2X]$, at least $(1-\epsilon)H/\log n$ primes
$p\in(n-H,n)$ give a normalized twofold graph coefficient that is
nonzero modulo $p$ in rank $n$. Each such prime admits a fixed
incidence pattern for two independently chosen bases per colour
in any arrival order, over every field of characteristic $p$ and
over every local ring of residue characteristic $p$.
\end{theorem}

\begin{proof}
Choose $3/10<\theta<1/3$ so close to $1/3$ that
$(11-6\theta)/10<9/10+\eta/2$.
Fix $0<\delta<\epsilon/8$. By
Lemma~\ref{lem:explicit-short-interval-exponent}, the set
$E\subset[X/2,2X]$ where
$\psi(x+x^\theta)-\psi(x)<(1-\delta)x^\theta$
has measure $O_{\delta,\eta}(X^{9/10+\eta})$. Put
$L=(2X)^\theta$ and $I_n=[n-H,n-L]$.
Each real $x$ lies in at most $H+1$ such intervals. Hence, apart
from $O_{\epsilon,\eta}(X^{9/10+\eta})$ ranks, the intersection
$E\cap I_n$ has measure at most $\delta H$. Since $L=o(H)$,
\[
 \int_{I_n}\frac{\psi(x+x^\theta)-\psi(x)}{x^\theta}\,dx
 \ge (1-\delta)(H-L-\delta H).
\]
Every integer $m$ contributing to this integral lies in $(n-H,n]$.
Across $I_n$ one has $x^\theta=n^\theta(1+O(H/X))$, so the set
of $x$ with $x<m\le x+x^\theta$ has length at most
$n^\theta(1+O(H/X))$. Its integral weight is therefore at most
$1+O(H/X)$. It follows that
$\psi(n)-\psi(n-H)\ge(1-3\delta)H$ for large $X$.
The higher prime powers contribute $O(\log^2 X)$: for each exponent
at least two the gaps between consecutive powers near $X$ exceed
$H$ for large $X$, and there are $O(\log X)$ possible exponents.
Since $n$ is even, $(n-H,n)$ consequently contains at least
$(1-4\delta)H/\log n$ primes.

Write $h=n-p+1$. All but $B(H)=o(H/\log X)$ of the possible even
offsets are in $\mathcal S$, by Theorem~\ref{thm:power-saving-twofold}.
For each such $h$ take the integer $c_h$ of
Section~\ref{dens:characteristic-windows-section}.
By \eqref{dens:content-height-budget} and
Lemma~\ref{dens:incidence-transfer}, the total number of pairs
$(h,p)$ with $p\in[X/2,2X]$ and $p\mid c_h$ is $O(H^3)$.
At most $O_\epsilon(H^2\log X)$ ranks lose
$\delta H/\log(2X)$ primes in this way, since each pair determines
$n=p+h-1$. All remaining primes satisfy $p\ge h^3$ and hence the
capacity condition of Lemma~\ref{lem:offset-numerics}. The
prime-offset construction gives the asserted graph on the original
labels. Apply Lemma~\ref{lem:frame-residual} over the residue field
and lift each selected placement on the same labels. Its output
determinants are units in the local ring.
\end{proof}

\begin{corollary}\label{cor:cubic-prime-aspect-without-critical-line}
Set $H=\lfloor X^{1/3}\rfloor$. For fixed $0<\alpha<1/30$, apart
from $O_\alpha(X^{2/3+\alpha})$ primes $p\in[X,2X]$, at most
$O_\alpha(X^{1/3-\alpha})$ even offsets $2\le h\le H$ fail to have
a twofold graph coefficient that is nonzero modulo $p$ in rank
$p+h-1$. For each fixed $0<\epsilon<1$, at most
$O_\epsilon(X^{2/3})$ primes lose more than $\epsilon\lfloor H/2\rfloor$
offsets. Both estimates use only the zero-density proof.
\end{corollary}
\begin{proof}
Theorem~\ref{thm:power-saving-twofold}, summed over dyadic intervals,
gives $B(H)\ll_\rho H^{9/10+\rho}$. Choose
$0<\rho<1/10-3\alpha$. In
Theorem~\ref{dens:critical-characteristic-window} take
$u=X^{1/3-\alpha}$. Then $B(H)=o(u)$ and
$\mathcal L(H)/(u\log X)\ll X/u$.
For the second bound use $u=\epsilon\lfloor H/2\rfloor/2$ and
$B(H)=o(H)$.
\end{proof}

\providecommand{\adj}{\operatorname{adj}}
\providecommand{\Res}{\operatorname{Res}}
\providecommand{\str}{\operatorname{str}}
\providecommand{\EE}{\mathbb E}
\providecommand{\coef}[1]{\left[#1\right]}
\providecommand{\one}{\mathbf 1}
\section{Prime ranks and their neighbours}\label{arch:range}
\begin{theorem}\label{arch:families}
Let $p$ be an odd prime. Over every characteristic-zero field, two arbitrary
bases per colour admit online placement on a fixed graph in every
positive rank $p-2\le n\le p+4$, and in ranks $2p$ and $2(p-1)$.
The first arriving basis may be assigned arbitrarily on its edges.
In rank $2(p-1)$ the same assertion holds in characteristic $p$, as
it does in rank $p+3$ for $p\ge53$.
In each covered odd rank $n\ge3$, the least online multiplicity over
$\mathbb C$ is two, and the least positive degree of an invariant
nonzero at the alternating tensor is $2n$.
\end{theorem}
The result follows from separate coefficients for the individual arithmetic
families. In the two doubled ranks the certificates are a cofactor
of a block circulant and a discriminant of binary forms, respectively.
In rank $p+4$ a determinant of order five controls the six derivatives
of a signed Latin-square polynomial.

\begin{proof}[Proof of Theorem~\ref{arch:families}]
Write $\operatorname{AT}(d)$ for the row-and-column sign imbalance in
order $d$. For an even $d$, the complete bipartite graph $K_{d,d}$
has signed count $\pm\operatorname{AT}(d)$. Thus
$\operatorname{AT}(d)\ne0$ gives onefold placement in rank $d$ by
Lemma~\ref{lem:frame-residual}, and twofold placement in rank $d-1$
by Corollary~\ref{cor:odd-optimal-online-invariant}. Use disjoint copies
of the onefold graph when two bases arrive in each colour.
Drisko and Glynn give $\operatorname{AT}(p\pm1)\ne0$
\cite{Drisko1997,Glynn}. This covers $p-2,p-1,p,p+1$ (rank one is
immediate). The following subsections prove nonzero twofold graph
coefficients for $p+2,2p,2(p-1)$ and $p+4$.

For $n=p+3$ and $p\ge53$, apply Theorem~\ref{paper:mixed-lift}
with $h=4$. The 576 Latin squares of order four all have positive
row-and-column sign: the four reduced squares, obtained by fixing
the first row and column, each have positive sign, and reduction
preserves the sign in even order. The complete rank-four graph therefore
has signed count of absolute value $576=2^6 3^2$. Disjoint unions of
two or three copies have counts prime to $p$. Their normalized
counts are also units since $p>4$. Take five blocks of multiplicity two
and one of multiplicity three. Their sum is $13=(4-1)^2+4$ and
$4\cdot13<p$. The mixed lift gives a rank-$p+3$ graph with
$U(G)\ne0\pmod p$. When $3\le p<53$, the even order $p+3$ is
at most $50$, hence has nonzero sign imbalance by
Juenemann~\cite[Corollary~8.1]{Juenemann}.

In rank $2(p-1)$ the binary discriminant gives a normalized count
prime to $p$. Lemma~\ref{lem:frame-residual} gives the prescribed
first assignment over each stated field. In odd rank, the lower
bounds follow from the online obstruction and the odd permutation
of two tensor copies in Corollary~\ref{cor:odd-optimal-online-invariant}.
\end{proof}

\subsection{A diagonal cut and its first derivative}
The operator $\mathcal C_n$ and its port orders are those of \eqref{arch:norm}.
\begin{proposition}\label{arch:prop:prime-plus-two-cusp-input}
Let $p$ be an odd prime and put $n=p+2$.
Then $\mathcal C_n\ne0$ and $D_n^2\in R_n$ in characteristic zero.
More precisely, define
\[
 P_n(x,y)=\operatorname{tr}
  \left(\mathcal C_n\operatorname{diag}(x,y,0,\ldots,0)^{\otimes n}\right).
\]
Then
\begin{equation}\label{arch:eq:prime-neighbour-derivative}
 \nu_p\left(\left.
        \frac{\partial P_n}{\partial x}\right|_{(x,y)=(1,-1)}
       \right)=2,
 \qquad
 \frac{1}{p^2}\left.
        \frac{\partial P_n}{\partial x}\right|_{(1,-1)}
       \equiv(-1)^{\binom n2}\pmod p .
\end{equation}
\end{proposition}
\begin{proof}
Taking the trace of the diagonal cut against the displayed diagonal matrix gives
\[
 P_n(x,y)
   =\sum_L\operatorname{sgn}_{\mathrm{row}}(L)
          \operatorname{sgn}_{\mathrm{col}}(L)
                     x^{\#\{i:L_{ii}=0\}}y^{\#\{i:L_{ii}=1\}},
\]
where the sum ranges over Latin squares whose diagonal uses only
symbols zero and one.

For a derangement $\sigma$ of $\{0,\ldots,n-1\}$, let $a_\sigma$
be the row-times-column signed count of Latin squares with
symbol zero in positions $(i,i)$ and symbol one in positions
$(i,\sigma(i))$.
The two symbol permutations form disjoint alternating cycles.
On each cycle, the diagonal of any square in the preceding
sum selects one of its two alternating matchings.
Starting with diagonal zero, replace column $j$ by old column
$\sigma(j)$ on any chosen cycle.
This changes the diagonal to one on that cycle and multiplies
the Latin sign by $(-1)^{n(\ell-1)}=(-1)^{\ell-1}$, where $\ell$
is its length. Normalizing the zero-symbol matching recovers
the original square and the chosen cycles uniquely.
Consequently
\begin{equation}\label{arch:eq:prime-neighbour-cycle-expansion}
 P_n(x,y)=\sum_{\sigma}a_\sigma
       \prod_{C\text{ a cycle of }\sigma}
             \left(x^{|C|}+(-1)^{|C|-1}y^{|C|}\right).
\end{equation}
Every displayed factor vanishes at $(x,y)=(1,-1)$.
After differentiating once, every term with two or more cycles
therefore vanishes. Simultaneous row and column relabelling
preserves the sign, so all $n$-cycles have the same count.
For one fixed $n$-cycle $\rho$, there are $(n-1)!$ such cycles,
and the derivative of its single factor is $n$. Hence
\begin{equation}\label{arch:eq:prime-neighbour-single-cycle}
                  \left.\frac{\partial P_n}{\partial x}
                       \right|_{(1,-1)}=n!\,a_\rho .
\end{equation}

It remains to evaluate $a_\rho/p$ modulo $p$.
Let $P_\rho$ be the permutation matrix with entries
$(P_\rho)_{i,\rho(i)}=1$, put
$K=I+P_\rho$, and let $C=J-K$, where $J$ is the all-ones matrix.
The matrix $C$ records the positions of the $p$ remaining symbols.
Choose one unfilled cell $(r,s)$.
Permuting these $p$ symbols preserves every Latin sign,
so their signed counts at that cell are equal.
If $d_{rs}$ is the count with one specified remaining symbol
in that cell, then the exact integer identity is
\begin{equation}\label{arch:eq:prime-neighbour-colour-division}
                              a_\rho=p\,d_{rs}.
\end{equation}

Fix the full permutation $\tau$ of that specified symbol.
After it is removed, the residual board has exactly $p-1$
cells in each row and column. Glynn's squarefree determinant
coefficient identity \cite[Section~3, Theorem~3.1]{Glynn} says that
\begin{equation}\label{arch:eq:prime-neighbour-glynn}
     [Z^A]\det(Z)^{p-1}\equiv(-1)^n\pmod p
\end{equation}
for every zero-one matrix $A$ with all row and column sums
equal to $p-1$.
The product of all row, column and symbol permutation signs
of a Latin square is $(-1)^{\binom n2}$: comparing their
cell orderings leaves the transposition of the grid, which
exchanges its $\binom n2$ pairs of off-diagonal cells.
The two prescribed symbol permutations have sign product one,
since $n$ is odd and $\rho$ is an $n$-cycle.
Summing \eqref{arch:eq:prime-neighbour-glynn} over the allowed $\tau$
with $\tau(r)=s$ therefore gives
\begin{equation}\label{arch:eq:prime-neighbour-cofactor}
       d_{rs}\equiv(-1)^{\binom n2+n}
                         \operatorname{cof}_{rs}(C)\pmod p.
\end{equation}
Here the signed sum of the allowed permutations is exactly
the indicated cofactor, since $C_{rs}=1$.

The matrix $K$ has row and column sums two and
$\det K=2$, because $\rho$ is a cycle of odd length.
The matrix determinant lemma and the rank-one inverse formula
give the exact identity over $\mathbb Q$
\[
                 \operatorname{adj}(J-K)
                       =\frac12J-\frac p2\operatorname{adj}K.
\]
Its denominators are units modulo the odd prime $p$, so every
cofactor of $C$ is congruent to $1/2$ modulo $p$.
Equations \eqref{arch:eq:prime-neighbour-colour-division} and
\eqref{arch:eq:prime-neighbour-cofactor} yield
\[
        \frac{a_\rho}{p}
                    \equiv\frac{(-1)^{\binom n2+1}}2\pmod p.
\]
Thus $\nu_p(a_\rho)=1$.
As $n=p+2<2p$ for every odd prime $p$,
$\nu_p(n!)=1$, and Wilson's theorem gives
$n!/p\equiv-2\pmod p$.
Multiplication proves \eqref{arch:eq:prime-neighbour-derivative}.
This derivative is nonzero, so $P_n$ and then $\mathcal C_n$
are nonzero. Equation~\eqref{arch:norm}
gives $D_n^2\in R_n$.
\end{proof}

\subsection{Twice a prime}\label{arch:sec:tp}

Let \(p\) be an odd prime and \(n=2p\). Order the positions by
\((0,0),\ldots,(0,p-1),(1,0),\ldots,(1,p-1)\).
For \(s\in\Fp\) define a word on \(p\) colours by
\[
 w_s(0,i)=i,\qquad w_s(1,i)=i-s .
\]
Each active colour occurs twice. The diagonal crown \(\mathcal C_n\) has \(n\) colours in total.
We use the port orders of \eqref{arch:norm}.

\begin{theorem}\label{arch:tp:th:twice}
The numbers \(\mathcal C_{2p}(w_s,w_t)/p!\) are integers and satisfy
\begin{equation}
 \frac{\mathcal C_{2p}(w_s,w_t)}{p!}\equiv
 \begin{cases}1,&s\ne t,\\0,&s=t\end{cases}\pmod p .
 \label{arch:tp:eq1}
\end{equation}
Consequently, for any \(2p\) labelled bases in dimension \(2p\) over a
characteristic-zero field there are \(4p\) transversal bases using every
original label exactly twice. The same arrangement conclusion holds in rank four.
\end{theorem}

The residue matrix is \(J-I\), where \(J\) is the \(p\)-by-\(p\) all-ones
matrix. It is invertible over \(\Fp\) since \(J^2=0\). Thus this family of
boundary words detects at least \(p\) independent crown directions.

Any off-diagonal entry in \eqref{arch:tp:eq1} makes the square sum
\eqref{arch:norm} positive. Lemma~\ref{lem:frame-residual} gives the
fixed-graph placement. Rank four follows from Glynn's theorem
\cite{Glynn}.

\subsubsection*{Removing the unused colours}

For equal-content words \(a,b\), let \(R_c=\{i:a_i=c\}\) and
\(S_c=\{j:b_j=c\}\). Take \(X=(x_{ij})\) with diagonal zero and independent
off-diagonal entries, and put \(m=\prod_{i\ne j}x_{ij}\). The crown entry is
\begin{equation}
 \mathcal C_n(a,b)=(-1)^{\binom n2+\mathrm{inv}(a)+\mathrm{inv}(b)}
 [m]\prod_c\det X[R_c^c,S_c^c].
 \label{arch:tp:eq2}
\end{equation}
Here \(\mathrm{inv}\) counts strict inversions. Each colour matches its
available rows bijectively to its available columns. For the sign, deleting
the diagonal port from each row and column contributes an even total
because the two missing words have equal content. Transposing the ordered
off-diagonal cells interchanges \(\binom n2\) pairs. The remaining reorderings
take the allowed pairs \((i,c)\), \(c\ne a_i\), from position-first to
colour-first order, and do the same for \(b\). For each \(i<j\) the crossing
count for \(a\) is
\(\binom n2-a_i-(n-1-a_j)+\one_{a_i>a_j}\).
After summation the two signs differ by the indicated inversion parities.
For \(a=w_s,b=w_t\) these parities agree, since a cyclic shift on \(p\)
letters is even. Thus the sign in \eqref{arch:tp:eq2} is \(-1\).

In each of the \(p\) active colours choose a partial matching as in \eqref{arch:tp:eq2}.
They must be disjoint. The unused board \(H\) is then a simple \(p\)-regular
bipartite graph on \(2p+2p\) ordered vertices. Write \(A(H)\) for the
signed sum of ordered factorizations into \(p\) perfect matchings, with
weight the product of their permutation signs. Colour relabelling gives
the integral quotient \(A(H)/p!\).

\begin{lemma}\label{arch:tp:lem:cof}
For a \(p\)-regular board on \(d+d\) vertices and any allowed edge
\((i,j)\),
\[
 \frac{A(H)}{p!}\equiv\frac{(-1)^d}{(p-1)!}\operatorname{cof}_{ij}(H)
 \pmod p.
\]
\end{lemma}
\begin{proof}
Apply Proposition~\ref{arch:prime-cofactor} with $m=d$, and use
Wilson's congruence $(p-1)!\equiv-1\pmod p$.
\end{proof}
All cofactors of a \(p\)-regular board agree modulo \(p\). Indeed the row
and column sums vanish, so its adjugate is a multiple of \(J\), including
the case when it is zero. In our dimension \(d=2p\), the factor in
Lemma~\ref{arch:tp:lem:cof} is \(-1\). It cancels the sign in \eqref{arch:tp:eq2}.

\subsubsection*{Cyclic configurations and the surviving cofactor}

Translate \(i\mapsto i+1\) in both position blocks and translate all
active colours together. The signed summand is invariant. The remaining
cofactor is unchanged by simultaneous row and column relabelling. For the
active signs, the product of the restriction signs over the active colours
is unchanged, since the translated holes cycle through the same lists.
Hence only fixed configurations contribute modulo \(p\).

A fixed configuration is determined by the partial matching \(\pi\) of
colour zero. Its missing rows are \((0,0),(1,s)\), its missing columns
\((0,0),(1,t)\). The edge from \((i,h)\) to \((j,h+d)\) has type
\((i,j,d)\). The translates of \(\pi\) are disjoint exactly when every
selected type occurs at most once. The diagonal types \((i,i,0)\) are
forbidden.

Let \(k\) be the number selected in block \(00\). The selected counts
and the residue-field matrix of the unused counts are respectively
\begin{equation}
 \begin{pmatrix}k&\ell\\ \ell&k\end{pmatrix},
 \qquad \begin{pmatrix}\ell&-\ell\\-\ell&\ell\end{pmatrix},
 \qquad \ell=p-1-k .
 \label{arch:tp:eq3}
\end{equation}
Each unused block is a circulant. Represent it by
\(L_{ij}(T)=\sum_{d\ {\rm unused}}T^d\) over
\(\Fp[T]/(T-1)^p\), and put \(D(T)=\det L(T)\). If \(\rho\) denotes
the regular representation, then
\begin{equation}
 \det\rho(L)=D(1)^p,\qquad
 \adj\rho(L)=\rho\big(D(T)^{p-1}\adj L(T)\big).
 \label{arch:tp:eq4}
\end{equation}
For the first equality use the filtration by powers of \(T-1\).
For the second, multiply by \(\rho(L)\) and use \(D(T)^p=D(1)^p\).
The identity first holds with generic invertible blocks and extends
polynomially to singular blocks.

Here \(D(1)=0\) and \(\adj L(1)=\ell J_2\). Hence
\(D'(1)=\ell\sum_{\rm unused}d\). The total available voltage
in all four blocks is zero. The selected voltage sum is \(s-t\),
by subtracting the sum of row indices from that of column indices
in the partial matching. Thus \(D'(1)=\ell(t-s)\).
Since \((T-1)^{p-1}=\sum_{d=0}^{p-1}T^d\) in the group algebra,
\eqref{arch:tp:eq4} gives the common cofactor
\begin{equation}
 \operatorname{cof}(H)=
 \begin{cases}
    \ell,&s\ne t,\\0,&s=t
 \end{cases}\quad\text{in }\Fp .
 \label{arch:tp:eq5}
\end{equation}
This also holds at \(\ell=0\). It proves the diagonal assertion in \eqref{arch:tp:eq1}.

\subsubsection*{The two open walks}

It remains to sum the signed matchings with the weight \(\ell\).
Use one variable for each allowed type, and impose its square equal to
zero. Write \(X_{ij}(T)=\sum_d x_{ij,d}T^d\), with the zero offsets
omitted in diagonal blocks. The required matchings are the squarefree
terms of the minor of \(\rho(X)\) with the two missing rows and two
missing columns. We keep the sum of coefficients in each \(k\) of \eqref{arch:tp:eq3}.

Regularize to \(M=I+\rho(X)\) and take the component of degree \(2p-2\)
in its same minor. This leaves the original minor. By \eqref{arch:tp:eq4},
\(\det M=\det(I+X(1))^p=1\) in the squarefree ring.
Jacobi's complementary-minor identity expresses the minor as the
two-by-two determinant of the inverse entries from the missing
columns to the missing rows, up to the deletion sign \((-1)^{s+t}\).
In the full orbit's product of matching signs this sign cancels.
Indeed the sign of translation on a \(p\)-block with hole \(r\)
is \((-1)^{r+[r+c]_p}\) for translation by \(c\), by the cofactor
formula for a permutation matrix. Multiply over both blocks, over the
row and column holes, and over \(c\in\Fp\). The translated index sums
give \(4\binom p2\) and the original holes give \(p(s+t)\).
The remaining representative sign is \(\sgn(\pi)^p=\sgn(\pi)\).

In \(M^{-1}=\sum_{h\ge0}(-\rho(X))^h\), each inverse entry counts
ordered walks on the two types. Each walk has a separately prescribed
voltage, namely its destination index minus its initial index. Their
total length is \(2p-2\), so their combined length sign is positive.
Only the margins in \eqref{arch:tp:eq3} are needed, by the original minor. Jacobi
gives a positive term for two straight endpoint types and a negative
term for two crossed endpoint types.

Here is the colour sum for any fixed pair of type walks. In
\(\Fp[\Fp^2]\), put \(J_L=\sum_{v\in L}[v]\) for a line \(L\) and
\(J_{\rm all}=\sum_v[v]\). Parallel line sums multiply to zero and
two distinct line sums multiply to \(J_{\rm all}\). Every line sum
annihilates \(J_{\rm all}\).

Consider an off-diagonal block with \(\ell>0\) occurrences. If the
first walk takes \(u\) of them, its ordered distinct offsets contribute
\begin{equation}
 (-1)^{\ell-1}(\ell-1)!\,J_{\langle(u,\ell-u)\rangle}
       \pmod{\Fp J_{\rm all}} .
 \label{arch:tp:eq6}
\end{equation}
To see this, impose distinctness by inclusion-exclusion on set
partitions of the \(\ell\) occurrences. A block with \(i,j\)
occurrences in the two walks contributes
\(\sum_{d\in\Fp}[(id,jd)]\), a line sum since
\(1\le i+j\le\ell<p\). The one-block partition has coefficient
\((-1)^{\ell-1}(\ell-1)!\). The coefficient follows also by summing
permutation signs over single cycles. Two-block terms give zero or a
multiple of \(J_{\rm all}\), and all higher terms vanish.

Let \(u_b,u_c\) denote the first walk's counts of \(0\to1\) and
\(1\to0\). The two lines from \eqref{arch:tp:eq6} are independent exactly when
\(\ell(u_b-u_c)\ne0\). A straight walk has \(u_b=u_c\), and its
whole contribution vanishes. A crossed first walk from 0 to 1 has
\(u_b-u_c=1\). The product for both off-diagonal blocks is then
\(((\ell-1)!)^2J_{\rm all}\). Each prescribed voltage pair is counted
equally. For each diagonal block the remaining \(k\) distinct offsets
belong to \(\Fp^\times\). Multiplication by \(J_{\rm all}\) takes their
total weight, \((p-1)(p-2)\cdots(p-k)=(-1)^k k!\) in \(\Fp\).
The combined colour weight of a crossed pair is therefore
\((k!)^2((\ell-1)!)^2\).

\subsubsection*{Finishing the sum}

Use commuting variables \(a,b,c,d\) for the four step types \(00,01,10,11\).
The generating function for a \(0\to1\) walk and a \(1\to0\) walk is
the product of the crossed entries of the ordinary two-state resolvent,
\[
 \frac{bc}{((1-a)(1-d)-bc)^2}.
\]
Expanding first in \(bc\) shows that the coefficient of
\(a^kd^kb^\ell c^\ell\) is
\(\ell\binom{k+\ell}{k}^2\). Including the cofactor \eqref{arch:tp:eq5}, the magnitude
for every \(0\le k\le p-2\) is
\[
 \ell\,(k!)^2((\ell-1)!)^2\,
       \ell\binom{k+\ell}{k}^2=((p-1)!)^2\equiv1\pmod p .
\]
The crossed term has Jacobi sign minus. Summing the \(p-1\) identical
residues gives \(-(p-1)=1\) in \(\Fp\), proving \eqref{arch:tp:eq1}.

\subsection{Twice one less than a prime}\label{arch:sec:tm}

\begin{theorem}\label{arch:tm:th:main}
Let \(p\) be a prime and \(n=2(p-1)\). For every \(n\) labelled bases of an \(n\)-dimensional vector space over a field of characteristic zero or characteristic $p$, there exist \(2n\) transversal bases using each original label exactly twice. For odd \(p\), a linear combination of the normalized original determinant caps has value \(1\bmod p\), with the factorization orientation below.
\end{theorem}

This includes rank \(120\) at \(p=61\). The proof constructs a functional on binary forms that retains exactly the \(p-1\) projective directions away from two fixed points. Each row operation producing it is a linear combination of original determinant caps.

\subsubsection*{A two-palette count on original caps}
Assume \(p\) is odd and put \(m=p-1,\ n=2m\). For each of the \(n\) original input axes choose an \(n\)-subset \(S_i\) of the \(2n\) sample positions. Feed the factors of those samples to one volume form and their complements to a second volume form. At the determinant tensor this graph has samples on the left and the \(2n\) caps on the right. Every vertex has degree \(n\), and each sample meets exactly one cap of each original axis.

Give the two sides fixed orders. For its board \(G\), let \(A(G)\) denote the sum over ordered decompositions into \(n\) permutation matchings of the product of their permutation signs. Up to a fixed port-order sign this is the contraction: a nonzero term assigns every colour exactly once at each vertex. Sorting the edges first by vertex and then by colour on both sides changes the two local sign products into the product of the matching signs; the two fixed initial edge orders account for the overall sign. Each cap may absorb its fixed sign.

Fix a sample \(v\). Assign colours in the order of the original axes at \(v\), which divides \(A(G)\) by \(n!\) over the integers. Declare the colours at the first \(m\) axes there to be the first palette. A choice of its edges forms an \(m\)-regular subboard, as does its complement. On either subboard \(D\) the signed ordered count is the squarefree coefficient of \(\det(Z)^m\). In any dimension \(d\) this coefficient is \((-1)^d\bmod p\) when every margin of the board is \(p-1\). To see this, over \(\Fp\) one has
\[
 \det(Z)^{p-1}=(-1)^d\sum_{u\in\Fp^d}\prod_{i=1}^d (Zu)_i^{p-1}.
\]
On invertible matrices change variables; on singular matrices count equal fibres. Each coordinate has degree at most \(p-1\), so equality of the functions proves polynomial equality. At a squarefree board the row multinomials give \(((p-1)!)^d\), and the coordinate power sums and the prefactor cancel. This is the squarefree case of Glynn's coefficient formula \cite{Glynn}.

Here \(d=2n\). The two residual palette normalizations divide by \((m!)^2=1\bmod p\). Consequently \(A(G)/n!\bmod p\) counts assignments of one of two palettes to every sample--axis incidence, with exactly \(m\) of each palette at every cap and sample, and the prescribed assignments at \(v\).

\subsubsection*{Binary row operations}
Write \(z=(X,Y)\), with \(X\) recording the first palette. For a set \(C\) of \(2m\) labelled positions put
\[
 U(z_C)=\sum_{\substack{I\subset C\\ |I|=m}}\prod_{i\in I}X_i\prod_{j\in C\setminus I}Y_j,
 \qquad [z_i,z_j]=X_iY_j-Y_iX_j.
\]
The physical row with caps \(S,S^c\) supplies \(U(z_S)U(z_{S^c})\). At each sample other than \(v\), take the coefficient of \(X^mY^m\). At \(v\) substitute \(e_X=(1,0)\) for each first-palette incidence, and \(e_Y=(0,1)\) for each other incidence.

Choose \(m\) disjoint ordered pairs \(M\) on the \(4m\) positions and let \(C\) be the \(2m\) positions outside those pairs. The following row is an \(\Fp\)-linear combination of legal row choices:
\begin{equation}
           \prod_{(a,b)\in M}[z_a,z_b]\ U(z_C).                   \label{arch:tm:eq1}
\end{equation}
Start with \(S\) containing the first endpoint of each pair and any \(m\) elements of \(C\). Alternate its row over the independent endpoint exchanges. For a first-palette set \(I\) of size \(2m\), the original test is \(1_{|I\cap S|=m}=\binom{|I\cap S|}{m}\bmod p\), since \(0\le |I\cap S|\le2p-2\). In the subset expansion of the binomial only the term using one endpoint from every marked pair survives alternation. Its value is \(\prod_{(a,b)\in M}(1_{a\in I}-1_{b\in I})\), exactly the coefficient in \eqref{arch:tm:eq1}. Both sides have total first-palette degree \(2m\).

\subsubsection*{The binary discriminant functional}
Let \(H\) be the space of homogeneous binary forms of degree \(m\) over \(\Fp\). On it use the bilinear form
\[
       B(f,g)=\coef{X^mY^m}f(X,Y)g(X,Y).
\]
It pairs complementary monomials with coefficient one. It is \(\SL_2\)-invariant: for either elementary shear this follows from \(\binom{j}{m}=0\bmod p\) when \(m<j\le 2m\); the diagonal torus also preserves it. Its reproducing kernel is \([z,s]^m\), because \(\binom{m}{i}=(-1)^i\bmod p\) and \(m\) is even. Thus \(B_z(f(z),[z,s]^m)=f(s)\).

\begin{lemma}\label{arch:tm:lem:disc}
There is an \(\SL_2\)-invariant multilinear functional \(D\) on \(2m-2\) copies of \(H\) such that \(D(f,\ldots,f)=\Res(f_X,f_Y)\), with the binary homogeneous resultant convention \(\Res(X^k,Y^k)=1\).
\end{lemma}
\begin{proof}
Put \(k=m-1=p-2\). Separately polarize the degree-\((k,k)\) binary resultant of two degree-\(k\) forms. Substitute \(\sum_{i=1}^{k}u_i g_i\) and \(\sum_{i=1}^k v_i h_i\), extract \(\prod_i u_iv_i\) and divide by \((k!)^2\). The resulting multilinear resultant agrees with the ordinary one when each group is constant.

In its first group take \(g_i=\partial_s f_i\), and in the second take \(h_i=\partial_t f_{k+i}\), where \(\partial_s=s_X\partial_X+s_Y\partial_Y\). Apply
\[
 \frac{(\partial_{s_X}\partial_{t_Y}-\partial_{s_Y}\partial_{t_X})^k}{k!(k+1)!}.
\]
All denominators are units. These constructions are equivariant under simultaneous determinant-one changes of the binary variables and directions. The operator sends \([s,t]^k\) to \(1\), by the binomial formula. At a common input \(f\), the biform before this operator equals \([s,t]^k\Res(f_X,f_Y)\): changing the two input forms by a \(2\)-by-\(2\) matrix multiplies their degree-\(k\) resultant by the \(k\)-th power of its determinant, as follows from the Sylvester matrix. This proves the assertion.
\end{proof}

Using \(B\) in every slot, represent the invariant functional
\[
 (f_1,\ldots,f_{2m})\longmapsto
       D(f_1,\ldots,f_{2m-2})B(f_{2m-1},f_{2m})
\]
by a polynomial \(P\) of degree \(m\) in each of \(2m\) binary vectors. It is invariant under the algebraic group: the constructions above work over every extension of \(\Fp\). This polynomial is a linear combination of products of \(m\) perfect-match bracket polynomials on these positions. Indeed the first fundamental theorem for \(\SL_2\) expresses \(P\) in brackets \cite{DecConciniProcesi}. Taking its multidegree gives \(m\)-regular bracket graphs. Split the \(2m\) positions equally into two sides. Every bracket internal to one side can be paired with an internal bracket of the other side and straightened into cross brackets by the Pl\"ucker identity. The resulting regular bipartite multigraphs split into \(m\) perfect matchings by Hall's theorem. The bracket spanning assertion can equally be used over \(\overline{\Fp}\); linear span of these prime-field coefficient vectors descends to \(\Fp\) by Gaussian elimination.

\subsubsection*{The isolated projective directions}
Let \(L\) be a set of \(2m-1\) sample positions and define
\[
 T(t,s)= B^{\otimes L}\big(U(z_L,t)^m,\;P(z_L,s)\big).
\]
In characteristic \(p\),
\begin{equation}
 U(z_1,\ldots,z_{2m})=
 -\sum_{\ell\in\{Y\}\cup\{X-aY:\ a\in\Fp\}}
              \prod_{j=1}^{2m}\ell(z_j).                          \label{arch:tm:eq2}
\end{equation}
Indeed the sums of powers of \(a\) select degree \(m\) and \(2m\); the extra form \(Y\) cancels the latter. The same shear calculation as for \(B\), or direct expansion of \(U\), shows algebraic \(\SL_2\)-invariance. More explicitly a specified coefficient with \(m-r\) occurrences of \(X\) after a shear receives \(\binom{m+r}{r}t^r=0\bmod p\) for \(1\le r\le m\). The opposite shear is identical.

Expand the \(m\)-th power of \eqref{arch:tm:eq2}. For an ordered tuple of \(m\) projective directions let \(f\) be the product of their linear forms. The sign is positive since \(m\) is even. The construction of \(P\) gives the exact finite sum
\[
               T(t,s)=\sum_{\ell_1,\ldots,\ell_m}
                    f(t)f(s)\Res(f_X,f_Y).
\]
A repeated direction gives a repeated linear factor and zero resultant. At \(t=e_X,s=e_Y\), the two evaluations exclude \(Y\) and \(X\). The remaining \(m\) directions must occur once each, and give \(f=X^m-Y^m\). Its two evaluations are \(1,-1\); its resultant is \((-m^2)^{m-1}=-1\bmod p\). There are \(m!=-1\bmod p\) orders. Hence \(T(e_X,e_Y)=-1\bmod p\). Since the two-vector invariant of bidegree \((m,m)\) is a multiple of \([t,s]^m\),
\begin{equation}
                         T(t,s)=-[t,s]^m .                         \label{arch:tm:eq3}
\end{equation}

\subsubsection*{Closing the original axes}
Write the \(4m\) samples as \(v,w,A,B'\), where \(|A|=|B'|=2m-1\). In the first \(m\) original axes mark perfect matchings of \(A\cup\{v\}\) in \eqref{arch:tm:eq1}, and use the matching expansion of \(P\) across these axes. Their combined polynomial is
\(P(z_A,e_X)U(z_{B'},w)^m\). In the last \(m\) axes use the same construction with \(A\) and \(B'\) interchanged and the other prescribed bit at \(v\). This gives \(P(z_{B'},e_Y)U(z_A,w)^m\). These choices use complementary \(n\)-subsets at each original axis throughout.

Contract at every position of \(A\) and \(B'\) and then at \(w\). By \eqref{arch:tm:eq3} the normalized value is
\[
 \coef{X_w^mY_w^m} T(w,e_X)T(w,e_Y)=1\pmod p .
\]
Thus an $\mathbb F_p$-linear combination of the normalized integers $U(G)=A(G)/n!$ is one.  Some $U(G)$ is a unit modulo $p$.  Theorem~\ref{thm:normalized-integral-graph} therefore gives an integral balanced identity valid both in characteristic zero and in characteristic $p$. For arbitrary bases \(B_i\), replace the sample tensor by
\(T_{j_1,\ldots,j_n}=\det(b_{1j_1},\ldots,b_{nj_n})\).
The contraction acquires the factor \(\prod_i\det(B_i)^2\). Every monomial in its expansion uses each label twice in its original row. A nonzero monomial is the required arrangement. For \(p=2\) the rank is two. Write the second basis in the first and choose a permutation \(\pi\) such that both entries \(B_{i,\pi(i)}\) are nonzero. Then the first-basis vector \(e_{3-i}\) and second-basis vector \(b_{\pi(i)}\) form a basis for each \(i=1,2\). Repeat these two bases. This finishes the proof.

\subsection{Four more than a prime}\label{arch:sec:pf}

\begin{theorem}\label{arch:pf:theorem}
Let \(p\) be prime and \(n=p+4\). For every \(n\) labelled bases in dimension \(n\) over a characteristic-zero field, there are \(2n\) transversal bases using every original label exactly twice. 
\end{theorem}

We use six derivatives of the two-colour polynomial of the diagonal cut. For \(p\ge37\) these derivatives have four common periods and an endpoint term. The integer matrix of their coefficients has rank five modulo every such prime. This proves nonvanishing uniformly, including primes at which the single-cycle completion vanishes.

\subsubsection*{A polynomial of the original cap}
Put an ordered alternating \(n\)-tensor on every row and column of the \(n\)-by-\(n\) square. Contract the off-diagonal positions and leave the two colours at each diagonal position open, giving the integer matrix \(\mathcal C_n\). Transposing the board shows \(\mathcal C_n=\mathcal C_n^{\mathsf T}\). Crossing the diagonal ports of two copies gives a legal cap with value \(\tr(\mathcal C_n^2)=\sum_{a,b}\mathcal C_n(a,b)^2\). Each input axis has two ordinary determinants on complementary \(n\)-subsets of the \(2n\) samples. Thus \(\mathcal C_n\ne0\) is sufficient. Substituting the transversal determinant tensor of arbitrary input bases multiplies the cap by the product of their squared determinants. A nonzero term gives the stated arrangement.

Set \(F_n(x,y)=\tr(\mathcal C_n\,\operatorname{diag}(x,y,0,\ldots,0)^{\otimes n})\). This is the row--column signed enumeration of Latin squares whose diagonal uses the first two symbols, with their two weights. Fix these symbols on \(I,P_\rho\) for a derangement \(\rho\). Let \(D_\rho=J-I-P_\rho\); write \(A(D_\rho)\) for the product-of-permutation-signs count of its ordered factorizations. The corresponding Latin sign differs by \((-1)^{\binom n2}\sgn(\rho)\), by sorting the square by symbol and transposing the two orders.

For odd \(n\), the two-symbol expansion, normalized by \(n!(n-2)!\) and this common Latin orientation, is
\begin{equation}
 \mathcal F_n(x,y)=
 \sum_{\substack{\lambda\vdash n\\\ell\in\lambda\ {\rm odd},\ \ell\ge3}}
 \frac{A(D_\lambda)}{(n-2)!}\,
 \frac{\prod_{\ell\in\lambda}(x^\ell+y^\ell)}
      {\prod_{\ell}\ell^{m_\ell}m_\ell!}.
 \label{arch:pf:eq1}
\end{equation}
Here \(m_\ell\) is the multiplicity of length \(\ell\). To obtain \eqref{arch:pf:eq1}, move the first symbol to the diagonal and consider the alternating cycles of the first two symbols. On a length-\(\ell\) cycle either matching can supply the weighted diagonal. The second choice has sign \((-1)^{\ell-1}\). A class with an even cycle cancels: invert its first even cycle by permuting its columns and exchange its two symbols on the cycle. This preserves the remaining cycle type and reverses the Latin sign. For odd parts all signs are positive and \(\sgn\rho=1\). There are \(n!/\prod_\ell\ell^{m_\ell}m_\ell!\) permutations of each type.

For a prime \(p\ge5\), the board \(D_\lambda\) has degree \(p+2\). Prescribe the entire colour order at a root row to divide by \((n-2)!\) over the integers. First select three disjoint labelled matchings through any three prescribed distinct allowed ports there. Every residual \((p-1)\)-regular squarefree board has ordered signed count \((-1)^n\pmod p\), by the squarefree coefficient of \(\det(Z)^{p-1}\) \cite{Glynn}. The squarefree formula follows independently by evaluating \(\det(Z)^{p-1}=(-1)^n\sum_{u\in\Fp^n}\prod_i(Zu)_i^{p-1}\) on invertible and singular matrices, interpolating in the entries and applying Wilson's theorem to the row multinomials. Its remaining pinned normalization divides by \((p-1)!\), giving \(1\bmod p\) since \(n\) is odd. Thus the normalized \(A(D_\lambda)\) is the signed three-matching sum with those ports. A part \(p\) would leave four positions, which cannot be written as odd parts of size at least three. All denominators in \eqref{arch:pf:eq1} other than the factorial normalization already taken are \(p\)-units.

\subsubsection*{Rational generating functions for the six readings}
We describe the finite transfer explicitly. At each site take odd variables \(\bar\psi_i,\psi_i\) in interleaved order for colours \(i=1,2,3\), with top monomial \(\Omega\). An allowed edge contributes \(1+\sum_i\bar\psi_{i,a}\psi_{i,b}\); top-coefficient extraction gives signed disjoint matchings. For each nonempty colour subset \(J\) introduce a dual pair \(z_J,w_J\) of parity \(|J|\bmod2\). The Gaussian covariance is \(1\) for subsets of size one or two and \(-2\) for the triple. The commuting moments are factorial moments; exterior moments use the displayed order \(z_Jw_J\). For the complete board the edge product factors into local source factors
\(\prod_J(1+\bar\psi_J z_J)(1+w_J\psi_J)\) before this Gaussian expectation. Indeed the logarithm of a single edge gives subset coefficient \((-1)^{k+1+\binom k2}(k-1)!\) in degree \(k\), exactly the three listed covariances after the Gaussian pairs are contracted. Use subset order by size and then lexicographically.

Delete the diagonal by multiplying that local source by \((1+\sum_i\bar\psi_i\psi_i)^{-1}\), giving \(W\). The eight subset states account for deleting the successor edge around each cycle. With \(P=1\) ordinarily or \(P=\psi_i\) at a target of colour \(i\), the local matrix is
\[
 T(P)_{S,D}=(-1)^{|D|+\binom{|D|}{2}}\,|D|!\,
                [\Omega]\,\psi_S P W\bar\psi_D .
\]
This is the expansion of the inverse successor-edge factor. Write \(T=T(1)\). The unpinned cycle is \(H_\ell=\str(T^\ell)\), using \((-1)^{|S|}\) at its closing state. At a pinned root the row is already prescribed: use only the unbarred factors \(\prod_J(1+w_J\psi_J)\), insert the three root bars in colour order, and take the empty outgoing state. In a cycle of length \(\ell\ge5\) traverse sites \(1,\ldots,\ell-1,0\) from the empty state. At sites \(2,3,4\) insert the three target colours and sum over their six assignments with the permutation sign. Denote the return by \(B_\ell\). It sums all six orders of the pinning. In particular a literal permutation enumeration on cycles of lengths five and three gives \(-5136\) for one fixed order, agreeing with the signed transfer.

Integrate the external odd variables with their original covariances. The three even pairs belong to \(\Lambda^2\mathbb Q^3\) and its dual. Colour change preserves contracted edges, site volumes and the complete signed pinning sum. Thus the resulting invariant polynomial of one vector and one dual vector is a polynomial of their pairing \(u\). This follows also from transitivity on pairs with fixed nonzero pairing. Compute in the chart \(z_{12}=1,\ w_{12}=u\), with other commuting coordinates zero. The remaining Gaussian moment is \(u^i\mapsto (i+2)!/2\), by expanding the pairing over the three commuting pairs. The remaining external exterior algebra has eight generators.

Specialize \(x=e^s,\ y=-e^{-s}\) in \eqref{arch:pf:eq1}. A cycle contributes \(2\sinh(\ell s)/\ell\) after its length denominator. For the three sequences just defined put
\[
 \begin{aligned}
 B(z,s)&=\sum_{\substack{\ell\ge5\\\ell\ {\rm odd}}} B_\ell z^\ell\,\frac{2\sinh(\ell s)}{\ell},
 &H(z,s)&=\sum_{\substack{\ell\ge3\\\ell\ {\rm odd}}} H_\ell z^\ell\,\frac{2\sinh(\ell s)}{\ell},\\
 H_0(z,s)&=H_3 z^3\,\frac{2\sinh(3s)}3 .
 \end{aligned}
\]
Take \(j=1,3,5,7,9,11\) and \(w=z^2\). The following is a rational function \(\mathcal R_j(w,u)\); \(\EE_{\rm odd}\) performs just the odd Gaussian:
\begin{equation}
 j!\,\EE_{\rm odd}
 \left.\partial_s^j\left\{z^{-5}B(z,s)
    \sum_{\substack{k\le j\\k\ {\rm odd}}}\frac{1}{k!}
    \sum_{a=0}^{k-1}H_0(z,s)^a H(z,s)^{k-1-a}\right\}\right|_{s=0}.
 \label{arch:pf:eq2}
\end{equation}
For \(n>3j\), every participating ordered tuple of at most \(j\) cycles contains a cycle of length at least five. Choose the first such cycle to carry the pin. Its \(a\) predecessors have length three and each subsequent cycle is unrestricted. Dividing the ordered sum by \(k!\) gives precisely the multiplicity denominators in \eqref{arch:pf:eq1}. The shift \(z^{-5}\) makes the index \((p-1)/2\). Consequently
\begin{equation}
 J_j(p)=\frac1{12}\sum_{i=0}^{p-3}(i+2)!\,
        [u^i w^{(p-1)/2}]\mathcal R_j(w,u)                         \label{arch:pf:eq3}
\end{equation}
is the reduction of \(j!\,\partial_s^j\mathcal F_n(e^s,-e^{-s})|_{s=0}\) for \(p\ge37\). The factor \(12\) removes the six orders and applies the Gaussian factor \(1/2\). Higher \(u\)-degrees have factorial zero modulo \(p\).

\subsubsection*{The fixed coefficients of the period calculation}
Put \(L=1-4w,\ Q=1-((u-8)^2-24)w+144w^2\). The exact numerator register for \eqref{arch:pf:eq2} has
\begin{equation}
 \mathcal R_j=\frac{N_j}{L^{j+2}Q^{j+4}},\qquad
 \deg_w N_j=11,21,30,39,48,57\quad\text{in the listed order}.
 \label{arch:pf:eq4}
\end{equation}
Here and below polynomial identities used in the computation are over the rationals before reduction. The procedure to reproduce \eqref{arch:pf:eq4} is as follows. At zero odd variables the squared transfer is annihilated by \((E-4)(E^2-((u-8)^2-24)E+144)\), by its eight-by-eight matrix. On the full exterior transfer that polynomial takes values in the positive-degree ideal, whose ninth power vanishes. This proves an order-27 recurrence. Compute the first 55 odd-length values of the pinned and unpinned sequences by the displayed local matrices. The common scalar denominators of their full exterior components, in the shifts \(5+2k\) and \(3+2k\), are \(L^3Q^5\) and \(L^4Q^5\). To verify each shorter recurrence, test its first 27 differences; the proved order-27 recurrence then makes all differences zero. Multiplying the initial sequence by the verified denominator gives its numerator. In \eqref{arch:pf:eq2} a length power at initial length \(e\) acts by \(e+2w\partial_w\). Exterior multiplication, ordinary rational arithmetic and the odd expectation now give \eqref{arch:pf:eq4}; no extrapolation of ranks is involved.

Make the substitution \(u=8+t+12/t\). The three factors split with roots \(\alpha=4,t^2,144/t^2\), in the convention \(1-\alpha w\). For a term \(c_{\alpha,l}(t)/(1-\alpha w)^l\) of the partial fractions, replace its binomial multiplier at \(k=(p-1)/2\) by
\(\binom{2l-2}{l-1}/4^{l-1}\), the value of \(\binom{k+l-1}{l-1}\) at \(-1/2\). The polynomial part has degree below \(k\) for \(p\ge37\). Summing the three sets of coefficients gives rational functions \(A_j,B_j,C_j\) independent of \(p\), with
\begin{equation}
 [w^{(p-1)/2}]\mathcal R_j
    = A_j(t)+t^{p-1}B_j(t)+t^{1-p}C_j(t)\quad\bmod p .             \label{arch:pf:eq5}
\end{equation}
The partial fractions can be obtained by expanding \((1-\alpha w)^{e_\alpha}\mathcal R_j\) at \(w=(1-h)/\alpha\) to order \(e_\alpha-1\). This also specifies them at arbitrary precision without evaluating at colliding scalar poles.

Use the branch \(t(0)=-2\), for which \(t'(0)=-1/2\). Set
\[
      G_j=A_j-2B_j/t-tC_j/2,\qquad
      V_j=-\tfrac12(B_j/t-tC_j/4).
\]
Frobenius gives \(t(u)^p=-2-u^p/2+O(u^{2p})\). The radial coefficient in \eqref{arch:pf:eq5} agrees with \(G_j+u^p V_j\) through degree \(p-3\). The regularity, denominator checks and the finite endpoint calculation are included below. For \(V_j\) of pole order \(b\) at the base point, its possible contribution to \(12J_j(p)\) is exactly
\[
 \sum_{k=3}^b \frac{(-1)^{k-2}}{(k-3)!}
       \operatorname*{res}_{t=-2}\big(u(t)^{k-1} V_j(t)u'(t)\,dt\big).
\]
Indeed only its polar coefficients shifted to \(u^{p-k}\) remain, and \((p-k+2)!\equiv(-1)^{k-2}/(k-3)!\). The pole orders are \(1,2,5,7,9,11\); all six finite corrections are exactly zero.

Write \(D_t=\partial_t-u'(t)\). Reduce \(u^2G_j u'\) over \(\mathbb Q(t)\) in the form
\begin{equation}
 u^2G_j u'=D_t K_j + a_j/t+b_j/t^2
           +c_j\big(1/(t-2)+2/(t-6)\big)+d_j t/(t^2+12).          \label{arch:pf:eq6}
\end{equation}
The primitive \(K_j\) is regular at \(-2\). For reproduction, clear the rational denominator. At an ordinary irreducible pole \(q\) of order \(e\) take a trial primitive with terms \(t^h/q^l\), \(0\le h<\deg q,\ 1\le l<e\), leaving initially all simple-pole numerators. At zero allow the primitive up to two orders less than the density pole, leaving \(1/t,1/t^2\). At infinity include the polynomial part through the growth degree of the density. Solving the resulting rational linear system and differentiating the primitive verifies \eqref{arch:pf:eq6}. The other simple-pole coefficients vanish, and the displayed pair has coefficient ratio two.

For \(\mathcal E_p(f)=\sum_{i=0}^{p-1}i![u^i]f\), elementary cancellation gives \(\mathcal E_p((\partial_u-1)K)=-K(0)\) in \(\Fp\) for a regular \(p\)-integral series. Apply this to \(K_j(t(u))\). The four common periods are \(\mathcal E_p\) of each displayed rational remainder divided by \(u'\) on that branch. Equation \eqref{arch:pf:eq6} expresses \(12J_j(p)\) as the row \((-K_j(-2),a_j,b_j,c_j,d_j)\) applied to the vector consisting of \(1\) and these four periods.

\subsubsection*{Integral certificate and completion}
Divide each row by its listed content \(s_j\), then divide the five columns by \(1,1,1,128,8\), respectively. The latter two factors can be absorbed into the two corresponding periods. The two tables give the five columns of the resulting integer matrix, with the same row order.
\begin{center}\small
\begin{tabular}{rrrrr}\toprule
\(j\)&\(s_j\)& endpoint & \(1/t\) & \(1/t^2\)\\\midrule
1&48&3973&21400&75960\\
3&4608&-5942&56545&-26235\\
5&11520&-4307611&-18830400&-78469440\\
7&26880&-2828822821&185006374016&142898974336\\
9&92897280&228779195533&-2031467767424&1111450568576\\
11&23654400&-95004588770266871&1044686885466288128&-287067459105525760\\
\bottomrule\end{tabular}

\smallskip
\begin{tabular}{rrr}\toprule
\(j\)&\(1/(t-2)+2/(t-6)\)&\(t/(t^2+12)\)\\\midrule
1&-7&24\\
3&-367&93\\
5&-13816&71872\\
7&-847274400&174754432\\
9&13351566192&642694016\\
11&-6439469518080000&61194355568640\\
\bottomrule\end{tabular}\end{center}
The exact six-by-five integer matrix has greatest common divisor of maximal minors
\[
                   415236096=2^{22}\,3^2\,11 .
\]
The row Hermite form contains the pure endpoint row
$(99,0,0,0,0)$ (Figure~\ref{fig:arch-period-removal}). Its other
four rows project to a nonsingular triangular matrix on the period
coordinates. Consequently $99$ is the least positive constant
attainable by integral elimination of all four periods.
Thus the five columns are independent modulo every prime \(p\ge37\). The first coordinate of the period vector is \(1\); the six derivatives cannot all be zero.

\begin{figure}[tbp]
\centering
\begin{tikzpicture}[x=1cm,y=1cm,font=\small,text=figInk,
  pf head/.style={font=\small\bfseries,anchor=west},
  pf note/.style={font=\footnotesize,align=left,anchor=west}]
\node[pf head] at (0,0) {Local expansion at $t=-2$};
\node[pf head] at (6.95,0) {Integral row operations};
\node[pf note] at (0,-.51) {$u=8+t+12/t$,\quad $u(-2)=0$,\quad $u'(-2)=-2$.};
\node[pf note] at (6.95,-.51) {Hermite basis of the lattice spanned by the six rows};
\node[anchor=west,font=\footnotesize] at (0,-1.13) {derivative $j$};
\node[anchor=west,font=\footnotesize] at (0,-1.62) {pole order of $V_j$};
\node[anchor=west,font=\footnotesize] at (0,-2.11) {residue correction};
\foreach \xx/\jet/\pole in {2.86/1/1,3.43/3/2,4/5/5,4.57/7/7,5.14/9/9,5.71/11/11} {
 \node[font=\footnotesize\bfseries] at (\xx,-1.13) {\jet};
 \node[font=\footnotesize] at (\xx,-1.62) {\pole};
 \node[font=\footnotesize,text=figBlue] at (\xx,-2.11) {$0$};
}
\draw[figInk!45,line width=.45pt] (0,-1.37)--(6.01,-1.37);
\draw[figSlate!65,line width=.45pt] (6.49,-.89)--(6.49,-3.87);
\node[pf note,text width=6.25cm] at (0,-3.17)
 {Each derivative gives one endpoint and the same four periods.
 The local denominators are units away from $2$ and $3$.};
\node[anchor=west,font=\footnotesize] at (6.95,-1.05) {coordinate};
\foreach \xx/\lab in {9.14/{1},10.53/{P_1},11.91/{P_2},13.05/{P_3},14.12/{P_4}}
 \node[font=\footnotesize] at (\xx,-1.05) {$\lab$};
\draw[figInk!45,line width=.45pt] (6.95,-1.28)--(14.52,-1.28);
\fill[figBlue!10] (6.96,-1.36) rectangle (14.52,-1.79);
\node[anchor=west,font=\footnotesize\bfseries,text=figBlue] at (7.04,-1.57) {endpoint};
\foreach \yy/\a/\b/\c/\d/\e in {
 -1.57/99/0/0/0/0,
 -2.07/64/16384/0/0/0,
 -2.57/52/16128/256/0/0,
 -3.07/95/5280/224/1/0,
 -3.57/45/5429/233/0/1}
 {
  \foreach \xx/\v in {9.14/\a,10.53/\b,11.91/\c,13.05/\d,14.12/\e}
   \node[font=\footnotesize] at (\xx,\yy) {$\v$};
 }
\draw[figInk!22] (9.82,-.92)--(9.82,-3.80);
\draw[figBlue!70,line width=.55pt] (0,-4.03)--(14.52,-4.03);
\node[anchor=west,text width=14.43cm,font=\small] at (0,-4.49)
 {$\displaystyle \langle(99,0,0,0,0),(1,P_1,P_2,P_3,P_4)\rangle=99
   \not\equiv0\pmod p\qquad(p\ge37).$};
\end{tikzpicture}
\caption{Cancellation of the four periods in rank $p+4$. The pole at $t=-2$
can contribute to the factorial moment through the Frobenius term
$u^pV_j$, but its residue correction is zero for all six derivatives.
After the row and column scalings above, the Hermite basis on the right
spans exactly the same integer lattice as the six coefficient rows.
Pairing its first row with the period vector eliminates all four unknown
periods. Thus at least one $J_j(p)$ is nonzero.}
\label{fig:arch-period-removal}
\end{figure}

To reduce the identities modulo $p$, consider their denominators. All \(s_j\) have prime divisors among \(2,3,5,7,11\). The monic denominator representations of \(A_j,B_j,C_j,G_j,V_j,K_j\) have coefficient denominators supported on \(2,3\). For their denominators the first nonzero Taylor coefficient at \(t=-2\) is a unit away from \(2,3\). The root of \(t^2-(u-8)t+12=0\) on our branch is simple away from 2. Direct checks of these coefficient statements, the pole orders, the residues, \eqref{arch:pf:eq6} and the maximal minors are supplied in the coefficient files and verification script accompanying the source. This validates the series reduction for \(p\ge37\), including the error term after the polar factors in \eqref{arch:pf:eq5}.

For $3\le p<37$, the order $p+5$ is even and at most $36$.
Its sign imbalance is nonzero by Juenemann's theorem. The adjacent
odd rank $p+4$ follows from Corollary~\ref{cor:odd-optimal-online-invariant}.

\subsection{Consequences of the bordering identity}\label{sec:finite-400}
For odd $n$ write $d=n+1$ and $L_d=[\prod_{i,j}x_{ij}]\det(X)^d$.
Let $r_n$ be the alternating row sum of the split-diagonal operator,
with its first boundary word fixed to the identity permutation.
\begin{proposition}\label{prop:rank119-donor}
In the natural port orders,
\[
             r_n=c_{(1^n)}
               =\frac{(-1)^{\binom d2}L_d}{d!\,(d-1)!}.
\]
\end{proposition}
\begin{proof}
The exterior basis tensor has coefficients $\sgn(\pi)$ on the
permutation words. Its coefficient at the identity is one, so its
eigenvalue is the indicated row sum. By \eqref{nov:crown-extremes}
this counts squares with fixed diagonal symbol and first row.
There are $d!$ ways to place that symbol and $(d-1)!$ ways to
relabel the others. Both normalizations preserve the product of row
and column signs in even order. Passing to the product of the symbol
signs, counted by $L_d$, multiplies by $(-1)^{\binom d2}$.
\end{proof}

We obtained the adjacent-order identities \eqref{nov:crown-extremes} independently in November 2026. At rank $119$, the second identifies
the exterior scalar with the signed unipotent count in order $120$.
Juenemann's recent preprint gives the required nonvanishing and
the further nonvanishing orders used in Corollary~\ref{cor:finite-400}
\cite[Theorem~1.1 and Figure~1]{JuenemannSeven}.

Our November common-flag theorem applies in every characteristic. In rank $119$, if $59$ of the original
bases are adapted to one complete flag, the other $60$ bases may
be arbitrary. In the independent-input form of
Corollary~\ref{cor:half-flag-independent}, both bases of each
designated colour have prescribed flag-level destinations when
the designated inputs arrive first.

\begin{corollary}\label{cor:finite-400}
In characteristic zero, two independent bases per colour have an
online arrangement on a fixed graph at every rank $1\le n\le400$
outside the following thirteen:
\[
   121,123,124,207,208,219,220,301,303,304,325,327,328 .
\]
This includes every rank through $120$ and $192$ of the $200$ odd
ranks in the interval.
\end{corollary}
\begin{proof}
The even orders through $400$ covered by the cited Alon--Tarsi
results include every even $d$ outside
\begin{equation}\label{eq:even-range}
                 122,124,208,220,302,304,326,328 .
\end{equation}
The complete board works in rank $d$, and
Proposition~\ref{prop:rank119-donor} gives the cut in rank $d-1$.
Finally Theorem~\ref{arch:families} gives $122=2\cdot61$,
$302=2\cdot151$ and $326=2\cdot163$.
\end{proof}

\subsection{One omission per row from the diagonal cut}
\label{sec:diagonal-defect-packing}

\begin{proposition}\label{prop:diagonal-defect-packing}
Over any field in which the diagonal cut $\mathcal C_n$ is nonzero,
$n$ transversal bases can be chosen online with at most one repeated
and one omitted label in each input row. Its only possible repeated
label occupies that row's diagonal slot. If
$\mathcal B_n=\operatorname{Tr}_n\mathcal C_n\ne0$, one prescribed
row can be used exactly once, and the coverage rises from $n^2-n$ to
$n^2-n+1$. For odd $n$ in characteristic zero, $\mathcal C_n\ne0$ implies
$\mathcal B_n\ne0$.
\end{proposition}

\begin{proof}
At every column take its determinant, alternate on the $n-1$
off-diagonal entries of each row and leave its diagonal slot open.
Contracting against a wedge and a single vector in every row defines
a functional on $\bigotimes_r(\bigwedge^{n-1}V\otimes V)$. Under
$\bigwedge^{n-1}V\simeq V^*\otimes\det V$ this is precisely the
cut matrix, up to transpose, determinant lines and the fixed port
sign. Indeed the missing row index is the open row endpoint, and
the vector at the diagonal slot supplies the open column endpoint.
Moving the missing index to position $r$ gives the sign $(-1)^{n-r}$.
Taking the full alternating form instead in one row closes that
pair of endpoints and gives the corresponding partial trace.
Apply Lemma~\ref{lem:first-split-bijection} with group sizes
$(n-1,1)$ in the open rows. All entries
off the diagonal of such a row are distinct. Permuting row and column
names together allows any distinguished input row.

For odd $n\ge3$ in characteristic zero, work first over $\mathbb Q$.
For $X=\operatorname{diag}(z_1,\ldots,z_n)$ put
$f(z)=\operatorname{tr}(\mathcal C_n X^{\otimes n})$.
Simultaneous row and column permutation makes the cut symmetric in
its $n$ endpoint pairs, and its polynomial on matrices is invariant
under conjugation. Thus $\mathcal C_n\ne0$ implies $f\ne0$ by
polarization and density of diagonalizable matrices. Expanding the
cut and averaging over column permutations gives
\[
 n!f(z)=\sum_{Q}\operatorname{sgn}(Q)\det(z_{Q_{ij}})_{i,j=1}^n,
\]
where $Q$ ranges over Latin squares and the sign is the product of
its row and column signs. In odd order a permutation of the columns
changes the Latin sign by its own sign, giving the determinant in
this average. Each displayed matrix has row and column sums
$u=\sum_i z_i$. It acts by $u$ on the constant line and preserves
the sum-zero hyperplane. Adding $c$ to all $z_i$ acts trivially on
this hyperplane. Consequently $f(z)=u h(z)$ for a nonzero polynomial
$h$ invariant under common translation. Differentiating gives
\[
 n\operatorname{tr}(\mathcal B_n X^{\otimes(n-1)})
 =\left.\frac{d}{dc}f(z+c\mathbf1)\right|_{c=0}=nh(z)\ne0
\]
as a polynomial. Hence $\mathcal B_n\ne0$.
\end{proof}

In the scalar case $A(K_{n,n}\setminus I)\ne0$, choose the diagonal
as the degree-one board and its complement as the degree-$(n-1)$
board in the proof of Theorem~\ref{thm:prime-defect-packing}.
It then permits any $n-1$ priority labels in every row in the
offline packing. In odd order the scalar is $(n-1)!\,U_n$ in the
matching-sign convention. In even order, expanding $\det(X)^n$
along its first determinant gives
$A(K_{n,n})=n!A(K_{n,n}\setminus I)$, since permuting columns to
move the first matching to the diagonal changes all $n$ matching
signs by the same factor.

\begin{corollary}\label{cor:diagonal-two-exact}
Let $n\ge2$. Over any field where $\mathcal C_n\ne0$, the diagonal-cut packing
can use its entire first basis in any prescribed order and omit at
most $n-1$ labels. In particular this holds in characteristic zero
in every dimension $2p$ with $p$ an odd prime. If
$\mathcal B_n\ne0$, any second named input can also use its whole
basis, giving coverage at least $n^2-n+2$. This stronger conclusion
holds in every odd rank over a field of characteristic zero for which
$\mathcal C_n\ne0$.
For fixed inputs, both conclusions admit rational distributions with
exact expected use of every label. The diagonal positions stay fixed
and the first-row bijection may vary. At most $(n-1)^2+1$ lists suffice
in the first case and $(n-2)(n-1)+1$ in the second.
\end{corollary}
\begin{proof}
Apply Lemma~\ref{lem:first-split-bijection} to the tensor of
Proposition~\ref{prop:diagonal-defect-packing}, leaving groups of
sizes $n-1,1$ at each remaining open row. In the second case take
the partial trace at the specified other row. The rank $2p$ statement
uses Theorem~\ref{arch:tp:th:twice}, whose integral crown entry is
nonzero in characteristic zero. Proposition~\ref{prop:grouped-occupation-distribution} gives the
two support bounds, since the occupations can vary in at most
$n-1$ and $n-2$ rows, respectively.
\end{proof}

In odd rank $n\ge3$, the two exact rows follow from
$\operatorname{AT}(n+1)\ne0$ by Corollary~\ref{cor:odd-optimal-online-invariant}.
In characteristic zero the same conclusion holds for $n=p+2,p+4$
with $p$ any odd prime, by Proposition~\ref{arch:prop:prime-plus-two-cusp-input}
and Theorem~\ref{arch:pf:theorem}, and whenever Zappa's $U_n\ne0$.
Corollary~\ref{cor:finite-400} consequently gives coverage
$n^2-n+2$ in every odd rank $3\le n\le119$ and in $191$ of the
$199$ odd ranks from $3$ through $399$. Rank one is immediate.

\subsection{The first nonzero cut in odd rank}

To obtain twofold destinations from two copies of $K_{n,n}$, choose a
set $S$ of cells. At each chosen cell exchange the two column endpoints
between the copies. Write $M_S(a,b)$ for the original grid with those
cells cut open, with row and column boundary words $a,b$ in the same
cell order. Summing the colours on the crossed edges gives, up to the
fixed port sign,
\begin{equation}\label{eq:crossed-cells-trace}
       A(G_S)=\pm\sum_{a,b}M_S(a,b)M_S(b,a)
             =\pm\operatorname{tr}(M_S^2).
\end{equation}
How many cells have to change sheets before this count can survive?

\begin{theorem}[The first nonzero cut in odd rank]\label{thm:least-odd-grid-cut}
Let $n\ge3$ be odd. Every cut of fewer than $n-1$ cells vanishes
integrally. At $n-1$ cells, only matchings can survive. If
$\mathcal C_n\ne0$ in characteristic zero, each such matching gives
a nonzero signed count on the two-sheeted graph, so $n-1$ exchanges
are necessary and sufficient. The unmatched input and output can
be prescribed independently.

In odd prime rank $p$, with the natural slot orders, the cut at the
first $p-1$ diagonal cells satisfies
\[
       \mathcal B_p=\operatorname{Tr}_p\mathcal C_p
              \equiv (-1)^{(p+1)/2}I_{p^{p-1}}\pmod p .
\]
Thus every matching cut at the first possible size is an invertible
operator, in characteristic zero and in characteristic $p$.
\end{theorem}
\begin{proof}
Interchanging two untouched rows fixes every boundary label and
reverses all $n$ column signs. Over $\mathbb Z$ this gives $M_S=0$.
The same argument applies to two untouched columns. For $|S|=n-1$
it leaves exactly the matchings. Relabelling rows and columns identifies
each matching cut with $\mathcal B_n$, up to a sign and a common
permutation of the boundary factors. The standard cut is symmetric:
transposing the board interchanges its two words. Its squared trace
in \eqref{eq:crossed-cells-trace} is therefore the sum of the squares
of its integer entries. Proposition~\ref{prop:diagonal-defect-packing}
gives $\mathcal B_n\ne0$ whenever $\mathcal C_n\ne0$ in characteristic
zero.

For the prime assertion, the translation calculation in that
proposition gives, first on diagonal matrices and then by conjugacy
and density on every matrix $X$,
\[
 \operatorname{tr}(\mathcal C_n X^{\otimes n})=
 \operatorname{tr}(X)\operatorname{tr}(\mathcal B_n X^{\otimes(n-1)}).
\]
Both tensors are symmetric in their pairs of slots. Polarize over
$\mathbb Q$ and clear $n$ to get the integer identity
$n\mathcal C_n=\sum_{i=1}^n\operatorname{ins}_i(I,\mathcal B_n)$,
where $\operatorname{ins}_i$ inserts $I$ at position $i$.
At $n=p$ the sum is zero modulo $p$. Choose a basis of
$\operatorname{End}(\mathbb F_p^p)$ containing $I$. In the basis of
orbit sums of tensor words, inserting $I$ in all positions sends a
word orbit with $a$ occurrences of $I$ to $a+1$ times a distinct
orbit. The only orbit killed has $a=p-1$. Hence $\mathcal B_p$ is a
scalar multiple of $I^{\otimes(p-1)}$ modulo $p$.

Evaluate that scalar at the boundary word $(1,\ldots,1)$. Each of
the first $p-1$ columns already contains $1$ on its diagonal, so the
last row must also place $1$ on its diagonal. The resulting entry is
$(p-1)!\sum_{L\in\mathcal U_p}\epsilon(L)$, with the normalization of
\eqref{nov:crown-extremes}. Drisko's congruence in the form of
Kotlar~\cite[Corollary~1]{Kotlar} gives
$\sum_{L\in\mathcal U_p}\epsilon(L)\equiv(-1)^{(p-1)/2}\pmod p$.
Wilson's theorem now gives the stated sign.
\end{proof}

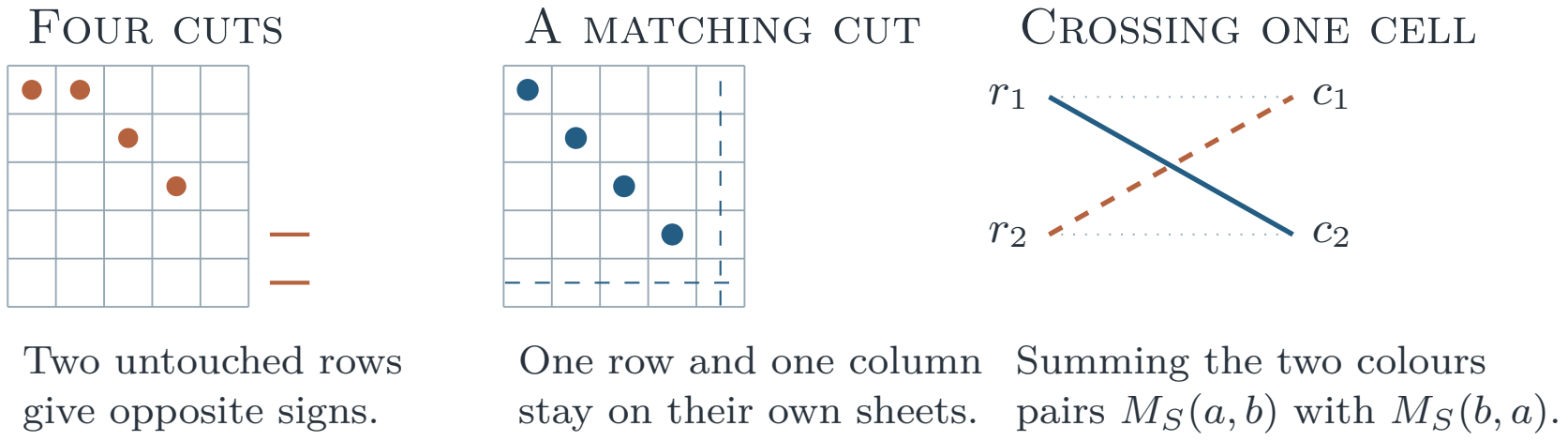
\begin{figure}[tbp]
\centering
\begin{tikzpicture}[x=1cm,y=1cm,font=\footnotesize,text=figInk]
\foreach \x/\title in {0/{Four cuts},3.5/{A matching cut}}{
\begin{scope}[xshift=\x cm]
\node[ls panel] at (0,1.98) {\title};
\foreach \i in {0,...,5}{\draw[figSlate!63,line width=.35pt] (.34*\i,0)--(.34*\i,1.7) (0,.34*\i)--(1.7,.34*\i);}
\end{scope}}
\foreach \i/\j in {0/0,0/1,1/2,2/3}{\fill[figRust] ({.34*\j+.17},{1.53-.34*\i}) circle (2pt);}
\foreach \i in {3,4}{\draw[figRust,line width=.8pt] (1.85,{1.53-.34*\i})--(2.13,{1.53-.34*\i});}
\foreach \i in {0,1,2,3}{\fill[figBlue] ({3.67+.34*\i},{1.53-.34*\i}) circle (2.2pt);}
\draw[figBlue,dashed] (3.51,.17)--(5.19,.17) (5.03,.01)--(5.03,1.69);
\node[anchor=north west,align=left,font=\scriptsize] at (-.03,-.14) {Two untouched rows\\give opposite signs.};
\node[anchor=north west,align=left,font=\scriptsize] at (3.47,-.14) {One row and one column\\stay on their own sheets.};
\begin{scope}[xshift=7.0cm]
\node[ls panel] at (0,1.98) {Crossing one cell};
\node[anchor=east] (r1) at (.35,1.48) {$r_1$};\node[anchor=east] (r2) at (.35,.51) {$r_2$};
\node[anchor=west] (c1) at (2.07,1.48) {$c_1$};\node[anchor=west] (c2) at (2.07,.51) {$c_2$};
\draw[figSlate!55,dotted] (r1.east)--(c1.west) (r2.east)--(c2.west);
\draw[figBlue,line width=1pt] (r1.east)--(c2.west);
\draw[figRust,line width=1pt,dashed] (r2.east)--(c1.west);
\node[anchor=north west,align=left,font=\scriptsize] at (-.02,-.14) {Summing the two colours\\pairs $M_S(a,b)$ with $M_S(b,a)$.};
\end{scope}
\end{tikzpicture}
\caption{The first possible crossing pattern in rank five. Dots mark
the cut cells. In the middle board the dashed row and column can be
chosen separately. The cut is $\mathcal B_5$ up to relabelling.
The two copies of the matching cut therefore contribute a sum of squares.}
\label{fig:least-odd-cut}
\end{figure}

\begin{corollary}[Exact colours in complementary squares]
\label{cor:odd-complementary-exact}
Let $n\ge3$ be odd with $\mathcal C_n\ne0$ in characteristic zero.
Given $n$ labelled bases, use the same basis on both sheets in each
colour. There are two lists of $n$ transversal bases which together
use every label twice. Each list uses two prescribed colours exactly
once and omits at most one label in every other colour, so each
covers at least $n^2-n+2$ labels. One exact colour may arrive first,
with its first copy placed in any prescribed order. The rule fixes
its second copy at the same time and can place the remaining copies
irrevocably in any adaptive order.

More generally, prescribe the unmatched colour and a set $J$ of
$h\ge1$ other colours. If their $h$ bases are independently adapted
to a common complete flag, each list can use every colour of $J$
and the unmatched colour exactly once, covering at least
$n^2-n+1+h$ labels. Given the flag, the $h$ pairs can be placed
first in any order, followed by the remaining copies in any order.
\end{corollary}
\begin{proof}
Put $B=\mathcal B_n$ in matching coordinates. Permuting the matched
rows and columns together shows that $B$ is symmetric in its $n-1$
pairs of tensor slots. It also commutes with simultaneous changes
of basis, since the row and column volume characters cancel.
As $B\ne0$, polarization and the nondegenerate trace pairing show
that $X\mapsto\operatorname{tr}(BX^{\otimes(n-1)})$ is a nonzero
polynomial in characteristic zero. It is invariant under conjugation,
so density of diagonalizable matrices over the algebraic closure
implies that its restriction to diagonal matrices is nonzero.
In particular some diagonal entry $B(a,a)$ is nonzero.

Require the two copies of each row $i\in J$ to place the same label
on their crossed edges. At coordinate inputs the restricted signed
sum is, up to sign,
\[
        \sum_{a,b:\,a_i=b_i\ (i\in J)} B(a,b)^2
                       \ \ge\ \sum_a B(a,a)^2>0 .
\]
These are squares of integers. Grouping the terms by the two
permutations at every row in $J$ gives a choice with nonzero
residual on the still-alternating inputs. For a single crossed
colour, a simultaneous ambient change of basis takes its first
permutation to any prescribed order of the arriving basis, preserving
the common crossed label. Lemma~\ref{lem:frame-residual} then places
the remaining copies successively.

For several flagged colours use coordinates adapted to the flag, and
order each basis by flag level, so its matrix $A_i$ is upper
triangular. Keep the chosen pair of permutations at each $i\in J$
and factor out the determinants of the other $2(n-h)$ inputs by
full alternation. Call the remaining polynomial $F((A_i)_{i\in J})$.
It is nonzero at identity matrices, uses every column of $A_i$
twice and satisfies
\[
             F((gA_i)_i)=\det(g)^{2h}F((A_i)_i),
\]
since the original product contains $2n$ output determinants.
A diagonal $g$ shows that every occurring monomial has the same
total row-index sum as its column-index sum. In upper triangular
matrices every row index is at most its column index. Equality
therefore forces every selected entry onto the diagonal, giving
\[
                F((A_i)_i)=F((I)_i)\prod_{i\in J}\det(A_i)^2\ne0 .
\]
The fixed permutations thus work for all the flagged inputs,
and successive expansion places the other copies. Each row in $J$
exchanges equal labels between its sheets. The unmatched row exchanges
none, and each remaining row exchanges just one occurrence.
\end{proof}

In prime rank $p$, the nonzero operator in characteristic $p$ gives
the two-exact-row single list of Corollary~\ref{cor:diagonal-two-exact}.
The trace of its square is zero modulo $p$, since the scalar operator
has dimension $p^{p-1}$.

\section{Further properties of the exterior transfer}\label{app:structure}
\subsection{The trace in every colour dimension}
\label{subsec:full-colour-trace}

Replace the colour space in \eqref{eq:aux-transfer-definition} by
$\mathbb Q^d$, with $d\ge h-1$. Write $T_{h,d}$ for the resulting
operator on $W_{h,d}=\bigotimes_{a=1}^{h-1}\Lambda^{h-a}\mathbb Q^d$,
and $W_{h,d,\mathbb Z}$ for its exterior lattice.
The second general linear group in \eqref{eq:aux-cauchy-weight} still
has rank $h$. Thus changing $d$ changes the colour multiplicities
and the upper bound $\mu_0\le d$, while the same operators $T_\mu$
act on the same row weight spaces $H_\mu$.

For a partition $\nu=(\nu_1,\ldots,\nu_s)$ and $0\le t\le\nu_1$,
let
\[
 D_\nu(t)=\gcd\left\{\prod_{i=1}^s u_i!:
 u_i\in\mathbb Z_{\ge0},\quad \sum_i u_i=t,\quad
 \sum_{i=j}^s u_i\le\nu_j\ (1\le j\le s)\right\}.
\]
A choice of $u_i$ boxes in row $i$ can occupy distinct columns
precisely under these suffix inequalities. Indeed, the boxes in
rows $j,\ldots,s$ lie in the first $\nu_j$ columns. Conversely,
work upwards from the last row, placing each row's boxes in the
columns still available to it.

\begin{theorem}\label{thm:full-colour-trace}
For $h\ge2$, $d\ge h-1$ and $m\ge1$,
\[
 \tr(T_{h,d}^m)\equiv \dim S_{\delta_h}\mathbb Q^d\pmod {2^m}.
\]
Its $2$-adic valuation equals that of the dimension whenever
$m>\nu_2(\dim S_{\delta_h}\mathbb Q^d)$.
More precisely, for $\mu\ne\delta_h$ use the positive intervals $J$
and partitions $\nu^J$ of Lemma~\ref{lem:aux-multiplicity-factorization}
and put
\[
 D_\mu=\prod_J D_{\nu^J}(|J|+1).
\]
The summand indexed by $\mu$ in the trace is a multiple of
$D_\mu^m\dim S_{\mu^{\mathsf T}}\mathbb Q^d$, and
$2^{\#\{J\}}\mid D_\mu$.
\end{theorem}
\begin{proof}
In the proof of Lemma~\ref{lem:aux-even-lattice}, an allocation with
row counts $u_i$ contributes $\prod_i u_i!$. Each of its $t=N-1$
new copies of the final basis vector must occupy a different column:
a column with two copies vanishes under $\Phi_\nu$.
Here $\nu_1\ge N-1$ since $\nu$ dominates $\delta_N$.
An integral vector of $L_N(\nu)_{\delta_N}$ lifts through $\Phi_\nu$
to the same weight, since the presentation is multigraded. Delete the
assignments with zero image and divide each remaining row monomial
coefficient by $D_\nu(t)$ before applying $\Phi_\nu$. This produces
a vector of $L_N(\nu)$ itself.
There are fewer positive rows than moves, so $2\mid D_\nu(t)$.
Tensoring the interval lattices gives
$T_\mu=D_\mu B_\mu$ with $B_\mu$ integral on a full lattice.
The highest-weight line contributes the identity. Hence
\[
 \tr(T_{h,d}^m)=\dim S_{\delta_h}\mathbb Q^d+
 \sum_{\mu\ne\delta_h}\dim S_{\mu^{\mathsf T}}\mathbb Q^d\,
                         D_\mu^m\tr(B_\mu^m).
 \qedhere
\]
\end{proof}

\subsection{Prime valuations from the row lengths}
\label{subsec:ferrers-arithmetic}

The column constraints allow the divisor $D_\nu(t)$ to be computed
at every prime from the boundary of the Young diagram. Set
$\nu_{s+1}=0$ and
$B_j=\max\{0,t-\nu_{j+1}\}$ for $0\le j\le s$.
Thus $B_0=0$, $B_s=t$, and the first $j$ rows must receive at least
$B_j$ moves. For $a\ge1$ put
\[
 Q_a=\max_{0\le j\le s}
       \left\lceil\frac{B_j-j(p^a-1)}{p^a}\right\rceil.
\]
The term $j=0$ makes $Q_a$ nonnegative.

\begin{theorem}\label{thm:column-factorial-valuation}
For every prime $p$ one has
\[
                     \nu_p(D_\nu(t))=\sum_{a\ge1}Q_a.
\]
More generally, fix any integers $0\le B_j\le t$ with $B_0=0$
and $B_s=t$ and require $\sum_{i=1}^j u_i\ge B_j$ for each $j$,
with $\sum_i u_i=t$. For each $p$ there is a feasible allocation
$(u_i)$ with $\sum_i\lfloor u_i/p^a\rfloor=Q_a$ simultaneously
for every $a$. These are the respective minima over all feasible
allocations.
\end{theorem}

\begin{proof}
We prove the simultaneous assertion for any integer prefix bounds
$0\le B_j\le t$ with $B_0=0$, $B_s=t$.
In the first $j$ rows at most $j(p^a-1)$ moves can remain outside
groups of $p^a$. Thus every allocation obeys
$\sum_i\lfloor u_i/p^a\rfloor\ge Q_a$.
The issue is to attain these bounds at every scale with the same rows.

Write $q=Q_1$, $R=t-pq$. The endpoint $B_s=t$ gives
$R\le s(p-1)$, and $B_j\le t$ gives $q\le\lfloor t/p\rfloor$.
Place the $R$ residues in the earliest rows, up to $p-1$ per row.
Their prefix sums are $e_j=\min(R,j(p-1))$. A quotient allocation
$v_i$ of $q$ lifts to a feasible allocation
$u_i=pv_i+e_i-e_{i-1}$ precisely when it satisfies the prefix bounds
\[
 B'_j=\max\left(0,\left\lceil(B_j-e_j)/p\right\rceil\right).
\]
They satisfy $0\le B'_j\le q$, $B'_0=0$ and $B'_s=q$:
the two inequalities $B_j\le t$ and
$B_j\le pq+j(p-1)$ give $B_j-e_j\le pq$.
If $q=0$, the residues alone give the desired allocation.

For $q>0$, choose $i$ attaining $Q_1$.
Since $B_i>p(q-1)+i(p-1)$ and $B_i\le t$,
\[
                         R\ge(i-1)(p-1).
\]
Let $Q'_a$ be the lower bound for the quotient problem, with
$B'_j$ in place of $B_j$. We claim $Q'_a=Q_{a+1}$.
Indeed $e_j\le j(p-1)$ shows $Q'_a\ge Q_{a+1}$
by taking successive ceilings. If $e_j=j(p-1)$, the contribution
of $j$ to $Q'_a$ is at most $Q_{a+1}$ by the same calculation.
If $e_j<j(p-1)$, then $j\ge i$, so its contribution is bounded by
\[
 \left\lceil\frac{q-i(p^a-1)}{p^a}\right\rceil
   =\left\lceil\frac{B_i-i(p^{a+1}-1)}{p^{a+1}}\right\rceil
   \le Q_{a+1}.
\]
Here the equality uses
$q=\lceil(B_i-i(p-1))/p\rceil$.
Induction on $t$ now gives a quotient allocation attaining all
$Q'_a$ since $q<t$. Lifting with the chosen residues attains
$Q_1$ at the first scale and $Q'_a=Q_{a+1}$ thereafter.
Legendre's formula
$\nu_p(\prod_i u_i!)=\sum_{a\ge1}\sum_i\lfloor u_i/p^a\rfloor$
proves the theorem.
\end{proof}

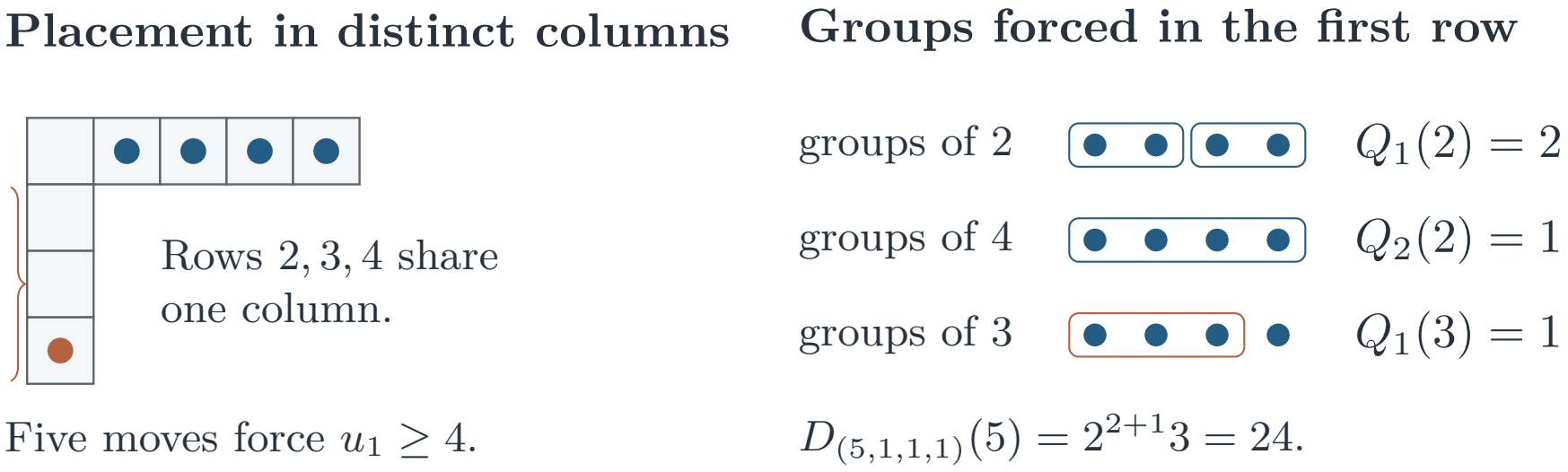
\begin{figure}[tbp]
\centering
\begin{tikzpicture}[x=1cm,y=1cm,font=\small,text=figInk]
 \begin{scope}
 \node[anchor=west,font=\small\bfseries] at (-.3,.65) {Placement in distinct columns};
 \foreach \i/\ell in {1/5,2/1,3/1,4/1}{
  \foreach \j in {1,...,\ell}{
   \draw[draw=figInk!75,line width=.45pt,fill=figGrey!50]
    ({.49*(\j-1)},{-.49*(\i-1)}) rectangle ++(.49,-.49);
  }
 }
 \foreach \j in {2,3,4,5}{
  \fill[figBlue] ({.49*(\j-.5)},-.245) circle (2.7pt);
 }
 \fill[figRust] (.245,-1.715) circle (2.7pt);
 \draw[decorate,decoration={brace,mirror,amplitude=3pt},figRust]
    (-.12,-1.94)--(-.12,-.51);
 \node[anchor=west,align=left,font=\footnotesize] at (.85,-1.2)
   {Rows $2,3,4$ share\\one column.};
 \node[anchor=west,font=\footnotesize] at (-.3,-2.37)
   {Five moves force $u_1\ge4$.};
 \end{scope}
 \begin{scope}[xshift=5.55cm]
 \node[anchor=west,font=\small\bfseries] at (0,.65) {Groups forced in the first row};
 \foreach \y/\txt in {0/{groups of $2$},-.7/{groups of $4$},-1.4/{groups of $3$}}{
   \node[anchor=west,font=\footnotesize] at (0,\y-.2) {\txt};
   \foreach \j in {0,1,2,3}{\fill[figBlue] ({2.32+.45*\j},\y-.2) circle (2.4pt);}
 }
 \foreach \x in {2.13,3.03}
   \draw[rounded corners=2pt,figBlue] (\x,-.04) rectangle ++(.84,-.32);
 \draw[rounded corners=2pt,figBlue] (2.13,-.74) rectangle ++(1.74,-.32);
 \draw[rounded corners=2pt,figRust] (2.13,-1.44) rectangle ++(1.29,-.32);
 \node[anchor=west] at (4.1,-.2) {$Q_1(2)=2$};
 \node[anchor=west] at (4.1,-.9) {$Q_2(2)=1$};
 \node[anchor=west] at (4.1,-1.6) {$Q_1(3)=1$};
 \node[anchor=west,font=\footnotesize] at (0,-2.37)
  {$D_{(5,1,1,1)}(5)=2^{2+1}3=24$.};
 \end{scope}
\end{tikzpicture}
\caption{The Ferrers diagram determines the factorial divisor.
Each marked box receives the same final basis vector, so alternating
in a column kills any second mark in it. At least four of the five
marks must lie in the first row. The pictured allocation $(4,0,0,1)$
attains every displayed bound. The individual row lengths alone,
without column antisymmetry, permit $(2,1,1,1)$ and give divisor $2$.}
\label{fig:column-gcd}
\end{figure}

For comparison, the gcd over \emph{all} allocations of $t$ moves to
$s$ rows is $g(t,s)=\gcd_{\sum u_i=t}\prod_i u_i!$. Taking
$B_j=0$ for $j<s$ in the proof gives
\[
 \nu_p(g(t,s))=\sum_{a\ge1}\max\left(0,
                  \left\lceil\frac{t-s(p^a-1)}{p^a}\right\rceil\right).
\]
The matching number of the Ferrers bipartite graph is
$r_\nu=\min_{1\le j\le s+1}(j-1+\nu_j)$: by Hall's theorem a
maximal deficiency occurs on a suffix of its nested row neighbourhoods.
A feasible allocation occupies at most $r_\nu$ rows, since selecting
one of its marks per occupied row gives a matching. Hence
$g(t,r_\nu)\mid D_\nu(t)$. In Figure~\ref{fig:column-gcd}
$r_\nu=2$ and $g(5,2)=12$.

\subsection{One Cartan projection in two topologies}
\label{subsec:cartan-two-topologies}

The trace congruence has an operator counterpart on the exterior
lattice. Let $E=S_{\delta_h}\mathbb Q^d$ be the Cartan component
of $W_{h,d}$ and $P$ its orthogonal projection in the exterior word
basis. Put $L=W_{h,d,\mathbb Z}\otimes\mathbb Z_{(2)}$, where
$\mathbb Z_{(2)}$ consists of rationals with odd denominator.

\begin{theorem}\label{thm:cartan-two-topologies}
For every $d\ge h-1$, $P\in\End(L)$ and
\[
     T_{h,d}^{-m}\longrightarrow P\quad\text{over }\mathbb R,
     \qquad
     T_{h,d}^{m}\longrightarrow P\quad\text{over }\mathbb Q_2 .
\]
If $E^\perp\ne0$, let $e$ be the degree of the minimal polynomial
of $T_{h,d}|_{E^\perp}$ over $\mathbb Q$. Then, for $m\ge0$,
\[
 T_{h,d}^{m}-P\in 2^{\max(0,m-e+1)}\End(L),
 \qquad
 \|T_{h,d}^{-m}-P\|\le\|T_{h,d}^{-1}|_{E^\perp}\|^m,
 \quad \|T_{h,d}^{-1}|_{E^\perp}\|<1 .
\]
In particular one may use $\dim W_{h,d}-\dim E$ in place of $e$.
For fixed $h$, both rates can be taken uniformly in $d$ by using
the two constants for $d=b=\binom h2$ whenever $E^\perp\ne0$.
\end{theorem}

\begin{proof}
Write $T_{h,d}=X_0\cdots X_{h-2}$ as in
\eqref{eq:aux-transfer-factorization}. With the standard Hermitian form
on the exterior algebra, $F_i=E_i^*$ and $\Gamma(s_i)$ is a self-adjoint
isometry. The root formula \eqref{eq:aux-root-exchange} gives
$X_i^*=X_i$ and $X_i^2=E_iF_i=I+F_iE_i$, because the adjacent
weights differ by one. On the weight line in the summand indexed
by $j$, $X_i$ has eigenvalue $(-1)^j(j+1)$; hence $X_i$ is
invertible and $\ker(X_i-I)=\ker E_i$. If
$U_i=X_i\cdots X_{h-2}$, $U_{h-1}=I$, subtraction of successive
squared norms gives
\[
 T_{h,d}^*T_{h,d}-I
    =\sum_{i=0}^{h-2}(E_i U_{i+1})^*(E_i U_{i+1}).
\]
Vanishing of the quadratic form forces $U_i v=U_{i+1}v=v$ by
descending induction. Its kernel is therefore $\bigcap_i\ker E_i$,
the highest-weight space for the row group at weight $\delta_h$,
which is $E$. Each $X_i$ fixes $E$ and preserves $E^\perp$.
Compactness of the unit sphere of $E^\perp$ gives strict contraction
for the inverse and the real norm bound.

For the integral projection, place the exterior factors in the
columns of the staircase. Let $C$ and $R$ be its column
antisymmetrizer and row symmetrizer on the tensor power.
The Young symmetrizer $Y=CR$ satisfies
$Y^2=H Y$ with odd hook product
$H=\prod_{i,j\ge1,\ i+j\le h}(2(h-i-j)+1)$
\cite{FultonHarris}.
The alternating inclusion $\iota$ has saturated image and $Y$
takes values there. Thus $\iota^{-1}Y\iota$ is integral.
To identify the image, choose a pure tensor $w$ constant across
each row and distinct down its columns, so $Rw=(\prod_i\delta_{h,i}!)w$
and $Cw$ is the nonzero exterior highest vector under $\iota$.
Then $Y^2w=HYw$ gives $Y(Cw)=H Cw$. The image of $Y$ on the
whole tensor power is the staircase Schur module, so its restriction
also has image $E$. If $u,v$ are column-alternating, $Cu=cu$ and
$Cv=cv$, where $c$ is the product of the column factorials. As $C$
and $R$ are self-adjoint,
\[
 \langle CRu,v\rangle=c\langle Ru,v\rangle
       =c\langle u,Rv\rangle=\langle u,CRv\rangle .
\]
The inclusion $\iota$ scales the exterior inner product by $c$.
Thus $H^{-1}\iota^{-1}Y\iota$ is the orthogonal projection $P$.
This gives $P\in\End(L)$.

On a full rational lattice in $E^\perp$, $T_{h,d}/2$ is integral
by the block divisibility in Theorem~\ref{thm:full-colour-trace}.
Hence its monic minimal polynomial has integer coefficients. The
minimal polynomial of $T_{h,d}|_{E^\perp}$ is therefore
$x^e+c_1x^{e-1}+\cdots+c_e$ with $2^i\mid c_i$.
The original lattice $(I-P)L$ is preserved by $T_{h,d}$. On this
lattice the resulting recurrence
$T_{h,d}^m=-\sum_{i=1}^e c_iT_{h,d}^{m-i}$ for $m\ge e$ proves the
stated divisibility by induction, starting with integral powers
$0\le m<e$. On $PL$ the difference $T_{h,d}^m-P$ vanishes. Each colour weight space uses at most
$b$ distinct labels. Relabelling them embeds that space isometrically
in $W_{h,b}$, preserving $T$ and $P$ by their formulas. Colour weight
spaces are mutually orthogonal, so both the minimal polynomial and the
inverse norm for $d=b$ provide the asserted uniform bounds.
\end{proof}

\begin{theorem}\label{thm:staircase-steinberg}
Set $d=h$, $W_{\mathbb Z}=W_{h,h,\mathbb Z}$ and
$E_{\mathbb Z}=W_{\mathbb Z}\cap E$. On the integral quotient
$W_{\mathbb Z}/E_{\mathbb Z}$, $T_h^h$ is divisible by four. Thus
\[
          T_h^m-P\in4^{\lfloor m/h\rfloor}\End(L)\qquad(m\ge0).
\]
Over $\mathbb F_2$, $T_h^h$ is an idempotent of rank $2^{\binom h2}$
whose image is the Steinberg module for the algebraic group $\SL_h$.
\end{theorem}

\begin{proof}
Open $h$ consecutive steps of the cyclic graph
\eqref{eq:aux-cyclic-graph}. Index a wire by the residues
$(i,j)$ of its left and right vertices. The wires $i<j$ join
successive periods; those with $i\ge j$ stay in one period.
Write $S=\{i<j\}$ and $R=\{i\ge j\}$ in the $h\times h$ square.
For the tensor product $A$ of the row volumes and the tensor
product $B$ of the column volumes use the same flattening, with
$S$ as outputs and $R$ as inputs. Summing the internal colours
produces $AB^{\mathsf T}=G_h^h$, the $h$ raw gates in
\eqref{eq:aux-raw-gate}. The row and column orders are the residue
orders from \eqref{eq:aux-cyclic-graph}; on a cut between periods
the increasing times of the right endpoints give increasing $j$.

Let $\iota_S,\iota_R$ denote unnormalized rowwise alternating
inclusions on the two regions. Their domains have successive exterior
degrees $h-1-i$ and $i+1$, respectively, for $0\le i<h$.
Taking complements in each row, with signs from the row volume, gives
a signed permutation $J$ from the $R$ domain to the $S$ domain.
Reflection $\tau(i,j)=(h-1-j,h-1-i)$ preserves both regions and
exchanges rows and columns. Its tensor permutations are $\tau_S,\tau_R$.
By expansion of each volume and reversal of its $h$ entries,
\[
 A=\iota_S J\iota_R^{\mathsf T},\qquad
 B=\sigma\tau_S A\tau_R,\qquad
 \sigma=(-1)^{h\binom h2}=(-1)^{h\binom{h-1}2}.
\]
Put $K=\iota_S^{\mathsf T}\tau_S\iota_S$ and
$H=J\iota_R^{\mathsf T}\tau_R\iota_R J^{\mathsf T}$.
Since $\iota_S^{\mathsf T}\iota_S=\alpha I$ with
$\alpha=\prod_{i=0}^{h-1}(h-1-i)!$, the two computations
\[
 \alpha^{-1}\iota_S^{\mathsf T}AB^{\mathsf T}\iota_S
    =\sigma HK=\sigma T_h^h
\]
give the integral factorization $T_h^h=HK$.
The last equality uses \eqref{eq:aux-raw-intertwining}.

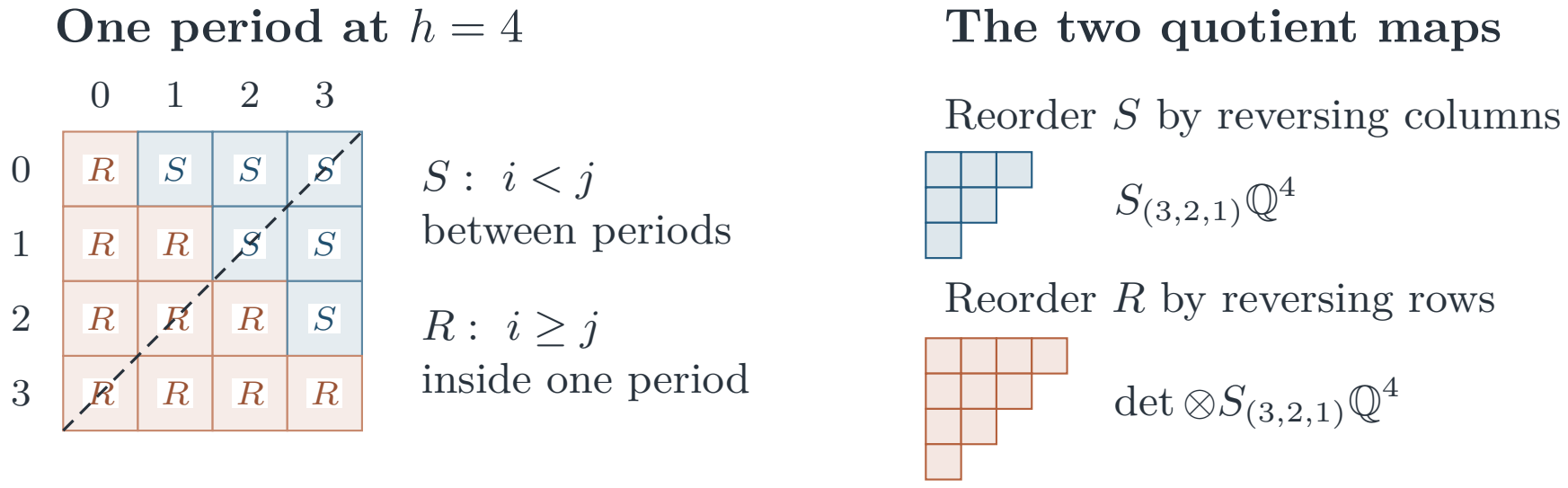
\begin{figure}[tbp]
\centering
\begin{tikzpicture}[x=1cm,y=1cm,font=\small,text=figInk]
 \begin{scope}
 \node[anchor=west,font=\small\bfseries] at (-.2,.75) {One period at $h=4$};
 \foreach \i in {0,1,2,3}{
  \node[font=\scriptsize,anchor=east] at (-.10,{-.55*\i-.275}) {$\i$};
  \node[font=\scriptsize,anchor=south] at ({.55*\i+.275},.05) {$\i$};
  \foreach \j in {0,1,2,3}{
    \ifnum\i<\j
      \def\cellcolor{figBlue}\def\celltag{S}
    \else
      \def\cellcolor{figRust}\def\celltag{R}
    \fi
    \draw[draw=\cellcolor!75,fill=\cellcolor!12] ({.55*\j},{-.55*\i}) rectangle ++(.55,-.55);
    \node[font=\tiny,text=\cellcolor!85!black,fill=white,inner sep=.7pt] at ({.55*\j+.275},{-.55*\i-.275}) {$\celltag$};
  }
 }
 \draw[densely dashed,figInk,line width=.6pt] (0,-2.2)--(2.2,0);
 \node[font=\footnotesize,align=left,anchor=west] at (2.5,-.55)
    {$S:\ i<j$\\between periods};
 \node[font=\footnotesize,align=left,anchor=west] at (2.5,-1.65)
    {$R:\ i\ge j$\\inside one period};
 \end{scope}
 \begin{scope}[xshift=6.35cm]
 \node[anchor=west,font=\small\bfseries] at (0,.75) {The two quotient maps};
 \node[anchor=west,font=\footnotesize] at (0,.10) {Reorder $S$ by reversing columns};
 \foreach \i in {0,1,2}{
    \pgfmathtruncatemacro{\ell}{2-\i}
    \foreach \j in {0,...,\ell}
      \draw[draw=figBlue,fill=figBlue!15] ({.26*\j},{-.15-.26*\i}) rectangle ++(.26,-.26);
 }
 \node[anchor=west,font=\footnotesize] at (1.25,-.52) {$S_{(3,2,1)}\mathbb Q^4$};
 \node[anchor=west,font=\footnotesize] at (0,-1.25) {Reorder $R$ by reversing rows};
 \foreach \i in {0,1,2,3}{
    \pgfmathtruncatemacro{\ell}{3-\i}
    \foreach \j in {0,...,\ell}
      \draw[draw=figRust,fill=figRust!15] ({.26*\j},{-1.52-.26*\i}) rectangle ++(.26,-.26);
 }
 \node[anchor=west,font=\footnotesize] at (1.25,-2.00) {$\det\otimes S_{(3,2,1)}\mathbb Q^4$};
 \end{scope}
\end{tikzpicture}
\caption{Reflection in the dashed antidiagonal turns each row volume
into a column volume and preserves both parts of the cut.
The two diagrams on the right give the Schur maps through which
$K$ and $H$ factor modulo two. Both have rank at most $64$.
Their actions on the $64$-dimensional Cartan summand already have
this rank, so each contributes a factor of two on the
$32$-dimensional quotient of the original $96$-dimensional
exterior lattice.}
\label{fig:cartan-period}
\end{figure}

Figure~\ref{fig:cartan-period} shows the two Schur maps for $h=4$.
Each factor has rank at most $2^{\binom h2}$ modulo two. To see
this for $K$, reverse the columns of $S$. Its diagram becomes
$\delta_h$ and $\tau_S$ becomes transposition. Composing exterior
inclusion, transposition and rowwise symmetric quotient is the Schur
map for $\delta_h$ \cite{ABW}. Its rational rank is
$\dim S_{\delta_h}\mathbb Q^h=2^{\binom h2}$, so every larger
integral minor vanishes. In characteristic two exterior multiplication
factors through symmetric multiplication. Composition with this
additional quotient gives $K$ and proves the rank bound. Reversing
the rows of $R$ gives the self-conjugate staircase
$(h,h-1,\ldots,1)$. Its Schur module is
$\det\otimes S_{\delta_h}\mathbb Q^h$, giving the same bound for $H$.

Both $K$ and $H$ commute with the colour group. For $K$ this follows
from its construction. For $H$ it follows because $J$ intertwines
the exterior representation on $R$ with the contragredient
representation on $S$ twisted by $\det^h$. On the multiplicity-one
summand $E$ they act by scalars in $\mathbb Z$: the highest exterior
word is primitive. Their product acts there by $1$, so both scalars
are units modulo two. In a basis extending one of the saturated
lattice $E_{\mathbb Z}$, this exhausts the possible rank of each
factor modulo two. Both induced quotient maps are even, and their
product is divisible by four. The splitting afforded by $P$ gives
the asserted bound for all $m$.

After reduction, $T_h^h=P$, of rank $2^{\binom h2}$. Its image
contains the primitive highest vector at the staircase weight,
which restricts to $\rho$ for $\SL_h$. In characteristic two the
Weyl module of highest weight $(2-1)\rho$ is the simple Steinberg
module of dimension $2^{\binom h2}$ \cite[II.3.18--19]{Jantzen}.
Its nonzero quotient generated by this vector therefore fills the
image of $P$.
\end{proof}

\begin{corollary}\label{cor:cartan-one-fewer-colour}
At the least colour dimension $d=h-1$, the same original-lattice
bound $T_{h,d}^m-P\in4^{\lfloor m/h\rfloor}\End(L)$ holds.
For $h\ge3$, the image of $T_{h,h-1}^h$ in characteristic two
is the Steinberg module for $\SL_{h-1}$, of dimension
$2^{\binom{h-1}2}$.
\end{corollary}
\begin{proof}
Splitting off the last standard basis vector exhibits
$W_{h,h-1,\mathbb Z}$ as a direct summand of $W_{h,h,\mathbb Z}$.
Both the transfer and the normalized Young symmetrizer commute with
the inclusion and projection of colour spaces. The integral bound
therefore restricts. The staircase on $h-1$ colours obeys
$S_{\delta_h}\mathbb Q^{h-1}=\det\otimes S_{\delta_{h-1}}\mathbb Q^{h-1}$.
The primitive highest vector survives reduction and its restricted
highest weight is $\rho$ for $\SL_{h-1}$, so the same dimension
argument identifies the image.
\end{proof}

\begin{corollary}\label{cor:decreasing-exterior-degrees}
Let $d\ge p_0>\cdots>p_{s-1}\ge0$ and
$W_p=\bigotimes_i\Lambda^{p_i}\mathbb C^d$.
On adjacent factors of degrees $a>c$ use the exchange
\[
 X_{a,c}(u_1\wedge\cdots\wedge u_a\otimes v)=
 \sum_{|J|=a-c}\sgn(J,J^c)\,(u_J\wedge v)\otimes u_{J^c},
\]
where subwords retain their original order. If a product $U$ uses
each adjacent exchange at least once, $U^{-m}$ converges in operator
norm to the orthogonal projection onto $S_{p^{\mathsf T}}\mathbb C^d$.
\end{corollary}
\begin{proof}
Write $q=a-c$. On the two-factor Pieri constituent of shape
$(2^{c-j},1^{q+2j})$, the row weight line is
$x^{q+j}y^j$ in $\det^{c-j}\otimes\Sym^{q+2j}\mathbb C^2$.
Directly extracting $q$ wedge positions identifies the exchange with
$(-1)^c\Gamma(s)F^{(q)}$, where $s$ is the row transposition:
moving the extracted positions across the $c$ retained entries
and transposing the rows gives $(-1)^{qc+ac}=(-1)^c$.
Thus its scalar is $(-1)^j\binom{q+j}{j}$. The constituents are
orthogonal and the absolute value exceeds one precisely when $j>0$.
Equality of the norms before and after applying $U$ forces equality
at every factor. Each factor consequently fixes the original vector
in its $j=0$ summand. Since all adjacent pairs occur, this is the
common kernel of all the simple raising operators at row weight $p$,
namely $S_{p^{\mathsf T}}\mathbb C^d$. Compactness on its orthogonal
complement gives $\|U^{-1}|_{(S_{p^{\mathsf T}}\mathbb C^d)^\perp}\|<1$
whenever that complement is nonzero.
\end{proof}

\begin{remark}
The exchange is the rational exterior $R$-matrix of Dalipi and
Felder \cite[Theorem~4.6]{DalipiFelder} at $u=-(a-c)/2$, with
$\hbar=1$ and the normalization that fixes the product of highest
vectors. Indeed the denominators $u+i+(a-c)/2$ specialize to $i$
for $i\ge1$. Their formula becomes $\sum_{v\ge0}(-1)^v F^{(v)}E^{(v)}$,
whose scalar on the same line is
\[
 \sum_{v=0}^j(-1)^v\binom jv\binom{q+j+v}{v}
     =\binom{-q-1}{j}=(-1)^j\binom{q+j}{j}.
\]
Consequently, for $a>c>f$ the three local exchanges obey
$X_{a,c}^{12}X_{a,f}^{13}X_{c,f}^{23}
 =X_{c,f}^{23}X_{a,f}^{13}X_{a,c}^{12}$
by the Yang--Baxter equation at parameters $-a/2,-c/2,-f/2$.
\end{remark}

\section{Boundary traces in ranks five and seven}\label{app:rank-seven}

In ranks five and seven the trace congruence gains one power of two for every positive exponent. This includes the critical cyclic width in both ranks.

\subsection{Rank five}

\begin{proposition}\label{prop:rank-five-boundary}
For every $m\ge1$,
\[
           \operatorname{tr}(T_5^m)
                         \equiv2^{10}\pmod{2^{m+1}}.
\]
Consequently $\nu_2(\operatorname{tr}(T_5^m))=10$ for
every $m\ge10$.
\end{proposition}
\begin{proof}
In \eqref{eq:aux-cauchy-weight}, the partitions satisfying
$\mu\unrhd(4,3,2,1,0)$ and $\mu_0\le5$ are the following.
The second row gives the colour dimension from the Weyl formula.
\[
\begin{array}{c|rrrrrrrrr}
\mu&55000&54100&53200&53110&52210&44200&44110&43300&43210\\\hline
\dim S_{\mu^{\mathsf T}}\mathbb Q^5
&1&24&75&126&175&126&200&175&1024
\end{array}
\]
Here a string lists the five parts, including zeros. The last
column is the Cartan component. Every other even-dimensional
colour factor contributes a multiple of $2^{m+1}$ by
Proposition~\ref{prop:aux-trace-congruence}.

For the four remaining factors, the supported root profiles and
the reduced characteristic polynomials of $B_\mu=T_\mu/2$ are
\[
\begin{array}{c|r|c|c}
\mu&\text{colour dimension}&\text{profile}&
                         \det(xI-B_\mu)\pmod2\\\hline
(5,5,0,0,0)&1&(1,3,1)&x(x+1)\\
(5,3,2,0,0)&75&(1,1,1)&x(x+1)^3\\
(5,2,2,1,0)&175&(1)&x+1\\
(4,3,3,0,0)&175&(1)&x+1
\end{array}
\]
We give the small matrices so that the parity calculation can
be checked directly. After the component reduction, the first
two highest weights are $(5,5,0,0)$ and $(5,3,2,0)$, both
with target weight $(4,3,2,1)$. In the Gelfand--Tsetlin bases
specified below, their scaled transfers are
\begin{equation}\label{eq:rank-five-small-matrices}
 B_{(1,3,1)}=\begin{pmatrix}1&-2\\-2&-2\end{pmatrix},
 \qquad
 B_{(1,1,1)}=
 \begin{pmatrix}
 -1/5&0&-1/5&0\\
 0&1&0&1\\
 28/15&2/3&1/5&0\\
 -56/3&-2/3&-2&0
 \end{pmatrix}.
\end{equation}
For the first matrix, the patterns, with the fixed top row
omitted, are
\[
 (4;\,4,3;\,5,4,0),\qquad
 (4;\,5,2;\,5,4,0).
\]
For the second, in the displayed matrix order, they are
\[
 (4;\,4,3;\,4,3,2),\quad
 (4;\,5,2;\,5,2,2),\quad
 (4;\,4,3;\,5,3,1),\quad
 (4;\,5,2;\,5,3,1).
\]
Applying the raising and lowering formulas in
\eqref{eq:rank-seven-GT} to these patterns, followed by
\eqref{eq:aux-divided-exchange} and \eqref{eq:aux-transfer-factorization},
gives \eqref{eq:rank-five-small-matrices}. Every denominator
is odd. Modulo two these matrices are upper triangular with
diagonals $(1,0)$ and $(1,1,1,0)$, respectively, so each
positive power has odd trace. The profile $(1)$ has
$T=-2$ by \eqref{eq:aux-divided-exchange}, hence $B=-1$ and
the same trace parity.

All four colour dimensions are odd. Their combined contribution
after division by $2^m$ is therefore even. Adding the Cartan
contribution $2^{10}$ proves the congruence.
\end{proof}

\subsection{Rank seven}

The four rational matrices used below and their reconstruction accompany the article as \texttt{rank\_seven\_certificate.json} and
\texttt{rank\_seven\_verifier.py}.

\begin{proposition}\label{prop:rank-seven-boundary}
For the transfer of \eqref{eq:aux-transfer-definition} in rank seven,
\[
       \operatorname{tr}(T_7^m)\equiv2^{21}\pmod{2^{m+1}}
                         \qquad(m\ge1).
\]
In particular $F_{7,3}(\varepsilon_7)\ne0$ and, in characteristic
zero, $D_7^3\in R_7$.
\end{proposition}

\begin{proof}
In \eqref{eq:aux-cauchy-weight}, put
$\delta=(6,5,4,3,2,1,0)$ and $\lambda=\mu^{\mathsf T}$.
For the colour factor $S_\lambda\mathbb Q^7$, let
$x_i=\lambda_i+7-i$, $1\le i\le7$.
The Weyl dimension formula shows that this factor has odd
dimension precisely when the seven $x_i$ have distinct residues
modulo eight. Indeed, the valuation of a Vandermonde product is
the sum, over $a\ge1$, of the number of pairs congruent modulo
$2^a$. For seven integers these numbers are minimized by balanced
residue classes, and the denominator of the Weyl formula attains
all the minima. Equality requires distinct residues modulo eight;
here that condition also gives the minimum at every other power
of two.

One has $0\le x_i\le12$ and $\sum_i x_i=42$.
Thus the residues omit the residue $2$, and exactly two of them have been
increased by eight. If $R=\{0,1,3,4,5,6,7\}$, their set is
$(R\setminus A)\cup(A+8)$, where
$A\subseteq\{0,1,3,4\}$ and $|A|=2$.
The choice $A=\{3,4\}$ gives
$\lambda=(6,6,3,3,3,0,0)$, which violates
$\lambda\unlhd\delta$.
The remaining possibilities are
\[
\begin{array}{c|c|c}
A&\mu&\text{nontrivial component profile}\\ \hline
\{0,1\}&(7,7,7,0,0,0,0)&(1,3,6,3,1)\\
\{0,3\}&(7,6,6,1,1,0,0)&(1,2,4,2,1)\\
\{0,4\}&(7,6,5,1,1,1,0)&(1,2,3,1)\\
\{1,3\}&(6,6,6,2,1,0,0)&(1,3,2,1)\\
\{1,4\}&(6,6,5,2,1,1,0)&(1,2,1).
\end{array}
\]
For the first row, the six root operators distribute among three divided powers. If two parts receive at least two operators each, their factorials contribute a factor of four. Otherwise one part receives at least four operators, whose factorial also contributes four. The proof of Lemma~\ref{lem:aux-even-lattice} therefore gives a transfer divisible by four.
Every other non-Cartan colour factor outside the table has even
dimension, while its row transfer is twice integral by
Proposition~\ref{prop:aux-trace-congruence}.
Their total contribution is therefore divisible by $2^{m+1}$
for every $m\ge1$.

For each of the last four rows let $B$ be its component transfer
divided by two. Its highest and target weights after removing
the appended zero row, and its characteristic-polynomial reduction,
are
\begin{equation}\label{eq:rank-seven-polynomials}
\begin{array}{c|c|r|c}
\text{highest weight}&\text{target weight}&\dim B&
                              \det(xI-B)\pmod2\\ \hline
(7,6,6,1,1,0)&(6,5,4,3,2,1)&30&x^{27}(x^3+x^2+1)\\
(6,5,4,0,0)&(5,4,3,2,1)&12&x^9(x^3+x^2+1)\\
(6,6,2,1,0)&(5,4,3,2,1)&12&x^9(x^3+x^2+1)\\
(5,4,1,0)&(4,3,2,1)&5&x^2(x^3+x^2+1).
\end{array}
\end{equation}
The finite determinant identities in this table use the following
matrix construction.

For highest weight $\nu$ and target weight $w$, take all integral
Gelfand--Tsetlin patterns
$\lambda^{(1)},\ldots,\lambda^{(N)}=\nu$ with interlacing rows and
\[
 |\lambda^{(a)}|-|\lambda^{(a-1)}|=w_a.
\]
Rows are weakly decreasing; put
$l_{ai}=\lambda^{(a)}_i-i+1$.
The classical rational basis formulas \cite[Theorem~2.3]{MolevGT}
are
\begin{equation}\label{eq:rank-seven-GT}
\begin{aligned}
 E_{a,a+1}v_\lambda
   &=-\sum_{i=1}^a
      \frac{\prod_{j=1}^{a+1}(l_{ai}-l_{a+1,j})}
           {\prod_{j\ne i}(l_{ai}-l_{aj})}
                         v_{\lambda+\delta_{ai}},\\
 E_{a+1,a}v_\lambda
   &=\sum_{i=1}^a
      \frac{\prod_{j=1}^{a-1}(l_{ai}-l_{a-1,j})}
           {\prod_{j\ne i}(l_{ai}-l_{aj})}
                         v_{\lambda-\delta_{ai}}.
\end{aligned}
\end{equation}
A term with a noninterlacing pattern is zero.
Apply these formulas also at intermediate weights, and form
\[
       B=\frac12\prod_{a=1}^{N-1}
                \left(\sum_{h\ge0}(-1)^h
                    E_{a+1,a}^{(h)}E_{a,a+1}^{(h)}\right).
\]
The factors are written in increasing order, with the rightmost
acting first. The sum for root $a$ stops at the corresponding
root-difference coefficient.
This is exactly the local formula
\eqref{eq:aux-divided-exchange} and the ordered product
\eqref{eq:aux-transfer-factorization}.

Rational evaluation of these four finite determinants gives
\eqref{eq:rank-seven-polynomials}.
The accompanying certificate lists every pattern, every local
matrix, the full ordered product, and every coefficient of its
characteristic polynomial over $\mathbb Q$.
The verifier reconstructs them from the displayed formulas and
compares every coefficient. Thus the table is a finite
computer-assisted identity with its matrices and reconstruction recorded.
Some matrix entries have even denominators; reduction is applied
to the integral characteristic polynomials, not to those entries.
Their integrality also follows from the stable lattices constructed
in Proposition~\ref{prop:aux-trace-congruence}.

All four reductions have the same three nonzero roots with the same
multiplicities. Their positive power traces therefore have the same
parity. All four colour dimensions are odd, so their sum is even.
Multiplying by $2^m$ and adding the Cartan contribution $2^{21}$
proves the congruence.
At $m=21$ it gives $\nu_2(\operatorname{tr}(T_7^{21}))=21$.
Lemma~\ref{lem:aux-cyclic-trace} then proves the nonzero
degree-$21$ evaluation, and its determinant character gives
$D_7^3\in R_7$.
\end{proof}

\section{Transversal bases with controlled label use}\label{sec:unit-packing}

\begin{theorem}[Controlled label use]\label{thm:all-field-packing}
Over every field, $n$ labelled bases admit $n$ transversal bases
that cover at least $\lceil3n^2/4\rceil$ input labels and use every
label at most twice. Every label of any prescribed input basis
is used once.

More precisely, place that basis last and order the others as
$B_1,\ldots,B_{n-1}$. In $B_j$, the number of labels used twice
equals the number omitted, and both are at most
\[
                         \min(j,n-j).
\]
The order of these bases may be prescribed before the construction.
\end{theorem}

The exterior factors will record two subsets of labels in each input
basis. If their sizes are $n-j$ and $j$, and their intersection has
size $d_j$, then the corresponding row has
\[
 \begin{array}{c|ccc}
 \text{occupation}&0&1&2\\\hline
 \text{number of labels}&d_j&n-2d_j&d_j
 \end{array},
 \qquad d_j\le\min(j,n-j).
\]
We construct a nonzero polynomial with these exterior degrees for
$j=1,\ldots,n-1$. Its last factor uses every label of the prescribed
basis once.

In this section $\varepsilon_n=E_n$ is the alternating tensor. Let $V_1,\ldots,V_n$ be copies of $K^n$ indexing the labels of the
input bases. Put $U=Kf_0\oplus Kf_1$ and order the
basis of $V_j\otimes U$ by its original label first:
\[
 e_0f_0,e_0f_1,e_1f_0,e_1f_1,\ldots,e_{n-1}f_0,e_{n-1}f_1.
\]
For $1\le j<n$, let $M_j$ be the span of the degree-$n$ wedges using $j$
entries with auxiliary label $1$. The direct-sum decomposition gives
\begin{equation}\label{eq:unit-graded-target}
 \Lambda^n(V_j\otimes U)
 =\bigoplus_{q=0}^n
       \Lambda^{n-q}(V_j\otimes f_0)\otimes
                         \Lambda^q(V_j\otimes f_1),
 \qquad M_j\simeq\Lambda^{n-j}V_j\otimes\Lambda^jV_j.
\end{equation}
The projection $\pi_j$ onto $M_j$ commutes with $\GL(V_j)$ over
every field. It selects an auxiliary degree, so its matrix has
entries $0$ and $1$ in the exterior basis.

In each wedge, the sample positions are $a=0,\ldots,n-1$.
For $T\in V_1\otimes\cdots\otimes V_n$, form
\begin{align}
 \mathcal G_T(t_0,\ldots,t_{n-1})
  =\sum_{(i_{ja})}\left(\prod_{a=0}^{n-1}
                         T_{i_{1a}\cdots i_{na}}\right)
   &\bigotimes_{j=1}^{n-1}
       \bigwedge_{a=0}^{n-1}
           \bigl(e_{i_{ja}}\otimes(f_0+t_af_1)\bigr)
       \notag\\[-2pt]
   &\otimes\bigwedge_{a=0}^{n-1}e_{i_{na}},
                 \label{eq:unit-generating-function}\\
 \mathcal H_n(T)
   =[t_0^0t_1^1\cdots t_{n-1}^{n-1}]\,
                   &\mathcal G_T(t_0,\ldots,t_{n-1}).
                 \label{eq:unit-covariant}
\end{align}
The map $\mathcal H_n$ has degree $n$ and integer coefficients.
Tensor products, exterior products and coefficient extraction commute
with the separate $\GL(V_j)$ actions. Consequently both $\mathcal H_n$
and its graded component
\begin{equation}\label{eq:unit-graded-covariant}
 \widetilde{\mathcal H}_n
   =\left(\bigotimes_{j<n}\pi_j\otimes I\right)\mathcal H_n
   :\bigotimes_{j=1}^nV_j
     \longrightarrow\bigotimes_{j<n}M_j\otimes\Lambda^nV_n
\end{equation}
are equivariant. We will find a coordinate of
$\widetilde{\mathcal H}_n(\varepsilon_n)$ equal to $1$ over
$\mathbb Z$.

For $1\le j<n$, put
\[
 u_j=\bigwedge_{c=0}^{n-1}
             \bigl(e_c\otimes f_{\mathbf1_{c<j}}\bigr),
 \qquad \omega=e_0\wedge\cdots\wedge e_{n-1}.
\]
These wedges are in the declared basis order.

\begin{theorem}\label{thm:unit-coefficient}
The coefficient of $u_1\otimes\cdots\otimes u_{n-1}\otimes\omega$
in $\mathcal H_n(\varepsilon_n)$, and hence in its graded component
$\widetilde{\mathcal H}_n(\varepsilon_n)$, is $1$ over $\mathbb Z$.
\end{theorem}

\begin{proof}
Consider a nonzero summand contributing to this coordinate.
Each of the first $n-1$ output rows uses every colour once,
and its auxiliary label is forced by the selected coordinate:
\[
              \text{auxiliary label in row $j$ is }
                            \mathbf1_{i_{ja}<j}.
\]
The last row is a permutation; write $c_a=i_{na}$.
Every source column is also a permutation, because its
$\varepsilon_n$ coefficient is nonzero. The exponent of $t_a$
is therefore
\begin{equation}\label{eq:unit-exponent}
                    a=\#\{j<n:i_{ja}<j\}.
\end{equation}

We prove by induction on $a$ that
\begin{equation}\label{eq:unit-forced-square}
            c_a=a,
            \qquad i_{ja}=j+a\pmod n\quad(1\le j<n).
\end{equation}
Suppose the columns before $a$ have this form. In row $j$, the
cyclic distances $0,\ldots,a-1$ from $j$ have already been used.
Thus the distance of the new entry satisfies
\[
 d_j=(i_{ja}-j)\bmod n\in\{a,a+1,\ldots,n-1\}.
\]
Writing the residue without modular notation and summing gives
\begin{align}
 \sum_{j=1}^{n-1}d_j
 &=\sum_{j=1}^{n-1}(i_{ja}-j)
                       +n\#\{j<n:i_{ja}<j\}\notag\\
 &=\left(\sum_{c=0}^{n-1}c-c_a\right)
                       -\sum_{j=1}^{n-1}j+na
   =na-c_a.                                    \label{eq:unit-distance-sum}
\end{align}
The lower bounds $d_j\ge a$ imply
\[
              (n-1)a\le na-c_a,
              \qquad c_a\le a.
\]
The last row has already used $0,\ldots,a-1$, so $c_a\ge a$.
Both inequalities are equalities. Hence $c_a=a$ and every
$d_j=a$, proving \eqref{eq:unit-forced-square}. The argument
starts at $a=0$ without any previously used entries.
Figure~\ref{fig:unit-coefficient} shows the induction at $n=5$.

% BEGIN fig_unit.tex
\begin{figure}[tbp]
\centering
\begin{tikzpicture}[x=1cm,y=1cm,font=\small,text=figInk]
  \node[ls panel] at (0,.9) {(a) The choices at sample $a=2$, $n=5$};
  \node[font=\footnotesize,anchor=east] at (-.15,.22) {$d$};
  \foreach \d in {0,...,4}
    \node[font=\footnotesize] at (.72*\d+.36,.22) {$\d$};
  \foreach \j in {1,...,4} {
    \pgfmathtruncatemacro{\row}{\j-1}
    \node[font=\footnotesize,anchor=east] at (-.15,-.65*\row-.3) {$j=\j$};
    \foreach \d in {0,...,4} {
      \pgfmathtruncatemacro{\v}{mod(\j+\d,5)}
      \ifnum\d<2
        \draw[ls line,fill=figGrey] (.72*\d,-.65*\row) rectangle ++(.72,-.6);
        \node[text=figSlate] at (.72*\d+.36,-.65*\row-.3) {$\v$};
        \draw[draw=figSlate!65,line width=.55pt]
          (.72*\d+.15,-.65*\row-.12)--++(.42,-.36);
      \else
        \draw[ls line,fill=white] (.72*\d,-.65*\row) rectangle ++(.72,-.6);
        \node at (.72*\d+.36,-.65*\row-.3) {$\v$};
      \fi
    }
  }
  \draw[draw=figBlue,line width=1.3pt] (1.44,.04) rectangle (2.16,-2.59);
  \draw[decorate,decoration={brace,mirror,amplitude=3pt},draw=figSlate]
    (0,-2.8)--(1.44,-2.8);
  \node[font=\footnotesize,text=figSlate,anchor=north] at (.72,-3.03) {used};
  \draw[decorate,decoration={brace,mirror,amplitude=3pt},draw=figInk]
    (1.44,-2.8)--(3.6,-2.8);
  \node[font=\footnotesize,anchor=north] at (2.52,-3.03) {$d_j\ge2$};
  \node[ls fine,anchor=west,text width=2.6cm] at (4,-1.05)
    {Each row lists its colours in order of cyclic distance from $j$.};
  \node[ls panel] at (7.8,.9) {(b) The sum forces the next column};
  \foreach \j in {1,...,4} {
    \pgfmathtruncatemacro{\row}{\j-1}
    \node[font=\footnotesize,anchor=east] at (7.7,-.65*\row-.3) {$d_{\j}$};
    \foreach \d in {0,1}
      \draw[ls line,fill=figBlue!23] (7.9+.57*\d,-.65*\row-.08) rectangle ++(.57,-.45);
    \foreach \d in {2,3}
      \draw[draw=figSlate,dashed,line width=.4pt] (7.9+.57*\d,-.65*\row-.08) rectangle ++(.57,-.45);
  }
  \node[anchor=west,font=\footnotesize] at (10.85,-.6)
    {$\displaystyle 8\le\sum_{j=1}^{4}d_j=10-c_2$};
  \node[anchor=west] at (10.85,-1.35) {$c_2\le2$};
  \node[anchor=west,font=\footnotesize] at (10.85,-2.05) {$c_0=0$, $c_1=1$};
  \node[anchor=west] at (10.85,-2.55) {$c_2\ge2$};
  \node[anchor=west,text=figBlue] at (7.8,-3.15)
    {$c_2=2,\qquad d_1=d_2=d_3=d_4=2$.};
  \node[ls panel] at (0,-4.15) {(c) The forced Latin array and the binary labels};
  \node[font=\footnotesize,anchor=east] at (-.15,-4.7) {$a$};
  \foreach \a in {0,...,4}
    \node[font=\footnotesize] at (.7*\a+.35,-4.7) {$\a$};
  \foreach \j in {1,...,5} {
    \pgfmathtruncatemacro{\row}{\j-1}
    \node[font=\footnotesize,anchor=east] at (-.15,-5-.7*\row-.35) {$\j$};
    \foreach \a in {0,...,4} {
      \pgfmathtruncatemacro{\v}{mod(\j+\a,5)}
      \ifnum\j<5
        \ifnum\v<\j
          \draw[ls line,fill=figRust!23] (.7*\a,-5-.7*\row) rectangle ++(.7,-.7);
        \else
          \draw[ls line,fill=white] (.7*\a,-5-.7*\row) rectangle ++(.7,-.7);
        \fi
      \else
        \draw[ls line,fill=figGrey!60] (.7*\a,-5-.7*\row) rectangle ++(.7,-.7);
      \fi
      \node at (.7*\a+.35,-5-.7*\row-.35) {$\v$};
    }
  }
  \draw[draw=figBlue,line width=1.3pt] (1.4,-4.96) rectangle (2.1,-8.54);
  \node[font=\footnotesize,anchor=east,text=figRust] at (-.15,-8.95) {$\# f_1$};
  \foreach \a in {0,...,4}
    \node[font=\footnotesize,text=figRust] at (.7*\a+.35,-8.95) {$\a$};
  \draw[ls line,fill=figRust!23] (4.05,-5.18) rectangle ++(.36,-.36);
  \node[font=\footnotesize,anchor=west] at (4.58,-5.36) {label $1$: $c<j$};
  \draw[ls line,fill=white] (4.05,-5.86) rectangle ++(.36,-.36);
  \node[font=\footnotesize,anchor=west] at (4.58,-6.04) {label $0$: $c\ge j$};
  \node[ls fine,anchor=north west,text width=2.7cm] at (4.05,-6.95)
    {Column $a$ has $a$ filled cells.};
  \node[font=\footnotesize,anchor=west] at (4.05,-8.15) {Last row: $c_a=a$.};
  \node[font=\footnotesize,anchor=west] at (8.3,-5.1) {Row $j=3$, sorted by colour};
  \foreach \c in {0,...,4} {
    \ifnum\c<3
      \draw[ls line,fill=figRust!23] (8.3+.9*\c,-5.6) rectangle ++(.8,-1.1);
      \node at (8.7+.9*\c,-6.4) {$1$};
    \else
      \draw[ls line,fill=white] (8.3+.9*\c,-5.6) rectangle ++(.8,-1.1);
      \node at (8.7+.9*\c,-6.4) {$0$};
    \fi
    \node at (8.7+.9*\c,-5.9) {$\c$};
    \draw[draw=figSlate!70,line width=.4pt] (8.3+.9*\c,-6.15)--++(.8,0);
  }
  \node[font=\footnotesize,anchor=east] at (8.18,-5.9) {colour};
  \node[font=\footnotesize,anchor=east] at (8.18,-6.4) {label};
  \node[anchor=north west,text width=6.8cm] at (8.3,-7.25)
    {$\displaystyle u_3=(e_0f_1)\wedge(e_1f_1)\wedge(e_2f_1)$\newline\vspace{3pt}
     $\displaystyle\hphantom{u_3={}}\wedge(e_3f_0)\wedge(e_4f_0).$};
  \node[ls fine,anchor=north west,text width=6.6cm] at (8.3,-8.45)
    {The prescribed exterior coordinate fixes both colour
     and the auxiliary label. The distance argument forces one contributing
     array; its total sign is $+1$.};
\end{tikzpicture}
\caption{The induction in the unit-coefficient proof, shown at
$a=2$ for $n=5$. The earlier columns have removed the first two
cyclic distances from every row. The lower bound on the remaining
distances and the unused last-row colour force equality, thereby
forcing the entire next column. The filled region in panel (c)
records the powers $t_a^a$ directly.}
\label{fig:unit-coefficient}
\end{figure}
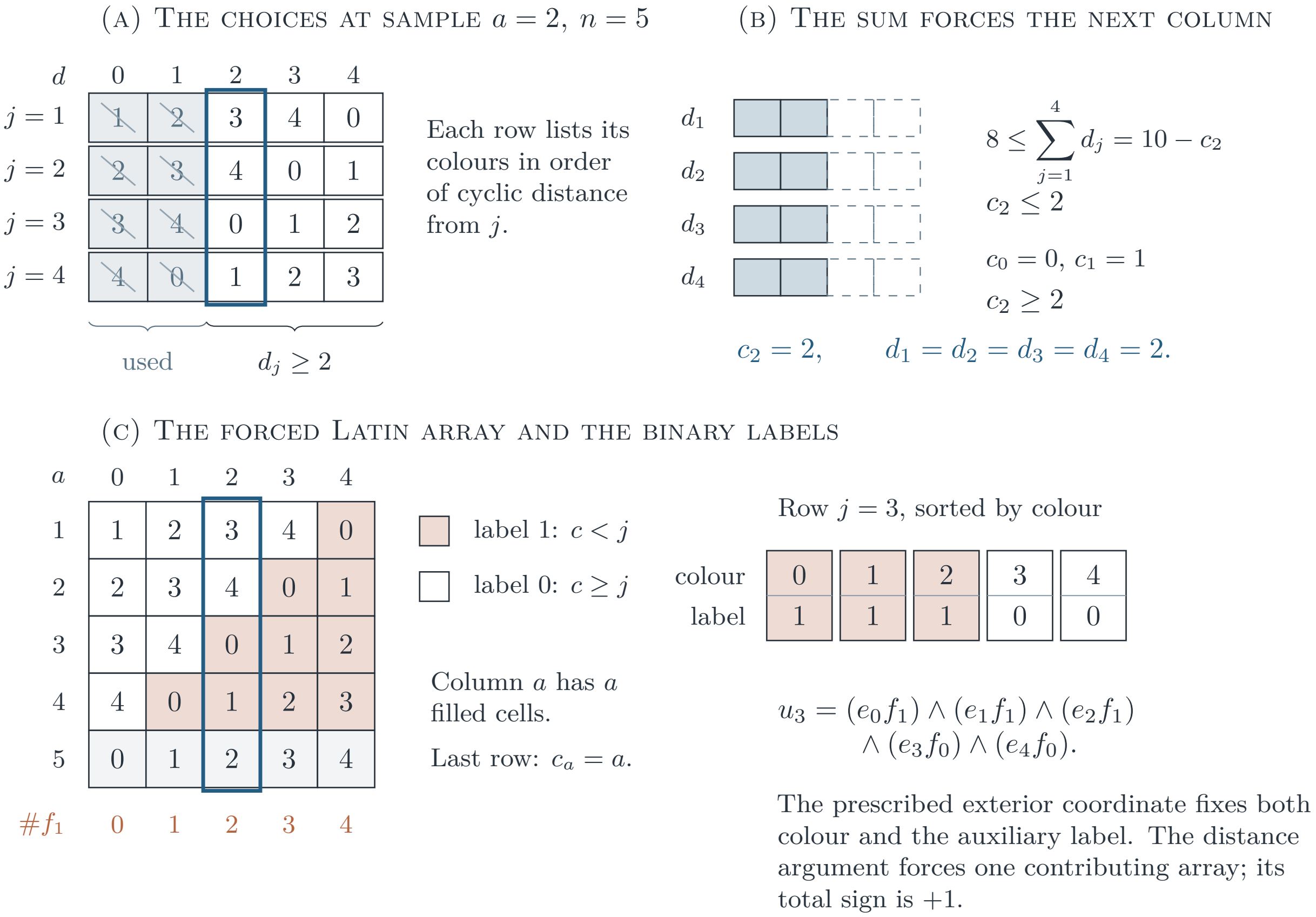

% END fig_unit.tex

There is consequently one contributing colour array. Its signs
can be computed from cyclic shifts. In sample column $a$, the
ordered colours are
\[
          1+a,2+a,\ldots,n-1+a,a\pmod n,
\]
whose permutation sign is $(-1)^{(a+1)(n-1)}$. In output row
$j<n$, the colours occur in the order $j,j+1,\ldots,j+n-1$
modulo $n$. Reordering the selected colour--auxiliary pairs into
colour-first order has sign $(-1)^{j(n-1)}$. The last row is
already in increasing order. Thus the total sign is
\begin{align*}
 (-1)^{(n-1)\left(\sum_{a=0}^{n-1}(a+1)+\sum_{j=1}^{n-1}j\right)}
       &=(-1)^{n^2(n-1)}=1.
\end{align*}
Each selected auxiliary term has coefficient $1$. The required
coefficient is therefore $1$.
\end{proof}

\begin{proof}[Proof of Theorem~\ref{thm:all-field-packing}]
Place the prescribed basis last, and assign the other bases the
roles $j=1,\ldots,n-1$ in any prescribed order. The grading in
\eqref{eq:unit-graded-target} is preserved by changes of basis.
For invertible input matrices, equivariance therefore gives
\[
 \widetilde{\mathcal H}_n(t(A))
 =\left(\bigotimes_{j<n}
      \left.\Lambda^n(A_j^{\mathsf T}\otimes I_2)\right|_{M_j}
      \otimes\Lambda^n(A_n^{\mathsf T})\right)
                 \widetilde{\mathcal H}_n(\varepsilon_n)\ne0.
\]
The rightmost vector has an integer unit coordinate by
Theorem~\ref{thm:unit-coefficient}, and the displayed linear map
is invertible over every field.

Choose a nonzero coordinate, then a nonzero summand in its
expansion. Its scalar part is a product of $n$ mixed determinants,
so it selects $n$ transversal bases. In row $j<n$, let $S_j^0,S_j^1$
be the sets of original labels carrying auxiliary label $0,1$.
The exterior degrees and the chosen coordinate give
\begin{equation}\label{eq:packing-row-profile}
 |S_j^0|=n-j,\qquad |S_j^1|=j,\qquad
 d_j:=|S_j^0\cap S_j^1|\le\min(j,n-j).
\end{equation}
A label in the intersection occurs twice. A label in the symmetric
difference occurs once, and a label outside the union is omitted.
Since $|S_j^0|+|S_j^1|=n$,
\[
 |S_j^0\cup S_j^1|=n-d_j,
 \qquad |\{0,\ldots,n-1\}\setminus(S_j^0\cup S_j^1)|=d_j.
\]
The last factor $\Lambda^nV_n$ uses all labels of the prescribed
basis once. Summing the row bounds proves that the number of
covered original labels is at least
\begin{equation}\label{eq:packing-total-coverage}
 n^2-\sum_{j=1}^{n-1}d_j
 \ge n^2-\sum_{j=1}^{n-1}\min(j,n-j)
 =n^2-\left\lfloor\frac{n^2}{4}\right\rfloor
 =\left\lceil\frac{3n^2}{4}\right\rceil.
\end{equation}
\end{proof}

\begin{corollary}
For invertible frames over a commutative ring the legal products
of determinants in Theorem~\ref{thm:all-field-packing} generate the
unit ideal. They give a single packing over every local ring and
a packing on a principal-open cover in general.
\end{corollary}
\begin{proof}
At each maximal ideal reduce the frames modulo that ideal and apply
the field theorem. Some legal product has nonzero residue. The ideal
of the products lies in no maximal ideal, so equals the unit ideal.
\end{proof}

\begin{corollary}\label{cor:triangular-priorities}
Over every field the positions in Theorem~\ref{thm:all-field-packing}
can be fixed explicitly. Number the columns $0,\ldots,n-1$. In row
$j<n$ the first $n-j$ positions receive distinct labels and so do
its last $j$ positions. One may prescribe any $n-j$ labels for the
first positions in each row simultaneously. With the choice of
labels left to the rule, all rows can instead be assigned on arrival
in any adaptive order. Each undistinguished row may then receive
two independent bases, one for each group of positions.
\end{corollary}
\begin{proof}
Take the product of the column determinants and alternate separately
in both groups of each row $j<n$ and on the full distinguished row.
Call the resulting multilinear functional $L$. Its coordinate on
\[
 (e_j\wedge\cdots\wedge e_{n-1})\otimes
 (e_0\wedge\cdots\wedge e_{j-1})
\]
in every undistinguished row and on the full volume in the last row
is an integer unit. Indeed, imposing these groups gives exactly
$a$ marked cells in column $a$. Hence every surviving term is a
term of the unit coordinate of Theorem~\ref{thm:unit-coefficient}.
The unique contributing array there has $i_{ja}=j+a\pmod n$, so
$i_{ja}<j$ exactly in the last $j$ positions. It therefore belongs
to this single choice of positions, with coefficient $\pm1$ after
the fixed changes of wedge order. Lemma~\ref{lem:first-split-bijection}
now places the rows online, also for independent frames in the two groups.

For the specified labels, pass to a rational function field and
choose a common complete flag $F_j$ transverse to their respective
$(n-j)$-dimensional spans. Fix a basis $e_0,\ldots,e_{n-1}$ with
$F_j=\langle e_0,\ldots,e_{j-1}\rangle$. Put the priority wedge
in the first group and the volume $e_0\wedge\cdots\wedge e_{j-1}$
in the second. Expand every priority wedge in the exterior basis.
A nonzero term uses all $n$ colours in each column and all $n$ in
the distinguished row. Its total sum of colour indices in the first
groups is consequently
\[
   (n-1)\sum_{a=0}^{n-1}a-\sum_{j=1}^{n-1}\sum_{a=0}^{j-1}a
       =\sum_{j=1}^{n-1}\sum_{a=j}^{n-1}a.
\]
On the right each inner sum is the largest possible sum for
$n-j$ distinct indices. Equality thus forces the first wedge in
every row to have index set $\{j,\ldots,n-1\}$. Its coefficient
is the determinant of the priority frame in $V/F_j$, nonzero by
transversality. The value of $L$ is the product of these determinants
times the unit above and the distinguished-row volume. Expand each
$F_j$-volume in wedges of actual input labels, then expand the row
alternations. A nonzero summand gives the asserted placements over
the original field.
\end{proof}

\subsection{Rational distributions on the packings}

Let $G$ be a product of special linear groups over an algebraically
closed field, with diagonal torus $T$. For a vector $v$ in a rational
$G$-module, write $\operatorname{supp}_T(v)$ for the weights at which
its component is nonzero. If $v\ne0$ and its stabilizer lies in no
proper parabolic of $G$, then
\begin{equation}\label{eq:occupation-convex-hull}
       0\in\operatorname{conv}\bigl(\operatorname{supp}_T(gv)\bigr)
       \qquad(g\in G).
\end{equation}
Indeed Kempf's instability theorem gives $0\notin\overline{Gv}$
\cite{Kempf}. If strict separation placed the finite weight support
on one side of the origin, one could take a rational separating
functional and clear denominators. The corresponding one-parameter
subgroup of $T$ would carry $gv$ to zero in the limit. A parabolic
of $G$ is a product of parabolics of its factors. Thus it suffices
that the stabilizer contain a subgroup whose projection acts
irreducibly on the natural module of each factor.

\begin{figure}[tbp]
\centering
\begin{tikzpicture}[x=1cm,y=1cm,font=\footnotesize,text=figInk]
\node[ls panel] at (0,0) {(a) The two first assignments};
\node[anchor=west] at (0,-.54)
  {$P=\det(a_1,b)\det(a_2,c)$};
\node[anchor=north west,inner sep=0pt] at (.12,-1.05) {
\renewcommand{\arraystretch}{1.5}
\begin{tabular}{@{}ccc@{}}
$(a_1,a_2)$ & forced $(b,c)$ & $F_\sigma(b,c)$\\
\midrule
$(e_1,e_2)$ & $(e_2,e_1)$ & $-b_2c_1$\\
$(e_2,e_1)$ & $(e_1,e_2)$ & $-b_1c_2$
\end{tabular}};
\node[anchor=west] at (0,-3.31)
  {All three input bases are $(e_1,e_2)$.};
\draw[figSlate!40] (6.46,.02)--(6.46,-3.52);
\node[ls panel] at (6.86,0) {(b) Centred label counts};
\begin{scope}[shift={(9.4,-2.30)},x=1.08cm,y=.78cm]
\draw[ls arrow,figSlate] (-1.7,0)--(1.92,0)
  node[right] {$x_B$};
\draw[ls arrow,figSlate] (0,-1.4)--(0,1.55)
  node[above] {$x_C$};
\draw[figBlue,line width=1pt] (-1,1)--(1,-1);
\fill[figRust] (-1,1) circle (2.5pt);
\node[above left,inner sep=2pt] at (-1,1) {$F_{12}$};
\fill[figBlue] (.945,-1.075) rectangle (1.055,-.925);
\node[right,inner sep=3pt] at (1.07,-1) {$F_{21}$};
\draw[draw=figInk,fill=white,line width=.7pt] (0,0) circle (2.45pt);
\end{scope}
\end{tikzpicture}
\caption{Input $A$ fills one slot of each determinant, and $B,C$
each fill one slot. Once $A$ is ordered, each other input has only
one successful label. For $i=B,C$ write
$x_i=\mathbf 1_{\{i\text{ uses }e_1\}}-1/2$. The two completions
give $(-1/2,1/2)$ and $(1/2,-1/2)$. Their midpoint gives each label
probability $1/2$ at each one-slot input. In the proof, multiplication
of the two residuals adds their weights.}
\label{fig:grouped-occupation}
\end{figure}
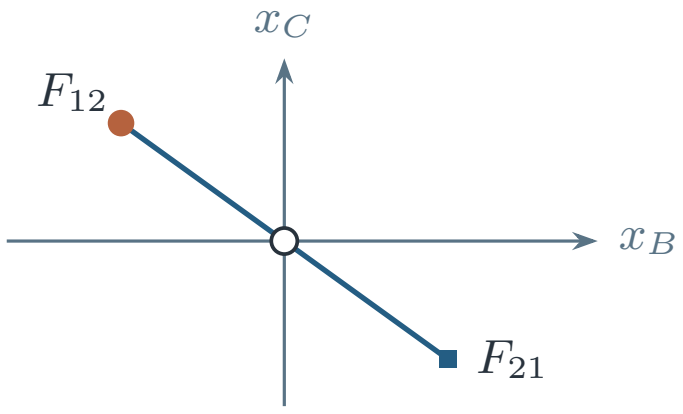

\begin{proposition}\label{prop:grouped-occupation-distribution}
In the setting of Lemma~\ref{lem:first-split-bijection}, let input
$i$ have $r_i$ slots and fix one labelled basis per input. Keep all
destinations and groups fixed. One may require a specified input with
$n$ slots to use its entire basis. There is a rational probability
distribution on successful lists in which each label of input $i$
is used $r_i/n$ times in expectation. Every list uses distinct
labels within each group and uses the specified basis bijectively
if one was prescribed. Its bijection may vary across the support.

Let $s$ count the inputs having a group of size strictly between
$0$ and $n$, excluding the specified input if present. At most
$s(n-1)+1$ lists suffice. In particular every label has expected
multiplicity one when all inputs have $n$ slots.
\end{proposition}
\begin{proof}
Work over the algebraic closure. First suppose no input is specified.
The nonzero tensor $F$ of the grouped alternations is fixed by the
simultaneous $\mathrm{SL}(V)$, since each output is a determinant.
For the product $G$ of the special linear groups on the input spaces,
this diagonal subgroup is contained in no proper parabolic. Thus \eqref{eq:occupation-convex-hull} applies to $F$.

Now take the specified basis as the ambient coordinate basis.
Figure~\ref{fig:grouped-occupation} shows how a fixed first order
can force the later label choices. For
each bijection $\sigma$ of its labels to its destinations, write
$F_\sigma\in W$ for the residual tensor on the other inputs, which
remain alternating in their groups. Each $F_\sigma$ is nonzero by
Lemma~\ref{lem:first-split-bijection}, so their product
$Z=\prod_\sigma F_\sigma$ in the symmetric algebra of $W$ is nonzero.
Let $G$ now denote the product over the remaining inputs. A simultaneous monomial
matrix of determinant one permutes the $F_\sigma$ up to the sign
of its permutation: the product of its $n$ diagonal rescalings is
that sign. The resulting sign on $Z$ is $+1$ since $n!$ is even
for $n\ge2$; rank one is immediate. The monomial subgroup acts
irreducibly in every factor: the diagonal torus separates the
coordinate lines and permutations act transitively on them. Hence
its diagonal image lies in no proper parabolic of $G$. Equation~\eqref{eq:occupation-convex-hull} applies to $Z$.

Passing to the actual bases in the active inputs preserves
\eqref{eq:occupation-convex-hull}, since an invertible matrix is a
scalar times a special linear matrix over the algebraic closure. For $F$ each
weight is represented, up to the dual sign, by the array of label
multiplicities after subtracting the row mean $r_i/n$ from row $i$. In $Z$ every
supported weight is a sum of $n!$ such weights of the individual
$F_\sigma$. Dividing by $n!$ in the real weight space therefore
places the array with constant rows $r_i/n$ in the convex hull
of occupations in both cases. Each nonzero exterior coordinate has a nonzero
summand when its alternations are expanded, giving a successful
list over the original field with precisely those occupations.
A group of size $n$ uses every label once, so only $s$ rows vary,
each with fixed sum $r_i$. An affinely independent
support has size at most $s(n-1)+1$, and its barycentric coefficients
are rational because the occupation arrays are integral and the row means rational.
\end{proof}

The same argument balances the groups separately. Give each group
of size $d$ its own labelled basis, and even allow different groups
of one input to receive different bases. Treat each group as an input
with $d$ slots in the proposition. There is then a distribution in
which every label of that group occurs with probability $d/n$.
If $b$ groups have size strictly between $0$ and $n$, at most
$b(n-1)+1$ lists suffice. When several groups use the same actual
basis, this prescribes its marginal probabilities separately on
their fixed sets of destinations.

\begin{theorem}\label{arch:fractional-packing}
Let $n\ge2$. Fix $n$ labelled bases over any field, choose one
as the last basis and order the other $n-1$. There is a rational
probability distribution on at most $(n-2)(n-1)+1$ lists of $n$
transversal bases such that every input label occurs exactly once in
expectation. Every list uses the last basis and basis
$j_0=\lfloor n/2\rfloor$ exactly once, covers at least
$n^2-\lfloor(n-1)^2/4\rfloor$ labels and uses each label at most
twice. At each remaining row $j$ at most $\min(j,n-j)$ labels
occur twice, and precisely as many are omitted. The order of the last
basis in the output columns may be prescribed in every list.
Rank one has a single placement.
\end{theorem}
\begin{proof}
Use the fixed positions of Corollary~\ref{cor:triangular-priorities},
whose grouped tensor has an exterior coordinate $\pm1$. In
Proposition~\ref{prop:grouped-occupation-distribution} specify basis
$j_0$. The last basis is fully alternating, so $n-2$ other rows
can vary. In each such row $j$ the two sets of selected labels
have sizes $n-j$ and $j$. Their intersection counts both repetitions
and omissions, and has size at most $\min(j,n-j)$. Summing over
$j\ne j_0$ gives $\lfloor(n-1)^2/4\rfloor$. Permute the output columns
of each list to put the last basis in its prescribed order.
\end{proof}

The value $\widetilde{\mathcal H}_n(E_n)$ of the graded covariant
in \eqref{eq:unit-graded-covariant} is also semistable. Its unit
coordinate gives nonvanishing, and equivariance puts the diagonal
$\mathrm{SL}_n$ in its stabilizer. An invertible change of the input bases stays in the
same product-group orbit up to scalar over the algebraic closure.

For any real weights on the labels, some list in this support has
total weight at most the sum of all label weights. The same distribution
works for every choice of weights. For invertible frames over a
commutative local ring, apply the theorem in the residue field.
Each output determinant on the same labels is then a unit.

\begin{corollary}\label{cor:cut-packing-distribution}
For fixed input bases the lists of Theorem~\ref{thm:online-winding-packing}
admit a rational probability distribution on at most
$(n-2)(n-1)+1$ lists for which every label occurs exactly once in
expectation. Every support member has at most
$\lfloor(n-1)^2/4\rfloor$ omissions and the same $m-n+2$ exact
inputs. At $m=n$ the other exact input may be specified. If the output
columns may be renamed separately in each list, the first basis
can also be put into a common prescribed order.
\end{corollary}
\begin{proof}
Specify the first input in Proposition~\ref{prop:grouped-occupation-distribution}.
The cut leaves $n-2$ further inputs split. At $m=n$ the incidence
graph is complete, so input relabelling specifies the second exact
basis. A permutation of the output columns in each list restores
the prescribed first order and preserves all label multiplicities.
\end{proof}

\Needspace{4\baselineskip}
\medskip
\noindent\textit{Use of AI.} The author developed the original results and main
methods. ChatGPT and OpenAI's Codex assisted with proofs, computational
checks, literature searches, and language editing. The author verified the
arguments and results and takes full responsibility for the manuscript.

\smallskip
\noindent\textit{Email.} \href{mailto:eren321@gmail.com}{\nolinkurl{eren321@gmail.com}}
\end{document}